\documentclass[11pt,a4paper]{article}
\usepackage{cmap}
\usepackage[T1]{fontenc}
\usepackage{lmodern}
\input{glyphtounicode}
\usepackage{amsmath,amssymb,amsthm}
\usepackage{booktabs}
\usepackage{graphicx}
\usepackage{enumitem}
\usepackage{longtable}
\usepackage[margin=25mm]{geometry}
\usepackage{xcolor}
\usepackage{microtype}
\usepackage[unicode,pdfencoding=auto,colorlinks=true,linkcolor=blue!50!black,citecolor=green!40!black,urlcolor=blue!50!black]{hyperref}
\hypersetup{pdftitle={Singularities of the Oja--Brockett Flow},pdfauthor={Shintaro Yoshizawa}}

\setlist{itemsep=2pt,topsep=4pt}
\numberwithin{equation}{section}

\newcommand{\R}{\mathbb{R}}
\newcommand{\C}{\mathbb{C}}
\newcommand{\Z}{\mathbb{Z}}
\newcommand{\Q}{\mathbb{Q}}
\newcommand{\g}{\mathfrak{g}}
\newcommand{\N}{\mathcal{N}}
\newcommand{\cS}{\mathcal{S}}
\newcommand{\qb}[2]{\genfrac{[}{]}{0pt}{}{#1}{#2}_t}
\DeclareMathOperator{\tr}{tr}
\DeclareMathOperator{\diag}{diag}
\DeclareMathOperator{\ind}{ind}
\DeclareMathOperator{\grad}{grad}
\DeclareMathOperator{\Hess}{Hess}
\DeclareMathOperator{\Fl}{Fl}
\DeclareMathOperator{\St}{St}
\DeclareMathOperator{\spec}{spec}

\DeclareMathOperator{\rank}{rank}

\newcommand{\proved}{\textup{[\textsc{Proved}]}}
\newcommand{\computed}{\textup{[\textsc{Verified by computation}]}}
\newcommand{\evidence}{\textup{[\textsc{Numerical evidence}]}}
\newcommand{\conjectured}{\textup{[\textsc{Conjectural}]}}

\theoremstyle{plain}
\newtheorem{thm}{Theorem}[section]
\newtheorem{prop}[thm]{Proposition}
\newtheorem{lem}[thm]{Lemma}
\newtheorem{cor}[thm]{Corollary}
\newtheorem{conj}{Conjecture}
\theoremstyle{definition}
\newtheorem{defn}[thm]{Definition}
\newtheorem{ex}[thm]{Example}
\newtheorem{prob}{Problem}
\theoremstyle{remark}
\newtheorem{rem}[thm]{Remark}

\begin{document}
\sloppy

\title{Singularities of the Oja--Brockett Flow}
\author{Shintaro Yoshizawa\thanks{Affiliation: Nagoya Mathematical and Information Science Research.\protect\\ Email: \href{mailto:shintaro.yoshizawa.net@gmail.com}{\texttt{shintaro.yoshizawa.net@gmail.com}}}}
\date{}
\maketitle

\begin{abstract}
We study \emph{eigenvalue dynamical systems}---differential equations whose limits compute eigenvalues and eigenvectors of matrices---from the viewpoint of singularity theory and $D$-modules.
Our central object is the Oja--Brockett flow $\dot X=AXD-XDX^{\top}AX$, shown by Yoshizawa, Helmke and Starkov (YHS) to be a gradient flow on the whole Euclidean space, together with its potential
\[
  f(X)=\tfrac14\tr\bigl((AXDX^{\top})^2\bigr)-\tfrac12\tr\bigl(A^2XD^2X^{\top}\bigr),\qquad X\in\R^{n\times k}.
\]
Since $f$ is a polynomial, it complexifies directly, and the machinery of vanishing cycles, bouquets of spheres and $D$-modules of oscillatory integrals becomes available.

Starting from the preliminaries and assuming as little background as possible, we establish the following results.
\begin{itemize}
\item \textbf{The real picture.} A closed formula for the generating function of the indices of the real critical points. Restriction to the Stiefel manifold yields a $\Z/2$-perfect Morse function on a partial flag manifold, recovering the cell structure of the Brockett flow.
\item \textbf{The complex picture.} A complete classification of the complex critical points (via complex symmetric matrices $\cS$ with $\cS^2$ diagonal, and complex Householder reflections), the number $\mu(n,k)$ of critical points, and explicit critical values. For $k\ge2$, \emph{non-real} critical points appear.
\item \textbf{Bouquets.} For $k=1$ we prove tameness for every $n$ and show that the generic fibre is $\bigvee^{2n+1}S^{n-1}$; for $(n,k)=(2,2)$ it is $\bigvee^{25}S^3$ ($17$ real and $8$ non-real vanishing cycles).
\item \textbf{Parameters.} An explicit discriminant, including a new component other than eigenvalue collisions, and a pitchfork bifurcation along it; monodromy and the Berry phase.
\item \textbf{$D$-modules.} An explicit derivation of the Gauss--Manin system of the oscillatory integral. Its irregular type (exponential factors) coincides with the critical values; Stokes jumps; and a uniform interpretation of the discriminant as the confluence of exponential factors.
\item \textbf{Conceptual explanations.} The meaning and universality of bouquets, the concrete mechanism of cell attachment, why oscillatory integrals appear, and what Stokes matrices reveal, each explained where the notion is defined. This includes a proof of the Morse--Bott property at weight collisions, a confluence theorem for exponential factors, and elementary accounts of the Springer correspondence, Picard--Lefschetz reflections and the Hotta--Kashiwara system.
\item \textbf{General theory of the Gauss--Manin system.} The YHS metric becomes Euclidean in the $Y$-coordinates; Euler identities and scaling; integral representations via the polar decomposition (Rayleigh quotients for $k=1$, Wishart-type averages of the Brockett partition function in general); explicit formulas for the linearized spectrum and the Hessian determinant; the spectrum at infinity; and a dictionary between the Gauss--Manin system and the Oja--Brockett flow.
\item \textbf{A random matrix viewpoint.} The partition function is reinterpreted as a quartic matrix integral with external fields. For $(2,2)$ the Gauss--Manin system is made completely explicit sector by sector under the sign group (verified numerically to machine precision), and the spectrum at infinity $\{1,\frac32^{(6)},2^{(11)},\frac52^{(6)},3\}$ is determined. The complex ($\beta=2$) model with a one-sided external field is solved exactly via the HCIZ integral; the loop equations close (with rank $2^k$) for one-sided fields but not for two-sided ones.
\item \textbf{Constant terms, Maslov indices and time dependence.} Solutions of the equation $C+AXD-XDX^{\top}AX=0$ with a constant term are interpreted as fibres of a gradient (Lagrangian) map. We prove that the signed number of real solutions is always $1$, that for $k=1$ the Galois group of the solutions is the full symmetric group $S_{2n+1}$ (so the equation is not solvable by radicals), and that the bifurcation set carries cusps and $D_4^+$ umbilics (the ``factor-three rule''). We establish a dichotomy: eigenvalue degeneracies have codimension $2$ (Maslov index $0$, monodromy by sign changes only), whereas for commuting families or indefinite $A$ the Maslov index jumps across walls of codimension $1$; this explains how the state behaves when time-dependent coefficients pass through a degeneracy (continuous rotation versus delayed reordering).
\item \textbf{Band matrices, repeated eigenvalues and the S-Oja--Brockett flow.} The S-Oja--Brockett equation with a not necessarily symmetric $A$ is reduced by symmetrization, and a complete classification of equilibria allowing repeated eigenvalues of $A$ and $D$ is given (strata of partial isometries, Morse--Bott property, normal hyperbolicity). For a $(2\ell+1)$-diagonal $A$ we exhibit a ``band ladder'': the maximal multiplicity $\ell$, the number of diagonal symmetrization conditions, the topological types of equilibrium families, the Euler characteristic of the complex fibre (depending only on parities of multiplicities), and the maximal corank $\ell+1$ of singularities of the gradient map all increase step by step with the bandwidth.
\end{itemize}
We conclude with conjectures and problems concerning general $(n,k)$, non-symmetric matrices, other eigenvalue flows, and Lie-theoretic generalizations.
Each statement is labelled as \proved{} (proof given), \computed{} (confirmed by exact computation or high-precision numerics), \evidence{} (strong computational evidence) or \conjectured{} (conjecture).
\end{abstract}

\newpage
\tableofcontents
\newpage

\section{Introduction: the question and a map of the paper}\label{sec:intro}

\subsection{The question}

The question pursued in this paper can be stated in one sentence.
\begin{quote}
\emph{What topological structure (a bouquet of spheres) does the configuration of equilibria of an eigenvalue-computing gradient flow acquire when it is viewed as the system of vanishing cycles of a function, and how is this structure reflected in a $D$-module, that is, in a system of linear differential equations?}
\end{quote}

\subsection{The cast}

\begin{enumerate}
\item \textbf{Eigenvalue dynamical systems}: the gradient flow of the Rayleigh quotient, Oja's flow, Brockett's double bracket flow, and the Oja--Brockett flow.
      Each of them descends some function $f$, and its limit points (equilibria) are eigenvectors.
\item \textbf{Morse theory}: the theory by which the shape (topology) of a space is read off from the critical points of a function $f$ and their indices.
\item \textbf{Vanishing cycles and bouquets}: when the function is considered over the complex numbers, each critical point carries a sphere that collapses onto it, and the level set as a whole becomes a collection of spheres joined at one point (a bouquet).
\item \textbf{$D$-modules and oscillatory integrals}: the system of linear differential equations satisfied by an integral $\int e^{-f/\hbar}$.
      The critical values govern the behaviour of the solutions at $\hbar=0$ (the exponential factors), and the intersection pattern of the vanishing cycles governs the Stokes phenomenon.
\end{enumerate}
The line of argument is
\[
\begin{aligned}
  &\text{eigenvalue dynamical system}\ \xrightarrow{\ \text{gradient flow}\ }\ \text{Morse theory of } f\\
  &\quad\xrightarrow{\ \text{complexification}\ }\ \text{vanishing cycles, bouquets}\\
  &\quad\xrightarrow{\ \text{oscillatory integrals}\ }\ \text{$D$-modules, Stokes phenomena}.
\end{aligned}
\]
The significance of the result of Yoshizawa, Helmke and Starkov~\cite{YHS} is that the first arrow holds not only on compact manifolds (orthogonal groups or Stiefel manifolds) but on the whole Euclidean space $\R^{n\times k}$.
Once a polynomial function on the whole Euclidean space is available, the subsequent arrows can be applied directly.

\subsection{Summary of the main results}

Throughout, $A=\diag(\lambda_1,\dots,\lambda_n)$ and $D=\diag(\mu_1,\dots,\mu_k)$ have distinct positive diagonal entries (Section~\ref{sec:notation}).
``Generic'' means avoiding finitely many algebraic equalities.

\begin{center}
\small
\begin{longtable}{@{}p{0.06\textwidth}p{0.62\textwidth}p{0.24\textwidth}@{}}
\toprule
 & Statement & Status and location\\
\midrule
\endhead
\multicolumn{3}{@{}l}{\textbf{The real picture}}\\
R1 & YHS: the Oja--Brockett flow is a gradient flow on $\R^{n\times k}$, and every solution converges to a single point. & \proved\ \cite{YHS}, Thm.~\ref{thm:YHS}\\
R2 & Classification of the real critical points and an explicit formula for their Hessian indices. & \proved\ Prop.~\ref{prop:index}\\
R3 & Index generating function $P_{n,k}(t)=\sum_r2^rt^{(n-r)(k-r)}\qb kr[n]_t!/[n-r]_t!$. & \proved\ Thm.~\ref{thm:P}\\
R4 & The restriction to the Stiefel manifold is a $\Z/2$-perfect Morse function on $\Fl(1,\dots,k;\R^n)$. & \proved\ Thm.~\ref{thm:St}\\
R5 & Sublevel sets are shells $\simeq S^{nk-1}$; the Morse function on the shell is not perfect for $nk\ge2$. & \proved\ Sec.~\ref{sec:shell}\\
R6 & An elementary proof (via von Neumann's trace inequality) of the global minimum $-\frac14\sum_{r\le k}(\lambda_r\mu_r)^2$ and of its $2^k$ minimizers. & \proved\ Prop.~\ref{prop:globalmin}\\
\multicolumn{3}{@{}l}{\textbf{The complex picture}}\\
C1 & Under $Y=A^{1/2}XD^{1/2}$, $f=\frac14\tr(G^2)-\frac12\tr(Y^{\top}AYD)$ with $G=Y^{\top}Y$; the critical equations become row-wise matrix-pencil conditions. & \proved\ Sec.~\ref{sec:reduction}\\
C2 & Critical points are described by data $(S,T,\text{block partition},\text{reflection blocks})$. & \proved\ (one dimension count only) Thm.~\ref{thm:classification}\\
C3 & The number $\mu(n,k)=\sum_r\binom nr\binom kr2^rb_r$ and the critical values $-\frac14\sum_Pm_Ps_P^2$. & \proved\ + \computed\ Thm.~\ref{thm:count}\\
C4 & $k=1$: tame for every $n$; generic fibre $\simeq\bigvee^{2n+1}S^{n-1}$. & \proved\ Thm.~\ref{thm:k1}\\
C5 & $(2,2)$: tame; generic fibre $\simeq\bigvee^{25}S^3$. & \computed\ (exact) Cor.~\ref{cor:22}\\
C6 & For every $(n,k)$ there is no escape to infinity along isotropic directions. & \proved\ Prop.~\ref{prop:iso}\\
C7 & The real part of the vanishing sphere is $S^{i-1}$ for index $i$, and empty at non-real critical points. & \proved\ (local) + \computed\ Sec.~\ref{sec:dictionary}\\
C8 & $k=2$: the non-real critical points are exactly those with $G_{12}\ne0$, and they are isotropic ($\tr G=0$); this is precisely where the proof of the real classification breaks down. & \proved\ Prop.~\ref{prop:isotropic}\\
C9 & Complete classification for $k=2$: $8$ non-real critical points for each pair of rows; $\mu(n,2)=8n^2-4n+1$. & \proved\ Thm.~\ref{thm:k2class}\\
P5 & The minor component flow (MHM) is the Oja--Brockett potential with indefinite $A$. Real critical points pass into the imaginary world through pitchfork bifurcations at the walls $\sigma=\gamma_a$, while the bouquet is unchanged. Spurious critical points are realizations of non-real ones. PCA and MCA are the real and imaginary slices. & \proved\ + \computed\ Sec.~\ref{sec:MHM}\\
\multicolumn{3}{@{}l}{\textbf{Parameters and $D$-modules}}\\
P1 & The discriminant of $(2,2)$: $\lambda_1\lambda_2\mu_1\mu_2(\lambda_1-\lambda_2)(\mu_1-\mu_2)(\lambda_1\mu_1+\lambda_2\mu_2)^2(\lambda_1\mu_2+\lambda_2\mu_1)^2$. & \computed\ Thm.~\ref{thm:disc}\\
P2 & At a collision, non-real critical points escape to infinity at the rate $|\lambda_1-\lambda_2|^{-1/2}$ (failure of tameness). & \computed\ Sec.~\ref{sec:escape}\\
P4 & The product of the Hessian determinants over all complex critical points is a product of powers of the factors of the discriminant; explicit for $k=1$ and $k=2$ (all $n$). & \proved\ Thm.~\ref{thm:poissonprod-general} (Thm.~\ref{thm:poissonprod} for $(2,2)$)\\
P3 & At the weight collision $D=\mu I_k$ the real critical points merge into orbits of Stiefel manifolds $V_r(\R^k)$ ($\sum_{r\le k}\binom nr$ orbits). & \proved\ (orbits) + \computed\ (Morse--Bott, $(3,2)$) Sec.~\ref{sec:disc}\\
D1 & The Gauss--Manin system of the oscillatory integral is made explicit for $(1,1)$ and $(2,1)$; $\hbar=0$ is an irregular singularity of Poincar\'e rank $1$. & \proved\ Sec.~\ref{sec:GM}\\
D2 & Irregular type (exponential factors) $=$ critical values (with multiplicity). & \computed\ $(1,1),(2,1),(3,1),(2,2)$\\
D3 & Stokes jumps (coefficient $-1$); discriminant $=$ confluence of exponential factors. & \computed\ Sec.~\ref{sec:stokes}\\
\multicolumn{3}{@{}l}{\textbf{Constant terms, Maslov indices and time dependence}}\\
T1 & Solutions of $C+AXD-XDX^{\top}AX=0$ are fibres of the gradient map $\nabla f$; $\sum(-1)^{\ind}=1$ over real solutions, and there are $\mu(n,k)$ complex solutions when $f$ is tame. & \proved\ Thm.~\ref{thm:tiltcount}\\
T2 & $k=1$: secular equation, index formula, $1+2m$ real solutions, uniqueness of the global minimum. & \proved\ Thm.~\ref{thm:secular}\\
T3 & For $k=1$ the Galois group is $S_{2n+1}$ (not solvable by radicals once a constant term is present); for every $(n,k)$ the monodromy is transitive. & \proved\ Thm.~\ref{thm:galois}\\
T4 & Degree $3n-2$ of the bifurcation set; cusps and the $D_4^+$ umbilic for $n=2$ ($c_2=3c_1$); the factor-three rule. & \proved\ Prop.~\ref{prop:discdeg}, Thms.~\ref{thm:umbilic2}, \ref{thm:threefold}\\
T5 & Maslov--monodromy dichotomy: eigenvalue degeneracy has codimension $2$ (Maslov index $0$); walls of codimension $1$ occur for commuting families and for indefinite $A$. & \proved\ Thm.~\ref{thm:maslovdich}\\
T6 & Time-dependent coefficients: continuous rotation at avoided crossings; for commuting families the reordering is delayed until a time symmetric to the entrance time. & \proved\ (linearized) + \evidence\ Prop.~\ref{prop:slow}\\
T7 & Thom-polynomial predictions decrease in three stages (generic $\to$ isotropic leading term $\to$ OB). For $k=1$ the lifting gives $2^{n+1}=(2n+1)+1+2(2^n-n-1)$, the last term being the excess intersection of the isotropic quadric at infinity. & \proved\ + \computed\ Prop.~\ref{prop:threetier}, Thm.~\ref{thm:liftexcess}\\
T8 & Real umbilics are always hyperbolic, $D_4^+$ (elliptic $D_4^-$ never occurs). & \proved\ Thm.~\ref{thm:hyperbolicumbilic}\\
T9 & The deficit from the prediction $3^n$ is the contribution of the isotropic quadric at infinity: reduced if cubic terms are present ($3^n+1-2^{n+1}$), double for OB ($3^n-2n-1$). & \proved\ Thm.~\ref{thm:firstdrop}\\
T10 & One-dimensional reduction $Z=\int\prod(\sigma-c_i)^{-1/2}e^{-sV}$; difference of critical values $\frac14(q_b-q_a)(y_a-y_b)^{\cdot2}$. The Maxwell set is where the difference is isotropic; real critical values are in reverse order of $|y|^2$; there are no first-order transitions. & \proved\ Thms.~\ref{thm:onedimV}, \ref{thm:valuediff}, Cor.~\ref{cor:maxwell}\\
T11 & Three stages of multi-singularities for $n=2$: cusps $16\to12\to8$, nodes $36\to21\to8$, Maxwell degree $30\to16\to6$. The generic stage agrees with the formulas of Farnik--Jelonek--Ruas, and the OB deficit is concentrated at the isotropic points at infinity. & \computed\ Prop.~\ref{prop:multitier2}\\
\multicolumn{3}{@{}l}{\textbf{Band matrices, repeated eigenvalues and the S-Oja--Brockett flow}}\\
B1 & The S-Oja--Brockett flow reduces to the symmetric case. For half-bandwidth $\ell$, positive diagonal symmetrizability is governed by $(\ell-1)n-\frac{\ell(\ell+1)}2+1$ triangle identities. & \proved\ Thms.~\ref{thm:symmetrizer}, \ref{thm:bandcycles}\\
B2 & Complete classification of equilibria with multiplicities: partial isometries, strata as group orbits, Morse--Bott property, normal hyperbolicity, formulas for $N_\pm,N_0$. & \proved\ Thms.~\ref{thm:beq}--\ref{thm:bstratum}\\
B3 & Band ladder: multiplicities of an irreducible band matrix of half-bandwidth $\ell$ are $\le\ell$, and the bound is attained; product formula for the tridiagonal discriminant and a lower bound for the gaps. & \proved\ Thms.~\ref{thm:ladder}, \ref{thm:jacobidisc}\\
B4 & Euler identity and the parity principle; splitting formula (index generating functions) for separating repeated eigenvalues; $8$ circles and $5$ points for $3\times2$. & \proved\ + \computed\ Thm.~\ref{thm:splitting}, Prop.~\ref{prop:ex32}\\
B5 & Complex: $\chi$ of the generic fibre is $1+(-1)^{n-1}(2o+1)$ ($o$ the number of eigenvalues of odd multiplicity); $2s+1$ solutions with a constant term. & \proved\ Thms.~\ref{thm:chimult}, \ref{thm:tiltmult}\\
B6 & The corank of singularities of the gradient map is $\le\max m_\alpha+1\le\ell+1$; the excess over the Thom-polynomial prediction is $\frac{(m+2)(m-1)}2$. & \proved\ Thm.~\ref{thm:corankladder}\\
\multicolumn{3}{@{}l}{\textbf{General theory of the Gauss--Manin system}}\\
G1 & In the $Y$-coordinates the YHS metric is Euclidean: $\dot Y=AYD-YY^{\top}Y$. & \proved\ Thm.~\ref{thm:euclid}\\
G2 & Euler identities and scaling ($\hbar\to0$ $=$ enlargement of the eigenvalue scale). & \proved\ Thm.~\ref{thm:euler}\\
G3 & Polar decomposition: Rayleigh quotients for $k=1$, Wishart-type averages of the Brockett partition function in general; the flow decomposes likewise. & \proved\ Thms.~\ref{thm:rayleigh}--\ref{thm:brockettwishart}\\
G4 & Linearized spectra at all real equilibria and a product formula for Hessian determinants; formulas at the non-real points of $(2,2)$. & \proved\ + \computed\ Thm.~\ref{thm:linearization}\\
G5 & Leading coefficients $=$ local convergence rates; Eyring--Kramers transition rates. & \proved\ (application of known theorems) Sec.~\ref{sec:normalization}\\
G7 & $\int e^{-|\nabla f|^2/\varepsilon}$ counts all real equilibria with weight $1/|\det\Hess|$; its signed version equals $(\pi\varepsilon)^{nk/2}$ exactly. & \proved\ Prop.~\ref{prop:kacrice}\\
G8 & $Z$ is the normalizing constant of an exponential family; KL $=\frac s4\sum(c_{rr}-c'_{rr})^2+{}$(Bregman divergence of $-\frac12\log D_*$)$+O(1/s)$. & \proved\ + \computed\ Thm.~\ref{thm:KL}\\
G9 & At eigenvalue collisions the RLCT jumps from $N/2$ to $(N-d)/2$; for $k=1$, $n=2$ a Bessel representation interpolates. & \proved\ + \computed\ Rem.~\ref{rem:rlct}\\
G6 & A formula for the spectrum at infinity for $k=1$ (independent of the eigenvalues). & \computed\ ($n\le5$) Prop.~\ref{prop:spectrum}\\
\multicolumn{3}{@{}l}{\textbf{A random matrix viewpoint}}\\
M1 & Sector decomposition of the Gauss--Manin system of $(2,2)$ under the sign group; spectrum $\{1,\frac32^{(6)},2^{(11)},\frac52^{(6)},3\}$. & \computed\ Thms.~\ref{thm:gm22}, \ref{thm:spec22}\\
M2 & Determinant formula (HCIZ) for $\beta=2$ with a one-sided external field. & \computed\ Thm.~\ref{thm:beta2}\\
M3 & The invariant loop equations close for a one-sided field (rank $2^k$) and do not close for two-sided fields. & \computed\ + \proved\ Thm.~\ref{thm:loop}, Prop.~\ref{prop:noclose}\\
M4 & Explicit forms of the partition function (dual representation, series in zonal and Schur functions), scaling laws, an explicit $Z(A,D;1)$, Feynman-parameter representation and divided differences. & \proved\ Sec.~\ref{sec:explicit}\\
M5 & Information geometry: the collision set is e-flat and m-projection is moment matching; the Fisher metric in the collision direction is $\frac s2+\frac1{2\delta^2}$ at low temperature. & \proved\ + \computed\ Sec.~\ref{sec:infogeom}\\
\bottomrule
\end{longtable}
\end{center}

\subsection{What is new: methodology and consequences}\label{sec:novelty}

The tools used in this paper---Morse theory, bouquets, Gauss--Manin systems, Lagrangian singularities, Maslov indices, Thom polynomials, Galois groups and monodromy---are all well established.
What is new is \textbf{the structure that becomes visible only when these tools are brought to bear on the concrete object of an eigenvalue dynamical system, with the eigenvalues of the coefficient matrices $A$ and $D$ treated as parameters}, together with the modifications of the tools that this required.
We describe the novelty under three headings: methodology, refinements, and consequences.

\paragraph{Methodology.}
\begin{enumerate}
\item \textbf{Complexify the eigenvalues on the same footing as the variables.}
      When not only the state $X$ but also the eigenvalues $\lambda,\mu$ are allowed to vary over the complex numbers, the equilibria that appear in the real world as a single ``reordering'' turn out to be part of a combinatorial family of complex critical points (reflection blocks attached to pairs of rows; Theorem~\ref{thm:k2class}).
      Non-real critical points appear exactly where the proof of the real classification breaks down ($G_{12}\ne0$).
\item \textbf{Read a constant term as a ``tilt'' and recast solving the equation as describing fibres of a Lagrangian map.}
      In this way the number of solutions (degree theory and Jelonek's theorem), their bifurcations (caustics) and the existence of solution formulas (Galois groups) are treated within a single framework (Section~\ref{sec:tilt}).
\item \textbf{Organize the division of labour between real and complex invariants by the codimension of walls.}
      Maslov indices measure real walls of codimension $1$, whereas Picard--Lefschetz transformations and Galois groups measure the complex discriminant.
      Since eigenvalue degeneracy has codimension $2$ among real symmetric matrices, it is invisible to Maslov indices and visible only to monodromy (Theorem~\ref{thm:maslovdich}).
\item \textbf{Use Thom polynomials as ``predictions for the generic case'' and read structure off the deviations.}
      For a generic quartic potential the degree of the locus of $D_4$ Lagrangian singularities is determined by the Harris--Tu formula, whereas for Oja--Brockett it is only $4n$ (remark after Theorem~\ref{thm:threefold}). The size of the deviation quantifies the symmetry carried by $q=|y|^2$.
\item \textbf{Read the ``shape'' of the coefficient matrix (its bandwidth) as a ladder of eigenspace dimensions.}
      Through the maximal multiplicity of eigenvalues, the bandwidth determines step by step the topological types of the families of equilibria, the Euler characteristic of the complex fibre and the corank of the singularities of the gradient map (Sections~\ref{sec:SOB}--\ref{sec:bandsummary}).
      The sparsity structure of the matrix is mapped directly onto the structure of singularities and bouquets.
\end{enumerate}

\paragraph{Refinements of known results.}
\begin{itemize}
\item The secular equation for stationary values of a quadratic function on a sphere (Forsythe--Golub) is extended to a quartic potential without the spherical constraint, in a form that includes the index formula, the number $1+2m$ of real solutions and the uniqueness of the global minimum (Theorem~\ref{thm:secular}).
\item Harris's principle ``Galois group $=$ monodromy group'' is applied in a form that exhibits the fold transpositions explicitly, using the fact that the secular polynomial is linear in the constant term; this proves $S_{2n+1}$, and $S_5$, $S_7$ are verified directly on rational examples (Theorem~\ref{thm:galois}).
\item The classical picture of ``reordering'' for the Brockett and Oja flows (Proposition~\ref{prop:index}) is quantified for time-dependent coefficients, distinguishing avoided crossings from delayed loss of stability (Neishtadt) (Proposition~\ref{prop:slow}).
\end{itemize}

\paragraph{Consequences: what we learn about the relation between the eigenvalues of the coefficients and the state $X$.}
\begin{itemize}
\item \textbf{How many equilibria there are and which are stable.} Even with a constant term, the signed number of real equilibria is always $1$; the number of stable points is constant on each region bounded by the bifurcation curves, and for $k=1$ it can be read off from the graph of the secular function.
\item \textbf{When the stability structure changes qualitatively.} The eigenvalue-ratio condition $c_m\le3c_l$ (the factor-three rule) is the condition for the appearance of the codimension-$3$ singularity $D_4^+$. The condition $\lambda_2=3\lambda_1$ observed in Hessian--Maslov geometry is its smallest instance.
\item \textbf{Whether solution formulas exist.} Without a constant term the solutions are expressible by square roots alone; with a constant term they are in general not expressible by radicals. Computing the solutions by the flow (an iterative method) therefore becomes essential.
\item \textbf{What happens while eigenvalues coincide.} Equilibria form continuous families of partial isometries, all of which are Morse--Bott and normally hyperbolic. Separating the eigenvalues slightly splits each family into a definite number of points (a circle splits into $4$), with index distribution given by $t$-factorials. In the tridiagonal case coincidences cannot occur; families of circles first appear for pentadiagonal matrices.
\item \textbf{Whether the state can keep up with changing coefficients.} For generic variations the eigenvectors rotate continuously and are tracked provided the rate satisfies $\varepsilon\ll\delta^2$ for the gap $\delta$. For simultaneously diagonalizable variations the state remains at the old equilibrium after crossing the wall and jumps at a time symmetric to the entrance time.
\end{itemize}

\subsection{How to read this paper}

\begin{itemize}
\item Part~I (Preliminaries) explains the basics of Morse theory, vanishing cycles, bouquets and $D$-modules using only examples in one and two variables. Readers familiar with them may skip it.
\item Part~II (The real picture) treats the classical aspects of the Brockett flow and of the YHS global gradient system.
\item Part~III (The complex picture) is the core of the paper, including the discovery and complete classification of non-real critical points.
\item Part~IV (Parameters) and Part~VI ($D$-modules) treat the phenomena arising when the eigenvalues are varied as parameters.
      Section~\ref{sec:MHM} of Part~IV reinterprets the principal and minor component flows (Manton--Helmke--Mareels) as two real slices of one complex function.
\item Sections~\ref{sec:tilt}--\ref{sec:slow} of Part~IV treat equations with constant terms, Maslov indices and time-dependent coefficients; this is where we answer what happens to the state $X$ when the coefficients $A,D$ degenerate or pass through a degeneracy.
\item Part~V (Band matrices, repeated eigenvalues and the S-Oja--Brockett flow) treats band matrices $A$ that need not be symmetric, as well as repeated eigenvalues. Its theme is what newly occurs each time the band is widened by one step (the band ladder).
\item Conceptual explanations---``what is gained'', ``why oscillatory integrals'', ``what the Stokes phenomenon tells us''---are placed where the respective notions are defined (Sections~\ref{sec:why-bouquet}, \ref{sec:why-oscint}, \ref{sec:stokesmeaning}, among others).
\item Part~VII treats the general theory of the Gauss--Manin system and its correspondence with the Oja--Brockett flow. A list of the main theorems and the open problems are collected in Section~\ref{sec:theorems}.
\item Part~VIII reinterprets the partition function as a quartic matrix integral and applies random matrix methods.
\item Part~IX collects conjectures and problems towards generalizations. The Appendix (Part~X) records the computations.
\end{itemize}

\subsection{Notation and conventions}\label{sec:notation}

\begin{itemize}
\item $A$ is an $n\times n$ real symmetric positive definite matrix with distinct eigenvalues $\lambda_1>\cdots>\lambda_n>0$ and unit eigenvectors $v_1,\dots,v_n$.
      In most places we work in the eigenbasis, so that $A=\diag(\lambda_1,\dots,\lambda_n)$ and $v_i=e_i$.
\item $D=\diag(\mu_1,\dots,\mu_k)$ is the weight matrix, with $\mu_1>\cdots>\mu_k>0$.
\item For $X\in\R^{n\times k}$ (or $\C^{n\times k}$ after complexification) we write $x_j$ for the $j$-th column and $r_i$ for the $i$-th row.
\item The transpose is $X^{\top}$. By the convention of Section~\ref{sec:convention}, the conjugate transpose $X^{H}$ is in principle not used.
\item $[m]_t=1+t+\cdots+t^{m-1}$, $[m]_t!=[1]_t[2]_t\cdots[m]_t$, and $\qb kr=[k]_t!/([r]_t![k-r]_t!)$.
\end{itemize}

\part{Preliminaries}

\section{The eigenvalue problem as a minimization problem}\label{sec:rayleigh}

\subsection{The Rayleigh quotient}

The largest eigenvalue of a symmetric matrix $A$ is
\begin{equation}
  \lambda_1=\max_{\|x\|=1}x^{\top}Ax ,
\end{equation}
and the maximizers are the eigenvectors $\pm v_1$.
Differentiating $x^{\top}Ax-\lambda(\|x\|^2-1)$ by the method of Lagrange multipliers gives $Ax=\lambda x$;
that is, \textbf{the critical points of the function $x^{\top}Ax$ on the unit sphere are exactly the eigenvectors $\pm v_i$}.

\subsection{Gradient flows}

The differential equation $\dot x=\grad h(x)$, which moves in the direction of increasing $h$, is called a \textbf{gradient flow}.
Along a gradient flow $h$ increases monotonically ($\frac{d}{dt}h(x(t))=\|\grad h\|^2\ge0$), so solutions approach critical points of $h$.
Computing the gradient of $h(x)=x^{\top}Ax$ on the unit sphere (by projecting onto the tangent space) gives
\begin{equation}
  \dot x=Ax-(x^{\top}Ax)\,x , \label{eq:oja1}
\end{equation}
which is \textbf{Oja's one-unit flow}~\cite{Oja82,OjaKarhunen}.
From almost every initial point the solution converges to the top eigenvector $\pm v_1$.
There are $2n$ equilibria $\pm v_1,\dots,\pm v_n$, and all except $\pm v_1$ are unstable.

\begin{rem}
The information ``how many unstable equilibria there are, and in how many directions each is unstable'' looks like a nuisance in convergence arguments.
In Morse theory, however, it is precisely this information that determines the shape of the space. Here lies the first link between eigenvalue dynamical systems and topology.
\end{rem}

\section{Elements of Morse theory}\label{sec:morse}

\subsection{Critical points and indices}

Let $M$ be an $N$-dimensional manifold and $f\colon M\to\R$ a smooth function.
\begin{defn}
A point $p$ with $df(p)=0$ is a \textbf{critical point}, and $f(p)$ a \textbf{critical value}.
A critical point $p$ is \textbf{non-degenerate} if the Hessian $\Hess f(p)=\bigl(\partial^2f/\partial x_i\partial x_j\bigr)$ is invertible;
the number of negative eigenvalues of the Hessian is then the \textbf{index} of $p$, denoted $\ind(p)$.
A function all of whose critical points are non-degenerate is a \textbf{Morse function}.
\end{defn}
The index is the number of directions in which $f$ decreases from $p$: local minima have index $0$, local maxima index $N$, and saddles lie in between.
For the descending gradient flow $\dot x=-\grad f$, the \textbf{unstable manifold} of an equilibrium of index $i$ (the set of trajectories flowing out of it) is $i$-dimensional.

\begin{lem}[Morse lemma]
Near a non-degenerate critical point $p$ there are coordinates $(y,z)$ in which
$f=f(p)-y_1^2-\cdots-y_i^2+z_1^2+\cdots+z_{N-i}^2$, where $i=\ind(p)$.
\end{lem}

\subsection{Change of sublevel sets: attaching cells}

The set $M^c=\{x\in M:f(x)\le c\}$ is a \textbf{sublevel set}. In what follows we assume that $f$ tends to $+\infty$ at infinity, so that every $M^c$ is compact.

\begin{thm}[Fundamental theorem of Morse theory~\cite{MilnorMorse}]\label{thm:morse}
\begin{enumerate}
\item If $[a,b]$ contains no critical value, then $M^a$ and $M^b$ are diffeomorphic.
\item Let $c$ be the critical value of exactly one non-degenerate critical point $p$ of index $i$. For sufficiently small $\varepsilon>0$,
      $M^{c+\varepsilon}$ is homotopy equivalent to $M^{c-\varepsilon}$ with one $i$-dimensional disc ($i$-cell) attached.
\end{enumerate}
\end{thm}
Intuitively, as the water level $c$ rises, a ``bridge'' is built or a ``hole'' is filled at each saddle; the dimension of the bridge is the index.

\begin{ex}[Height function on a circle]
The height function on $S^1$ has a minimum (index $0$) and a maximum (index $1$).
As the level rises, a point ($0$-cell) appears and grows into an interval, and finally the two ends of the interval are closed up by a $1$-cell to give the circle.
\end{ex}

\subsection{Euler characteristic and Morse inequalities}

By Theorem~\ref{thm:morse}, $M$ is built by attaching one cell for each critical point.
Let $c_i$ be the number of critical points of index $i$ and $P(t)=\sum_ic_it^i$ the \textbf{Morse polynomial}. With $b_i$ the $i$-th Betti number,
\begin{equation}
  \sum_i(-1)^ic_i=\chi(M),\quad c_i\ge b_i,\quad
  P(t)-\sum_ib_it^i=(1+t)Q(t)\ \ (Q\ge0\text{ coefficientwise}); \label{eq:morseineq}
\end{equation}
the last statement is the \textbf{strong Morse inequality}. A function with $c_i=b_i$ for all $i$ is a \textbf{perfect Morse function}.

\begin{ex}[Rayleigh quotient and projective space]\label{ex:RP}
On the sphere $S^{n-1}$ the function $h(x)=-x^{\top}Ax$ (which Oja's flow descends) has critical points $\pm v_i$ with $\ind(\pm v_i)=i-1$.
Identifying $x$ with $-x$ gives a function on real projective space $\R P^{n-1}$ whose critical points $v_1,\dots,v_n$ have indices $0,1,\dots,n-1$.
Since all $\Z/2$ Betti numbers of $\R P^{n-1}$ equal $1$, this function is $\Z/2$-perfect.
\end{ex}

\section{Singularities, vanishing cycles and bouquets}\label{sec:sing}

From now on we consider functions over the complex numbers.
The aim of this section is to explain how a single number, the number of critical points, determines the shape of the level sets of a function.
To this end we first examine in detail the level sets of the simplest function $z_1^2+\cdots+z_N^2$ (complex spheres), and then glue them together to arrive at the ``bouquet'' in the general case.

\subsection{Terminology: discs, spheres and collapsed spaces}\label{sec:cells-def}

We define the spaces that will be used repeatedly. Here $\|x\|=\sqrt{x_1^2+\cdots+x_N^2}$ is the usual length on $\R^N$.
\begin{defn}
\begin{enumerate}
\item The \textbf{$N$-dimensional disc} (closed ball): $D^N=\{x\in\R^N:\|x\|\le1\}$. Thus $D^1=[-1,1]$ is a segment, $D^2$ a disc and $D^3$ a solid ball.
\item \textbf{Its boundary}: $\partial D^N=\{x\in\R^N:\|x\|=1\}$, which is the $(N-1)$-sphere $S^{N-1}$ itself:
      $\partial D^1=\{-1,+1\}=S^0$ (two points), $\partial D^2=S^1$ (a circle), $\partial D^3=S^2$ (a sphere).
\item \textbf{The space with collapsed boundary}: $D^N/\partial D^N$ is the quotient space obtained from $D^N$ by identifying all points of $\partial D^N$ to a single point.
\end{enumerate}
\end{defn}

\begin{figure}[h]
\centering
\includegraphics[width=\textwidth]{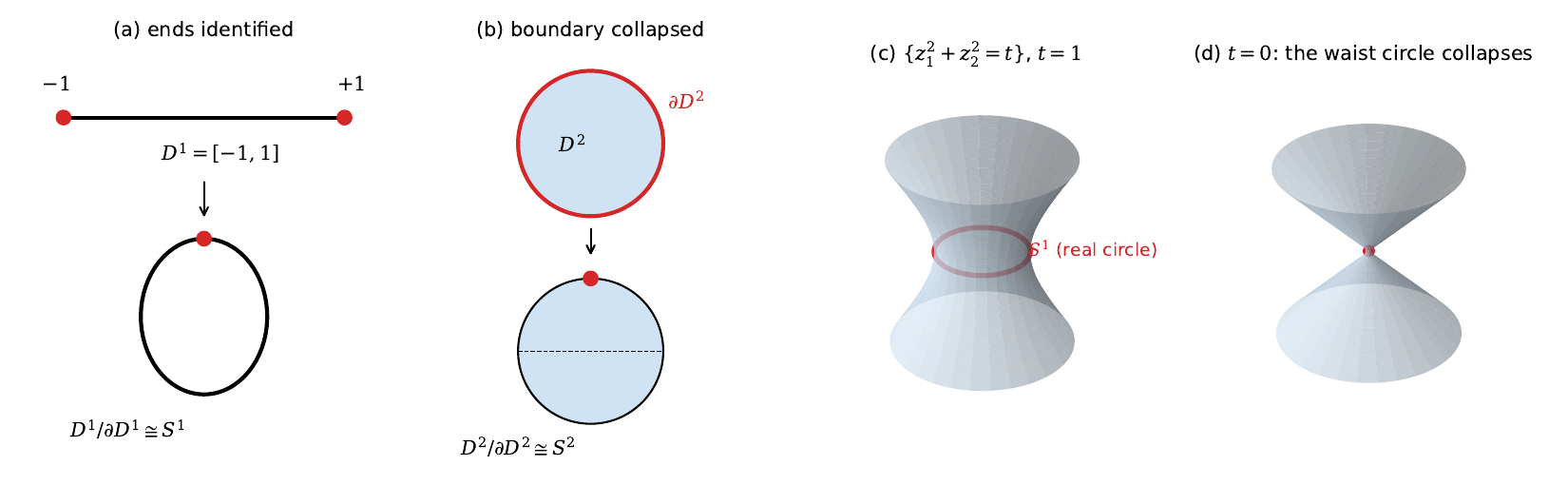}
\caption{(a) $D^1/\partial D^1\cong S^1$. (b) $D^2/\partial D^2\cong S^2$.
(c) The complex circle $\{z_1^2+z_2^2=1\}\subset\C^2$ (a real surface), drawn in $\R^3$ via the coordinates $(\cos\theta\cosh y,\ \sin\theta\cosh y,\ \sinh y)$.
It has the shape of a cylinder (a hyperboloid of one sheet), and the red circle at its waist is the real circle $\{x_1^2+x_2^2=1\}=S^1$.
(d) At $t=0$ the waist circle collapses to a point, giving two cones joined at their vertex. The collapsing circle is the vanishing cycle.}
\label{fig:topo}
\end{figure}

\begin{prop}\label{prop:quotsphere}
$D^N/\partial D^N$ is homeomorphic to the $N$-sphere $S^N$.
\end{prop}
\begin{proof}
Send an interior point $x$ of $D^N$ ($\|x\|<1$) to the point
\[
  \Phi(x)=\bigl(\sin(\pi\|x\|)\,\tfrac{x}{\|x\|},\ \cos(\pi\|x\|)\bigr)\qquad(\text{the north pole }(0,\dots,0,1)\text{ for }x=0)
\]
of $S^N\subset\R^{N+1}$. As $\|x\|$ increases from $0$ to $1$, $\Phi(x)$ descends along a meridian from the north pole to the south pole $(0,\dots,0,-1)$,
and every boundary point $\|x\|=1$ is sent to the south pole. Thus $\Phi$ induces a continuous bijection from the collapsed space onto $S^N$; being a continuous bijection from a compact space onto a Hausdorff space, it is a homeomorphism.
\end{proof}
\noindent
For instance, for $N=1$ joining the two ends of a segment gives a circle; for $N=2$ drawing the boundary of a disc together like the mouth of a drawstring bag gives a sphere (Figure~\ref{fig:topo}(a)(b)).
\textbf{Caution}: $\partial D^N=S^{N-1}$ (the boundary itself) and $D^N/\partial D^N\cong S^N$ (the collapsed space) differ in dimension by one. The latter represents what is newly added when a cell is attached, and is used in the homology computation of Step~4 below.

\subsection{The simplest example: complex spheres}

\begin{ex}[One variable: $z^2=t$]
The level set $f^{-1}(t)$ of $f(z)=z^2$ consists of two points $\{\pm\sqrt t\}$ for $t\ne0$ and of one point for $t=0$.
As $t\to0$ the two points collide. Since two points form the $0$-sphere $S^0$, we may say that ``$S^0$ collapses and vanishes''. This is the simplest \textbf{vanishing cycle}.
\end{ex}

\begin{ex}[Two variables: $z_1^2+z_2^2=t$]
Let $t=1$. Looking only at the \emph{real points} of $(z_1,z_2)\in\C^2$, we obtain the unit circle $x_1^2+x_2^2=1$.
The set of all complex points $Q=\{z_1^2+z_2^2=1\}$ is parametrized by $z_1=\cos w$, $z_2=\sin w$ with $w=\theta+\sqrt{-1}\,y\in\C$.
Since $w$ and $w+2\pi$ give the same point, $Q$ is the \textbf{cylinder} obtained from the strip $\{0\le\theta<2\pi,\ y\in\R\}$ by gluing its edges (Figure~\ref{fig:topo}(c)).
The waist $y=0$ of the cylinder is the real circle. As $t\to0$ this circle collapses to a point; this is the vanishing cycle $S^1$.
\end{ex}

The same happens for general $N$.
\begin{prop}[Complex spheres]\label{prop:cxsphere}
Let $Q_t=\{z\in\C^N:z_1^2+\cdots+z_N^2=t\}$ with $t\ne0$.
\begin{enumerate}
\item For $t>0$, the real points of $Q_t$ form the sphere of radius $\sqrt t$, $\sqrt t\,S^{N-1}=\{x\in\R^N:\|x\|^2=t\}$.
\item $Q_1$ is homeomorphic to the tangent bundle of the sphere, $TS^{N-1}=\{(u,v)\in\R^N\times\R^N:\|u\|=1,\ u\cdot v=0\}$, and deformation retracts onto the zero section $\{v=0\}$, the real sphere $S^{N-1}$.
      In particular $Q_t\simeq S^{N-1}$ (homotopy equivalence).
\item As $t\to0$ the real sphere $\sqrt t\,S^{N-1}$ collapses to the origin. $Q_0$ is a cone with vertex at the origin and is contractible.
\end{enumerate}
\end{prop}
\begin{proof}
(1) is immediate from the definition.
(2) Writing $z=x+\sqrt{-1}\,y$ with $x,y\in\R^N$, the equation $z_1^2+\cdots+z_N^2=1$ splits into real and imaginary parts:
\[
  \|x\|^2-\|y\|^2=1,\qquad x\cdot y=0 .
\]
The map $(x,y)\mapsto(u,v)=(x/\|x\|,\ y)$ is a homeomorphism from $Q_1$ onto $TS^{N-1}$, with inverse $(u,v)\mapsto(\sqrt{1+\|v\|^2}\,u,\ v)$.
$TS^{N-1}$ is contracted onto its zero section by $v\mapsto sv$, $s\in[0,1]$.
(3) $Q_0$ is invariant under $z\mapsto sz$ and hence contracts to the origin.
\end{proof}
\noindent
\textbf{Remark on counting dimensions.} Although $Q_1$ is described by $N$ complex coordinates $z_1,\dots,z_N$, the sphere contained in it is the $(N-1)$-dimensional $S^{N-1}$.
The condition ``the sum of the squares of $N$ coordinates equals $1$'' describes an $(N-1)$-dimensional sphere in $\R^N$ (a circle for $N=2$, an ordinary sphere for $N=3$).
The space $Q_1\subset\C^N$ has complex dimension $N-1$ (real dimension $2N-2$); it is the ``complexification'' of the real sphere $S^{N-1}$ and contracts continuously onto $S^{N-1}$.
This $S^{N-1}$ is called the \textbf{vanishing sphere}.
By the complex Morse lemma (near a non-degenerate critical point one can change coordinates so that $f=f(p)+z_1^2+\cdots+z_N^2$), \textbf{near every non-degenerate critical point the level sets look like $Q_t$, and each carries one vanishing sphere}.

\subsection{Bouquets of spheres}\label{sec:bouquet-def}

\begin{defn}
The space obtained from $\mu$ copies of $S^d$ by choosing one point in each and identifying these points,
\[
  \bigvee^{\mu}S^d=\underbrace{S^d\vee S^d\vee\cdots\vee S^d}_{\mu\ \text{copies}},
\]
is called the \textbf{bouquet} (wedge) of $\mu$ spheres of dimension $d$. The identified point is the \textbf{base point}.
\end{defn}

\begin{figure}[h]
\centering
\includegraphics[width=\textwidth]{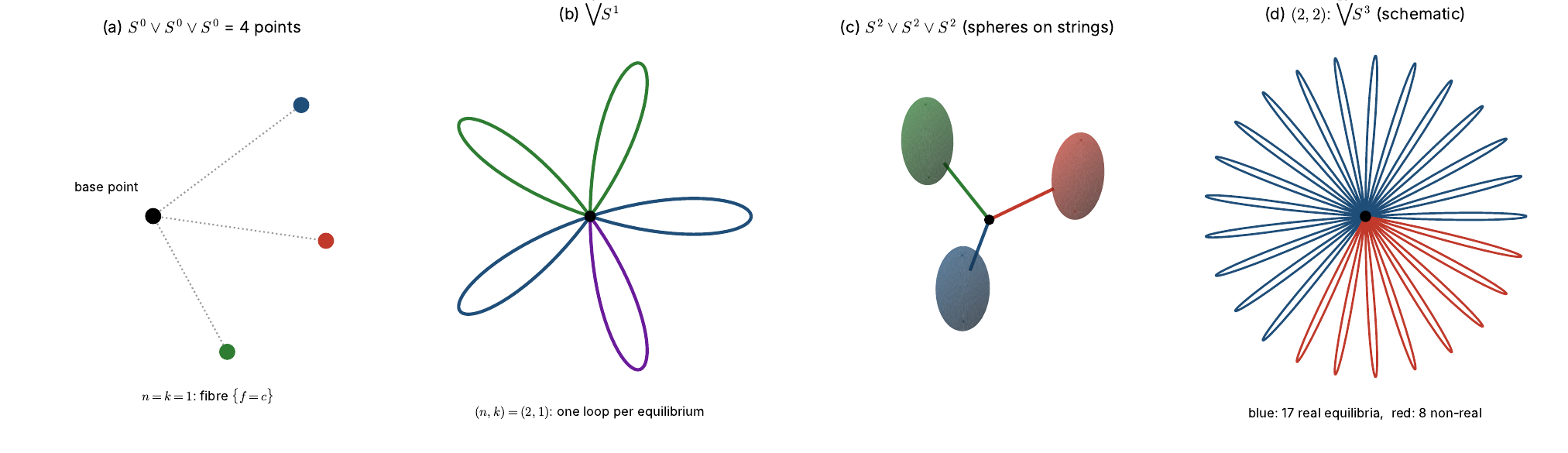}
\caption{Bouquets of spheres. (a) $\bigvee^3S^0$ (the fibre for $n=k=1$, four points). (b) $\bigvee^5S^1$ ($(n,k)=(2,1)$: one circle for each equilibrium $0,\pm v_1,\pm v_2$).
(c) $\bigvee^3S^2$ (as balloons attached by strings). (d) Schematic of $\bigvee^{25}S^3$ for $(n,k)=(2,2)$: blue spheres correspond to the $17$ real equilibria, red ones to the $8$ non-real equilibria.}
\label{fig:bouquet}
\end{figure}

Examples are shown in Figure~\ref{fig:bouquet}.
\begin{itemize}
\item $d=0$: since $S^0$ consists of two points, $\bigvee^\mu S^0$ is ``the base point plus $\mu$ points'', i.e.\ $\mu+1$ points (panel (a)).
\item $d=1$: circles joined at one point, in the shape of petals (panel (b)).
\item $d=2$: spheres joined at one point. In three-dimensional space it is hard to draw them without further intersections,
      so panel (c) shows them as a ``bunch of balloons'' attached to the base point by thin strings.
      Since the strings can be contracted to a point, this is a homotopy equivalence.
\end{itemize}

\paragraph{Homology and the meaning of the tilde (reduced homology).}
The \textbf{homology groups} $H_i(X)$ of a space $X$ roughly count the $i$-dimensional holes of $X$.
\begin{itemize}
\item $H_0(X)$ counts connected components: if $X$ has $c$ components then $H_0(X)\cong\Z^c$.
\item $H_1(X)$ counts holes surrounded by loops, $H_2(X)$ cavities surrounded by spheres, and so on.
\end{itemize}
However, even a point has one component, so $H_0(\mathrm{pt})\cong\Z$; it is inconvenient that $H_0$ of a space without holes is non-zero.
We therefore lower $H_0$ by one.
\begin{defn}[Reduced homology]
Set $\tilde H_i(X)=H_i(X)$ for $i\ge1$ and $\tilde H_0(X)=\ker\bigl(H_0(X)\to H_0(\mathrm{pt})=\Z\bigr)$,
where $H_0(X)\to\Z$ sends each component to $1$ (it is induced by the map collapsing $X$ to a point).
Thus $\tilde H_0(X)\cong\Z^{c-1}$, where $c$ is the number of components.
\end{defn}
\noindent
The tilde indicates ``reduced''. Reduced homology has two advantages.
\begin{enumerate}
\item \textbf{It vanishes identically on contractible spaces}: $\tilde H_i(\mathrm{pt})=0$ for all $i$, which expresses ``a space contractible to a point has no holes'' as a formula.
\item \textbf{The formula for bouquets holds uniformly, including $d=0$.}
\end{enumerate}
Indeed, the reduced homology of a bouquet is
\[
  \tilde H_i\Bigl(\bigvee^\mu S^d\Bigr)\cong\begin{cases}\Z^\mu&(i=d),\\0&(i\ne d).\end{cases}
\]
For $d=0$, $\bigvee^\mu S^0$ consists of $\mu+1$ points, so $H_0=\Z^{\mu+1}$, while $\tilde H_0=\Z^\mu$ in accordance with the formula.
For $d\ge1$, $H_0=\Z$ (connected), $\tilde H_0=0$ and $H_d=\tilde H_d=\Z^\mu$:
there are exactly $\mu$ holes of dimension $d$ and no holes in other dimensions.
\textbf{The topological information is condensed into just two numbers, the dimension $d$ and the count $\mu$}; this is the defining feature of a bouquet.

\subsection{Milnor fibres and the bouquet theorem}

Let $f\colon(\C^N,0)\to(\C,0)$ be a polynomial with an isolated critical point at the origin.
For a small ball $B_\varepsilon$ about the origin and small $t\ne0$, $F=f^{-1}(t)\cap B_\varepsilon$ is the \textbf{Milnor fibre}.
\begin{thm}[Milnor's bouquet theorem~\cite{Milnor}]
$F\simeq\bigvee^{\mu}S^{N-1}$, where $\mu=\dim_{\C}\C[[z]]/(\partial_1f,\dots,\partial_Nf)$ is the \textbf{Milnor number}.
\end{thm}
\noindent
For instance, for $f=z_1^2+\cdots+z_N^2$ we have $\mu=1$, and $F$ is (part of) the $Q_t$ of Proposition~\ref{prop:cxsphere}, which has the shape of $S^{N-1}$.

\subsection{From cell attachment to bouquets: a careful explanation}\label{sec:why}

We explain, starting from examples, the mechanism by which bouquets arise. The key is the following three facts.
\begin{enumerate}
\item[(A)] \textbf{Each critical point carries one cell}: the Lefschetz thimble emanating from a critical point is an $N$-dimensional disc (an $N$-cell $D^N$) whose boundary is the vanishing sphere $S^{N-1}=\partial D^N$.
\item[(B)] \textbf{All complex Morse points have index $N$}: hence all cells have the same dimension $N$ (the Hessian of $\mathrm{Re}f$ contributes a pair $\pm|\kappa|$ for each eigenvalue $\kappa$ of the complex Hessian, so it has exactly $N$ negative eigenvalues).
\item[(C)] \textbf{The total space is contractible}: $\C^N$ contracts to a point.
\end{enumerate}

\begin{figure}[h]
\centering
\includegraphics[width=\textwidth]{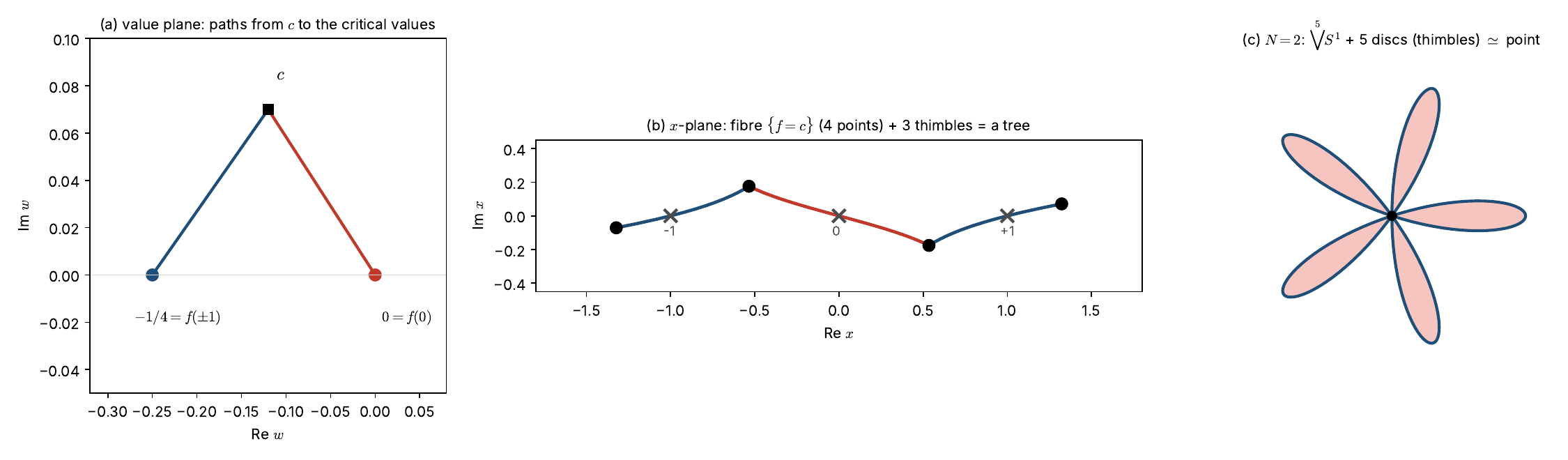}
\caption{Attaching cells. (a) The value plane: paths from a generic value $c$ to the critical values. (b) The $x$-plane: the fibre (four points, black) and three thimbles ($1$-cells) form a tree;
red passes through the critical point $0$, blue through $\pm1$. (c) Schematic for $N=2$: attaching five discs (thimbles) to $\bigvee^5S^1$ yields a contractible space.}
\label{fig:cells}
\end{figure}

\paragraph{Example 1: $N=1$, $f=\frac14x^4-\frac12x^2$.}
The fibre $F=\{f=c\}$ over a generic value $c$ consists of four points. The critical values are $0$ (at $x=0$) and $-\frac14$ (at $x=\pm1$).
Draw segments in the value plane from $c$ to each critical value (Figure~\ref{fig:cells}(a)), and follow the four roots of $f(x)=w$ as $w$ moves along each segment.
At the end of a segment (a critical value) two roots collide at a critical point. The union of the trajectories of the two colliding roots is a thimble, a one-dimensional disc (a segment),
whose boundary (two end points) consists of two points of $F$, i.e.\ the vanishing cycle $S^0$.
There are three critical points and hence three thimbles, which form a \textbf{tree} (a graph without cycles) joining the four points of $F$ (Figure~\ref{fig:cells}(b)).
Since a tree contracts to a point,
\[
  F\cup(\text{three $1$-cells})\simeq\text{point}.
\]
Adding three edges to four points to obtain a tree means that $F$ is ``the base point plus three points'', i.e.\ $\bigvee^3S^0$.

\paragraph{Example 2: $N=2$.}
For $(n,k)=(2,1)$ there are five critical points and hence five thimbles, each a two-dimensional disc.
Attaching five discs to the fibre $F$ (a complex curve) along their boundaries (the vanishing circles) yields a contractible space.
Since five discs fill all the holes, $F$ has exactly five one-dimensional holes, that is, $F\simeq\bigvee^5S^1$ (Figure~\ref{fig:cells}(c)).

\paragraph{The general case in five steps.}
Let $f\colon\C^N\to\C$ be a tame polynomial (Section~\ref{sec:tame-prelim}) with $\mu$ non-degenerate critical points and critical values $c_1,\dots,c_\mu$ (possibly repeated), and let $c$ be a non-critical value.
$F=f^{-1}(c)$ is called the generic fibre. We use the following terms.
\begin{itemize}
\item \textbf{Deformation retraction}: if there is a continuous deformation shrinking $X$ onto a subspace $B\subset X$ (keeping the points of $B$ fixed), $X$ deformation retracts onto $B$. Then $X$ and $B$ are homotopy equivalent and have the same homology.
\item \textbf{Fibre bundle}: a map $f\colon E\to U$ is a fibre bundle if near each point of $U$ it looks like a product with a fixed space $F$. Over a fibre bundle, fibres can be transported continuously along paths in the base.
\end{itemize}

\begin{enumerate}
\item \textbf{Choose paths.}
      In the value plane $\C$, draw paths $\gamma_p$ from $c$ to each critical value $c_p$, mutually disjoint except at the common end point $c$.
      Their union $\Sigma=\bigcup_p\gamma_p$ is a star centred at $c$ and contracts to the point $c$.
\item \textbf{Shrink everything onto the paths.}
      Over $\C\setminus\{c_1,\dots,c_\mu\}$ the map $f$ is a fibre bundle (Ehresmann's theorem; tameness ensures that the shape of the fibre does not change from infinity).
      The value plane $\C$ deformation retracts onto the star $\Sigma$ (push towards $\Sigma$ keeping the critical values fixed).
      Lifting this deformation by means of the fibre bundle structure, $\C^N$ deformation retracts onto $f^{-1}(\Sigma)$.
\item \textbf{Over the paths lie thimbles.}
      Along $\gamma_p$, as one moves from $c$ towards $c_p$, the vanishing sphere in the fibre (Proposition~\ref{prop:cxsphere}) shrinks.
      The union of all these shrinking spheres is the \textbf{thimble} $\Delta_p$ (Definition~\ref{def:thimble}), which is homeomorphic to the $N$-disc $D^N$ (a family of spheres whose radius shrinks to $0$ is a disc),
      and its boundary $\partial\Delta_p\cong S^{N-1}$ is the vanishing sphere in $F$.
      $f^{-1}(\gamma_p)$ deformation retracts onto $F\cup\Delta_p$. Combining all paths,
      \[
        \C^N\simeq F\cup\Delta_1\cup\cdots\cup\Delta_\mu ;
      \]
      that is, attaching $\mu$ $N$-cells to $F$ along their boundaries yields the contractible space $\C^N$.
\item \textbf{Count homology.}
      When the cells $\Delta_p$ are attached to $F$, the newly added part is the wedge, at the base point, of the collapsed spaces $D^N/\partial D^N\cong S^N$ (Proposition~\ref{prop:quotsphere}).
      More precisely, excision for relative homology gives
      \[
        H_j(\C^N,F)\cong H_j\Bigl(F\cup\bigcup_p\Delta_p,\ F\Bigr)\cong\tilde H_j\Bigl(\bigvee^\mu D^N/\partial D^N\Bigr)=\tilde H_j\Bigl(\bigvee^\mu S^N\Bigr)=\begin{cases}\Z^\mu&(j=N),\\0&(j\ne N).\end{cases}
      \]
      On the other hand, in the exact sequence of the pair $(\C^N,F)$,
      \[
        \cdots\to\tilde H_{j}(\C^N)\to H_{j}(\C^N,F)\xrightarrow{\ \partial\ }\tilde H_{j-1}(F)\to\tilde H_{j-1}(\C^N)\to\cdots,
      \]
      we have $\tilde H_\bullet(\C^N)=0$ because $\C^N$ is contractible (advantage 1 of reduced homology). Hence the boundary map $\partial$ is an isomorphism, and
      \[
        \tilde H_{i}(F)\cong H_{i+1}(\C^N,F)=\begin{cases}\Z^\mu&(i=N-1),\\0&(\text{otherwise}).\end{cases}
      \]
      Since $\partial$ sends each cell to its boundary, the vanishing spheres $\partial\Delta_1,\dots,\partial\Delta_\mu$ form a basis of $H_{N-1}(F)\cong\Z^\mu$.
\item \textbf{Determine the shape.}
      Step~4 determines only the homology. To determine the homotopy type we use two further facts.
      \begin{itemize}
      \item Since $F$ is a complex affine variety of dimension $N-1$, it is homotopy equivalent to a CW complex of real dimension at most $N-1$ (Andreotti--Frankel~\cite{AndreottiFrankel}).
      \item For $N\ge3$, $F$ is simply connected ($\C^N$ is simply connected and the attached cells have dimension at least $3$, so by the Seifert--van Kampen theorem the fundamental group does not change).
      \end{itemize}
      By Whitehead's theorem, a simply connected CW complex of dimension $N-1$ whose homology is concentrated in degree $N-1$ is homotopy equivalent to $\bigvee^\mu S^{N-1}$.
      The cases $N=1$ (finitely many points) and $N=2$ (curves) are checked directly. Thus $F\simeq\bigvee^\mu S^{N-1}$.
\end{enumerate}

\paragraph{Contrast with the real case.}
The same argument works for real functions, except that fact (B) fails. The cells have dimensions varying with the index, and cells cancel each other;
as a result the homology is smaller than the number of cells ($Q_{n,k}\ne0$ in Section~\ref{sec:shell}).
\begin{quote}
\textbf{In the complex world all cells have the same dimension, so no cancellation occurs and the number of critical points is exactly the number of holes.
This is the meaning of the bouquet, and the reason why complex Morse theory is automatically ``perfect''.}
\end{quote}

\subsection{Real critical points and the real part of vanishing spheres}

\begin{prop}\label{prop:realpart}
Let $f$ have real coefficients and let $p$ be a real non-degenerate critical point of index $i$. For $c=f(p)-\varepsilon$ with $\varepsilon>0$ small,
the real points of the vanishing sphere $S^{N-1}$ of $p$ form exactly an $S^{i-1}$ (empty if $i=0$).
\end{prop}
\begin{proof}
Writing $f=f(p)-\sum_{s\le i}y_s^2+\sum_{s\le N-i}z_s^2$ by the Morse lemma, the vanishing sphere is
$\{y\in\R^i,\ z\in\sqrt{-1}\,\R^{N-i},\ \sum y_s^2+\sum|z_s|^2=\varepsilon\}$, whose real part ($z=0$) is $S^{i-1}$.
\end{proof}
Thus \textbf{the real Morse index $i$ is one more than the dimension of the part of the complex vanishing sphere $S^{N-1}$ that is visible in the real world}.

\subsection{What is gained from a bouquet}\label{sec:why-bouquet}

\paragraph{Six advantages.}

\begin{enumerate}
\item \textbf{The topology is condensed into a single number.}
      The homology of a bouquet $\bigvee^\mu S^{N-1}$ is concentrated in degree $N-1$, where it has rank $\mu$ (Section~\ref{sec:bouquet-def}).
      The shape of the fibre---a complicated complex manifold of dimension $N-1$---is determined by a single number, \textbf{the number of critical points}.
\item \textbf{Local and global data correspond one to one.}
      Each critical point (local information: one solution of $\nabla f=0$) contributes exactly one hole of the fibre (global information).
      For the Oja--Brockett flow, \textbf{each equilibrium corresponds to one $(nk-1)$-dimensional hole of the fibre}.
\item \textbf{There are no cancellations.}
      In the real world, cells of critical points of different indices cancel, and the number of critical points differs from the size of the homology ($Q_{n,k}\ne0$ in Section~\ref{sec:shell}).
      In the complex world all cells have the same dimension, so no cancellation occurs and \textbf{no critical point is wasted} (Section~\ref{sec:why}).
\item \textbf{Everything is computable.}
      Since a basis of $H_{N-1}(F)\cong\Z^\mu$ is given by vanishing spheres, the intersection form and the monodromy are integer $\mu\times\mu$ matrices.
      The change under a loop around a critical value is given by the Picard--Lefschetz formula $\gamma\mapsto\gamma\pm\langle\gamma,\delta\rangle\delta$~\cite{AGZV}.
\item \textbf{A basis for the space of integration cycles.}
      Thimbles bounded by vanishing spheres form a basis of the space of integration contours for oscillatory integrals $\int e^{-f/\hbar}$; hence the rank of the $D$-module is $\mu$ (Section~\ref{sec:dmod-prelim}).
\item \textbf{Robustness under deformation.}
      As long as the parameters move without touching the discriminant, the shape of the fibre, and hence $\mu$, is unchanged. Thus $\mu$ is an invariant of the complex geometry of the eigenvalue problem.
\end{enumerate}

\paragraph{Meaning for the Oja--Brockett flow.}

\begin{itemize}
\item \textbf{Invisible equilibria are counted on an equal footing.}
      For $k\ge2$, non-real equilibria, which do not appear in the real flow, contribute one sphere each to the bouquet, exactly as real ones do.
      For $(2,2)$, $8$ of the $25$ spheres arise in this way (Figure~\ref{fig:bouquet}(d)).
      The difference $\mu(n,k)-N_c(n,k)$ measures the number of equilibria hidden in the eigenvalue problem.
\item \textbf{The real world is a shadow of the complex world.}
      Of the sphere of a real equilibrium of index $i$, only $S^{i-1}$ is visible in the real world, and the spheres of non-real equilibria are entirely invisible (Section~\ref{sec:dictionary}).
      The complexity of the real flow (cancellation of cells) is the result of looking at shadows of the complex world.
\item \textbf{The number becomes an invariant.}
      Away from the discriminant, $\mu(n,k)$ is independent of the values of the eigenvalues $\lambda$ and the weights $\mu$; it is a combinatorial invariant measuring the complexity of the $n\times k$ eigenvalue problem.
\end{itemize}

\subsection{Universality of bouquets}\label{sec:universality}

Bouquets are the universal shape arising whenever singularities are isolated.
\begin{center}
\small
\begin{tabular}{@{}p{0.42\textwidth}p{0.5\textwidth}@{}}
\toprule
Situation & Result\\
\midrule
Milnor fibre of an isolated hypersurface singularity & $\bigvee^\mu S^{N-1}$ (Milnor~\cite{Milnor})\\
Milnor fibre of an isolated complete intersection singularity & bouquet of spheres (Hamm~\cite{Hamm})\\
Generic fibre of a tame polynomial & $\bigvee^\mu S^{N-1}$ (Broughton~\cite{Broughton})\\
Polynomial with isolated singularities at infinity & $\bigvee^{\mu+\lambda}S^{N-1}$ (Siersma--Tib\u{a}r~\cite{SiersmaTibar})\\
\midrule
\multicolumn{2}{@{}l}{\textbf{Examples that are not bouquets}}\\
Milnor fibre of the nilpotent cone (non-isolated singularity) & flag variety (homology in all even degrees; Section~\ref{sec:adjoint})\\
Sublevel set of a real function & complex of cells of various dimensions\\
\bottomrule
\end{tabular}
\end{center}
The common principle is given by the three conditions (A), (B), (C) of Section~\ref{sec:why}: if the total space is contractible, each critical point contributes a cell, and all cells have the same dimension, the result is a bouquet.
Conversely, \textbf{failure to be a bouquet diagnoses non-isolated singularities}---critical points forming families, or extra contributions from infinity.
In this paper, the escape of non-real critical points to infinity and the resulting failure of tameness at eigenvalue collisions (Section~\ref{sec:escape}) are instances of exactly this diagnosis.

\section{Global theory of polynomials: tameness}\label{sec:tame-prelim}

We now consider the generic level set $f^{-1}(c)$ of a polynomial $f$ on the whole of $\C^N$, not merely near the origin.
The issue is whether vanishing cycles can emerge from infinity.

\begin{defn}
A polynomial $f\colon\C^N\to\C$ is \textbf{tame} (in the sense of Broughton) if there are $R,\delta>0$ such that $\|\nabla f(x)\|\ge\delta$ whenever $\|x\|\ge R$.
\end{defn}

\paragraph{The idea behind the definition.}
Critical points are the zeros of $\nabla f$. Failure of tameness means that there is a sequence with $\|x_m\|\to\infty$ and $\nabla f(x_m)\to0$, that is, \textbf{there are ``would-be critical points'' (asymptotic critical points) at infinity}.
Critical points at finite distance are counted by Milnor numbers, but would-be critical points at infinity are not, and yet they can change the shape of the fibres.
Tameness is the condition that this nuisance is \textbf{absent}.
Roughly speaking, for a tame polynomial the shape of the fibre $f^{-1}(c)$ changes only when $c$ passes a critical value (Broughton~\cite{Broughton} showed that for tame polynomials the set of atypical values coincides with the set of critical values),
so the topology is determined by the critical points at finite distance alone.

\begin{ex}[A non-tame example (Broughton)]\label{ex:broughton}
Consider $f(x,y)=x(xy-1)=x^2y-x$. For $\nabla f=(2xy-1,\ x^2)$ to vanish we need $x=0$ and $-1=0$, so \textbf{there are no critical points at all} ($\mu=0$).
Nevertheless, the shape of the fibre changes at $c=0$.
\begin{itemize}
\item $c\ne0$: solving $y=(c+x)/x^2$ ($x\ne0$) gives $f^{-1}(c)\cong\C^*$ (the $x$-coordinate), with Euler characteristic $0$.
\item $c=0$: $x=0$ or $xy=1$, so $f^{-1}(0)=\C\sqcup\C^*$ (two disjoint components), with Euler characteristic $1$.
\end{itemize}
The cause lies at infinity: with $x\to0$ and $y=\frac1{2x}\to\infty$ we have $\nabla f=(0,x^2)\to0$, so the sequence approaches a critical point while going off to infinity.
If $f$ were tame, the generic fibre would have the shape of $\bigvee^{0}S^1$, a point; in fact it is $\C^*$, homotopic to a circle. Without tameness the bouquet theorem fails.
\end{ex}

\paragraph{Role in this paper.}
\begin{itemize}
\item \textbf{The simple sufficient condition does not apply.} A convenient sufficient condition states that $f$ is tame if its top-degree homogeneous part $f_{\mathrm{top}}$ has no critical points other than the origin.
      For the Oja--Brockett potential, however, the gradient $YG$ of the top part $\frac14\tr(G^2)$ vanishes on the whole set of \textbf{isotropic} complex matrices $Y\ne0$ with $G=Y^{\top}Y=0$ (for instance $Y=(1,\sqrt{-1})^{\top}$), so the condition fails.
      Tameness must therefore be verified differently (by computation using Lemma~\ref{lem:criterion} below, and by Proposition~\ref{prop:iso}, which excludes escape in isotropic directions). In fact the potential is tame for $k=1$ and for $(2,2)$.
\item \textbf{The moment tameness is lost.} When eigenvalues or weights collide, non-real critical points escape to infinity and become exactly such would-be critical points (Section~\ref{sec:escape}). Failure of tameness is one face of the discriminant (the singularities in parameter space).
\end{itemize}

\begin{thm}[Broughton~\cite{Broughton}]\label{thm:broughton}
If $f$ is tame with finitely many critical points (total Milnor number $\mu$), then $f^{-1}(c)\simeq\bigvee^{\mu}S^{N-1}$ for generic $c$.
Moreover, the fibre over a critical value $c$ is a bouquet of $\mu-\mu_c$ spheres, where $\mu_c$ is the sum of the Milnor numbers of the critical points on that fibre.
\end{thm}
Without tameness, additional vanishing cycles may emerge from infinity.
Siersma and Tib\u{a}r~\cite{SiersmaTibar} showed that $f^{-1}(c)\simeq\bigvee^{\mu+\lambda}S^{N-1}$ when the singularities at infinity are isolated, where $\lambda$ is the number of vanishing cycles at infinity.

\begin{lem}[Algebraic criterion for tameness; Broughton~\cite{Broughton}, Proposition~3.1]\label{lem:criterion}
Suppose that $F=\nabla f\colon\C^N\to\C^N$ is generically finite ($F^{-1}(W)$ consists of $d$ points for generic $W$),
and that $F^{-1}(0)$ is finite with total multiplicity $\mu$. Then $\mu\le d$, and
\[
  f\ \text{is tame}\iff\mu=d .
\]
\end{lem}
\begin{proof}[Sketch of proof]
Consider the closure $\Gamma$ (irreducible, $N$-dimensional) of the graph of $F$ in $\mathbb{P}^N\times\C^N$ and the proper projection $\pi\colon\Gamma\to\C^N$.
Non-tameness of $f$ is equivalent to $\pi^{-1}(0)$ containing a point at infinity.
Since $\Gamma$ is irreducible, at least one preimage of a generic $W$ near $0$ then lies near infinity.
The number of preimages converging to finite points is the sum of local degrees ($=$ multiplicities) $\mu$, hence $\mu<d$.
If $f$ is tame, all preimages converge to finite points, so $\mu=d$ (see also Jelonek's theory of the non-properness set~\cite{Jelonek}).
\end{proof}
The number $d$ can be computed exactly by Gr\"obner bases with $W$ as a parameter, and $\mu$ is the dimension of the Jacobian ring $\dim\C[x]/(\partial f)$.
In this paper the criterion was carried out with the computer algebra system Singular~\cite{Singular}.

\section{Elements of $D$-modules and oscillatory integrals}\label{sec:dmod-prelim}

\subsection{What a $D$-module is: an algebraic language for differential equations}

Roughly speaking, a $D$-module is a \textbf{system of linear differential equations}.
For instance, the equation $y''+p(z)y'+q(z)y=0$ in a variable $z$ can be written $Py=0$ with the differential operator $P=\partial_z^2+p\,\partial_z+q$.
The $D$-module viewpoint treats the equation as the module $\mathcal D/\mathcal DP$ obtained by dividing by the multiples of $P$ (where $\mathcal D$ is the ring of differential operators).
Treating equations as modules turns operations such as changes of variables, integration and Fourier transformation into algebraic operations.

First-order systems $\frac{d}{dz}Y=B(z)Y$ ($Y$ a column vector, $B$ a matrix-valued function) are handled in the same way; we mainly use this form below.
A point $z_0$ where the coefficient $B(z)$ becomes infinite is a \textbf{singular point}. Analytic continuation of a solution once around a singular point may turn it into another solution; this is \textbf{monodromy}.

\subsection{Regular and irregular singular points}\label{sec:regirreg}

Singular points fall into two classes according to the growth of solutions nearby. We place the singular point at $z=0$.
\begin{defn}
\begin{enumerate}
\item \textbf{Regular singular point}: as $z\to0$, every solution grows at most like a power of $|z|$ ($|Y(z)|\le C|z|^{-K}$).
      Solutions are sums of terms $z^\alpha(\log z)^m\times(\text{holomorphic function})$.
\item \textbf{Irregular singular point}: otherwise. Solutions grow or decay \textbf{exponentially}, like $\exp(c/z)$.
\end{enumerate}
\end{defn}

\begin{ex}[Two prototypes]\label{ex:regirreg}
\begin{enumerate}
\item The solution of $z\,y'=\alpha\,y$ is $y=z^\alpha$. The coefficient $\alpha/z$ has a \textbf{pole of order $1$} at $z=0$; this is a regular singular point.
\item The solution of $z^2y'=-c\,y$ is $y=e^{c/z}$. The coefficient $-c/z^2$ has a \textbf{pole of order $2$} at $z=0$; this is an irregular singular point.
      Depending on the direction of approach to $z=0$, $e^{c/z}$ blows up ($\mathrm{Re}(c/z)\to+\infty$) or tends rapidly to $0$.
\end{enumerate}
\end{ex}
\noindent
If the coefficient matrix has a pole of order $1$, the singular point is regular (first-order version of Fuchs's criterion).
If the pole has order $r+1$ ($r\ge1$) and cannot be lowered by any change of variables, $r$ is called the \textbf{Poincar\'e rank} (see Section~\ref{sec:poincare}).
At an \textbf{irregular singular point of Poincar\'e rank $1$}, solutions are approximated by sums of terms $e^{c/z}\,z^{\rho}\,(1+a_1z+a_2z^2+\cdots)$;
the numbers $c$ are the \textbf{exponential factors}, and their set is the \textbf{irregular type}.

\paragraph{Variables used in this paper.}
The parameter playing the role of the ``temperature'' of the oscillatory integral is denoted $\hbar>0$, and its inverse $s=1/\hbar$.
\begin{itemize}
\item Regarding $\hbar$ as the variable, solutions behave like $e^{-c/\hbar}$, where $c$ is a \textbf{constant} (a critical value) and $\hbar$ is the variable.
      The point $\hbar=0$ is an \textbf{irregular singular point} of the same form as Example~\ref{ex:regirreg}(2).
\item In terms of $s=1/\hbar$, solutions behave like $e^{-cs}$, and the irregular singular point is at $s=\infty$.
      Indeed, with $w=1/s$ we have $\frac{d}{dw}=-s^2\frac{d}{ds}$, so $\frac{dy}{ds}=-c\,y$ becomes $w^2\frac{dy}{dw}=c\,y$, with a pole of order $2$ at $w=0$ ($s=\infty$).
\item The point $s=0$ ($\hbar=\infty$, the high-temperature limit) is a regular singular point.
\end{itemize}
Thus the phrase ``solutions behave like $e^{c/\hbar}$ at the irregular singular point'' means that, as $\hbar\to0$ ($s\to\infty$), the solutions behave exponentially as functions of $\hbar$ (or $s$).
At an irregular singular point the asymptotic expansions of solutions differ from direction to direction (from sector to sector); the switching between them is the \textbf{Stokes phenomenon} (Section~\ref{sec:stokes}).

\subsection{Oscillatory integrals and integration contours}

\begin{figure}[h]
\centering
\includegraphics[width=\textwidth]{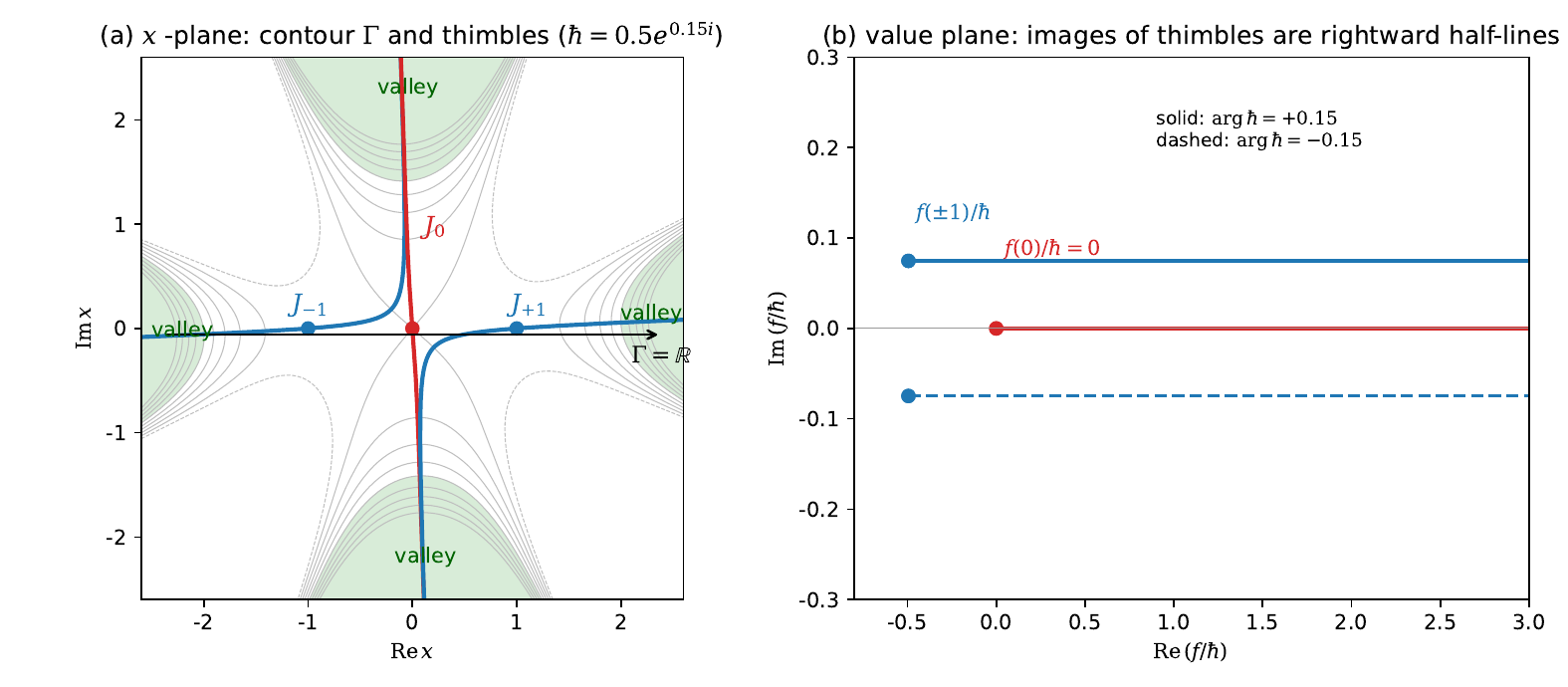}
\caption{Integration contours for the oscillatory integral \eqref{eq:oscint} ($N=1$, $f=\frac14x^4-\frac12x^2$).
(a) The $x$-plane. Grey curves are level lines of $\mathrm{Re}(f/\hbar)$; green regions are the ``valleys'' where $\mathrm{Re}(f/\hbar)$ is large (the integrand is small).
The steepest descent paths from the critical points $-1,0,+1$ are the thimbles $J_{-1},J_0,J_{+1}$, and the real axis $\Gamma$ gives the same integral as $J_{-1}+J_0+J_{+1}$.
(b) The value plane $f/\hbar$. Images of the thimbles are half-lines emanating to the right from the critical values. Changing the sign of $\arg\hbar$ interchanges the relative vertical positions of $f(\pm1)/\hbar$ and $0$.
For $\arg\hbar=0$ two half-lines overlap (a Stokes line) and the thimbles are rearranged (Section~\ref{sec:stokes}).}
\label{fig:paths}
\end{figure}

The prototypical $D$-module attached to a function $f$ is that of the \textbf{oscillatory integral}
\begin{equation}
  I_\Gamma(\hbar)=\int_\Gamma e^{-f(x)/\hbar}\,dx . \label{eq:oscint}
\end{equation}
For positive real $\hbar$ and $\Gamma=\R^N$ this is an ordinary convergent integral.
To allow complex $\hbar$, or to isolate the contributions of non-real critical points of $f$, the contour $\Gamma$ must be replaced by an $N$-dimensional ``curved'' contour in $\C^N$.
Figure~\ref{fig:paths} shows the case $N=1$, $f=\frac14x^4-\frac12x^2$.
\begin{itemize}
\item \textbf{Admissibility of contours.} For the integrand $e^{-f/\hbar}$ to decay rapidly at infinity, both ends of the contour must go off in directions where $\mathrm{Re}(f/\hbar)\to+\infty$ (the green ``valleys'' in the figure).
      Since $f\sim x^4/4$, there are four valleys, in the directions $\arg x\approx\frac14\arg\hbar+\frac{m\pi}2$ ($m=0,1,2,3$).
      By Cauchy's theorem, the integral does not change when the contour is deformed continuously with its ends kept in the same valleys.
\item \textbf{Lefschetz thimbles.} For each critical point $p$, let $J_p$ be the contour emanating from $p$ along the directions of steepest increase of $\mathrm{Re}(f/\hbar)$ (the paths of steepest descent of the integrand).
      On it $\mathrm{Im}(f/\hbar)$ is constant, so the integrand does not oscillate; it is maximal at $p$ and decreases monotonically.
      In dimension $N$, $J_p$ is an $N$-dimensional disc, the same as the thimble $\Delta_p$ of Section~\ref{sec:why}; its boundary is the vanishing sphere.
\item \textbf{Decomposition of the real axis.} The real axis $\Gamma=\R$ connects the pair of valleys (left, right).
      It can be deformed into the sum of thimbles $\R=J_{-1}+J_0+J_{+1}$ (panel (a): $J_{-1}$ runs from the left valley to the upper one, $J_0$ from the upper valley to the lower one, $J_{+1}$ from the lower valley to the right one);
      shared ends cancel, leaving a contour from left to right.
\item \textbf{The picture in the value plane.} The image of the thimble $J_p$ under $f/\hbar$ is the half-line emanating from the critical value $f(p)/\hbar$ to the right (panel (b)).
\end{itemize}

\begin{defn}[The thimbles $\Delta_p$ and $J_p$: two views of the same object]\label{def:thimble}
Let $p$ be a non-degenerate critical point and $c_p=f(p)$. Let $\gamma$ be a path in the value plane starting at $c_p$ and avoiding the other critical values.
For each value $w$ on $\gamma$, take the vanishing sphere $S_w\cong S^{N-1}$ in the fibre $f^{-1}(w)$ that collapses onto $p$; the union
\[
  \mathrm{Th}_p(\gamma)=\{p\}\cup\bigcup_{w\in\gamma\setminus\{c_p\}}S_w\qquad(\cong D^N\ \text{or}\ \R^N)
\]
is the \textbf{thimble} over $\gamma$. Its boundary or end at infinity consists of vanishing spheres, and its shape is that of a cone obtained by shrinking a sphere towards $p$.
\begin{itemize}
\item \textbf{$\Delta_p$ (topological view, Section~\ref{sec:why})}: $\gamma$ is a \textbf{finite segment} from $c_p$ to a generic value $c$. It is an $N$-dimensional disc whose boundary is the vanishing sphere in $F=f^{-1}(c)$; it serves as a cell of the bouquet.
\item \textbf{$J_p$ (analytic view, this section)}: $\gamma$ is the \textbf{half-line} $\{c_p+t\hbar:t\ge0\}$ from $c_p$ to infinity in the direction of $\hbar$.
      It coincides with the $N$-dimensional surface obtained by extending the steepest-descent paths for $\mathrm{Re}(f/\hbar)$ from $p$ (on which $\mathrm{Im}(f/\hbar)$ is constant),
      and in the language of the complexified gradient flow (Section~\ref{sec:cflow}) it is \textbf{the stable manifold of the equilibrium $p$}. It serves as an integration contour for the oscillatory integral.
\end{itemize}
Thus \textbf{$\Delta_p$ and $J_p$ differ only in the path along which the vanishing spheres are collected}.
The boundary $\partial\Delta_p$, an $(N-1)$-dimensional cycle in the fibre, is called a \textbf{vanishing cycle}; the way two thimbles intersect (their intersection numbers) determines the Stokes coefficients and the monodromy (Sections~\ref{sec:stokes}, \ref{sec:PL}).
\end{defn}

\paragraph{What is known about oscillatory integrals.}
\begin{itemize}
\item For tame $f$, the thimbles $J_p$ form a basis of the space of contours. Hence the dimension of the solution space spanned by the $I_\Gamma$ (the \textbf{rank} of the $D$-module) equals $\mu$~\cite{Pham,DouaiSabbah}.
\item By the method of stationary phase (Laplace's method), $I_{J_p}(\hbar)\approx(2\pi\hbar)^{N/2}\det(\Hess f(p))^{-1/2}e^{-f(p)/\hbar}$;
      that is, \textbf{the critical value $f(p)$ determines the exponential factor $e^{-f(p)/\hbar}$ at $\hbar=0$} (explained in detail at the beginning of Part~VI).
\item As $\arg\hbar$ varies the thimbles change shape, and they jump in directions where $\mathrm{Im}(f(p)/\hbar)=\mathrm{Im}(f(q)/\hbar)$ for two critical values $f(p),f(q)$ (\textbf{Stokes lines}).
      The jump coefficients are intersection numbers of vanishing cycles (Picard--Lefschetz theory).
\end{itemize}
In Part~VI these are computed explicitly for the Oja--Brockett potential.

\subsection{Why oscillatory integrals appear}\label{sec:why-oscint}

\paragraph{Reason 1: Laplace transform of the volume of level sets.}

\begin{figure}[h]
\centering
\includegraphics[width=\textwidth]{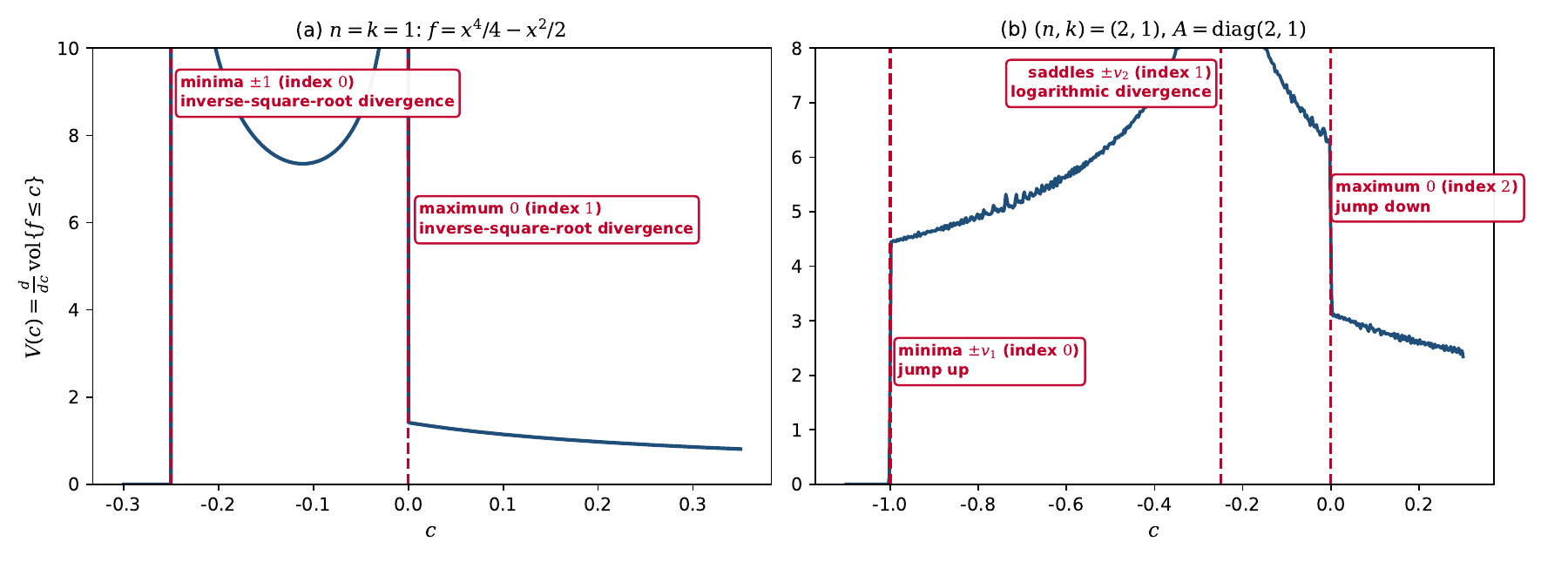}
\caption{The derivative $V(c)$ of the volume of level sets, singular at the critical values (red dashed lines). (a) $n=k=1$: inverse square-root divergences at the minimum and maximum.
(b) $(n,k)=(2,1)$: a jump up at the minimum (index $0$), a logarithmic divergence at the saddle (index $1$), and a jump down at the maximum (index $2$). The oscillatory integral is the Laplace transform of this function.}
\label{fig:volume}
\end{figure}

\textbf{An oscillatory integral is a generating function that records the geometry of the level sets.}
We explain this in the real case. With $V(c)=\frac{d}{dc}\mathrm{vol}\{f\le c\}$ (the ``size of the level set'' at $c$), a change of variables gives
\begin{equation}
  \int_{\R^N}e^{-f(x)/\hbar}\,dx=\int_{-\infty}^{\infty}e^{-c/\hbar}\,V(c)\,dc ; \label{eq:laplaceV}
\end{equation}
that is, the oscillatory integral is the \textbf{Laplace transform} of $V(c)$.
The function $V(c)$ records the change of the sublevel sets $\{f\le c\}$, that is, Morse theory itself. It is singular at the critical values, with singularities whose shape is determined by the index (Figure~\ref{fig:volume}).
\begin{itemize}
\item For $N=2$, it jumps up at a minimum, diverges logarithmically at a saddle and jumps down at a maximum.
\item The Laplace transform converts the singularity at $c=f(p)$ into the exponential factor $e^{-f(p)/\hbar}$.
\item The differential equations satisfied by $V(c)$ (the Gauss--Manin system, of regular singular type in $c$) and by the oscillatory integral (of irregular singular type in $\hbar$) are exchanged by the Fourier--Laplace transform.
\end{itemize}
The same information is viewed either value by value ($c$) or temperature by temperature ($\hbar$).

\paragraph{Reason 2: the partition function of the noisy Oja--Brockett flow.}

Oja's learning rule is originally a stochastic algorithm. Consider the Oja--Brockett flow with noise in continuous time (a Langevin equation)
\begin{equation}
  dY=-\nabla f(Y)\,dt+\sqrt{2\hbar}\,dW_t\qquad(\text{in the coordinates } Y=A^{1/2}XD^{1/2}). \label{eq:langevin}
\end{equation}
As shown in Section~\ref{sec:euclid}, the YHS metric becomes the Euclidean metric in the $Y$-coordinates.
Hence the stationary distribution of \eqref{eq:langevin} is exactly the \textbf{Gibbs distribution} $Z(\hbar)^{-1}e^{-f(Y)/\hbar}\,dY$, and its normalizing constant
\[
  Z(\hbar)=\int e^{-f(Y)/\hbar}\,dY
\]
is the oscillatory integral itself, with $\hbar$ playing the role of \textbf{temperature} (noise strength).
\begin{itemize}
\item As $\hbar\to0$ (low temperature) the system concentrates near the equilibria. The exponential factor $e^{-f(p)/\hbar}$ at the irregular singular point $\hbar=0$ is the Boltzmann weight of the equilibrium $p$.
\item Transition rates between equilibria (for example sign flips of eigenvectors) are determined by differences of critical values (barrier heights) and Hessians (Eyring--Kramers, Section~\ref{sec:kramers}).
\end{itemize}

\paragraph{Reason 3: exact relations between moments.}

For the moments $\langle Y^\alpha\rangle=Z^{-1}\int Y^\alpha e^{-f/\hbar}dY$ of the Gibbs distribution, integration by parts gives
\begin{equation}
  \Bigl\langle\frac{\partial g}{\partial Y_{ij}}\Bigr\rangle=\frac1\hbar\Bigl\langle g\,\frac{\partial f}{\partial Y_{ij}}\Bigr\rangle\qquad(\text{for every polynomial } g), \label{eq:stein}
\end{equation}
which is \textbf{Stein's identity}~\cite{Stein} in statistics and the Schwinger--Dyson equation in physics.
The ``integration-by-parts relations'' used to derive the Gauss--Manin system in Section~\ref{sec:GM} are exactly these.
Hence \textbf{the Gauss--Manin system is a closed-form summary of the exact relations among the moments of the stationary state of the noisy Oja--Brockett flow}.

\paragraph{Reason 4: translating topology into analysis.}

Oscillatory integrals translate the topology of fibres (vanishing cycles, their intersections, monodromy) into analytic quantities (asymptotic expansions, Stokes coefficients, singularities of differential equations).
Topology is hard to compute directly, whereas analytic quantities can be studied by numerical computation and asymptotic analysis. In this paper, for instance, the Stokes jump coefficient $-1$ was confirmed by numerical integration (Section~\ref{sec:stokes}).

\part{The real picture}

\section{Brockett's double bracket flow}\label{sec:brockett}

\subsection{Definition and gradient structure}

Brockett~\cite{Brockett88,Brockett} considered the differential equation
\begin{equation}
  \dot H=[H,[H,N]],\qquad [P,Q]=PQ-QP, \label{eq:brockett}
\end{equation}
for symmetric matrices $H$, where $N=\diag(\nu_1,\dots,\nu_n)$ with $\nu_1>\cdots>\nu_n$ is a constant matrix.
With $H(0)=A$ one can write $H(t)=\Theta(t)^{\top}A\,\Theta(t)$ with $\Theta(t)$ orthogonal, and
\begin{equation}
  \dot\Theta=\Theta\,[\Theta^{\top}A\Theta,\ N] . \label{eq:brockettO}
\end{equation}
The eigenvalues of $H(t)$ are constant in time (an \textbf{isospectral flow}).
As $t\to\infty$, $H(t)$ converges to a diagonal matrix whose diagonal entries are the eigenvalues in decreasing order.
Equation \eqref{eq:brockett} is the gradient flow increasing $F(H)=\tr(HN)$ on the isospectral manifold $\mathcal O_A=\{\Theta^{\top}A\Theta\}$ with respect to the normal metric~\cite{BBR,HelmkeMoore}.
Its equilibria are the $n!$ matrices $H_\sigma=\diag(\lambda_{\sigma(1)},\dots,\lambda_{\sigma(n)})$, $\sigma\in S_n$.

\begin{ex}[$n=2$]
$\mathcal O_A$ is a circle, and there are two equilibria: the stable $\diag(\lambda_1,\lambda_2)$ and the unstable $\diag(\lambda_2,\lambda_1)$.
For Hermitian matrices $\mathcal O_A$ is a $2$-sphere, which collapses to a point as $\lambda_1-\lambda_2\to0$; that is, \textbf{the isospectral manifold itself is a vanishing sphere}.
\end{ex}

\subsection{Indices and Schubert cells}

$\mathcal O_A$ is the real flag manifold $\Fl_n(\R)=O(n)/\{\pm1\}^n$.
(The sequence of eigenspaces $V_1\subset V_2\subset\cdots\subset V_n=\R^n$ of $H=\Theta^{\top}A\Theta$, where $V_i$ is spanned by the top $i$ eigenvectors, is a \textbf{flag}; points of $\mathcal O_A$ correspond bijectively to flags.)

\paragraph{Schubert cells (summary).}
Fix the reference flag $E_1\subset E_2\subset\cdots$, $E_i=\mathrm{span}(e_1,\dots,e_i)$.
Writing a basis of an arbitrary flag as the columns of a matrix and performing \textbf{column reduction (Gaussian elimination)}, the positions of the first non-zero entries (pivots) of the columns define a permutation $\sigma$, and some entries beyond the pivots remain free in the resulting normal form.
The set of flags with a given $\sigma$ is the \textbf{Schubert cell} $C_\sigma$. With suitable conventions the number of free entries is exactly the number of inversions $\ell(\sigma)$, so $C_\sigma\cong\R^{\ell(\sigma)}$ is a cell, and
\[
  \Fl_n(\R)=\bigsqcup_{\sigma\in S_n}C_\sigma\qquad(\text{with }\#\{\sigma:\ell(\sigma)=d\}\text{ cells of dimension }d)
\]
is a cell decomposition of the flag manifold.
Example: for $n=2$, $\Fl_2(\R)$ is the set of lines in $\R^2$ (the circle $\R P^1$), divided into $C_{12}=\{\mathrm{span}(e_1)\}$ (a $0$-cell) and $C_{21}=\{\mathrm{span}(xe_1+e_2):x\in\R\}$ (a $1$-cell).
\textbf{Relation with the Brockett flow}: the index of the equilibrium $H_\sigma$ equals $\ell(\sigma)$ (with appropriate ordering conventions), and the unstable manifold of $H_\sigma$ is exactly the Schubert cell $C_\sigma$.
In other words, Schubert cells classify the intermediate states of sorting according to how many transpositions (inversions) remain.

\paragraph{What the Poincar\'e polynomial expresses.}
The \textbf{Poincar\'e polynomial} of a space $M$ is $P_M(t)=\sum_ib_it^i$, where the Betti number $b_i=\dim H_i(M)$ is roughly the number of $i$-dimensional holes ($b_0$ the number of components, $b_1$ the number of loops, and so on).
The following can be read off from it.
\begin{itemize}
\item $P_M(-1)=\chi(M)$ (Euler characteristic), $P_M(1)$ is the total Betti number, and the top degree is the dimension (for compact orientable manifolds).
\item \textbf{Morse inequalities}: the generating function $\mathcal M(t)=\sum_pt^{\ind p}$ of the critical points of a Morse function on $M$ (the Morse polynomial) satisfies $\mathcal M(t)-P_M(t)=(1+t)Q(t)$ with non-negative coefficients of $Q$.
      In particular \textbf{there are at least $b_i$ critical points of index $i$}, and the total number of critical points is at least $P_M(1)$.
      When $\mathcal M=P_M$ ($Q=0$), the Morse function is \textbf{perfect}: the critical points represent the topology without waste.
\item If $Q\ne0$, pairs of critical points whose indices differ by $1$ cancel in homology, and they are joined by connecting orbits of the gradient flow.
\end{itemize}
For the Brockett flow, $\mathcal M(t)=\sum_\sigma t^{\ell(\sigma)}=[n]_t!:=\prod_{m=1}^n(1+t+\cdots+t^{m-1})$ coincides with the $\Z/2$ Poincar\'e polynomial (a perfect Morse function), and the number $n!$ of equilibria is the minimum required by the topology.
For the Oja--Brockett flow below (Section~\ref{sec:shell}), $\R^{nk}$ is contractible ($P=1$) and yet there are many critical points; the part $Q\ne0$ carries the information on pairs of cancelling critical points.

\paragraph{Moment maps (as opposed to statistical moments).}
$F(H)=\tr(HN)=\sum_i\nu_iH_{ii}$ is the pairing of the diagonal map $\Phi(H)=(H_{11},\dots,H_{nn})$ with the diagonal entries of $N$.
On the Hermitian version of $\mathcal O_A$ (the complex flag manifold, a symplectic manifold), the diagonal unitary matrices (the torus $T^n$) act by $H\mapsto UHU^\dagger$, and $\Phi$ is the \textbf{moment map} of this action.
A moment map assembles, for each direction $\xi$ of the group action, the Hamiltonian function $\langle\Phi,\xi\rangle$ generating the rotation in that direction; the name comes from \textbf{momentum} in mechanics (just as angular momentum generates rotations).
The following facts are known.
\begin{itemize}
\item \textbf{Convexity} (Schur--Horn, Atiyah~\cite{Atiyah82}, Guillemin--Sternberg~\cite{GuilleminSternberg}): $\Phi(\mathcal O_A)$ is the convex polytope (permutohedron) with vertices $(\lambda_{\sigma(1)},\dots,\lambda_{\sigma(n)})$, $\sigma\in S_n$.
\item Each component $\langle\Phi,\xi\rangle$ of a moment map is a perfect Morse function whose critical points are exactly the torus-fixed points. The critical points $H_\sigma$ of $F=\langle\Phi,N\rangle$ map to the vertices of the polytope, and the Brockett flow appears as the flow that pushes $\Phi(H)$ inside the polytope in the direction of $N$, carrying it to the highest vertex.
\end{itemize}
This is a \textbf{different notion} from \textbf{moments in statistics} (expectations such as $\mathbb E[X^m]$); the similarity of names is a coincidence (momentum versus moment).
In this paper, however, the two meet. The complex ($\beta=2$) version of the Oja--Brockett potential can be written
\[
  f(Y)=\bigl\|\Phi_{U(k)}(Y)\bigr\|^2-\bigl\langle c,\Phi_{T}(Y)\bigr\rangle,\qquad
  \Phi_{U(k)}(Y)=\tfrac12Y^\dagger Y,\quad \Phi_T(Y)=\bigl(\tfrac12|y_{ij}|^2\bigr)_{i,j},
\]
where $\Phi_{U(k)}$ is the moment map of the right action of $U(k)$, $\Phi_T$ that of the torus rotating the phase of each entry (signs and constants depending on conventions), and $\|X\|^2=\tr(X^2)$.
Thus $f$ is the ``square of the norm of a moment map'' (the function used by Kirwan~\cite{Kirwan} in Morse theory) shifted by a linear term.
The expectation parameters $\eta_{ij}=\langle|y_{ij}|^2\rangle=2\langle(\Phi_T)_{ij}\rangle$ of Section~\ref{sec:infogeom} are \textbf{statistical expectations of the moment map}, i.e.\ second moments of $y$:
the two kinds of ``moment'' are linked by the fact that the mean value of the moment map is the m-coordinate of information geometry.
(Since the real space $\R^{nk}$ for $\beta=1$ is not itself symplectic, this interpretation refers to the complex version.)
\begin{center}
\begin{tabular}{@{}cccc@{}}
\toprule
Ordering $\sigma$ & Diagonal & Inversions & Meaning\\
\midrule
$123$ & $(\lambda_1,\lambda_2,\lambda_3)$ & $0$ & stable (sorted)\\
$213,\ 132$ & & $1$ & \\
$231,\ 312$ & & $2$ & \\
$321$ & $(\lambda_3,\lambda_2,\lambda_1)$ & $3$ & most unstable\\
\bottomrule
\end{tabular}
\end{center}
\paragraph{Limitation.}
The stage $\mathcal O_A$ of the Brockett flow is a compact manifold, not a polynomial function on a whole Euclidean space.
Hence the theory of complexification and bouquets of Sections~\ref{sec:sing} and \ref{sec:tame-prelim} cannot be applied directly. The Oja--Brockett flow, discussed next, overcomes this obstacle.

\section{The Oja--Brockett flow and the global gradient structure of YHS}\label{sec:OB}

\subsection{From Oja's flow to the Oja--Brockett flow}

Oja's subspace flow~\cite{Oja89} $\dot X=(I-XX^{\top})AX$, the extension of Oja's flow~\eqref{eq:oja1} to $k$ vectors,
finds the subspace spanned by the top $k$ eigenvectors but does not separate the individual eigenvectors. Introducing a weight $D$, the flow
\begin{equation}
  \boxed{\ \dot X=AXD-XDX^{\top}AX,\qquad X\in\R^{n\times k}\ } \label{eq:OB}
\end{equation}
was proposed (Brockett~\cite{Brockett88}, Xu~\cite{Xu}); it is called the \textbf{Oja--Brockett flow}~\cite{MHM}.

\paragraph{Relation with the Brockett flow.}
The Stiefel manifold $\St(n,k)=\{X^{\top}X=I_k\}$ is invariant under \eqref{eq:OB}:
indeed, if $X^{\top}X=I$ and $H=X^{\top}AX$, then $\frac{d}{dt}(X^{\top}X)=DH-HD+HD-DH=0$.
For $k=n$, on $\St(n,n)=O(n)$ equation \eqref{eq:OB} becomes $\dot X=X[X^{\top}AX,D]$, which is \textbf{exactly} the Brockett flow~\eqref{eq:brockettO} with $N=D$.
Thus the Oja--Brockett flow is an extension of the Brockett flow to the whole Euclidean space $\R^{n\times k}$.

\subsection{The theorem of YHS}

For a long time \eqref{eq:OB} was believed not to be a gradient flow~\cite{Yoshizawa23}.

\begin{thm}[Yoshizawa--Helmke--Starkov~\cite{YHS}]\label{thm:YHS}
Let $A=A^{\top}>0$, $D=D^{\top}>0$, and set
\begin{align}
  f(X)&=\tfrac14\tr\bigl((AXDX^{\top})^2\bigr)-\tfrac12\tr\bigl(A^2XD^2X^{\top}\bigr), \label{eq:f}\\
  \langle\Omega_1,\Omega_2\rangle_{A,D}&=\tr\bigl(A\,\Omega_1D\,\Omega_2^{\top}\bigr). \label{eq:metric}
\end{align}
Then \eqref{eq:metric} is a Riemannian metric on $\R^{n\times k}$, and \eqref{eq:OB} coincides with $\dot X=-\grad f$.
Solutions exist for all $t\ge0$ and converge to a single equilibrium.
\end{thm}

\paragraph{Verification of the gradient.}
The Euclidean gradient is $\nabla f=AXDX^{\top}AXD-A^2XD^2$.
The gradient $G$ with respect to \eqref{eq:metric} is determined by $\tr(AGD\Omega^{\top})=\tr(\nabla f\,\Omega^{\top})$ for all $\Omega$,
so $G=A^{-1}(\nabla f)D^{-1}=XDX^{\top}AX-AXD$, and $-G$ coincides with the right-hand side of \eqref{eq:OB}.

\paragraph{Key points of convergence.}
(a) The quartic term of $f$ equals $\frac14\|A^{1/2}XDX^{\top}A^{1/2}\|^2\ge0$, so sublevel sets are compact.
(b) Since $f$ is a polynomial, the {\L}ojasiewicz gradient inequality implies convergence to a single point.

\begin{rem}
The fact that the potential $f$ is \textbf{a polynomial on the whole Euclidean space} is the starting point of everything that follows.
\end{rem}
\begin{rem}[Minor component flow]
Manton, Helmke and Mareels~\cite{MHM} derived the \textbf{minor component flow}, which computes eigenvectors of small eigenvalues, as the gradient flow of the potential $\frac12\tr(CXNX^{\top})+\frac\sigma4\|N-X^{\top}X\|^2$, where $\sigma>0$ is the coefficient of the penalty term.
After rescaling the state to $Y=\sqrt\sigma X$, this becomes $1/\sigma$ times the Oja--Brockett potential in the $Y$-coordinates (Section~\ref{sec:euclid}) with $A=\sigma I-C$ (plus a constant), where $A$ need not be positive definite.
Its meaning from the viewpoint of singularities and bouquets is discussed in Section~\ref{sec:MHM}.
\end{rem}

\section{Real critical points and indices}\label{sec:realcrit}

\subsection{Classification and critical values}

\begin{prop}[Real critical points~\cite{YHS}]\label{prop:crit}
If the $\lambda_i$ are distinct and the $\mu_j$ are distinct, the real critical points of $f$ are exactly the following:
for a subset $J\subset\{1,\dots,k\}$ of columns with $|J|=r$, an injection $a\colon J\to\{1,\dots,n\}$ and signs $\epsilon_j=\pm1$,
the matrix with $x_j=\epsilon_jv_{a(j)}$ for $j\in J$ and $x_j=0$ for $j\notin J$.
Their number is $N_c(n,k)=\sum_r\binom kr\frac{n!}{(n-r)!}2^r$.
\end{prop}

\begin{prop}[Critical values]\label{prop:value}
The value at such a critical point is $f=-\frac14\sum_{j\in J}\lambda_{a(j)}^2\mu_j^2$.
\end{prop}
\begin{proof}
Since $AXDX^{\top}=\sum_{j\in J}\lambda_{a(j)}\mu_jv_{a(j)}v_{a(j)}^{\top}$,
we have $\tr((AXDX^{\top})^2)=\sum\lambda_{a(j)}^2\mu_j^2=\tr(A^2XD^2X^{\top})$, hence $f=\frac14\Sigma-\frac12\Sigma$.
\end{proof}
The minimum is attained by pairing large $\lambda$ with large $\mu$ (the rearrangement inequality), giving the stable equilibria $X=[\pm v_1,\dots,\pm v_k]$.

The proof uses the following classical inequality.
\begin{lem}[von Neumann's trace inequality]\label{lem:vonNeumann}
Let $P,Q$ be $m\times m$ real symmetric matrices with eigenvalues $\alpha_1\ge\cdots\ge\alpha_m$ and $\beta_1\ge\cdots\ge\beta_m$. Then
\[
  \tr(PQ)\le\sum_{i=1}^m\alpha_i\beta_i ,
\]
with equality when $P,Q$ are simultaneously diagonalized by an orthogonal matrix with eigenvalues arranged in the same order (and only then, if the eigenvalues are simple).
For general real matrices, $|\tr(PQ)|\le\sum_ip_iq_i$ with singular values $p_i,q_i$ in decreasing order.
\end{lem}
\noindent
Intuitively this is the matrix version of the \textbf{rearrangement inequality}: a sum of products is largest when large factors are multiplied with large ones and small with small.
As a consequence, the sum of the top $p$ eigenvalues of a positive semidefinite $M$ equals $\max\{\tr(U^{\top}MU):U^{\top}U=I_p\}$ (Ky Fan's maximum principle; apply the lemma to $P=M$, $Q=UU^{\top}$).

\begin{prop}[Elementary proof of the global minimum]\label{prop:globalmin}
Let $\lambda_1>\dots>\lambda_n>0$ and $\mu_1>\dots>\mu_k>0$. In the $Y$-coordinates (Section~\ref{sec:reduction}), with singular values $\sigma_1\ge\dots\ge\sigma_k\ge0$ of $Y$,
\[
  f(Y)\ \ge\ \sum_{r=1}^k\Bigl(\tfrac14\sigma_r^4-\tfrac12\lambda_r\mu_r\sigma_r^2\Bigr)\ \ge\ -\tfrac14\sum_{r=1}^k(\lambda_r\mu_r)^2 ,
\]
with equality exactly at the $2^k$ points $Y=\sum_{r}\pm\sqrt{\lambda_r\mu_r}\,E_{rr}$.
\end{prop}
\begin{proof}
We have $\tr G^2=\sum\sigma_r^4$. Let $m_1\ge m_2\ge\cdots$ be the eigenvalues of $M=YDY^{\top}$.
By Ky Fan's maximum principle, $m_1+\dots+m_p=\tr(U^{\top}YDY^{\top}U)$ for some $n\times p$ matrix $U$ with $U^{\top}U=I_p$, which equals $\tr(D\,W)$ with $W=Y^{\top}UU^{\top}Y$.
Since $W$ has rank at most $p$ and eigenvalues bounded by the eigenvalues $\sigma_r^2$ of $Y^{\top}Y$, Lemma~\ref{lem:vonNeumann} gives $m_1+\dots+m_p\le\sum_{r\le p}\mu_r\sigma_r^2$.
Applying Lemma~\ref{lem:vonNeumann} to $\tr(AM)$ yields $\tr(AM)\le\sum_r\lambda_rm_r$, and since $\lambda$ is positive and decreasing, Abel summation (adding the partial-sum inequalities with weights $\lambda_r-\lambda_{r+1}\ge0$) gives $\sum_r\lambda_rm_r\le\sum_r\lambda_r\mu_r\sigma_r^2$.
Each term $\frac14z^2-\frac12\lambda_r\mu_rz$ ($z=\sigma_r^2\ge0$) attains its minimum $-\frac14(\lambda_r\mu_r)^2$ at $z=\lambda_r\mu_r$.
Since the eigenvalues are simple, the equality conditions force the singular vectors to align with the coordinate axes, leaving only the signs of the columns free.
\end{proof}
\noindent Note that the index with respect to the ascending flow of $S=-f$ is $\ind_S=nk-\ind_f$, and the Hessian eigenvalues at equilibria of rank $1$ and $2$ are exactly the blocks (I)--(III) of Proposition~\ref{prop:index}.

\subsection{Hessian indices}

\begin{prop}[Index formula]\label{prop:index}
Every critical point $X=(J,a,\epsilon)$ is non-degenerate, with index
\begin{align*}
  \ind X&=\sum_{j\notin J}\Bigl[(n-r)+\#\{l\in J:\mu_l<\mu_j\}\Bigr] &&\text{(I)}\\
  &\quad+\sum_{j\in J}\#\{b\notin a(J):\lambda_b>\lambda_{a(j)}\} &&\text{(II)}\\
  &\quad+\#\bigl\{\{j,l\}\subset J:(\mu_j-\mu_l)(\lambda_{a(j)}-\lambda_{a(l)})<0\bigr\} &&\text{(III)}
\end{align*}
(independent of the signs $\epsilon$).
\end{prop}
\begin{proof}
Expand $f=\frac14\sum_{j,l}\mu_j\mu_l(x_j^{\top}Ax_l)^2-\frac12\sum_j\mu_j^2x_j^{\top}A^2x_j$ column by column,
and decompose the perturbation of each column into components along the eigenvectors $v_b$. The quadratic form splits into the following blocks.
\begin{itemize}
\item \textbf{(I) Zero columns $j\notin J$}: the coefficient of the $v_b$-component is $\mu_j\lambda_b^2(\mu_l-\mu_j)$ if $b=a(l)$ with $l\in J$, and $-\mu_j^2\lambda_b^2<0$ if $b\notin a(J)$.
\item \textbf{(II) Unused directions of non-zero columns}: the coefficient of the $v_b$-component ($b\notin a(J)$) is $\mu_j^2\lambda_b(\lambda_{a(j)}-\lambda_b)$.
\item \textbf{(III) Exchanges between non-zero columns}: with $p=a(j)$, $q=a(l)$, let $c$ be the $v_q$-component of $h_j$ and $d$ the $v_p$-component of $h_l$. The matrix of the quadratic form is
\[
  \begin{pmatrix}\mu_j^2\lambda_q(\lambda_p-\lambda_q)+\mu_j\mu_l\lambda_q^2&\mu_j\mu_l\lambda_p\lambda_q\\
  \mu_j\mu_l\lambda_p\lambda_q&\mu_l^2\lambda_p(\lambda_q-\lambda_p)+\mu_j\mu_l\lambda_p^2\end{pmatrix},
\]
with determinant $\mu_j\mu_l\lambda_p\lambda_q(\lambda_p-\lambda_q)(\mu_j-\mu_l)(\lambda_p\mu_j+\lambda_q\mu_l)$.
\item The coefficient of the own direction $v_{a(j)}$ is $2\mu_j^2\lambda_{a(j)}^2>0$.
\end{itemize}
There are no quadratic cross terms between different blocks.
\end{proof}
\noindent(Numerical check: agreement at all critical points for $(n,k)=(2,1),(3,1),(3,2),(4,2),(3,3),(4,3)$.)

\subsection{Examples}

\begin{figure}[h]
\centering
\includegraphics[width=\textwidth]{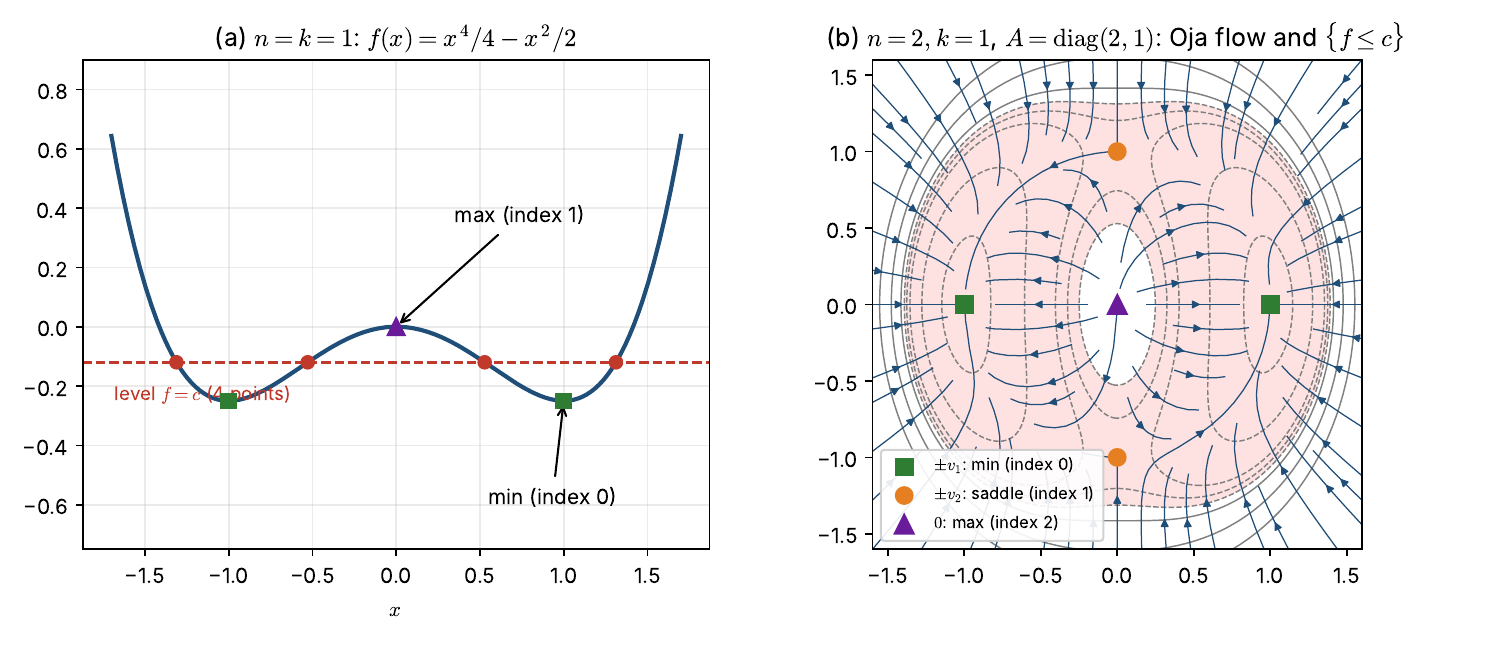}
\caption{(a) The potential for $n=k=1$; a horizontal line meets the graph in four points ($=$ a bouquet of three $S^0$).
(b) Oja's flow and level lines for $n=2$, $k=1$, $A=\diag(2,1)$. The light red region is the sublevel set $\{f\le-0.12\}$, an annulus ($\simeq S^1$).}
\label{fig:oja}
\end{figure}

\begin{ex}[$n=k=1$]\label{ex:11}
Equation \eqref{eq:OB} reads $\dot x=ad\,x(1-x^2)$ and $f=a^2d^2(\frac14x^4-\frac12x^2)$. The critical points are $0$ (maximum, index $1$) and $\pm1$ (minima, index $0$).
\end{ex}
\begin{ex}[$n=2,\ k=1$]\label{ex:21}
There are five critical points: $0$ (index $2$), $\pm v_1$ (index $0$) and $\pm v_2$ (index $1$) (Figure~\ref{fig:oja}).
\end{ex}

\section{Global topology}\label{sec:realglobal}

\subsection{Index generating function}

\begin{thm}\label{thm:P}
The generating function of the indices of the real critical points is
\begin{equation}
  P_{n,k}(t)=\sum_{r=0}^{\min(n,k)}2^r\,t^{(n-r)(k-r)}\,\qb kr\,\frac{[n]_t!}{[n-r]_t!} .\label{eq:P}
\end{equation}
\end{thm}
\begin{proof}
\begin{itemize}
\item The part $(n-r)$ of (I) sums to $(n-r)(k-r)$, independently of $J$.
\item The remaining part of (I), $\#\{(j\notin J,l\in J):\mu_l<\mu_j\}$, is the number of inversions between $J$ and its complement; summed over $|J|=r$ its generating function is $\qb kr$.
\item (II)+(III): order the columns of $J$ as $j_1,\dots,j_r$ in decreasing order of $\mu$ and choose the eigenvalues $a(j_s)$ in turn.
      Let $c_s$ be the number of eigenvalues not yet chosen that exceed $\lambda_{a(j_s)}$.
      Each such larger eigenvalue is either never used ((II)) or used by a later column (a reversed pair in (III)), so (II)+(III)$=\sum c_s$.
      Since $c_s$ takes each value $0,\dots,n-s$ exactly once, the generating function is $\prod_s[n-s+1]_t=[n]_t!/[n-r]_t!$.
\end{itemize}
The signs, giving the factor $2^r$, do not affect the index.
\end{proof}
The three factors have the following meanings.
\begin{itemize}
\item $t^{(n-r)(k-r)}$: the normal directions of the zero columns (all unstable).
\item $\qb kr$: the choice of columns used, corresponding to Schubert cells of Grassmannian type.
\item $[n]_t!/[n-r]_t!$: the assignment of eigenvectors, corresponding to Schubert cells of the partial flag manifold.
\end{itemize}
Since $f$ is a Morse function on $\R^{nk}$ with compact sublevel sets, $P_{n,k}(-1)=\chi(\R^{nk})=1$.

\begin{table}[h]
\centering
\small
\begin{tabular}{@{}ccl@{}}
\toprule
$(n,k)$ & $N_c$ & $P_{n,k}(t)$\\
\midrule
$(1,1)$ & $3$ & $2+t$\\
$(2,1)$ & $5$ & $2+2t+t^2$\\
$(3,1)$ & $7$ & $2+2t+2t^2+t^3$\\
$(2,2)$ & $17$ & $4+6t+4t^2+2t^3+t^4$\\
$(3,2)$ & $37$ & $4+8t+10t^2+8t^3+4t^4+2t^5+t^6$\\
$(3,3)$ & $139$ & $8+20t+28t^2+28t^3+22t^4+16t^5+10t^6+4t^7+2t^8+t^9$\\
\bottomrule
\end{tabular}
\caption{Numbers of real critical points and distributions of indices. Exhaustive enumeration agrees with \eqref{eq:P} for ten pairs $(n,k)$.}
\end{table}

\subsection{The shell \texorpdfstring{$S^{nk-1}$}{S\^{}(nk-1)}}\label{sec:shell}

The origin is the only critical point with critical value $0$ (index $nk$, a maximum), and all other real critical values are negative.
(This statement concerns \textbf{real} critical points. The critical values of the non-real critical points appearing for $k\ge2$ (Section~\ref{sec:isotropic}) may be positive or non-real; for instance, the non-real critical points of $(2,2)$ have critical value $\frac12\lambda_1\lambda_2\mu_1\mu_2>0$.)
Hence for $c<0$ close to $0$, the sublevel set $\{f\le c\}$ is a large ball with a small ball around the origin removed, and
\begin{equation}
  \{f\le c\}\simeq S^{nk-1}
\end{equation}
(the annulus in Figure~\ref{fig:oja}(b)). The Morse polynomial of the shell is $P_{n,k}(t)-t^{nk}$, and the remainders $Q$ in the strong Morse inequality \eqref{eq:morseineq} are as follows.
\begin{center}
\begin{tabular}{@{}cl@{}}
\toprule
$(n,k)$ & $Q_{n,k}(t)$\\
\midrule
$(2,1)$ & $1$\\
$(3,1)$ & $1+t$\\
$(2,2)$ & $3+3t+t^2$\\
$(3,2)$ & $3+5t+5t^2+3t^3+t^4$\\
$(3,3)$ & $7+13t+15t^2+13t^3+9t^4+7t^5+3t^6+t^7$\\
\bottomrule
\end{tabular}
\end{center}
For $nk\ge2$ we have $Q\ne0$, so the Morse function on the shell is not perfect: there are connecting orbits between critical points of adjacent indices that cancel in homology.
For $k=1$ the function becomes perfect on $\R P^{n-1}$, the quotient by $X\mapsto-X$ (Example~\ref{ex:RP}).

\subsection{The part with all columns non-zero: Stiefel and partial flag manifolds}

\begin{thm}\label{thm:St}
\begin{enumerate}
\item $f|_{\St(n,k)}$ is a Morse function whose critical points are the real critical points with $r=k$; their index equals the index (II)+(III) in $\R^{nk}$.
\item $f|_{\St}$ is invariant under the free action of the column signs $(\Z/2)^k$ and induces a $\Z/2$-perfect Morse function on the quotient $\Fl(1,\dots,k;\R^n)$.
\end{enumerate}
\end{thm}
\begin{proof}
(1) At a critical point the ambient gradient vanishes, so the Hessian of $f|_{\St}$ is the restriction of the ambient Hessian to the tangent space $\{X\Omega+X_\perp K:\Omega^{\top}=-\Omega\}$.
The directions in (II) are tangent, and the own direction of each column is normal (with positive coefficient).
The block (III) restricted to the tangent direction $c=-d$ equals $(\lambda_p-\lambda_q)(\mu_j-\mu_l)(\lambda_q\mu_j+\lambda_p\mu_l)$, which is negative exactly for reversed pairs.
(2) The $\Z/2$ Poincar\'e polynomial of $\Fl(1,\dots,k;\R^n)$ is $[n]_t!/[n-k]_t!$ (Schubert cell decomposition), which coincides with the $r=k$ term of Theorem~\ref{thm:P} divided by $2^k$.
\end{proof}
\noindent(Numerical check: the tangential index agrees with the ambient index for $(3,2),(4,2),(4,3)$.)

For $k=n$ the quotient is the full flag manifold, recovering the classical results on the Brockett flow.
\begin{quote}
\textbf{Summary}: the global gradient system of YHS contains the Schubert cell structure of the Brockett flow as ``the stratum where all columns are non-zero'',
and assembles it, together with the critical points of lower rank, into a single sphere $S^{nk-1}$.
\end{quote}

\part{The complex picture}

\section{Conventions for complexification and the complexified flow}\label{sec:convention}

\subsection{What is made complex and what stays real}

Complexification in this paper follows these conventions.
\begin{enumerate}
\item \textbf{Only the variable $X$ is made complex} ($X\in\C^{n\times k}$).
\item \textbf{The coefficient matrices $A,D$ remain real symmetric positive definite} (they are not extended to Hermitian matrices).
\item \textbf{Transposes remain transposes}; they are not replaced by conjugate transposes $X^H$.
\end{enumerate}
In this way $f$ is a real polynomial with its variables extended to complex values, and we obtain a \textbf{holomorphic function} $f\colon\C^{nk}\to\C$.
All the tools of Sections~\ref{sec:sing}--\ref{sec:dmod-prelim} concern holomorphic functions.

\paragraph{Why we do not pass to Hermitian matrices.}
The extension of the coefficient matrices and the treatment of transposes are tied together as follows.
\begin{center}
\begin{tabular}{@{}p{0.36\textwidth}p{0.12\textwidth}p{0.42\textwidth}@{}}
\toprule
Coefficients & Transpose & Nature of $f$\\
\midrule
real symmetric (or complex symmetric, $A^{\top}=A$) & $X^{\top}$ & holomorphic polynomial (\textbf{our setting})\\
Hermitian, $A^H=A$ & $X^H$ & real-valued, not holomorphic (complex PCA type)\\
\bottomrule
\end{tabular}
\end{center}
\begin{itemize}
\item Combining a non-real Hermitian $A$ with the transpose $X^{\top}$ gives $A^{\top}=\bar A\ne A$, which destroys both the gradient formula and the YHS structure.
\item With Hermitian matrices and conjugate transposes, $f$ is real-valued and not holomorphic; moreover it is invariant under $X\mapsto e^{\sqrt{-1}\theta}X$, so its critical points lie on circles and are not isolated.
\end{itemize}

\paragraph{Role of positive definiteness.}
Positive definiteness of $A,D$ is used essentially in only two places: positivity of the YHS metric \eqref{eq:metric} and of the metric \eqref{eq:hmetric} below.
The arguments about complex critical points and tameness use only that the eigenvalues $\lambda_i$ and weights $\mu_j$ are non-zero and distinct.

\paragraph{When the coefficients are made complex.}
Coefficients are made complex only when studying monodromy in parameter space (Section~\ref{sec:monodromy}).
There $A=Q\diag(\lambda)Q^{\top}$ is a \textbf{complex symmetric} matrix, not a Hermitian one:
Hermitian matrices have real eigenvalues, so one cannot loop around an eigenvalue collision in the complex plane.

\subsection{The complexified flow: the gradient flow of \texorpdfstring{$\mathrm{Re}\,f$}{Re f}}\label{sec:cflow}

Let $V(X)=AXD-XDX^{\top}AX$. There are two candidates for a complexified flow.
\begin{itemize}
\item \textbf{(a) Solving the holomorphic vector field in real time (unsuitable).}
      Here $\frac{d}{dt}f=\tr(\nabla f\,V^{\top})$ is complex, and $f$ does not decrease monotonically.
      In a numerical example ($(2,2)$), $f$ wandered in the complex plane: $6.37-3.10\sqrt{-1}\to-14.2-24.8\sqrt{-1}\to3.9-14.4\sqrt{-1}\to\cdots$.
\item \textbf{(b) The gradient flow of $\mathrm{Re}\,f$ (adopted).}
      We use the Hermitian version of the YHS metric,
      \begin{equation}
        \langle\Omega_1,\Omega_2\rangle=\mathrm{Re}\,\tr\bigl(A\Omega_1D\Omega_2^{H}\bigr). \label{eq:hmetric}
      \end{equation}
\end{itemize}
\begin{prop}\label{prop:cflow}
With respect to the metric \eqref{eq:hmetric}, $-\grad\mathrm{Re}f=\overline{V(X)}$; that is,
\begin{equation}
  \dot X=A\bar XD-\bar XD\bar X^{\top}A\bar X . \label{eq:cflow}
\end{equation}
Moreover:
\begin{enumerate}
\item the real subspace is invariant, and the restriction to it is the original Oja--Brockett flow;
\item $\mathrm{Im}f$ is conserved and $\mathrm{Re}f$ decreases monotonically;
\item the equilibria are exactly the complex critical points of $f$ (including non-real ones).
\end{enumerate}
\end{prop}
\begin{proof}
Since $d(\mathrm{Re}f)(\Omega)=\mathrm{Re}\tr(\overline{\nabla f}\Omega^H)$ must equal $\mathrm{Re}\tr(AGD\Omega^H)$, we get $AGD=\overline{\nabla f}$,
and since $A,D$ are real, $G=-\overline{V}$.
(2): $\frac{d}{dt}f=-\tr(A^{-1}\nabla f\,D^{-1}(\nabla f)^H)=-\|A^{-1/2}(\nabla f)D^{-1/2}\|_F^2\le0$ is real.
(3): $V=-A^{-1}(\nabla f)D^{-1}$.
\end{proof}
At a complex Morse point the index of $\mathrm{Re}f$ is $nk$, so every equilibrium of \eqref{eq:cflow} has $nk$-dimensional stable and unstable manifolds.
These are Lefschetz thimbles, whose boundaries are vanishing spheres.
In other words, \textbf{\eqref{eq:cflow} realizes the bouquet structure as a flow, and the real Oja--Brockett flow is its restriction to the real subspace}.
In the complex world $\mathrm{Re}f$ is not bounded below, so descending solutions may diverge to infinity in finite time.
(Numerical check for $(2,2)$: $\mathrm{Im}f$ is constant to within $10^{-8}$, blow-up occurs at $t\approx0.1$--$0.2$, and the linearization at a non-real critical point has four positive and four negative eigenvalues.)

\begin{figure}[h]
\centering
\includegraphics[width=\textwidth]{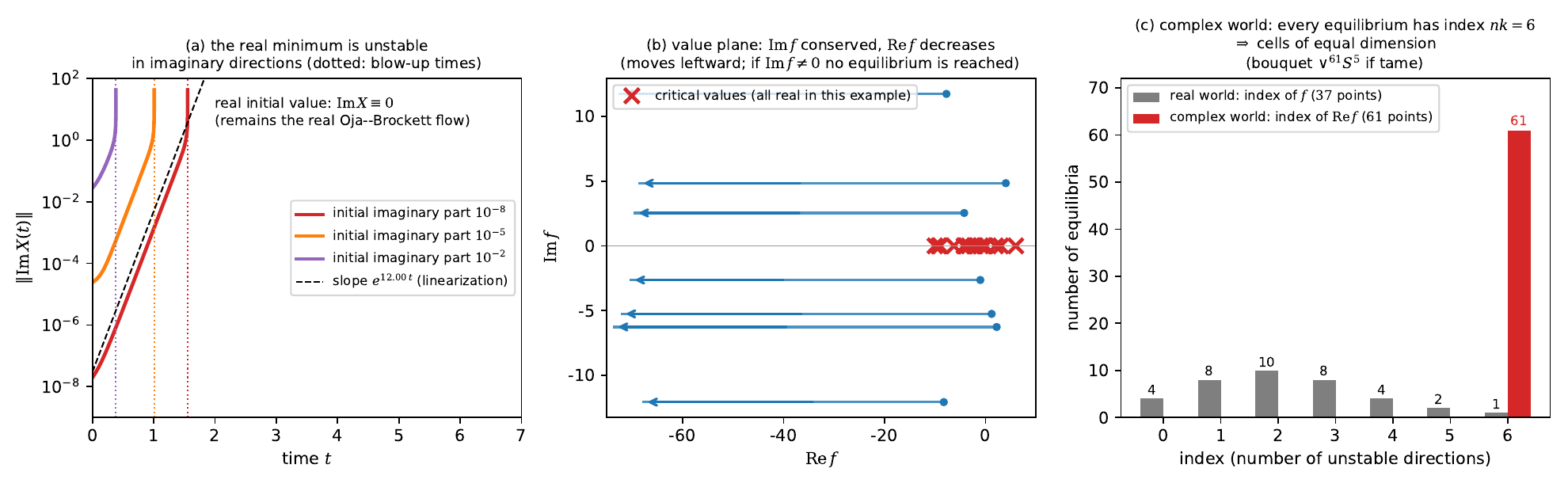}
\caption{The complexified flow \eqref{eq:cflow} for $3\times2$ matrices ($A=\diag(3,2,1)$, $D=\diag(2,1)$).
(a) $\|\mathrm{Im}X(t)\|$ (logarithmic scale) after adding imaginary parts $\varepsilon=10^{-8},10^{-5},10^{-2}$ to the real minimizer; the dashed line is the slope $e^{12t}$ predicted by linearization.
(b) Trajectories of $f(X(t))$ in the value plane ($\bullet$ marks the starting points) and the critical values ($\times$).
(c) Distribution of indices of equilibria: in the real world (index of $f$) and in the complex world (index of $\mathrm{Re}f$).}
\label{fig:cflow}
\end{figure}

\paragraph{An example with $3\times2$ matrices: what Figure~\ref{fig:cflow} conveys.}
Let $A=\diag(3,2,1)$, $D=\diag(2,1)$, $X\in\C^{3\times2}$. The three panels each illustrate one of the following statements at a glance.
\begin{enumerate}
\item[(a)] \textbf{A stable point of the real world is a saddle in the complex world.}
      Adding an imaginary part of size $\varepsilon$ to the real minimizer $X_*$ ($f=-10$) and solving \eqref{eq:cflow}, the imaginary part $\|\mathrm{Im}X(t)\|$ grows exponentially at the rate $e^{12t}$ (straight lines) and diverges to infinity in finite time (dotted).
      Here $12$ is the largest positive eigenvalue of the linearization at $X_*$, whose eigenvalues $\pm12,\pm8,\pm4,\pm4,\pm1,\pm1$ come in \textbf{six pairs of opposite sign}.
      If the imaginary part is exactly $0$, the solution stays in the real subspace and converges to $X_*$ as the original Oja--Brockett flow (Proposition~\ref{prop:cflow}(1)).
\item[(b)] \textbf{In the value plane, solutions move horizontally to the left.} Plotting $f(X(t))$ along solutions from random complex initial values, $\mathrm{Im}f$ stays constant and only $\mathrm{Re}f$ decreases (Proposition~\ref{prop:cflow}(2)).
      Hence only solutions starting on the horizontal line $\mathrm{Im}f=\mathrm{Im}f(p)$ can reach a given equilibrium $p$; their set is the stable manifold of $p$, the thimble $J_p$ (Definition~\ref{def:thimble}).
\item[(c)] \textbf{In the complex world all equilibria have the same index.} In the real world the indices of the $37$ real critical points range from $0$ to $6$ (grey),
      whereas in the complex world all $61$ critical points, including the non-real ones, have index $nk=6$ for $\mathrm{Re}f$ (red).
      This is fact (B) of Section~\ref{sec:why}, the reason why all cells of the bouquet have the same dimension.
\end{enumerate}

\section{Reduction and the critical point equations}\label{sec:reduction}

With $Y=A^{1/2}XD^{1/2}$ we have $AXDX^{\top}=A^{1/2}(YY^{\top})A^{-1/2}$ and $\tr(A^2XD^2X^{\top})=\tr(Y^{\top}AYD)$, so
\begin{equation}
  \boxed{\ f=\tfrac14\tr(G^2)-\tfrac12\tr(Y^{\top}AYD),\qquad G:=Y^{\top}Y\ } \label{eq:fY}
\end{equation}
and the gradient is $\nabla f=YG-AYD$. With $A=\diag(\lambda)$ and $r_i$ the $i$-th row of $Y$, we have $G=\sum_ir_i^{\top}r_i$, and the critical point equations are
\begin{equation}
  r_i\,(G-\lambda_iD)=0\qquad(i=1,\dots,n). \label{eq:rows}
\end{equation}
\textbf{Each row is either $0$ or an eigenvector of the matrix pencil $G-\lambda D$ for the eigenvalue $\lambda_i$.}
For $k=1$, $G$ is a scalar and the equations $r_i(G-\lambda_i\mu)=0$ separate completely.

\begin{lem}\label{lem:fcrit}
At a critical point, $f=-\frac14\tr(G^2)$.
\end{lem}
\begin{proof}
From $Y^{\top}(YG-AYD)=0$ we get $G^2=Y^{\top}AYD$; substitute $\tr(Y^{\top}AYD)=\tr(G^2)$ into \eqref{eq:fY}.
\end{proof}

\section{Complete classification of complex critical points}\label{sec:classification}

\subsection{Structure of the pencil and supports}

With $z_i=r_iD^{1/2}$ and $M=D^{-1/2}GD^{-1/2}$, equation \eqref{eq:rows} becomes $z_i(M-\lambda_iI)=0$, and
$M=D^{-1}ZD^{-1}$ with $Z=\sum_iz_i^{\top}z_i$. Let $S_{\mathrm{row}}=\{i:r_i\ne0\}$ and $r=|S_{\mathrm{row}}|$.

\begin{lem}\label{lem:eig}
\begin{enumerate}
\item $r\le k$; the $\lambda_i$ ($i\in S_{\mathrm{row}}$) are simple eigenvalues of $M$, and its only other eigenvalue is $0$; $M$ has rank $r$.
\item The $z_i$ ($i\in S_{\mathrm{row}}$) are non-isotropic ($z_iz_i^{\top}\ne0$) and mutually orthogonal.
\item $M=Q_r\Lambda_SQ_r^{\top}$ with $Q_r^{\top}Q_r=I_r$, whose columns are $\hat z_i^{\top}=z_i^{\top}/\sqrt{z_iz_i^{\top}}$.
\end{enumerate}
\end{lem}
\begin{proof}
$\rank M\le\rank Z\le r$. On the other hand, the $\lambda_i$ are distinct non-zero eigenvalues, so the sum of their algebraic multiplicities is at most $\rank M$.
Hence each $\lambda_i$ is simple, there are no other non-zero eigenvalues, and $M=0$ on the generalized eigenspace for $0$.
Generalized eigenspaces of a complex symmetric matrix for distinct eigenvalues are orthogonal with respect to the bilinear form $uv^{\top}$, and the form is non-degenerate on each of them;
hence the generators of the one-dimensional eigenspaces are non-isotropic.
\end{proof}

\begin{prop}[Determination of the support]\label{prop:support}
$V=\mathrm{span}\{z_i\}$ is $D$-invariant. Hence it is a coordinate subspace for some set $T$ of columns ($|T|=r$), and the critical point $Y$ vanishes outside the block $S_{\mathrm{row}}\times T$.
\end{prop}
\begin{proof}
With $\nu_i=z_iz_i^{\top}$ and $N=\diag(\nu_i)$ we have $Z=Q_rNQ_r^{\top}$, and $M=D^{-1}ZD^{-1}$ gives
$DQ_r\Lambda_SQ_r^{\top}D=Q_rNQ_r^{\top}$. The image of the left-hand side is $D(V)$ and that of the right-hand side is $V$.
Since $D$ has distinct eigenvalues, its invariant subspaces are coordinate subspaces.
\end{proof}

\subsection{The core problem: symmetric matrices with diagonal \texorpdfstring{$\cS^2$}{S\^{}2}}

Consider the ``core problem'' $r=k$ (all rows non-zero). With $Q=Q_r\in O(r,\C)$ we have
\begin{equation}
  B\Lambda B=N\ (\text{diagonal}),\qquad B:=Q^{\top}DQ , \label{eq:BLB}
\end{equation}
where $B$ is a complex symmetric matrix with the same eigenvalues as $D$. Conversely, each such $B$ yields $2^r$ critical points (signs).
With $\cS:=\Lambda^{1/2}B\Lambda^{1/2}$, \eqref{eq:BLB} becomes
\begin{equation}
  \boxed{\ \cS^2=\diag(d_1,\dots,d_r),\qquad \spec(\Lambda^{-1}\cS)=\{\mu_1,\dots,\mu_r\}\ } \label{eq:core}
\end{equation}
and the critical value is $f=-\frac14\sum d_i$.

\begin{rem}[Why non-real critical points are invisible in the real world]
If $\cS$ is real symmetric positive definite, it is the unique \emph{positive definite} square root of $\diag(d)$ and hence diagonal; these are the real critical points of YHS.
In the complex world square roots of matrices are not unique: when $d$ has repeated values, non-diagonal square roots appear. \textbf{Non-real critical points arise from non-diagonal square roots.}
\end{rem}

\subsection{Block decomposition and complex reflections}

Since $\cS$ commutes with $\cS^2$, it is block diagonal with respect to groups of indices with equal values of $d$.
On a block of size $m$ we have $\cS_P=sR$ with $s^2=d_P$ and $R$ a symmetric involution, $R^2=I$.
If the eigenvalue $-1$ of $R$ has multiplicity $p$, there are $p(m-p)+1$ unknowns and $m$ conditions (prescribed eigenvalues).
For solutions to exist for generic parameters we need $p\in\{1,m-1\}$, and replacing $s$ by $-s$ reduces to $p=1$. Hence we may take
\begin{equation}
  \cS_P=s\Bigl(I-\frac{2vv^{\top}}{v^{\top}v}\Bigr)\qquad(\text{a scaled complex Householder reflection}). \label{eq:householder}
\end{equation}

\begin{prop}[Solutions on a reflection block]\label{prop:block}
If $\Lambda_P=\diag(\lambda_1,\dots,\lambda_m)$ and the targets $\mu_1,\dots,\mu_m$ are generic, then \eqref{eq:householder} satisfies the conditions if and only if
\begin{equation}
  s^m=-\prod_i\lambda_i\prod_j\mu_j,\qquad
  \frac{v_i^2}{v^{\top}v}=\frac{\lambda_i\prod_j(u_i-\mu_j)}{2s\prod_{l\ne i}(u_i-u_l)},\quad u_i=\frac s{\lambda_i}. \label{eq:block}
\end{equation}
The number $h_m$ of such $\cS_P$ is $h_1=1$, $h_2=2$ and $h_m=m\,2^{m-1}$ for $m\ge3$.
\end{prop}
\begin{proof}
By the matrix determinant lemma, $\det(x-\Lambda_P^{-1}\cS_P)=\prod(x-u_i)+2s\sum_i\frac{w_i}{\lambda_i}\prod_{l\ne i}(x-u_l)$ with $w_i=v_i^2/v^{\top}v$.
For fixed $s$, Lagrange interpolation determines uniquely the $w$ making this equal to $\prod(x-\mu_j)$, which gives the second equation.
By the residue theorem the normalization $\sum w_i=1$ is equivalent to $\frac12(1-\prod\mu_j/\prod u_l)=1$, i.e.\ $s^m=-\prod\lambda\prod\mu$.
There are $m$ choices of $s$ and $2^{m-1}$ choices of $R$ from the signs of $v$; only for $m=2$ do $(s,v)$ and $(-s,v^\perp)$ give the same $\cS_P$.
\end{proof}

\subsection{Classification theorem, counts and critical values}

\begin{thm}[Classification of complex critical points]\label{thm:classification}
For generic $\lambda,\mu$, the complex critical points of $f$ are in one-to-one correspondence with the following data:
\begin{enumerate}
\item a set of rows $S\subset\{1,\dots,n\}$ and a set of columns $T\subset\{1,\dots,k\}$ with $|S|=|T|=r$;
\item a set partition $\pi$ of $S$ (blocks), together with an assignment of the $\mu$'s of $T$ to the blocks;
\item a solution of Proposition~\ref{prop:block} on each block;
\item one of $2^r$ choices of signs.
\end{enumerate}
All critical points are non-degenerate. The real critical points are exactly those for which all blocks have size $1$ (YHS).
\end{thm}

\begin{thm}[Counts and critical values]\label{thm:count}
\begin{equation}
  \mu(n,k)=\sum_{r=0}^{\min(n,k)}\binom nr\binom kr2^rb_r,\qquad
  b_r=\sum_\pi\frac{r!}{\prod_{P\in\pi}|P|!}\prod_{P\in\pi}h_{|P|} \label{eq:mu}
\end{equation}
($b_0,\dots,b_5=1,1,4,36,464,8800$; the real part is $r!$).
With the contribution $s_P^m=-\prod_{i\in P}\lambda_i\prod_{j\in T_P}\mu_j$ of a block $P$ of size $m$, the critical value is
\begin{equation}
  f=-\frac14\sum_Pm_P\,s_P^2 . \label{eq:value}
\end{equation}
For $m=1$ this is $-\frac14\lambda_i^2\mu_j^2$ (YHS), and for $m=2$ it is $+\frac12\lambda_i\lambda_{i'}\mu_j\mu_{j'}$.
\end{thm}

\begin{rem}[Rigour]
The reductions (Lemma~\ref{lem:eig}, Proposition~\ref{prop:support}) and the solution on reflection blocks (Proposition~\ref{prop:block}) are rigorous.
Only the non-existence, for generic parameters, of solutions of types $p\notin\{1,m-1\}$ rests on a dimension count; a rigorous proof remains open (Conjecture~\ref{conj:classification}).
Nevertheless, \eqref{eq:mu} agrees with the dimension of the Jacobian ring computed by Singular in all cases below, and for $(2,2),(3,2),(3,3)$ the sets of critical values also agree.
\end{rem}

\begin{table}[h]
\centering
\begin{tabular}{@{}cccc@{}}
\toprule
$(n,k)$ & real critical points $N_c$ & all critical points $\mu(n,k)$ & Singular\\
\midrule
$(2,1)$ & $5$ & $5$ & $5$\\
$(3,1)$ & $7$ & $7$ & $7$\\
$(2,2)$ & $17$ & $25$ & $25$\\
$(3,2)$, $(2,3)$ & $37$ & $61$ & $61$\\
$(4,2)$ & $65$ & $113$ & $113$\\
$(3,3)$ & $139$ & $451$ & $451$\\
$(4,3)$ & $361$ & $1465$ & $1465$\\
$(4,4)$ & $1473$ & $12641$ & ---\\
\bottomrule
\end{tabular}
\caption{Numbers of real critical points and of all complex critical points.}
\label{tab:mu}
\end{table}

\begin{rem}[Two points that are easily overlooked]
\begin{enumerate}
\item \textbf{Complex critical points are not necessarily exhausted by the real ones.} For $k=1$ they are ($N_c=\mu$), but not for $k\ge2$:
      as Table~\ref{tab:mu} shows, there are already $8$ non-real critical points for $(2,2)$, and they persist for generic coefficients.
\item \textbf{The number of spheres in the bouquet is $\mu$, not $N_c$.} Broughton's theorem (Theorem~\ref{thm:broughton}) counts the sum of the Milnor numbers of all complex critical points.
      Looking only at the real gradient flow one tends to expect $N_c$ spheres, but non-real critical points also contribute one sphere each.
\end{enumerate}
\end{rem}

\begin{ex}
\begin{itemize}
\item The $2\times2$ block for $(2,2)$: $s^2=-\lambda_1\lambda_2\mu_1\mu_2<0$. There are $8$ non-real critical points with critical value $\frac12\lambda_1\lambda_2\mu_1\mu_2>0$.
\item The $3\times3$ block for $(3,3)$ ($\lambda=(3,2,1.2)$, $\mu=(2,1,0.5)$): $s^3=-7.2$, with critical values $1.398\mp2.422\sqrt{-1}$ and $-2.797$.
      We reconstructed these numerically and confirmed non-degeneracy with $\|\nabla f\|<10^{-8}$. The last one is an example of \textbf{a non-real critical point with a real critical value}.
\end{itemize}
\end{ex}

\subsection{An elementary criterion for \texorpdfstring{$k=2$}{k=2}: non-real critical points are isotropic}\label{sec:isotropic}

For $k=2$ the content of the classification theorem can be stated in more elementary terms. Looking at where the proof of the real classification fails to extend to complex numbers reveals the nature of the non-real critical points.

\begin{prop}\label{prop:isotropic}\proved\
Let $\mu_1\ne\mu_2$ and consider a complex critical point $Y=(y_1\ y_2)$ for $k=2$. Write $G=Y^{\top}Y=\begin{pmatrix}u&c\\ c&v\end{pmatrix}$ (bilinear form, no complex conjugation).
\begin{enumerate}
\item $G^2$ is diagonal; hence $c\,(u+v)=0$.
\item If $c=0$, each column is $\pm\sqrt{\lambda_i\mu_j}$ times an eigenvector of $A$, or $0$, and the critical point is real (a point of Proposition~\ref{prop:crit}).
\item If $c\ne0$, then $\tr G=\sum_{i,j}y_{ij}^2=0$; that is, $Y$ is isotropic and necessarily non-real.
\end{enumerate}
Hence the non-real critical points are exactly the isotropic critical points whose two columns are not orthogonal with respect to the bilinear form. Their number is $\mu(n,2)-N_c(n,2)$ ($8$ for $(2,2)$, $24$ for $(3,2)$).
\end{prop}
\begin{proof}
Multiplying the critical equation $YG=AYD$ on the left by $Y^{\top}$ gives $G^2=CD$ with $C=Y^{\top}AY$.
Since $C$ and $G^2$ are symmetric, $CD=(CD)^{\top}=DC$, and $\mu_1\ne\mu_2$ forces $C$ to be diagonal. Hence $G^2=CD$ is diagonal; its off-diagonal entry is $c(u+v)$.
If $c=0$, the column equations become $\mu_jAy_j=G_{jj}y_j$, so $y_j$ is an eigenvector of $A$ or $0$; writing $y_j=\alpha e_i$ gives $\alpha^2=\lambda_i\mu_j$.
If $c\ne0$, then $u+v=0$. For real $Y$, $u+v=\|Y\|_F^2>0$, so this cannot happen unless $Y=0$.
\end{proof}

\begin{rem}
The naive proof of the real classification proceeds ``since $u+v=\|Y\|_F^2>0$, we have $c=0$''. Over the complex numbers only this one step fails, and that is exactly where the non-real critical points enter.
Numerically, all non-real critical points found by Newton's method for $(3,2)$ ($\lambda=(3,2,1)$, $\mu=(2,1)$) satisfy $|\tr G|<10^{-14}$ and $c\ne0$.
For general $k$, the condition ``$G^2$ is diagonal'' corresponds to the core problem \eqref{eq:core} ($\cS^2$ diagonal), and isotropy appears as a property of complex reflection blocks.
That the non-real critical points are isotropic and yet remain at finite distance is the counterpart of Proposition~\ref{prop:iso}, which excludes escape in isotropic directions.
\end{rem}

Pushing Proposition~\ref{prop:isotropic} one step further determines the complex critical points for $k=2$ completely, for all $n$.

\begin{thm}[Complete classification for $k=2$ and $\mu(n,2)$]\label{thm:k2class}\proved\
Let $\lambda_1,\dots,\lambda_n$ be distinct and non-zero, $\mu_1\ne\mu_2$ non-zero, and $(\lambda_p\mu_1+\lambda_q\mu_2)(\lambda_p\mu_2+\lambda_q\mu_1)\ne0$ (generic values). The complex critical points for $k=2$ are exactly:
\begin{enumerate}
\item the real critical points (Proposition~\ref{prop:crit}), $4n^2+1$ in number;
\item for each pair of rows $\{p,q\}$ ($p<q$), $8$ non-real critical points, vanishing outside rows $p,q$, with
      \[
        G=\begin{pmatrix}u&c\\ c&-u\end{pmatrix},\qquad u=-\frac{\mu_1\mu_2(\lambda_p+\lambda_q)}{\mu_1-\mu_2},\qquad u^2+c^2=-\lambda_p\lambda_q\mu_1\mu_2 ,
      \]
      and critical value $f=-\frac14\tr G^2=\frac12\lambda_p\lambda_q\mu_1\mu_2$.
\end{enumerate}
All are non-degenerate, and therefore
\[
  \mu(n,2)=4n^2+1+8\binom n2=8n^2-4n+1 .
\]
\end{thm}
\begin{proof}
By Proposition~\ref{prop:isotropic}, if $c=G_{12}=0$ the critical point is real, and the number of these is $N_c(n,2)=1+4n+4n(n-1)=4n^2+1$ by Proposition~\ref{prop:crit}.
Let $c\ne0$. Then $G=\begin{pmatrix}u&c\\ c&-u\end{pmatrix}$, so $G^2=\rho I$ with $\rho=u^2+c^2$.
Writing the critical equation $YG=AYD$ row by row as $r_i(G-\lambda_iD)=0$, every row with $r_i\ne0$ satisfies
\[
  \det(G-\lambda_iD)=\mu_1\mu_2\lambda_i^2+u(\mu_1-\mu_2)\lambda_i-\rho=0 .
\]
This is a quadratic equation in $\lambda_i$, so since the $\lambda_i$ are distinct there are at most two non-zero rows.
If $\rho=0$ then $G^2=0$, and $C=Y^{\top}AY$ in the proof of Proposition~\ref{prop:isotropic} satisfies $CD=G^2=0$, hence $C=0$. The roots of the quadratic are $0$ and $-u(\mu_1-\mu_2)/(\mu_1\mu_2)$, so there is only one non-zero row $r_p$, and $C=\lambda_pr_p^{\top}r_p=\lambda_pG=0$ gives $G=0$, contradicting $c\ne0$.
Hence $\rho\ne0$; a single non-zero row would give $\det G=-\rho=0$, a contradiction, so there are exactly two rows $p\ne q$.
Since $\lambda_p,\lambda_q$ are the two roots of the quadratic, $u$ and $\rho$ are determined by Vieta's formulas as stated.
This support $\{p,q\}\times\{1,2\}$ is a block of size $2$ in the classification Theorem~\ref{thm:classification}. For $k=2$ the support has size at most $2$, so the dimension count mentioned in the remark on rigour (blocks of size $\ge3$) is not needed,
and Proposition~\ref{prop:block} gives $h_2=2$ solutions (the sign of $c$) times $2^2$ row signs, i.e.\ $8$ points.
The critical value follows from Lemma~\ref{lem:fcrit}: $f=-\frac14\tr G^2=-\frac12\rho$.
Non-degeneracy: for real critical points by Theorem~\ref{thm:linearization}; for non-real ones the determinant is non-zero under the hypotheses by Lemma~\ref{lem:outside} and \eqref{eq:detHnonreal}.
Since all critical points are non-degenerate, the total Milnor number $\mu(n,2)$ equals the number of critical points.
\end{proof}
\noindent
This proves the formula $(2n+1)^2+8\binom n2-4n=8n^2-4n+1$ of Conjecture~\ref{conj:mun2}.
The values $25,61,113$ for $n=2,3,4$ agree with the dimensions of the Jacobian ring computed by Singular (Table~\ref{tab:mu}).

\section{A dictionary for real parts}\label{sec:dictionary}

By Proposition~\ref{prop:realpart}, the real points of the vanishing sphere of a real critical point of index $i$ form an $S^{i-1}$, and the vanishing sphere of a non-real critical point contains no real points.
We verified this for $(n,k)=(2,1)$, $A=\diag(2,1)$, $\varepsilon=10^{-3}$:
the vanishing circle was constructed from the Morse lemma, projected exactly onto the fibre $\{f=c\}$ by complex Newton iteration, and the points with vanishing imaginary part were counted ($2000$ points on the circle).
\begin{center}
\begin{tabular}{@{}lccc@{}}
\toprule
Critical point & Index & Real part of the circle & Prediction\\
\midrule
$0$ (maximum) & $2$ & entire circle & $S^1$\\
$\pm v_2$ (saddles) & $1$ & two isolated points & $S^0$\\
$\pm v_1$ (minima) & $0$ & none ($|\mathrm{Im}|\ge1.5\times10^{-2}$) & $\emptyset$\\
\bottomrule
\end{tabular}
\end{center}
Hence only real critical points contribute to the topology of the real fibre $\{f=c\}\cap\R^{nk}$,
and at most $N_c$ spheres of the bouquet $\bigvee^{\mu}S^{nk-1}$ cast a shadow on the real world.

\section{Tameness}\label{sec:tame}

\subsection{\texorpdfstring{$k=1$}{k=1}: tame for every \texorpdfstring{$n$}{n}}

For $k=1$ we have $f=\frac14q^2-\frac12p$ with $q=\sum a_ix_i^2$ and $p=\sum a_i^2x_i^2$, and the gradient separates into components $\partial_if=a_i(q-a_i)x_i$.

\begin{thm}\label{thm:k1}
If the $a_i$ are non-zero and distinct, then $f$ for $k=1$ is tame. Consequently the generic fibre is $\bigvee^{2n+1}S^{n-1}$,
and $f^{-1}(0)\simeq\bigvee^{2n}S^{n-1}$, $f^{-1}(-a_i^2/4)\simeq\bigvee^{2n-1}S^{n-1}$.
\end{thm}
\begin{proof}
Suppose $\|x^{(m)}\|\to\infty$ and $\nabla f(x^{(m)})\to0$. Passing to a subsequence we may assume $|x_i|\ge\|x\|/\sqrt n\to\infty$ for some $i$.
\begin{enumerate}
\item $|q-a_i|=|\partial_if|/(a_i|x_i|)\to0$.
\item For $j\ne i$, $|q-a_j|\to|a_i-a_j|>0$, hence $|x_j|\to0$.
\item Then $a_ix_i^2=q-\sum_{j\ne i}a_jx_j^2\to a_i$, so $|x_i|\to1$, contradicting $|x_i|\to\infty$.
\end{enumerate}
The critical points are the $2n+1$ points $0,\pm e_i$ (for each $i$, either $x_i=0$ or $q=a_i$), and they are non-degenerate. The rest follows from Broughton's Theorem~\ref{thm:broughton}.
\end{proof}
To move in an isotropic direction, two or more coordinates would have to become large simultaneously, which is prevented by the smallness of the gradient together with the distinctness of the eigenvalues.

\subsection{Arbitrary \texorpdfstring{$k$}{k}: no escape in isotropic directions}

\begin{prop}\label{prop:iso}
For every $(n,k)$ and distinct $\lambda_i\ne0$, there is no sequence with $\|Y_m\|\to\infty$, $\nabla f(Y_m)\to0$ and $G_m=Y_m^{\top}Y_m$ bounded.
\end{prop}
\begin{proof}
Passing to a subsequence, let $G_m\to G_0$ and $r_i^{(m)}/\|Y_m\|\to w_i$. Dividing the approximate equations \eqref{eq:rows} by $\|Y_m\|$ gives $w_i(G_0-\lambda_iD)=0$,
and $G_m/\|Y_m\|^2\to\sum w_i^{\top}w_i=0$.
Let $S$ be the set of $i$ with $w_i\ne0$. The $w_i$ ($i\in S$) are eigenvectors of the pencil for distinct eigenvalues and hence linearly independent.
The matrix $W_S$ with these rows has full row rank and satisfies $W_S^{\top}W_S=0$; with a right inverse $R$ we get $I=R^{\top}W_S^{\top}W_SR=0$, a contradiction.
\end{proof}
Hence, if tameness fails, $G\to\infty$ must accompany $Y\to\infty$.

\subsection{\texorpdfstring{$(2,2)$}{(2,2)}: an exact test}

We use Lemma~\ref{lem:criterion}. Treating $W$ as a parameter (coefficient field $\mathbb{Q}(w)$), we computed $\#(\nabla f)^{-1}(W)$ with Singular.
\begin{center}
\begin{tabular}{@{}cccc@{}}
\toprule
$(n,k)$ & $\mu$ ($W=0$) & number $d$ for generic $W$ & Verdict\\
\midrule
$(2,1)$ & $5$ & $5$ (parameter $W$) & tame\\
$(3,1)$ & $7$ & $7$ (parameter $W$) & tame\\
$(2,2)$ & $25$ & $25$ (parameter $W$) & \textbf{tame}\\
$(3,2)$ & $61$ & $61$ (two random rational $W$) & strong evidence\\
\bottomrule
\end{tabular}
\end{center}
\begin{cor}\label{cor:22}
For $(n,k)=(2,2)$ ($A=\diag(3,1)$, $D=\diag(2,1)$) the generic fibre is $\bigvee^{25}S^3$;
$17$ of the vanishing spheres come from real critical points and $8$ from non-real ones.
\end{cor}
(Supplement: the minimum of $\|\nabla f\|$ on the complex sphere $\|X\|=R$ also grows: $24,241,3165$ for $(3,1)$ and $2.3,79,5400$ for $(2,2)$, at $R=10,100,1000$.)

\section{The bouquets explicitly}\label{sec:bouquet}

\subsection{An independent check via Euler characteristics (\texorpdfstring{$k=1$}{k=1})}

Since $f$ is a function of the $x_i^2$ only, writing $\sigma(x)=(x_1^2,\dots,x_n^2)=y$ we have $f=g\circ\sigma$ with
$g(y)=\frac14L(y)^2-\frac12M(y)$, $L=\sum a_iy_i$, $M=\sum a_i^2y_i$.
The function $g$ is extremely simple---a quadratic minus a linear function---and $G_c=g^{-1}(c)\cong\C^{n-1}$ is a graph.
\textbf{All the complexity comes from the branching of the squaring map.} Since $\sigma$ is a $2^m$-to-$1$ covering over the points with exactly $m$ non-zero coordinates,
\[
  \chi(f^{-1}(c))=\sum_{S}2^{|S|}\chi(G_c\cap T_S),\qquad T_S=\{y_i\ne0\ (i\in S),\ y_j=0\ (j\notin S)\}.
\]
Inclusion--exclusion shows $\chi(G_c\cap T_S)=(-1)^{m+1}(m+1)$ for $|S|=m\ge1$, and hence
\begin{equation}
  \chi(f^{-1}(c))=\sum_{m=1}^n\binom nm2^m(-1)^{m+1}(m+1)=1+(-1)^{n-1}(2n+1),
\end{equation}
which agrees with the Euler characteristic of $\bigvee^{2n+1}S^{n-1}$ ($4,-4,8$ for $n=1,2,3$).
For $n=2$ it also agrees with an independent computation via the Riemann--Hurwitz formula.

\subsection{\texorpdfstring{$n=3$}{n=3}: three curves in a plane}

\begin{figure}[h]
\centering
\includegraphics[width=\textwidth]{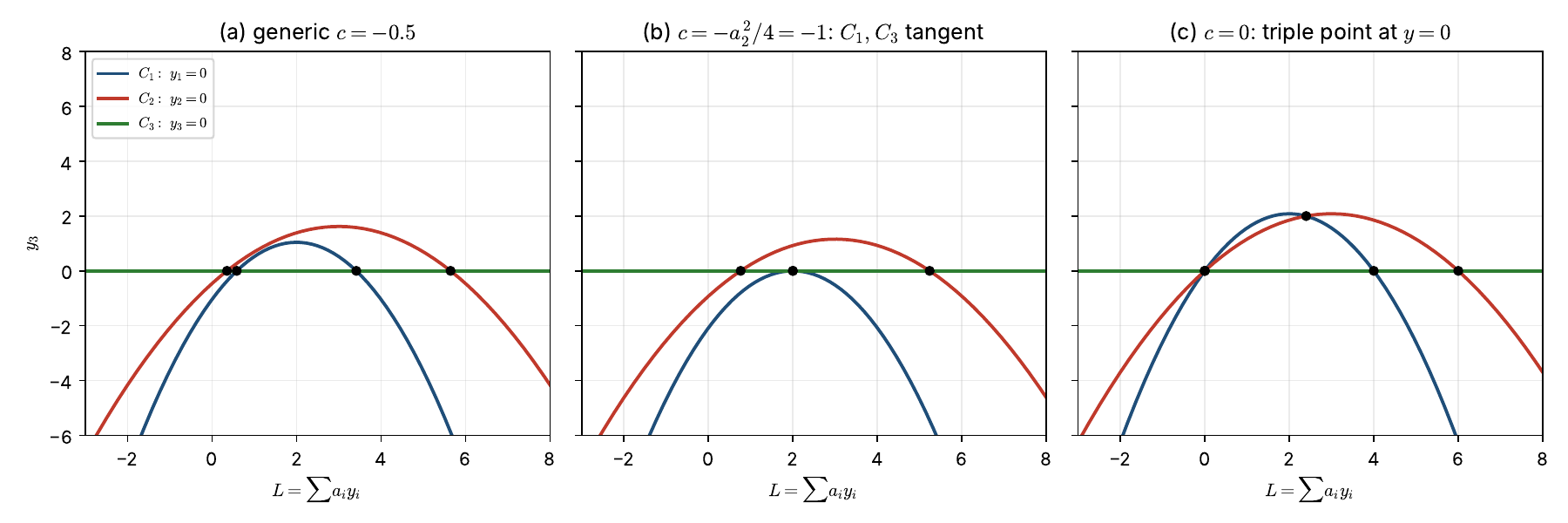}
\caption{Real parts of the branch curves for $n=3$, $a=(3,2,1.2)$ (the $(L,y_3)$-plane). (a) Generic $c$. (b) At $c=-a_2^2/4$, $C_1$ and $C_3$ are tangent ($\pm v_2$). (c) The triple point at $c=0$ (the origin).}
\label{fig:arr}
\end{figure}

For $n=3$, taking $(L,y_3)$ as coordinates on $G_c\cong\C^2$, the branch curves $C_i=G_c\cap\{y_i=0\}$ are
\[
  C_1:\ y_3=\frac{\frac12L^2-a_2L-2c}{a_3(a_3-a_2)},\qquad C_2:\ y_3=\frac{\frac12L^2-a_1L-2c}{a_3(a_3-a_1)},\qquad C_3:\ y_3=0
\]
(two parabolas and a line). For generic $c$ any two of them meet transversally in two points, and there are no triple points. The stratum-wise computation gives
\[
  8\cdot\underbrace{4}_{\C^2\setminus\cup C_i}+4\cdot\underbrace{(-9)}_{C_i\setminus\text{intersections}}+2\cdot\underbrace{6}_{\text{intersections}}=8=1+7 .
\]
All seven vanishing spheres are visible as changes of this configuration (Figure~\ref{fig:arr}).
\begin{itemize}
\item \textbf{The vanishing spheres of the eigenvectors $\pm v_k$ $=$ tangency of two curves}: $C_i\cap C_j$ ($\{i,j,k\}=\{1,2,3\}$) consists of points on the $y_k$-axis,
      and as $c\to-a_k^2/4$ the two points merge at $y_k=1$; their preimages are $\pm v_k$. The computed tangency values agree exactly with $-a_k^2/4$, where $\chi=6=8-2$.
\item \textbf{The vanishing sphere of the origin $=$ a triple point}: as $c\to0$ the three curves meet at one point $y=0$, where $\chi=7=8-1$.
\end{itemize}
Thus the $n$-dimensional vanishing spheres are assembled, through the covering of the squaring map, from the simplest one-dimensional vanishing cycle $S^0$ (the collision of two points).

\subsection{Summary}

\begin{center}
\begin{tabular}{@{}p{0.36\textwidth}p{0.12\textwidth}p{0.42\textwidth}@{}}
\toprule
$(n,k)$ & Generic fibre & Status\\
\midrule
$k=1$, all $n$ & $\bigvee^{2n+1}S^{n-1}$ & \proved\\
$(2,2)$ & $\bigvee^{25}S^3$ ($17$ real $+$ $8$ non-real) & \computed\ (exact)\\
$(3,2)$ & $\bigvee^{61}S^5$ & \evidence\\
general & $\bigvee^{\mu(n,k)}S^{nk-1}$ & \conjectured\ (Conjecture~\ref{conj:bouquet})\\
\bottomrule
\end{tabular}
\end{center}
\begin{quote}
\textbf{The real world}: the indices of the critical points vary, and gluing gives a single sphere $S^{nk-1}$.\\
\textbf{The complex world}: every complex critical point (including the non-real ones for $k\ge2$) contributes one vanishing sphere of the same dimension, forming a bouquet of $\mu(n,k)$ spheres.\\
The two are linked by Proposition~\ref{prop:realpart}: of the vanishing sphere of a real critical point of index $i$, only $S^{i-1}$ is visible in the real world.
\end{quote}

\part{Parameters: eigenvalue collisions and monodromy}

\section{Failure of the Morse property and the discriminant}\label{sec:disc}

\subsection{For positive real parameters: only at collisions}

The coefficients in the index formula (Proposition~\ref{prop:index}),
$\lambda_b(\lambda_{a(j)}-\lambda_b)$, $\mu_j\lambda_b^2(\mu_l-\mu_j)$ and $(\lambda_p-\lambda_q)(\mu_j-\mu_l)$, all contain a difference of eigenvalues or of weights.
Hence real critical points degenerate only when eigenvalues or weights collide.
This is a statement about \textbf{positive real parameters}: when the coefficients are made complex, new components of the discriminant appear on which critical points (in particular non-real ones) degenerate without any collision (Section~\ref{sec:newcomp}).
For example, at $\lambda_1=\lambda_2$ the four points $\pm v_1,\pm v_2$ merge into the circle $\{\|x\|=1\}\cap\mathrm{span}(v_1,v_2)$, a non-isolated critical set
(over $\C$, the conic $\{u^2+w^2=1\}\cong\C^*$).

The case of colliding weights ($D=\mu I_k$) can also be described explicitly. In the $Y$-coordinates $f$ becomes invariant under the right action of $O(k)$, and the critical points merge into the following orbits.
For each set of rows $P\subset\{1,\dots,n\}$ with $|P|=r\le k$,
\[
  \mathcal C_P=\bigl\{\,U_P\,\diag(\sqrt{\mu\lambda_i})_{i\in P}\,\Theta^{\top}\ :\ \Theta\in V_r(\R^k)\,\bigr\}\ \cong\ V_r(\R^k)\quad(\text{a Stiefel manifold})
\]
is a critical manifold, where $U_P$ is the $n\times r$ matrix with columns $e_i$ ($i\in P$). The number of orbits is $\sum_{r\le k}\binom nr$.
For instance, for $(3,2)$ there are one point $0$, three rank-$1$ circles $V_1(\R^2)=S^1$, and three rank-$2$ families $V_2(\R^2)=O(2)$ (pairs of circles).
The $12$ rank-$1$ points of the simple case are absorbed four to a circle, and the $24$ rank-$2$ points eight to each $O(2)$.
Note that not only the rank-$2$ families but also the rank-$1$ circles become critical manifolds.

\paragraph{The Morse--Bott property.}
When critical points are not isolated but form a manifold $\mathcal C$, the Hessian necessarily vanishes in the directions tangent to $\mathcal C$ (since $f$ is constant along $\mathcal C$).
\begin{defn}
A critical set $\mathcal C$ which is a manifold is \textbf{Morse--Bott} if at every point $p\in\mathcal C$ the kernel of the Hessian coincides with the tangent space of $\mathcal C$: $\ker\Hess f(p)=T_p\mathcal C$.
\end{defn}
\noindent
If $\mathcal C$ is Morse--Bott, the Hessian is non-degenerate in the directions normal to $\mathcal C$, and $f$ behaves like a non-degenerate quadratic form on each fibre of a bundle over $\mathcal C$.
Hence Morse theory and Laplace's method for isolated critical points can be used after a correction by the dimension of $\mathcal C$ (Remark~\ref{rem:rlct}).
The following theorem establishes the Morse--Bott property for all cases of coinciding weights, including partial coincidences.

\begin{thm}[Morse--Bott property at weight collisions]\label{thm:morsebott}\proved\
Let $\lambda_1,\dots,\lambda_n$ be positive and distinct, and let the weights $\mu_1,\dots,\mu_k>0$ fall into groups $g=1,\dots,m$ of equal values (with column sets $K_g$ of sizes $k_g$).
In the $Y$-coordinates $f$ is invariant under the right action of $H=O(k_1)\times\cdots\times O(k_m)$.
Let $\mathcal C=Y_*H$ be the $H$-orbit of a real critical point $Y_*=\sum_{j\in J}\sqrt{\lambda_{a(j)}\mu_j}\,E_{a(j),j}$ (Proposition~\ref{prop:crit}), and put $r_g=|J\cap K_g|$.
\begin{enumerate}
\item $\dim\mathcal C=\sum_g\bigl(r_g(k_g-r_g)+\binom{r_g}2\bigr)$ (in group $g$, the dimension of the Stiefel manifold $V_{r_g}(\R^{k_g})$).
\item $\ker\Hess f(Y_*)=T_{Y_*}\mathcal C$; that is, $\mathcal C$ is Morse--Bott.
\item The number of negative eigenvalues of the Hessian in the directions normal to $\mathcal C$ (the Morse--Bott index) is the number of negative entries among the eigenvalues listed in Theorem~\ref{thm:linearization}, after discarding those that vanish.
\end{enumerate}
\end{thm}

\begin{proof}
\textbf{(1)} An element $h=(h_1,\dots,h_m)$ of $H$ rotates columns within groups, and $Y_*h=Y_*$ exactly when, in each group $g$, $h_g$ fixes the $r_g$ columns in use.
Hence the stabilizer is $\prod_gO(k_g-r_g)$, and $\dim\mathcal C=\sum_g\bigl(\dim O(k_g)-\dim O(k_g-r_g)\bigr)=\sum_g\bigl(\binom{k_g}2-\binom{k_g-r_g}2\bigr)$,
with $\binom{k_g}2-\binom{k_g-r_g}2=r_g(k_g-r_g)+\binom{r_g}2$.

\textbf{(2)} In general $T_{Y_*}\mathcal C\subset\ker\Hess f(Y_*)$: along a curve $Y(\tau)$ in $\mathcal C$ we have $\nabla f(Y(\tau))=0$, and differentiating in $\tau$ gives $\Hess f(Y_*)\,\dot Y(0)=0$.
It therefore suffices to show $\dim\ker\Hess f(Y_*)=\dim\mathcal C$.
The eigenvalues of the Hessian are exhausted by the five types of blocks in Theorem~\ref{thm:linearization} (whose proof is a purely algebraic computation not using the distinctness of the $\mu_j$, so it remains valid with coinciding weights).
Since $\lambda$ is positive and distinct, only the following two types can give zero eigenvalues.
\begin{itemize}
\item Type (2) (zero column $j\notin J$, used row $a(l)$ with $l\in J$): the eigenvalue $\lambda_{a(l)}(\mu_l-\mu_j)$ vanishes if and only if $j$ and $l$ belong to the same group.
      There are $\sum_gr_g(k_g-r_g)$ of these.
\item Type (5) (a pair of non-zero columns $\{j,l\}\subset J$): the determinant of the $2\times2$ block is $(\lambda_p\mu_j+\lambda_q\mu_l)(\lambda_p-\lambda_q)(\mu_j-\mu_l)$, which vanishes if and only if $\mu_j=\mu_l$.
      The block is then $\mu\begin{pmatrix}\lambda_p&\sqrt{\lambda_p\lambda_q}\\ \sqrt{\lambda_p\lambda_q}&\lambda_q\end{pmatrix}$ ($\mu=\mu_j=\mu_l$) with trace $\mu(\lambda_p+\lambda_q)>0$, so it has exactly one zero eigenvalue.
      There are $\sum_g\binom{r_g}2$ of these.
\end{itemize}
The eigenvalues of the other types, $-\lambda_b\mu_j$, $2\lambda_{a(j)}\mu_j$ and $\mu_j(\lambda_{a(j)}-\lambda_b)$, never vanish.
Thus $\dim\ker\Hess f(Y_*)=\sum_g\bigl(r_g(k_g-r_g)+\binom{r_g}2\bigr)=\dim\mathcal C$, and together with (1) this gives $\ker=T\mathcal C$.

\textbf{(3)} By (2), the normal directions to $\mathcal C$ are spanned by eigenspaces of non-zero eigenvalues, and the signature of the Hessian there is determined by the signs of these eigenvalues.
For instance, if all $\mu$ coincide and $J=\{1,\dots,r\}$ with $a(j)=j$ (using the top $r$ eigenvalues), the only negative eigenvalues are the $(n-r)(k-r)$ of type (1) (none of type (4), since $\lambda_j>\lambda_b$), so the Morse--Bott index is $(n-r)(k-r)$ (as $f$ is minimized, index $0$ means stable).
\end{proof}

\noindent
\textbf{Numerical check}: for $\lambda=(3,2,1.2,0.7)$ and $(n,k)=(4,3)$, the kernel dimensions for $r=0,1,2,3$ are $0,2,3,3$ when $\mu=(1.5,1.5,1.5)$
and $0,0,1,1$ when $\mu=(2,1,1)$, in agreement with (1). The rank-$1$ and rank-$2$ points for $(3,2)$, $\mu=1.5$, mentioned above (both with one-dimensional kernel) are special cases of the theorem.

\begin{rem}[Colliding eigenvalues $\lambda$]
Under $Y\mapsto Y^{\top}$, $f$ keeps its form with $(A,D,n,k)$ and $(D,A,k,n)$ interchanged ($\tr\bigl((Y^{\top}Y)^2\bigr)=\tr\bigl((YY^{\top})^2\bigr)$, $\tr(Y^{\top}AYD)=\tr(YDY^{\top}A)$).
Hence the same theorem holds, for the left action of the orthogonal group, when the $\lambda$ collide and the $\mu$ are distinct.
The circle $\{\pm v_1,\pm v_2\}\to S^1$ for $\lambda_1=\lambda_2$, $k=1$, at the beginning of this section is the simplest example.
\end{rem}

\subsection{The discriminant of \texorpdfstring{$(2,2)$}{(2,2)}}

We determined the degeneracy conditions for all critical points, including the non-real ones, as functions of the parameters $(\lambda_1,\lambda_2,\mu_1,\mu_2)$,
by eliminating $X$ from $\nabla f=0$ and $\det\Hess f=0$ with Singular.

\begin{thm}[by computation]\label{thm:disc}
The discriminant of $(n,k)=(2,2)$ is
\begin{equation}
  \lambda_1\lambda_2\mu_1\mu_2\,(\lambda_1-\lambda_2)(\mu_1-\mu_2)\,(\lambda_1\mu_1+\lambda_2\mu_2)^2(\lambda_1\mu_2+\lambda_2\mu_1)^2=0 .
\end{equation}
\end{thm}
\begin{cor}
For positive real parameters, all $25$ critical points are non-degenerate if and only if $\lambda_1\ne\lambda_2$ and $\mu_1\ne\mu_2$.
\end{cor}

\subsection{Meaning of the new component}\label{sec:newcomp}

The new component $\lambda_1\mu_1+\lambda_2\mu_2=0$ is explained precisely as a coincidence of two critical values:
\[
  \underbrace{-\tfrac14(\lambda_1^2\mu_1^2+\lambda_2^2\mu_2^2)}_{\text{real type}}=\underbrace{\tfrac12\lambda_1\lambda_2\mu_1\mu_2}_{\text{non-real type}}
  \iff(\lambda_1\mu_1+\lambda_2\mu_2)^2=0 .
\]
In terms of reflection blocks, this is the condition $s=\lambda_i\mu_j$ under which a coordinate of $v$ vanishes and the $2\times2$ block degenerates to a diagonal one.
There one real-type critical point and two non-real critical points merge in a \textbf{pitchfork bifurcation},
consistent with the factor of the discriminant being squared.
For positive real parameters $\lambda_1\mu_1+\lambda_2\mu_2>0$, so this component is invisible from the real world.
For the minor component flow (the Manton--Helmke--Mareels potential), however, where $A$ becomes indefinite, it is reached by real parameters (Section~\ref{sec:MHMnewcomp}).

\begin{figure}[h]
\centering
\includegraphics[width=\textwidth]{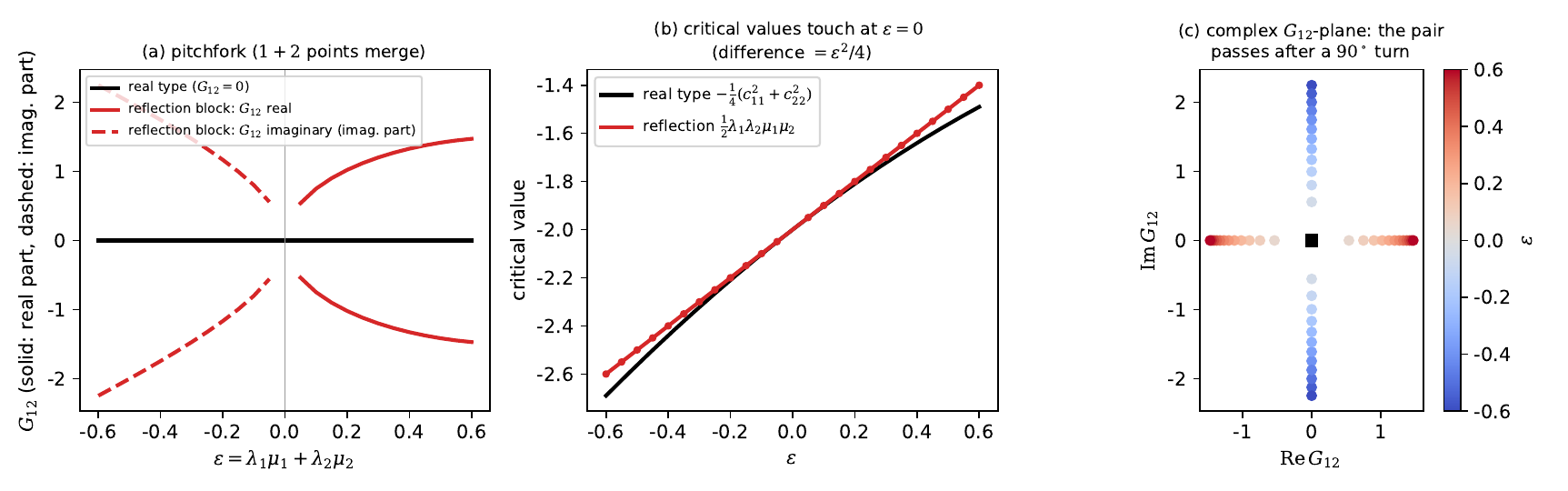}
\caption{Pitchfork bifurcation on the discriminant component $\lambda_1\mu_1+\lambda_2\mu_2=0$ ($\lambda_1=1$, $\mu=(2,1)$, $\lambda_2=-2+\varepsilon$).
(a) Bifurcation diagram of $G_{12}$: the real type (black) and the reflection-type pair (red; solid where $G_{12}$ is real, dashed where it is purely imaginary, showing its imaginary part).
(b) Critical values: the two curves are tangent at $\varepsilon=0$. (c) Positions of the reflection-type pair in the complex $G_{12}$-plane (colour indicates $\varepsilon$).}
\label{fig:pitch}
\end{figure}

\paragraph{The pitchfork bifurcation (Figure~\ref{fig:pitch}).}
As a one-parameter family crossing this component, we fix $\lambda_1=1$, $\mu=(2,1)$ and vary $\lambda_2=-2+\varepsilon$ (so that $\varepsilon=\lambda_1\mu_1+\lambda_2\mu_2$).
To distinguish the three merging points we use the ``inner product'' of the columns $G_{12}=y_1\cdot y_2$ (bilinear, Section~\ref{sec:isotropic}).
\begin{itemize}
\item At the real-type critical point (columns paired $1\leftrightarrow1$, $2\leftrightarrow2$), always $G_{12}=0$ (black line in panel (a)).
\item At the two points of the reflection block, $G_{12}^2$ is nearly proportional to $\varepsilon$ (numerically $G_{12}^2=0.81,\,-0.99$ at $\varepsilon=\pm0.15$).
      Hence $G_{12}=\pm(\text{real})$ for $\varepsilon>0$ and $G_{12}=\pm\sqrt{-1}\,(\text{real})$ for $\varepsilon<0$ (red solid and dashed lines in panel (a)).
\item At $\varepsilon=0$ the three points merge at $G_{12}=0$, in the shape of a pitchfork.
      In the complex $G_{12}$-plane (panel (c)), as $\varepsilon$ changes from negative to positive, the two points travel from the imaginary axis through the origin to the real axis, turning by $90^\circ$.
\item The critical values (panel (b)) are $-\frac14\bigl(c_{11}^2+c_{22}^2\bigr)=-2+\varepsilon-\frac{\varepsilon^2}4$ for the real type and $\frac12\lambda_1\lambda_2\mu_1\mu_2=-2+\varepsilon$ for the reflection type, differing by $\frac{\varepsilon^2}4$.
      The two curves do not cross at $\varepsilon=0$ but are \textbf{tangent}; this is the geometric meaning of the ``square'' in the factor $(\lambda_1\mu_1+\lambda_2\mu_2)^2$ of the discriminant.
\end{itemize}
At $\varepsilon=0$ the number of critical points found drops from $25$ to $17$ (in four pitchforks three points become one, $25-4\times2=17$).

\subsection{The product of Hessian determinants over all critical points: a ``product formula'' for the discriminant}\label{sec:poissonprod}

For a polynomial $F(x)=\prod_{i=1}^n(x-r_i)$ in one variable, the derivative at each root is $F'(r_i)=\prod_{j\ne i}(r_i-r_j)$,
so the product over all roots is the discriminant:
\[
  \prod_{i=1}^nF'(r_i)=\pm\prod_{i<j}(r_i-r_j)^2=\pm\Delta(F),\qquad\text{i.e.}\qquad \sum_i\log|F'(r_i)|=\log|\Delta(F)| .
\]
We consider the matrix version of the fact that ``the product of the first derivatives (Jacobians) at all solutions is the discriminant''.
For the Oja--Brockett potential the equation to be solved is $\nabla f=0$, and the ``derivative'' at a solution is the Hessian $\Hess f(p)$.
We therefore study the product over all \textbf{complex} critical points,
\[
  \Pi(\lambda,\mu):=\prod_{p\in\mathrm{Crit}_{\C}(f)}\det\Hess_Yf(p),
\]
which is independent of the labelling of the critical points and is a symmetric function of $\lambda,\mu$.

\begin{thm}[Product formula for $(2,2)$]\label{thm:poissonprod}\computed\
For $(n,k)=(2,2)$,
\begin{equation}
  \Pi(\lambda,\mu)=2^{48}\,(\lambda_1\lambda_2\mu_1\mu_2)^{30}\,(\lambda_1-\lambda_2)^{16}(\mu_1-\mu_2)^{16}\,
  (\lambda_1\mu_1+\lambda_2\mu_2)^{12}(\lambda_1\mu_2+\lambda_2\mu_1)^{12} . \label{eq:poissonprod}
\end{equation}
\end{thm}

\paragraph{Method of verification.}
All $25$ critical points were found by complex Newton iteration from random initial points, and the Hessian determinants were multiplied.
This was done for $10$ random parameter sets, and $\log|\Pi|$ was fitted by least squares as a linear combination of
$\log(\lambda_1\lambda_2)$, $\log(\mu_1\mu_2)$, $\log(\lambda_1-\lambda_2)$, $\log(\mu_1-\mu_2)$, $\log(\lambda_1\mu_1+\lambda_2\mu_2)$ and $\log(\lambda_1\mu_2+\lambda_2\mu_1)$.
The coefficients came out as exactly the integers $30,30,16,16,12,12$, the constant term as $\log2^{48}$, and the residual was $10^{-26}$; the argument of $\Pi$ is $0$ (a positive real number).
The degree can also be checked: under $\lambda\mapsto\kappa\lambda$, $Y\mapsto\sqrt\kappa\,Y$ gives $\Hess f\mapsto\kappa\Hess f$, so each determinant is multiplied by $\kappa^4$ and the product over $25$ points by $\kappa^{100}$;
indeed, the degree of \eqref{eq:poissonprod} in $\lambda$ is $60+16+12+12=100$.

\paragraph{Breakdown of the exponents.}
Each exponent counts, with multiplicity, the critical points whose linearization degenerates on the corresponding factor.
From formula \eqref{eq:detH} of Theorem~\ref{thm:linearization} and formula \eqref{eq:detHnonreal} for non-real points one reads off, for example:
\begin{itemize}
\item $(\lambda_1\mu_1+\lambda_2\mu_2)^{12}$: $4$ from the four real critical points whose columns are paired $1\leftrightarrow1$, $2\leftrightarrow2$ (including the global minima), and $8$ from the eight non-real critical points;
\item $(\lambda_1\mu_2+\lambda_2\mu_1)^{12}$: $4$ from the four real critical points with interchanged pairing, and $8$ from the eight non-real ones;
\item $(\lambda_1-\lambda_2)^{16}$, $(\mu_1-\mu_2)^{16}$: only from real critical points (the determinants at non-real points do not contain these factors).
\end{itemize}
The contribution of the non-real critical points is $\bigl(8\lambda_1\lambda_2\mu_1\mu_2(\lambda_1\mu_1+\lambda_2\mu_2)(\lambda_1\mu_2+\lambda_2\mu_1)\bigr)^8$,
so the product over the $17$ real critical points alone is $2^{24}(\lambda_1\lambda_2\mu_1\mu_2)^{22}(\lambda_1-\lambda_2)^{16}(\mu_1-\mu_2)^{16}(\lambda_1\mu_1+\lambda_2\mu_2)^4(\lambda_1\mu_2+\lambda_2\mu_1)^4$.

\paragraph{Meaning.}
\begin{enumerate}
\item \textbf{The zero set coincides with the discriminant.} $\Pi=0$ exactly when some critical point degenerates,
      and the factors of \eqref{eq:poissonprod} are exactly those of the discriminant in Theorem~\ref{thm:disc}.
      Whereas the discriminant counts each component reduced (e.g.\ $(\lambda_1\mu_1+\lambda_2\mu_2)^2$), $\Pi$ counts all critical points with weights.
\item \textbf{A natural extension of the one-variable formula.} $\sum_p\log|\det\Hess f(p)|=\log|\Pi|$ is the matrix version of $\sum_i\log|F'(r_i)|=\log|\Delta(F)|$.
      In general, the product of Jacobians $\prod_p\det\Hess f(p)$ is symmetric in all critical points and hence, by elimination, a rational function of the coefficients (just as symmetric functions of roots are expressed by coefficients in one variable); \eqref{eq:poissonprod} shows that this rational function actually has the simple form of a product of sums $\lambda_i\mu_j$ and differences of eigenvalues.
\item \textbf{In dynamical terms.} $\det\Hess f(p)$ is the product of the local convergence rates of the Oja--Brockett flow at the equilibrium $p$ (Section~\ref{sec:normalization}).
      Thus \eqref{eq:poissonprod} says that \textbf{the product of the convergence rates over all equilibria (including complex ones) is determined solely by the differences of eigenvalues and the sums $\lambda_i\mu_j$}:
      the flow slows down (a convergence rate approaches $0$) only when the parameters approach the discriminant.
\end{enumerate}

\subsection{Extension to general \texorpdfstring{$(n,k)$}{(n,k)}}\label{sec:poissonprod-general}

The formula for $(2,2)$ extends to general $n$, with proof, by the following two facts.

\begin{lem}[Separation outside the support]\label{lem:outside}\proved\
Let $Y$ be a critical point (real or non-real) with support $S\times T$ ($S$ the non-zero rows, $T$ the non-zero columns, $|S|=|T|=r$; Proposition~\ref{prop:support}), let $Y_S$ be its $S\times T$ part and $\Lambda_S=\diag(\lambda_i)_{i\in S}$.
Then $\Hess_Yf$ splits into three blocks---rows outside the support, columns outside the support in the support rows, and the support itself---and
\[
  \det\Hess_Yf=\underbrace{\prod_{b\notin S}\Bigl[\prod_{j\notin T}(-\lambda_b\mu_j)\prod_{j\in T}\mu_j\prod_{i\in S}(\lambda_i-\lambda_b)\Bigr]}_{\text{rows outside the support}}
  \cdot\underbrace{\prod_{j\notin T}\Bigl[\prod_{i\in S}\lambda_i\prod_{l\in T}(\mu_l-\mu_j)\Bigr]}_{\text{columns outside the support}}
  \cdot\det\Hess^{\mathrm{core}},
\]
where $\Hess^{\mathrm{core}}$ is the Hessian of $Y_S$ for the $(n,k)=(r,r)$ problem with data $\lambda_S,\mu_T$.
\end{lem}
\begin{proof}
$\Hess f(Y)[H]=HG+Y(H^{\top}Y+Y^{\top}H)-AHD$, and $Y$ vanishes outside the support.
(1) For a row $b$ outside the support, the output is $h_b(G-\lambda_bD)$, depending only on $h_b$; moreover $H^{\top}Y=\sum_{i\in S}h_i^{\top}y_i$ involves only the $h_i$ of support rows, so $h_b$ does not affect other outputs.
Since $G$ vanishes outside $T\times T$, $\det(G-\lambda_bD)=\prod_{j\notin T}(-\lambda_b\mu_j)\cdot\det(G_T-\lambda_bD_T)$.
By Lemma~\ref{lem:eig} the eigenvalues of $D_T^{-1/2}G_TD_T^{-1/2}$ are the $\lambda_i$ ($i\in S$), so $\det(G_T-\lambda D_T)=\prod_{j\in T}\mu_j\prod_{i\in S}(\lambda_i-\lambda)$.
(2) For support rows and a column $j$ outside the support, a similar computation shows that the output is $(Y_SY_S^{\top}-\mu_j\Lambda_S)h_{S,j}$, depending only on the $j$-th column of $H$.
The critical equation gives $Y_S^{\top}\Lambda_S^{-1}Y_S=G_TD_TG_T^{-1}$, so the eigenvalues of $\Lambda_S^{-1}Y_SY_S^{\top}$ are the $\mu_l$ ($l\in T$), and $\det(Y_SY_S^{\top}-\mu_j\Lambda_S)=\prod_{i\in S}\lambda_i\prod_{l\in T}(\mu_l-\mu_j)$.
(3) What remains is the problem on the support itself.
\end{proof}
\noindent
For real critical points this explains the factors (1), (2), (4) of Theorem~\ref{thm:linearization}, while (3), (5) make up $\det\Hess^{\mathrm{core}}$.
\textbf{The factors outside the support involve only differences of eigenvalues, differences of weights and the products $\lambda_b\mu_j$}; all new components of the discriminant (such as $\lambda_p\mu_1+\lambda_q\mu_2$) come from the determinant on the support.

\begin{thm}[Product formulas for $k=1$ and $k=2$]\label{thm:poissonprod-general}\proved\
Let the $\lambda_i$ be distinct positive numbers and $\mu_1\ne\mu_2$.
\begin{enumerate}
\item For $k=1$ ($\mu_1=\mu$):
\[
  \Pi(\lambda,\mu)=(-4)^n\,\mu^{2n^2+n}\,\Bigl(\prod_i\lambda_i\Bigr)^3\prod_{i<j}(\lambda_i-\lambda_j)^4 .
\]
\item For $k=2$:
\begin{equation}
  \begin{aligned}
  \Pi(\lambda,\mu)={}&2^{4n(5n-4)}\Bigl(\prod_i\lambda_i\Bigr)^{20n-10}(\mu_1\mu_2)^{8n^3-12n^2+7n}(\mu_1-\mu_2)^{4n^2}\\
  &\cdot\prod_{i<j}(\lambda_i-\lambda_j)^{16(2n-3)}\prod_{i<j}\bigl[(\lambda_i\mu_1+\lambda_j\mu_2)(\lambda_i\mu_2+\lambda_j\mu_1)\bigr]^{12} .
  \end{aligned}\label{eq:poissonprod-n2}
\end{equation}
\end{enumerate}
For $n=2$ this reduces to \eqref{eq:poissonprod}.
\end{thm}
\begin{proof}
For $k=1$ all critical points are real ($0$ and $\pm\sqrt{\lambda_i\mu}\,e_i$), with Hessian determinants $\prod_b(-\lambda_b\mu)$ and $2\lambda_i\mu\prod_{b\ne i}\mu(\lambda_i-\lambda_b)$ by Theorem~\ref{thm:linearization}; multiply them.
For $k=2$, by Theorem~\ref{thm:k2class} the critical points are the $4n^2+1$ real ones and $8$ non-real ones for each pair of rows $\{p,q\}$.
The Hessian determinants at real critical points are given by \eqref{eq:detH}, and at non-real ones, by Lemma~\ref{lem:outside} and \eqref{eq:detHnonreal},
\[
  8\lambda_p\lambda_q\mu_1\mu_2(\lambda_p\mu_1+\lambda_q\mu_2)(\lambda_p\mu_2+\lambda_q\mu_1)\prod_{b\ne p,q}\mu_1\mu_2(\lambda_b-\lambda_p)(\lambda_b-\lambda_q) .
\]
It remains to count how often each factor occurs. For instance, $(\lambda_i-\lambda_j)$ occurs $8+16(n-2)$ times from (4) at real points, $8$ times from (5), and $16(n-2)$ times from outside the supports of non-real points, in total $32n-48$ times;
$(\lambda_i\mu_1+\lambda_j\mu_2)$ occurs $4$ times from real points (the four points whose columns $1,2$ use rows $i,j$ respectively) and $8$ times from non-real points (the eight points of the pair $\{i,j\}$), $12$ times independently of $n$. The others are similar.
\end{proof}
\noindent
\textbf{Checks.} Factoring the products symbolically for $n=1,2,3,4$ reproduces \eqref{eq:poissonprod-n2}.
For $(3,2)$, with $\lambda=(3,2,1)$, $\mu=(2,1)$ and $\lambda=(2.3,1.7,0.6)$, $\mu=(1.9,0.4)$, all $61$ critical points were found by complex Newton iteration, and the product of Hessian determinants agrees with \eqref{eq:poissonprod-n2} to relative accuracy $10^{-15}$ (the determinants at the $24$ non-real points also agree individually with the formula above).
The degree is consistent as well: the degree in $\lambda$ is $n(20n-10)+\binom n2(32n-24)=2n\,\mu(n,2)$, in accordance with each determinant having degree $2n$ in $\lambda$.

\paragraph{What can be said for general $(n,k)$.}
From Lemma~\ref{lem:outside} and Theorem~\ref{thm:linearization} the following hold for general $(n,k)$.
\begin{itemize}
\item Splitting $\Pi=\Pi_{\R}\cdot\Pi_{\text{non-real}}$, the real part $\Pi_{\R}$ is completely explicit as a product of \eqref{eq:detH}, and its zeros consist only of collisions ($\lambda_i=\lambda_j$, $\mu_j=\mu_l$) and factors of the form $\lambda_p\mu_j+\lambda_q\mu_l=0$.
\item The determinant at a non-real critical point splits as ``factors outside the support (collision factors only)'' $\times$ ``determinant on the support''. Hence \textbf{new components of the discriminant are determined by the $r\times r$ problem on the support alone}.
\item When the support splits further into blocks (Proposition~\ref{prop:block}), whether the determinant on the support factors into contributions from individual blocks and from pairs of blocks has not been checked for blocks of size $3$ or more.
\end{itemize}

\begin{conj}\label{conj:poissonprod}
For general $(n,k)$, $\Pi(\lambda,\mu)$ is a constant times a product of powers of the factors of the discriminant of Conjecture~\ref{conj:disc}.
In particular, the determinant on the support of a reflection block of size $m\ge3$ is $\prod_{i\in P}\lambda_i\prod_{j\in T_P}\mu_j$ times a product of linear forms in $\lambda$ and $\mu$,
and the exponent of each factor equals the number, counted with multiplicity, of critical points whose determinant vanishes on that factor.
\end{conj}

\section{At collisions: non-real critical points escape to infinity}\label{sec:escape}

When eigenvalues (or weights) collide, the real critical points merge into Morse--Bott families as in the previous section. What happens to the non-real critical points?
The answer is that \textbf{non-real critical points do not merge but escape to infinity, and as a result $f$ ceases to be tame}. In this section we confirm this numerically and graphically.

\begin{figure}[t]
\centering
\includegraphics[width=\textwidth]{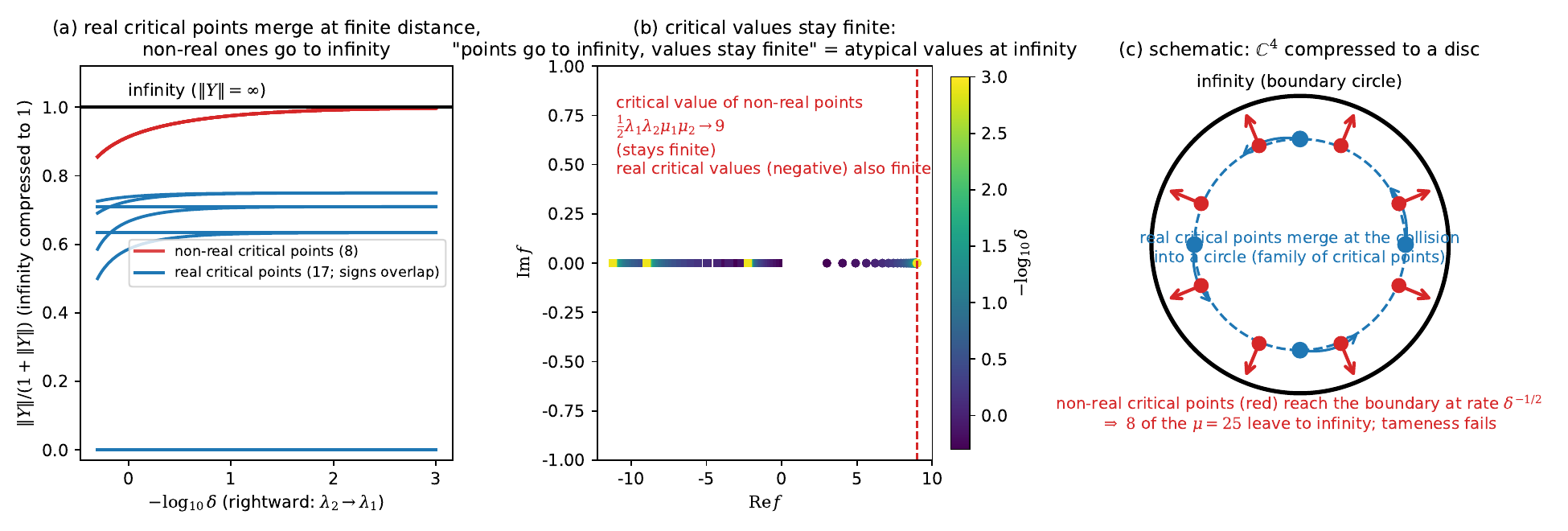}
\caption{What happens at a collision ($(2,2)$, $\lambda=(3,3-\delta)$, $\mu=(2,1)$). (a) Positions of critical points (on a scale compressing infinity to $1$). (b) Critical values (colour indicates $-\log_{10}\delta$). (c) Schematic.}
\label{fig:escapedisk}
\end{figure}

\paragraph{The overall picture (Figure~\ref{fig:escapedisk}).}
Take $(2,2)$, $\lambda=(3,3-\delta)$, $\mu=(2,1)$ and let $\delta\to0$.
\begin{itemize}
\item \textbf{(a) Distance}: plotting the positions of the critical points on the scale $\|Y\|/(1+\|Y\|)$, which compresses infinity to $1$, the real critical points (blue) merge in pairs at finite height, while the non-real critical points (red) cling to $1$ (infinity).
\item \textbf{(b) Values}: by contrast, all critical values remain finite; those of the non-real critical points tend to $\frac12\lambda_1\lambda_2\mu_1\mu_2\to9$.
      \textbf{The points go to infinity but the values stay finite}; this is the concrete form of an ``atypical value coming from infinity'', characteristic of non-tame polynomials (Example~\ref{ex:broughton}).
\item \textbf{(c) Schematic}: compressing $\C^4$ to a disc, the real critical points merge into circles (families of critical points, Morse--Bott), while the non-real ones are pushed out to the boundary circle.
      At the moment of collision, $8$ of the $25$ spheres of the bouquet disappear from the finite world.
\end{itemize}

\subsection{Tracking method}
At the base point $\lambda=(3,1)$, $\mu=(2,1)$ all $25$ critical points were computed, and the $8$ non-real ones were tracked by Newton's method while the gap $\delta=|\lambda_1-\lambda_2|$ (or $|\mu_1-\mu_2|$) was decreased from $2$ to $10^{-3}$ in $160$ logarithmically equal steps (using extrapolation from the previous two steps as predictor).
The real critical points $Y=\sum\pm\sqrt{\lambda_{a(j)}\mu_j}E_{a(j),j}$ are explicit and remain at finite positions before and after the collision.

\subsection{Results}
\begin{figure}[h]
\centering
\includegraphics[width=\textwidth]{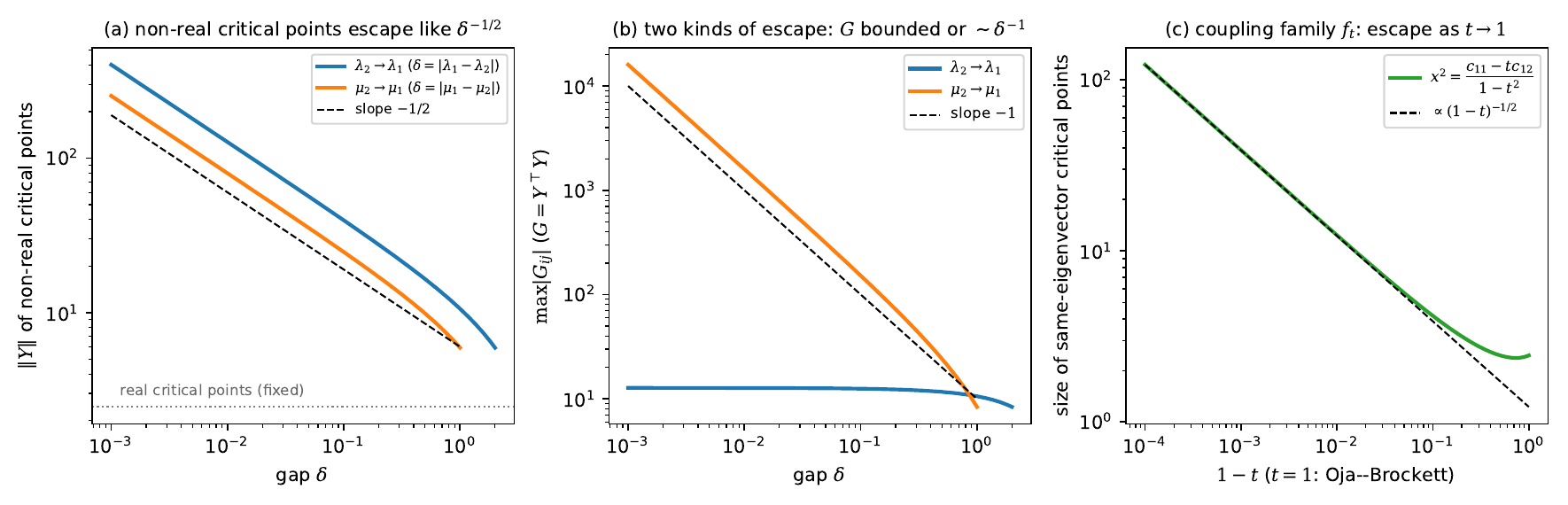}
\caption{Escape to infinity. (a) The size $\|Y\|$ of the non-real critical points diverges like $\delta^{-1/2}$ in the gap $\delta$ (base point $\lambda=(3,1)$, $\mu=(2,1)$); the real critical points do not move.
(b) The Gram matrix $G=Y^{\top}Y$: it diverges like $\delta^{-1}$ at a collision of $\mu$ and stays bounded at a collision of $\lambda$ (isotropic escape).
(c) In the coupling family $f_t$, the critical points of identical-eigenvector type diverge like $(1-t)^{-1/2}$ as $t\to1$.}
\label{fig:escape}
\end{figure}

\begin{center}
\begin{tabular}{@{}lccccc@{}}
\toprule
$\delta$ & $1$ & $0.1$ & $0.01$ & $0.001$ & behaviour\\
\midrule
$\lambda_2\to\lambda_1$: $\|Y\|$ at non-real points & $10.6$ & $39.6$ & $127.1$ & $402.4$ & $\propto\delta^{-1/2}$\\
$\mu_2\to\mu_1$: $\|Y\|$ at non-real points & $5.9$ & $24.7$ & $79.8$ & $252.9$ & $\propto\delta^{-1/2}$\\
$\|Y\|$ at real critical points & \multicolumn{4}{c}{$\le\sqrt{\lambda_1\mu_1+\lambda_2\mu_2}$} & bounded\\
\bottomrule
\end{tabular}
\end{center}
In the log--log plot of Figure~\ref{fig:escape}(a) the slope is exactly $-\frac12$ for both kinds of collision.
This agrees with the fact that, in the solution of the core problem \eqref{eq:core}, the entries of the matrix $B$ are proportional to $1/(\lambda_2-\lambda_1)$, while $Y$ has the size of their square root.

\paragraph{Two kinds of escape.}
Figure~\ref{fig:escape}(b) shows the size of the Gram matrix of the columns, $G=Y^{\top}Y$, at the same points. Here the two collisions differ clearly.
\begin{itemize}
\item \textbf{Collision of $\mu$}: $G\sim\delta^{-1}$ diverges. Since $\|Y\|^2\sim\delta^{-1}$, $Y$ grows in the ``ordinary'' way.
\item \textbf{Collision of $\lambda$}: although $\|Y\|\to\infty$, $G$ converges to the bounded matrix $\bigl(\begin{smallmatrix}-12&-12.73\sqrt{-1}\\-12.73\sqrt{-1}&12\end{smallmatrix}\bigr)$.
      Over the complex numbers $y$ can be large while $y\cdot y=\sum y_i^2$ is close to $0$ (isotropic directions), and $Y$ escapes in such a direction.
\end{itemize}
Proposition~\ref{prop:iso} showed that, as long as the $\lambda$ are distinct, no sequence of critical points escapes to infinity with $G$ bounded.
At a collision of $\lambda$ precisely this hypothesis fails, and precisely this kind of escape occurs.

\paragraph{The same phenomenon in the coupling family.}
In the family $f_t$ with a coupling strength $t$ between two columns (Section~\ref{sec:coupling}), as $t\to1$ (the Oja--Brockett case) the critical points of the type ``both columns point to the same eigenvector'' escape to infinity.
Their position is explicitly $x^2=(c_{11}-tc_{12})/(1-t^2)$, diverging like $x\sim(1-t)^{-1/2}$ (Figure~\ref{fig:escape}(c)).
The total number of critical points is $33$ for generic $t$ and $25$ for $t=1$; the difference of $8$ is lost through this escape.

\subsection{Summary and meaning}
\begin{quote}
\textbf{At a collision the real critical points merge into Morse--Bott families (Theorem~\ref{thm:morsebott}) and the non-real critical points escape to infinity; that is, $f$ ceases to be tame at collisions.}
\end{quote}
\begin{itemize}
\item At a collision, the $8$ non-real critical points are carried off to infinity, and the remaining $17$ real critical points merge into Morse--Bott families (whose Milnor numbers are not defined, but which stay at finite positions).
      The number $\lambda$ of ``vanishing cycles at infinity'' in the Siersma--Tib\u{a}r formula $f^{-1}(c)\simeq\bigvee^{\mu+\lambda}S^{N-1}$ (Section~\ref{sec:tame-prelim}) is expected to become positive here.
\item In the language of oscillatory integrals, the irregular type of the $D$-module changes at a collision (exponential factors merge and some disappear); this is treated in Theorem~\ref{thm:confluence} of Section~\ref{sec:stokes}.
\item In the language of the universality of bouquets (Section~\ref{sec:universality}), the failure to be a bouquet diagnoses non-isolatedness and contributions from infinity; this is an instance of it.
\end{itemize}

\section{Monodromy}\label{sec:monodromy}

\subsection{Loops of real symmetric matrices (the Berry phase)}

In the three-dimensional space of real symmetric $2\times2$ matrices, the matrices with a repeated eigenvalue (the scalar matrices) form a line, of codimension $2$ (von Neumann--Wigner~\cite{vNW}).
\begin{ex}
$A(\theta)=2I+\begin{pmatrix}\cos\theta&\sin\theta\\ \sin\theta&-\cos\theta\end{pmatrix}$ goes once around this line keeping the eigenvalues $3,1$.
The eigenvector $v_1(\theta)=(\cos\frac\theta2,\sin\frac\theta2)^{\top}$ changes sign at $\theta=2\pi$.
Since $A(\theta)=R(\tfrac\theta2)A(0)R(\tfrac\theta2)^{\top}$, we have $f_{A(\theta)}(X)=f_{A(0)}(R(\tfrac\theta2)^{\top}X)$, and the correspondence after one turn is $X\mapsto R(\pi)X=-X$.
\end{ex}
During the loop $f$ remains Morse and its critical values are unchanged, but the critical points are interchanged as $X\leftrightarrow-X$ (all $25$ points for $(2,2)$, the origin being fixed).
This is the most elementary example of monodromy, and the same phenomenon as the Berry phase in quantum mechanics~\cite{Berry}.

\subsection{Loops of complex parameters}

From the base point $\lambda=(3,1)$, $\mu=(2,1)$, the $25$ critical points were tracked along loops in the complex plane around each component of the discriminant (Newton continuation, at least $2000$ steps per loop).
\begin{center}
\begin{tabular}{@{}lc@{}}
\toprule
Loop & Induced permutation\\
\midrule
$\lambda_2$ around $\lambda_1=3$ & four transpositions of non-real points (real points fixed)\\
$\lambda_2$ around $-\lambda_1\mu_2/\mu_1=-1.5$ & four transpositions of non-real points\\
$\lambda_2$ around $-\lambda_1\mu_1/\mu_2=-6$ & four transpositions of non-real points\\
$\mu_2$ around $\mu_1=2$ & four transpositions of non-real points\\
\bottomrule
\end{tabular}
\end{center}
In a pitchfork bifurcation the central (real-type) point is fixed and the pair on both sides (non-real) is interchanged, in agreement with the table.

\begin{figure}[h]
\centering
\includegraphics[width=\textwidth]{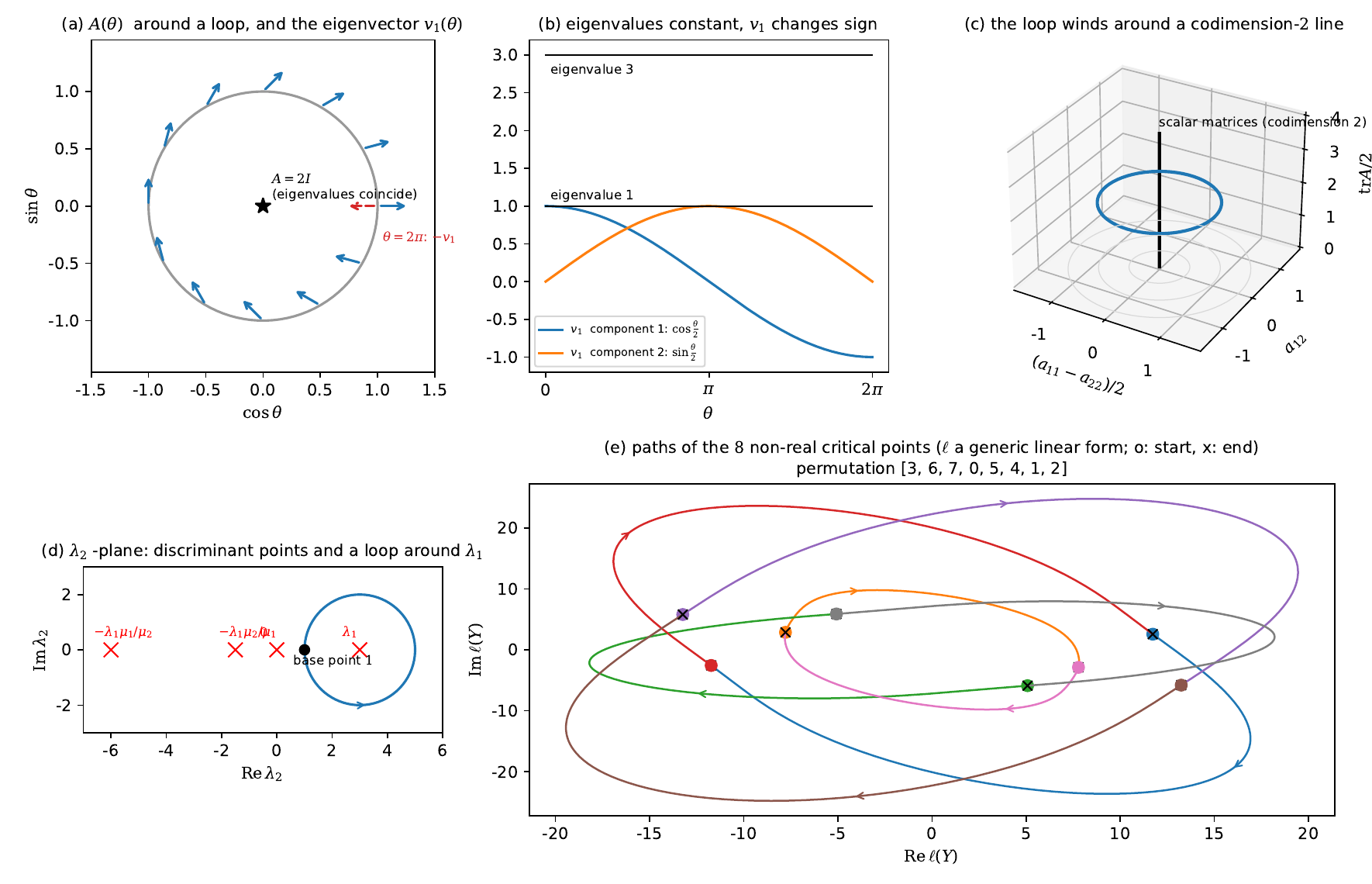}
\caption{Monodromy. (a) A loop around the point of eigenvalue coincidence ($\star$) and the eigenvector $v_1(\theta)$ (which becomes $-v_1$ after one turn). (b) The eigenvalues are constant, while the components of $v_1$ change sign.
(c) In the space of symmetric matrices the loop goes around the line of scalar matrices (codimension $2$).
(d) The complex $\lambda_2$-plane: points of the discriminant ($\times$) and a loop enclosing $\lambda_1=3$. (e) Trajectories of the $8$ non-real critical points along that loop (starting at circles, arriving at crosses); four pairs are interchanged.}
\label{fig:mono}
\end{figure}

\paragraph{Monodromy in pictures (Figure~\ref{fig:mono}).}
\begin{itemize}
\item Panels (a)--(c) show the real loop. Real symmetric $2\times2$ matrices form a three-dimensional space; in the coordinates $(\frac{a_{11}-a_{22}}2,\ a_{12},\ \frac{\tr A}2)$ the matrices with a repeated eigenvalue (the scalar matrices) form the $\tr A$-axis itself, a line (panel (c)).
      $A(\theta)$ goes once around this line.
      Meanwhile the eigenvalues stay at $3$ and $1$ (black lines in panel (b)), but the eigenvector $v_1(\theta)=(\cos\frac\theta2,\sin\frac\theta2)$ rotates only by the angle $\theta/2$,
      so after one turn $v_1\mapsto-v_1$ (panel (a): the arrow makes half a turn).
\item Panels (d), (e) show a complex parameter loop. In the $\lambda_2$-plane (panel (d)) the discriminant consists of the four points $\lambda_2=3$ ($=\lambda_1$), $-1.5$, $-6$ and $0$.
      From the base point $\lambda_2=1$ we went once around the circle $\lambda_2=3-2e^{\sqrt{-1}\theta}$ enclosing only $\lambda_1=3$.
      Panel (e) shows the positions of the $8$ non-real critical points, mapped to the complex plane by a generic linear form $\ell(Y)=\sum w_{ij}y_{ij}$ ($w_{ij}$ random complex numbers).
      Each point starting at a circle arrives, after one turn, at the circle of \emph{another} point (crosses).
      The permutation read off from the arrivals ($[3,6,7,0,5,4,1,2]$, numbering from $0$) is the product of four transpositions $(0\,3)(1\,6)(2\,7)(4\,5)$, which is the first row of the table.
\end{itemize}
The interchange of critical points along a loop means that the basis of the fibre homology $H_{nk-1}(F)\cong\Z^{\mu}$ given by the vanishing spheres is permuted.
This is the monodromy representation of the fibre, which the next section compares with the case of the adjoint quotient (Springer theory).

\section{Principal and minor component flows: the Manton--Helmke--Mareels potential}\label{sec:MHM}

Manton, Helmke and Mareels~\cite{MHM} (henceforth MHM) derived, from one and the same potential, both a flow computing \textbf{principal components} (eigenvectors for the largest eigenvalues) and a flow computing \textbf{minor components} (eigenvectors for the smallest eigenvalues).
In this section we show that their potential is nothing but the Oja--Brockett potential of the present work with an \textbf{indefinite} matrix $A$ (one having both positive and negative eigenvalues),
and we explain what becomes visible when it is viewed from the standpoint of singularities and bouquets.
To state the conclusions at the outset, there are four of them.
\begin{enumerate}
\item The phenomenon described by MHM, that ``as the penalty coefficient $\sigma$ decreases the critical points shrink to the origin and disappear'', is the passage of \textbf{real critical points to purely imaginary ones through a pitchfork bifurcation}. The total number of complex critical points (the number of spheres in the bouquet), $\mu(n,k)$, does not change.
\item The hypotheses of MHM (distinct eigenvalues, $\sigma$ different from every eigenvalue, distinct diagonal entries of $N$) are precisely the conditions for \textbf{avoiding the real components of the discriminant}. Moreover, once $A$ is indefinite, the new component of the discriminant (Section~\ref{sec:newcomp}), which we previously described as ``invisible from the real world'', becomes reachable with real parameters.
\item The ``spurious critical points unrelated to eigenvectors'' pointed out in the appendix of MHM are the \textbf{non-real critical points of the Oja--Brockett potential (the points of reflection blocks) that have become real}.
\item Principal component analysis (PCA) and minor component analysis (MCA) are \textbf{two real slices of one and the same complex function} (the real space $\R^{nk}$ and the imaginary space $\sqrt{-1}\,\R^{nk}$); they share the bouquet and the Gauss--Manin system. The two partition functions are two solutions of the same differential equation and are exchanged by the monodromy around the high-temperature point $s=0$.
\end{enumerate}

\subsection{The MHM potential and flow}

Let $C$ be a real symmetric $n\times n$ matrix (not necessarily positive definite), $N=\diag(N_{11},\dots,N_{pp})$ a matrix with distinct positive diagonal entries, and $\sigma>0$ a positive real number. (MHM write $\mu$; since in this work $\mu_j$ denotes the weights and $\mu(n,k)$ the Milnor number, we write $\sigma$.) For $X\in\R^{n\times p}$ put
\[
  f_{\mathrm{MHM}}(X)=\frac12\tr\bigl(CXNX^{\top}\bigr)+\frac\sigma4\bigl\|N-X^{\top}X\bigr\|^2
\]
($\|\cdot\|$ is the Frobenius norm; equation (5) of MHM). \textbf{The parameter $\sigma$ is a coefficient multiplying the whole penalty term}; it is not a shift of $N$. Its negative gradient flow is the minor component flow of MHM (their equation (2)):
\begin{equation}
  \dot X=-CXN+\sigma X\bigl(N-X^{\top}X\bigr). \label{eq:MHM}
\end{equation}
MHM proved the following~\cite{MHM}.
\begin{itemize}
\item \textbf{Critical points} (Proposition 3): each column $x_i$ of $X$ is either $0$ or an eigenvector of $C$ (with eigenvalue $\gamma$) satisfying $\|x_i\|^2=N_{ii}(1-\gamma/\sigma)$.
\item \textbf{Minima} (Proposition 5): if $\gamma_1<\cdots<\gamma_n$ are the eigenvalues of $C$, the minimum is unique (up to the signs of the columns), with eigenvectors of the smallest eigenvalues arranged in decreasing order of $N$; columns with $\gamma_i\ge\sigma$, however, vanish.
\item \textbf{Eigenvalues of the Hessian} (Proposition 6): $2N_{ii}(\sigma-\gamma_i)$, $N_{ii}(\gamma_j-\gamma_i)$, $(N_{ii}-N_{jj})(\gamma_j-\gamma_i)$, $N_{ii}(\sigma-\gamma_i)+N_{jj}(\sigma-\gamma_j)$.
\item \textbf{Relation with the Oja--Brockett flow} (Theorem 12): under the linear change of coordinates $X=\sigma^{-1/2}A^{1/2}ZN^{1/2}$, the Oja--Brockett flow $\dot Z=AZN-ZNZ^{\top}AZ$ becomes the case $C=\sigma I-A$ of \eqref{eq:MHM}.
      Replacing $C$ by $-C$ yields the principal component flow.
\end{itemize}

\subsection{It is the Oja--Brockett potential itself}

Expanding, $\frac\sigma4\|N-X^{\top}X\|^2=\frac\sigma4\tr\bigl((X^{\top}X)^2\bigr)-\frac\sigma2\tr(X^{\top}XN)+\frac\sigma4\tr N^2$, so that
$f_{\mathrm{MHM}}=\frac\sigma4\tr\bigl((X^{\top}X)^2\bigr)-\frac12\tr\bigl(X^{\top}(\sigma I-C)XN\bigr)+\frac\sigma4\tr N^2$.
Rescaling the state as
\[
  Y=\sqrt\sigma\,X,
\]
the quartic term becomes $\frac1{4\sigma}\tr((Y^{\top}Y)^2)$ and the quadratic term $-\frac1{2\sigma}\tr(Y^{\top}(\sigma I-C)YN)$; hence
\begin{equation}
  \sigma\,f_{\mathrm{MHM}}(X)=\underbrace{\frac14\tr\bigl((Y^{\top}Y)^2\bigr)-\frac12\tr\bigl(Y^{\top}AYD\bigr)}_{\text{$f$ of this work}}+\frac{\sigma^2}4\tr N^2,\qquad
  Y=\sqrt\sigma X,\quad A=\sigma I-C,\quad D=N. \label{eq:MHMisOB}
\end{equation}
For the flow, $\dot Y=\sqrt\sigma\dot X=-\sqrt\sigma\,\nabla_Xf_{\mathrm{MHM}}=-\nabla_Yf(Y)$, that is,
\[
  \dot Y=AYN-YY^{\top}Y\qquad(A=\sigma I-C),
\]
and the time scale is unchanged. The Hessians also agree, $\Hess_Xf_{\mathrm{MHM}}=\Hess_Yf$, so their eigenvalues coincide exactly.
\textbf{Thus the MHM potential, after the state is multiplied by $\sqrt\sigma$ and read in the $Y$-coordinates (Section~\ref{sec:euclid}), is $1/\sigma$ times the Oja--Brockett potential with $A=\sigma I-C$ (plus a constant)}, and \eqref{eq:MHM} is conjugate to \eqref{eq:OBY}.
The coordinate change $X=\sigma^{-1/2}A^{1/2}ZN^{1/2}$ of Theorem 12 of MHM is the composition of $Y=A^{1/2}ZD^{1/2}$ of Theorem~\ref{thm:euclid} with $Y=\sqrt\sigma X$.
What is new is that the eigenvalues of $A=\sigma I-C$,
\[
  \lambda_i=\sigma-\gamma_i,
\]
\textbf{may be negative}.
The observation of MHM (their Section 4) that ``the asymptotic convergence rates are unchanged under $C\to C+\alpha I$, $\sigma\to\sigma+\alpha$'' stems from the fact that the Hessian eigenvalues depend only on $A=\sigma I-C$.
The rewriting above shows more: for fixed $A$, two minor component flows with different values of $\sigma$ are \textbf{conjugate as whole flows} under the rescaling $X\mapsto\sqrt{\sigma/\sigma'}\,X$ (not only the convergence rates but all trajectories correspond).
Through the following dictionary, the results of MHM can be read as the special case $\lambda_i=\sigma-\gamma_i$, $\mu_j=N_{jj}$ of the results of this work.
\begin{center}
\small
\begin{tabular}{@{}p{0.3\textwidth}p{0.62\textwidth}@{}}
\toprule
MHM~\cite{MHM} & This work\\
\midrule
Critical points (Prop.~3) & Real critical points $Y=\sqrt\sigma X=\sum\pm\sqrt{\lambda_{a(j)}\mu_j}\,E_{a(j)j}$ (Proposition~\ref{prop:crit}); only those with $\lambda_{a(j)}>0$ are real\\
Lemma 2 ($X^{\top}X$ is diagonal) & The real part of Proposition~\ref{prop:isotropic} (Subsection~\ref{sec:MHMspurious} below)\\
Minima (Prop.~5) & Index formula (Proposition~\ref{prop:index}), global minimum (Proposition~\ref{prop:globalmin})\\
Hessian eigenvalues (Prop.~6) & Theorem~\ref{thm:linearization}: $2\lambda_i\mu_i$, $\mu_i(\lambda_i-\lambda_j)$, $(\mu_i-\mu_j)(\lambda_i-\lambda_j)$, $\lambda_i\mu_i+\lambda_j\mu_j$\\
Theorem 12 (change of coordinates) & Theorem~\ref{thm:euclid} ($Y$-coordinates)\\
Hypothesis A4 (distinct eigenvalues of $C$) & Discriminant component $\lambda_i=\lambda_j$ (Sections~\ref{sec:disc} and~\ref{sec:escape})\\
Hypothesis A3 (distinct diagonal entries of $N$) & Discriminant component $\mu_i=\mu_j$\\
Hypothesis A5 ($\sigma\ne\gamma_i$) & Discriminant component $\lambda_i=0$ (the factor $\lambda_1\lambda_2$ in Theorem~\ref{thm:disc})\\
\bottomrule
\end{tabular}
\end{center}
In particular the last Hessian eigenvalue in Proposition 6 of MHM, $N_{ii}(\sigma-\gamma_i)+N_{jj}(\sigma-\gamma_j)=\lambda_i\mu_i+\lambda_j\mu_j$, is the very expression defining the \textbf{new component} of the discriminant (Section~\ref{sec:newcomp}). This will be used below.
\begin{rem}[The role of Hypothesis A1 ($\sigma>0$)]
Since $\sigma$ plays two roles, as the shift in $A=\sigma I-C$ and as the coefficient of the quartic term, Hypothesis A1 is essential.
\begin{itemize}
\item If $\sigma>0$, the quartic term $\frac\sigma4\tr((X^{\top}X)^2)$ is positive, $f_{\mathrm{MHM}}$ is coercive (Lemma 7 of MHM), and $Y=\sqrt\sigma X$ is a real transformation.
\item At $\sigma=0$ the quartic term vanishes and $f_{\mathrm{MHM}}$ degenerates to a quadratic form (its critical set is a linear subspace). The correspondence \eqref{eq:MHMisOB} with Oja--Brockett becomes singular there.
\item For $\sigma<0$, $Y=\sqrt\sigma X=\sqrt{-1}\sqrt{|\sigma|}\,X$ is a \textbf{transformation onto the imaginary space}. Putting $W=\sqrt{|\sigma|}X$, the flow becomes $\dot W=-\bigl(A'WN-WW^{\top}W\bigr)$ with $A'=C+|\sigma|I=-A$: the \textbf{time reversal} (a diverging flow) of the Oja--Brockett flow for $-A$.
      This is the manifestation, on the side of flows, of the relation $f_A(\sqrt{-1}Y)=f_{-A}(Y)$ of Subsection~\ref{sec:MHMwick}.
\end{itemize}
\end{rem}

\subsection{Real critical points disappear, complex ones do not}\label{sec:MHMwall}

MHM state that ``as $\sigma$ decreases, the columns of the critical points shrink towards the origin and eventually become $0$'' (after their Proposition 3).
In the complex world the following takes place.

\begin{figure}[t]
\centering
\includegraphics[width=\textwidth]{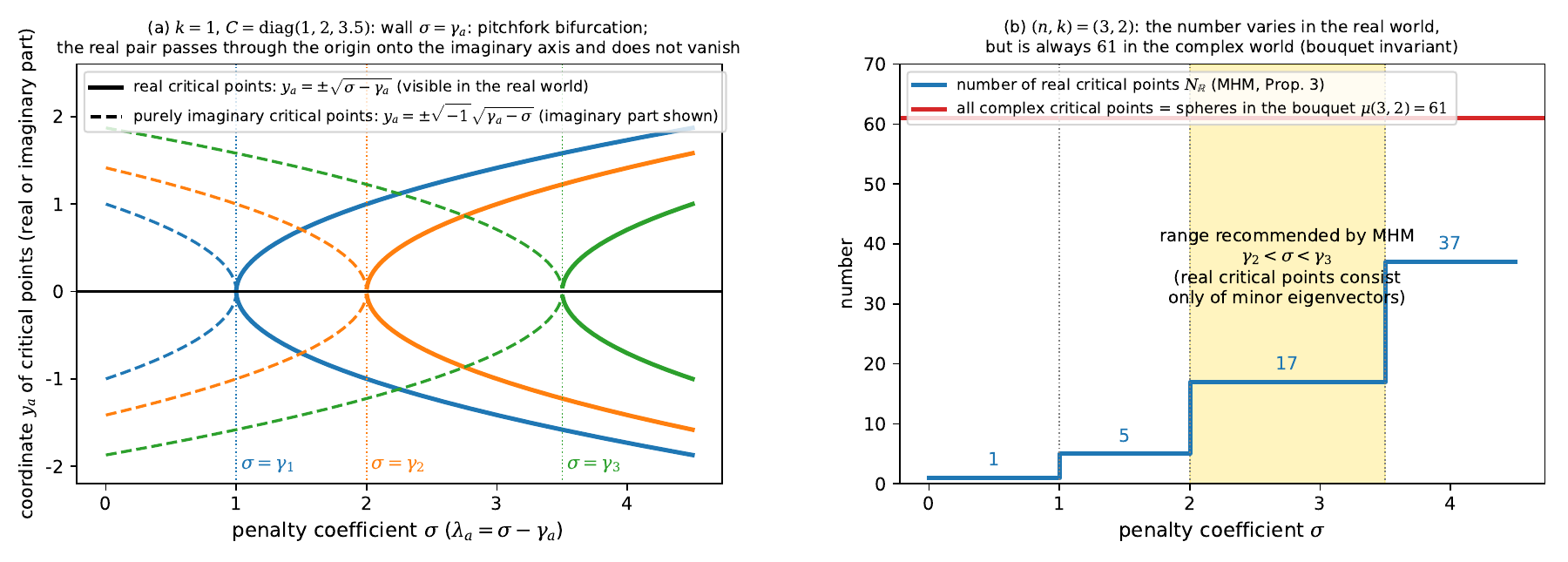}
\caption{Varying the penalty coefficient $\sigma$ in the MHM potential ($A=\sigma I-C$).
(a) Coordinates of the critical points for $k=1$, $N=1$, $C=\diag(1,2,3.5)$ (in the coordinates $Y=\sqrt\sigma X$). Solid curves: real critical points; dashed curves: imaginary parts of purely imaginary critical points. A pitchfork bifurcation occurs at each wall $\sigma=\gamma_a$, where a real pair passes through the origin onto the imaginary axis.
(b) The number of real critical points for $(n,k)=(3,2)$ (Proposition 3 of MHM) and the total number of complex critical points, $\mu(3,2)=61$. The shaded band is the range recommended by MHM.}
\label{fig:mhm}
\end{figure}

\paragraph{The case $k=1$ (Figure~\ref{fig:mhm}(a)).}
With $C=\diag(\gamma_1,\dots,\gamma_n)$ and $N=1$, the critical points in the coordinates $Y=\sqrt\sigma X$ are the $2n+1$ points $0$ and $\pm\sqrt{\sigma-\gamma_a}\,e_a$ (in the $X$-coordinates $\pm\sqrt{1-\gamma_a/\sigma}\,e_a$; Proposition 3 of MHM).
If $\sigma>\gamma_a$ then $\pm\sqrt{\sigma-\gamma_a}$ is real; if $\sigma<\gamma_a$ then $\pm\sqrt{-1}\sqrt{\gamma_a-\sigma}$ is purely imaginary.
Hence, when $\sigma$ crosses the wall $\sigma=\gamma_a$ ($\lambda_a=0$) downwards, two real critical points merge at the origin and \textbf{pass through it onto the imaginary axis}.
This is a pitchfork bifurcation: on the wall $f$ is $\frac14y_a^4$ in the direction $y_a$, and the origin is a singularity of type $A_3$ (Milnor number $3$).
Three nondegenerate critical points merge into one point of Milnor number $3$, which splits again into three; hence \textbf{the total Milnor number $2n+1$ is preserved}.
Since tameness for $k=1$ (Theorem~\ref{thm:k1}) uses only that the $\lambda_a$ are nonzero and distinct, the generic fibre is $\bigvee^{2n+1}S^{n-1}$ even when $A$ is indefinite.

\paragraph{General $(n,k)$ (Figure~\ref{fig:mhm}(b)).}
Let $m=\#\{a:\gamma_a<\sigma\}$ be the number of rows with $\lambda_a>0$. Real critical points can use only the rows with positive $\lambda_a$, so their number is
\[
  N_{\R}(m)=\sum_{r=0}^{\min(m,k)}\binom kr\frac{m!}{(m-r)!}\,2^r
\]
(for $m=n$ this is $N_c(n,k)$ of Proposition~\ref{prop:crit}). The total number of complex critical points, on the other hand, remains $\mu(n,k)$.
The product-type critical points using rows with negative $\lambda_a$ survive in the complex world as points whose entries in those rows are purely imaginary.
For $(n,k)=(3,2)$, $N_{\R}=1,5,17,37$ ($m=0,1,2,3$) varies, while the bouquet always has $61$ spheres.
MHM remark that ``choosing $\gamma_p<\sigma<\gamma_{p+1}$ reduces the number of unstable critical points''. This amounts to \textbf{expelling the principal-side critical points from the real world into the imaginary world}.

\textbf{Numerical check}: for $(2,2)$ with weights $(\mu_1,\mu_2)=(2,1)$ ($=$ the diagonal of $N$) and $\lambda=(3,\lambda_2)$, moving $\lambda_2=0.5\to-0.1$, the critical points found by the complex Newton method always numbered $25$, while the number of real ones changed from $17$ to $5$.
The norms of the $8$ non-real critical points (reflection blocks) stayed bounded, $4.56\to3.41$, and did not escape to infinity.
Computing the dimension of the Jacobian algebra with Singular gave $25$ also for $\lambda=(3,-1)$ and $(3,-0.4)$ (weights $(2,1)$).

\begin{rem}[The wall $\lambda_a=0$ is deeper for $k\ge2$]
For $k\ge2$ and exactly $\lambda_a=0$, a matrix $Y$ whose only nonzero row is the $a$-th one (call it $r$) is critical whenever $r\cdot r=\sum_jr_j^2=0$ (since $rG=(r\cdot r)\,r=0$).
On the wall, therefore, the whole complex \textbf{isotropic cone} $\{r\in\C^k:r\cdot r=0\}$ (of dimension $k-1$, extending to infinity) consists of critical points, which are no longer isolated.
In the real world this cone reduces to the origin and is invisible; this is why Proposition~\ref{prop:iso} assumes $\lambda_i\ne0$.
As soon as one leaves the wall the critical points become isolated again and, as the numerical example shows, their total number is preserved.
\end{rem}

\subsection{The new component of the discriminant appears for real parameters}\label{sec:MHMnewcomp}

In Section~\ref{sec:newcomp} we noted that the component $\lambda_1\mu_1+\lambda_2\mu_2=0$ of the discriminant for $(2,2)$ is ``invisible from the real world for positive real parameters''.
In the MHM setting $\lambda_i=\sigma-\gamma_i$ may be negative, and this component appears as the \textbf{real hypersurface in parameter space}
\[
  N_{11}(\sigma-\gamma_p)+N_{22}(\sigma-\gamma_q)=0\qquad(\gamma_p<\sigma<\gamma_q),
\]
which is the condition for one of the Hessian eigenvalues of Proposition 6 of MHM to vanish.
In the analysis of MHM this eigenvalue occurs only at real critical points with both columns nonzero, where $\sigma>\gamma_p,\gamma_q$, so that it is always positive.
In the complex world, however, a product-type critical point whose $p$-th row is real and whose $q$-th row is purely imaginary (invisible in the real world) merges, in a pitchfork, with two points of reflection blocks.
The example of Figure~\ref{fig:pitch} ($\lambda=(1,-2+\varepsilon)$, weights $(2,1)$) is precisely the real MHM setting with, for instance, $C=\diag(\sigma_0-1,\ \sigma_0+2-\varepsilon)$ and $N=\diag(2,1)$.
\textbf{The behaviour of the real gradient flow does not change at all across this wall}, yet the configuration of complex critical points, and hence the Stokes coefficients and the monodromy (Section~\ref{sec:monodromy}), do change.
In other words, the minor component flow of MHM possesses, at real parameters, a ``hidden bifurcation'' that real analysis alone cannot detect.

\subsection{Spurious critical points are non-real critical points that have become real}\label{sec:MHMspurious}

MHM first considered the cost with penalty term $\|I-X^{\top}X\|^2$,
\[
  \tilde f(X)=\tr\bigl(CXNX^{\top}\bigr)+\sigma\bigl\|I-X^{\top}X\bigr\|^2
\]
(their equation (4)), showed in their Appendix A that it may have ``spurious critical points unrelated to the eigenvectors of $C$'', and modified the penalty term to $\frac\sigma4\|N-X^{\top}X\|^2$ (equation (5); the $I$ inside the penalty is replaced by $N$).
This difference can be explained in the language of this work as follows.

\paragraph{(1) The rank of the coefficient matrix.}
For $C=\diag(\gamma_i)$ the quadratic part has the form $\sum_{i,j}c_{ij}x_{ij}^2$ with coefficients
\[
  \begin{aligned}
  &\text{after the modification: } c_{ij}=(\sigma-\gamma_i)N_{jj}=\lambda_i\mu_j\ \ (\text{rank }1),\\
  &\text{before: } c_{ij}\propto2\sigma-\gamma_iN_{jj}\ \ (\text{rank }2\text{ in general}).
  \end{aligned}
\]
The classification of this work (Lemma~\ref{lem:eig} and what follows) depends entirely on the \textbf{product form (rank $1$)} $c_{ij}=\lambda_i\mu_j$.
The modification of MHM is the operation that restores the product form of the coefficients and thereby brings the cost into the Oja--Brockett family.
The unmodified cost belongs to the family $f_C$ with ``decoupled coefficients'' introduced in Section~\ref{sec:feynman}. (For $k=1$ the coefficients are always of product form, so spurious critical points can arise only for $p\ge2$; the example in the appendix of MHM is indeed $2\times2$.)

\paragraph{(2) Where the proof of Lemma 2 breaks down over $\C$.}
Lemma 2 of MHM proceeds: ``since the right-hand side of $X^{\top}(\sigma I-C)XN=(X^{\top}X)^2$ is symmetric, the left-hand side commutes with $N$ and is therefore diagonal; hence $(X^{\top}X)^2$ is diagonal, \textbf{and so is $X^{\top}X$}.''
The last step is valid because $X^{\top}X$ is a real positive semidefinite matrix (the square root of a positive semidefinite matrix is unique).
For complex $Y$, however, $G=Y^{\top}Y$ is merely a complex symmetric matrix, and
\[
  G=\begin{pmatrix}u&c\\ c&-u\end{pmatrix}\ \Longrightarrow\ G^2=(u^2+c^2)I\ \text{(diagonal)}
\]
shows that \textbf{$G^2$ may be diagonal without $G$ being diagonal}. What is lost in this way are the non-real critical points of the reflection blocks of Proposition~\ref{prop:isotropic} and Theorem~\ref{thm:k2class}.
With rank-one coefficients they satisfy $\tr G=0$ and can therefore never be real (a real $G$ would be positive semidefinite with trace $0$, hence $G=0$).

\paragraph{(3) Numerically.}
For $(n,p)=(2,2)$ the dimension of the Jacobian algebra (Singular) was $25$ both for rank-one coefficients and for general coefficients.
For the unmodified cost with $\gamma=(0.54,1.85)$, $N=\diag(1.91,0.46)$ (normalized to $\sigma=1$), $19$ of the $25$ complex critical points were real, and $8$ of these were spurious, with $G_{12}\ne0$.
Connecting the rank-one coefficients $c_{ij}=(1.6-\gamma_i)N_{jj}$ to the unmodified coefficients along a complex path avoiding the discriminant and tracking the $25$ critical points,
\textbf{the $8$ non-real critical points of the reflection blocks moved exactly onto the $8$ spurious real critical points} (the remaining $17$ are continuations of product-type points, $11$ of them real).
Thus the spurious critical points of MHM are critical points that were present in the complex world all along and have emerged into the real world because the product structure of the coefficients was broken.
The number of spheres in the bouquet does not change; what changes is which spheres are visible from the real world.

\subsection{PCA and MCA are two real slices of one complex function}\label{sec:MHMwick}

Replacing $Y$ by $\sqrt{-1}\,Y$ sends $G\mapsto-G$, $\tr(G^2)\mapsto\tr(G^2)$ and $\tr(Y^{\top}AYD)\mapsto-\tr(Y^{\top}AYD)$; hence
\begin{equation}
  f_{A,D}\bigl(\sqrt{-1}\,Y\bigr)=f_{-A,D}(Y). \label{eq:wick}
\end{equation}
Regarding $f_{A,D}$ as a single holomorphic function on $\C^{nk}$:
\begin{itemize}
\item its restriction to the real space $\R^{nk}$ is $f_{A,D}$ itself, whose minimum consists of the eigenvectors of the \textbf{largest} eigenvalues of $A$ (PCA);
\item its restriction to the imaginary space $\sqrt{-1}\,\R^{nk}$ is $f_{-A,D}$, whose minimum consists of the eigenvectors of the largest eigenvalues of $-A$, that is, of the \textbf{smallest} eigenvalues of $A$ (MCA).
\end{itemize}
Consequently \textbf{PCA and MCA are two real slices of one and the same complex function}, sharing the set of critical points ($\mu(n,k)$ of them), the bouquet, the vanishing cycles and the discriminant.
Among the product-type critical points, those using only rows with positive $\lambda_a$ lie on the real space, those using only rows with negative $\lambda_a$ lie on the imaginary space, and those mixing both, together with the points of reflection blocks, lie on neither.
The duality noted by MHM, that ``replacing $C$ by $-C$ gives the principal component flow'', is this ``exchange of slices''.

\paragraph{Partition functions and the Gauss--Manin system.}
With $Z_A(s)=\int_{\R^{nk}}e^{-sf_{A,D}}dY$, \eqref{eq:wick} gives
\[
  \int_{\sqrt{-1}\,\R^{nk}}e^{-sf_{A,D}(Y)}\,dY=(\sqrt{-1})^{nk}\,Z_{-A}(s).
\]
Since $e^{-sf}$ decays rapidly at both ends of either contour, the integration-by-parts relations (the Gauss--Manin system, Section~\ref{sec:GMgeneral}) hold on both.
Hence \textbf{$Z_A$ and $Z_{-A}$ are two solutions of the same Gauss--Manin system}.
For example, for $k=1$, $Z(-c)$ also satisfies Stein's partial differential equation \eqref{eq:steinpde} (the equation is invariant under $c\mapsto-c$).
For the indefinite $c=(0.9,-0.4)$ and $s=1.3$ we checked that the residual of \eqref{eq:steinpde} is below $10^{-15}$ for both $Z(c)$ and $Z(-c)$.
Moreover, the scaling law (Proposition~\ref{prop:scaling}) gives $Z_A(s)=s^{-nk/4}\Phi(\sqrt s)$ with $\Phi(x)=Z_1(1;xA,D)$ an entire function of $x$; so, as $s$ goes once around the origin, $\sqrt s\mapsto-\sqrt s$, and
\[
  Z_A\bigl(e^{2\pi\sqrt{-1}}s\bigr)=e^{-\pi\sqrt{-1}\,nk/2}\,Z_{-A}(s).
\]
\textbf{Analytic continuation of the PCA partition function around the high-temperature point ($s=0$, $\hbar=\infty$) yields the MCA partition function}.
At low temperature ($s\to\infty$), $Z_A$ is dominated by the exponential factor $e^{-sf(p_{\mathrm{PCA}})}$ of the PCA minimum and $Z_{-A}$ by that of the MCA minimum.
While $s$ goes once around, the dominant exponential factors are exchanged; this is one manifestation of the Stokes phenomenon (Section~\ref{sec:stokes}).
In the language of thimbles, both $\R^{nk}$ and $\sqrt{-1}\,\R^{nk}$ decompose as integral combinations of the thimbles $J_p$ (Definition~\ref{def:thimble}), and the difference between PCA and MCA is the difference of the coefficients.

\subsection{Summary: principal and minor component flows from the viewpoint of singularities}

\begin{center}
\small
\begin{tabular}{@{}p{0.3\textwidth}p{0.3\textwidth}p{0.32\textwidth}@{}}
\toprule
Phenomenon (MHM) & As seen in the real world & Meaning in the complex world (singularities, bouquets)\\
\midrule
Columns shrink to $0$ as $\sigma$ decreases & Critical points disappear & They become purely imaginary through a pitchfork; $\mu(n,k)$ is invariant\\
Hypotheses A3--A5 & Technical assumptions of the analysis & Complement of the real components of the discriminant\\
Recommended range $\gamma_p<\sigma<\gamma_{p+1}$ & Fewer unstable critical points & Principal-side critical points are expelled into the imaginary world\\
$N_{ii}(\sigma-\gamma_i)+N_{jj}(\sigma-\gamma_j)$ in Prop.~6 & Always positive & New component of the discriminant, reachable with real parameters; a hidden pitchfork occurs there\\
Spurious critical points of the penalty $\|I-X^{\top}X\|^2$ & Critical points unrelated to eigenvectors & Non-real critical points (reflection blocks) that have become real\\
$C\to-C$ gives the principal flow & A different flow & Real and imaginary slices of one complex function; the partition functions solve the same Gauss--Manin system and are exchanged by the monodromy around $s=0$\\
\bottomrule
\end{tabular}
\end{center}

\section{Matrix equations with a constant term: the gradient map, the bifurcation set, the Galois group}\label{sec:tilt}

So far we have studied the equilibrium equation $AXD-XDX^{\top}AX=0$.
Here we consider the cubic matrix equation with a \textbf{constant term} $C\in\R^{n\times k}$,
\begin{equation}
  C+AXD-XDX^{\top}AX=0, \label{eq:tiltX}
\end{equation}
and the flow $\dot X=C+AXD-XDX^{\top}AX$ having its solutions as equilibria.
The constant term applies a constant ``external force'' to the state, independent of the data ($A$) and the weights ($D$); it appears in biased learning rules and in eigenvalue computations with external input.
To state the conclusion first: \textbf{a constant term is equivalent to adding a linear term to the potential (a tilt); consequently the set of equilibria is described as a fibre of the gradient map $\nabla f$, and its relation to the space of coefficients by the singularity theory of Lagrangian maps}.
Moreover, whereas the solutions of the equation without constant term can be written using square roots only (Theorem~\ref{thm:k2class}), with a constant term the solutions \textbf{can in general no longer be expressed by radicals} (Theorem~\ref{thm:galois}).

\subsection{The constant term is a linear term; equilibria are fibres of the gradient map}

\begin{prop}[Constant term $=$ tilt]\label{prop:tilt}\proved\
Let $A,D$ be positive definite symmetric matrices and put $Y=A^{1/2}XD^{1/2}$, $H=A^{1/2}CD^{1/2}$. Then the flow \eqref{eq:tiltX} becomes
\[
  \dot Y=H+AYD-YY^{\top}Y=-\nabla f_H(Y),\qquad f_H(Y)=f(Y)-\tr(H^{\top}Y),
\]
where $f(Y)=\tfrac14\tr\bigl((Y^{\top}Y)^2\bigr)-\tfrac12\tr(Y^{\top}AYD)$ is the potential of Theorem~\ref{thm:euclid}.
Hence the solutions of \eqref{eq:tiltX} correspond bijectively to the fibre $\nabla f^{-1}(H)$ of the gradient map $\nabla f\colon\R^{nk}\to\R^{nk}$ over $H$.
\end{prop}
\begin{proof}
Substitute into $\dot Y=A^{1/2}\dot XD^{1/2}$ and use $A^{1/2}XDX^{\top}AXD^{1/2}=YY^{\top}Y$ (the same computation as in Theorem~\ref{thm:euclid}). Also $\nabla_Y\tr(H^{\top}Y)=H$.
\end{proof}

\paragraph{The Lagrangian viewpoint.}
$\Lambda_f=\{(Y,\nabla f(Y))\}\subset T^*\R^{nk}$ is a Lagrangian submanifold (because the Hessian is symmetric), and the projection to momenta $(Y,P)\mapsto P$ is the gradient map $\nabla f$:
the \textbf{Lagrangian map} with generating function $f$~\cite{Arnold67,Duistermaat74}.
The constant term $H$ plays the role of a value of the ``momentum'', and solving \eqref{eq:tiltX} is nothing but finding a fibre of the Lagrangian map.
The singular set of this map (the \textbf{caustic}) is
\[
  \Sigma=\{Y:\det\Hess f(Y)=0\},
\]
and its image $\nabla f(\Sigma)$ is the set of constant terms at which the number or the stability of the solutions changes.
In the complex world we also add the set $J$ of points at which $\nabla f$ is not proper (Jelonek~\cite{Jelonek}) and call
\[
  \Delta=\nabla f(\Sigma_{\C})\cup J\subset\C^{nk}
\]
the \textbf{bifurcation set}. $\Delta$ is a proper algebraic subset.

\begin{thm}[Number of solutions]\label{thm:tiltcount}\proved\
\begin{enumerate}
\item \textbf{(Real solutions, all $(n,k)$.)} If $H\in\R^{nk}$ does not lie in $\nabla f(\Sigma)$, the real solutions are finite in number and
      \[
        \sum_{Y:\ \nabla f(Y)=H}(-1)^{\ind Y}=1 .
      \]
      In particular there is at least one real solution, and their number is odd.
\item \textbf{(Complex solutions.)} If $f$ is tame (all $n$ with $k=1$, and $(2,2)$) and $H\notin\Delta$, there are exactly $\mu(n,k)$ complex solutions, all nondegenerate.
      Moreover $J=\emptyset$ for $k=1$.
\end{enumerate}
\end{thm}
\begin{proof}
(1) For real $Y$, $\langle Y,\nabla f(Y)\rangle=\tr(G^2)-\tr(Y^{\top}AYD)\ge\|Y\|^4/k-c\|Y\|^2$; hence $\nabla f$ is proper, and the linear homotopy $t\nabla f+(1-t)\mathrm{id}$ joining $\nabla f$ to the identity has no zeros on a sufficiently large sphere.
Thus $\nabla f$ has degree $1$, and at a regular value $H$ the degree equals $\sum\operatorname{sign}\det\Hess f(Y)=\sum(-1)^{\ind Y}$.
(2) By Lemma~\ref{lem:criterion}, tameness gives $\mu=d$, where $d$ is the number of points of a generic fibre.
By Jelonek's theorem~\cite{Jelonek}, for $H\notin J$ the number of points of the fibre counted with multiplicity is $d$, and for $H\notin\nabla f(\Sigma_{\C})$ they are all nondegenerate.
That $J=\emptyset$ for $k=1$: $\nabla f(y)_i=y_i(q-c_i)$ with $q=\sum y_m^2$. If $\nabla f$ stayed bounded as $\|y\|\to\infty$, each growing component $y_i$ would require $q\to c_i$; as the $c_i$ are distinct only one component can grow, and then $q\sim y_i^2\to\infty$, a contradiction.
\end{proof}
\noindent
\textbf{Numerical check}: for $(2,2)$, $\lambda=(3,1)$, $\mu=(2,1)$ and four random choices of $H$ (of varying size), there were always $25$ complex solutions, with $17,3,1,3$ real ones, and $\sum(-1)^{\ind}=1$ held in every case.
The larger $H$, the fewer the real solutions: under a strong external force the state is essentially uniquely determined.

\subsection{\texorpdfstring{$k=1$}{k=1}: a complete description by the secular equation}

For $k=1$, with $c_i=\lambda_i\mu_1$, the equation reads $y_i(q-c_i)=h_i$ ($q=|y|^2$); it has the same ``secular equation'' structure as trust-region methods and the problem of stationary values of a quadratic function on a sphere (Forsythe--Golub~\cite{ForsytheGolub}).

\begin{thm}[Secular equation]\label{thm:secular}\proved\
Let $c_1<\dots<c_n$ be nonzero and let all $h_i$ be nonzero.
\begin{enumerate}
\item The equilibria correspond bijectively, via $y_i=h_i/(q-c_i)$, to the roots $q$ of the polynomial of degree $2n+1=\mu(n,1)$
      \[
        P(q)=q\prod_{i=1}^n(q-c_i)^2-\sum_{i=1}^nh_i^2\prod_{j\ne i}(q-c_j)^2 .
      \]
\item In terms of the secular function $\varphi(q)=q-\sum_ih_i^2/(q-c_i)^2$ (so that $P=\varphi\prod(q-c_i)^2$), the Hessian determinant and the index at an equilibrium are
      \[
        \det\Hess f_H=\prod_{i=1}^n(q-c_i)\cdot\varphi'(q),\qquad
        \ind=\#\{i:c_i>q\}-[\varphi'(q)<0]
      \]
      (where $[\ \cdot\ ]$ is $1$ if the condition holds and $0$ otherwise).
\item There is exactly one real root in $(c_n,\infty)$, and either $0$ or $2$ in each of $(-\infty,c_1)$ and $(c_i,c_{i+1})$.
      Hence the number of real equilibria is $1+2m$ ($0\le m\le n$), and the indices of a pair appearing together are $(j-1,j)$, where $j$ is the number of $c_i$ to the right of the interval.
\item The global minimum is unique and corresponds to the root in $(c_n,\infty)$.
\end{enumerate}
\end{thm}
\begin{proof}
(1) Substituting $y_i=h_i/(q-c_i)$ into $q=\sum y_i^2$ gives $\varphi(q)=0$; since $h_i\ne0$ forces $q\ne c_i$, the correspondence is bijective.
(2) $\Hess f_H=\diag(q-c_i)+2yy^{\top}$, and the matrix determinant lemma gives $\det=\prod(q-c_i)(1+2\sum y_i^2/(q-c_i))$; substituting $y_i^2=h_i^2/(q-c_i)^2$ yields $1+2\sum h_i^2/(q-c_i)^3=\varphi'(q)$.
A positive rank-one perturbation decreases the number of negative eigenvalues by $0$ or $1$, and it decreases it exactly when the determinant changes sign, that is, when $\varphi'<0$.
(3) Since $\varphi''=-6\sum h_i^2/(q-c_i)^4<0$, $\varphi$ is concave on each interval and tends to $-\infty$ at the poles. Hence the bounded intervals and $(-\infty,c_1)$ contain $0$ or $2$ roots ($\varphi'>0$ at the left one, $\varphi'<0$ at the right one), while on $(c_n,\infty)$ we have $\varphi'>0$ and $\varphi$ increases from $-\infty$ to $+\infty$, so there is exactly one root. The indices follow from (2).
(4) The global minimum $y$ is also a minimum on the sphere $|y|^2=q$. The multiplier condition for minima of a quadratic function on a sphere (\cite{ForsytheGolub}) gives $\diag(q-c_i)\succeq0$, i.e.\ $q\ge c_n$, and $q>c_n$ if $h_n\ne0$; that interval contains only one root.
\end{proof}
\noindent
Example: for $c=(1,2.3,3.1)$, $h=(0.4,-0.3,0.25)$ the roots of $P$ are $3.242,\,2.948,\,2.500,\,2.082,\,1.360$ and a complex-conjugate pair, with indices $0,0,1,1,2$ in this order; the formula of (2) agreed with numerical computation.
There are two minima ($q=3.242$ and $2.948$), and the global minimum is the root in $(c_3,\infty)$.

\paragraph{Degree of the bifurcation set.}
With $u_i=h_i^2$, $P$ is linear in $u$, so the set $D$ of $u$ for which $P$ has a double root is a ruled variety, the union over $t$ of the solution sets of the two linear equations $P(t)=P'(t)=0$.

\begin{prop}\label{prop:discdeg}\proved\
For $n\ge2$ and generic $c$, the discriminant of $P$ in $q$ factors, as a polynomial in $u$, as $u_1\cdots u_n\cdot R(u)$, where $R$ is irreducible of degree $3n-2$.
The factors $u_i=0$ are spurious ($q=c_i$ becomes a double root, but the two corresponding equilibria $y_i=\pm\sqrt{c_i-\sum_{j\ne i}y_j^2}$ are distinct); the true bifurcation set is $\{R(h_1^2,\dots,h_n^2)=0\}$, of degree $6n-4$ in $h$.
\end{prop}
\begin{proof}[Proof and verification]
Over $t\notin\{c_i\}$, $I=\{(t,u):P(t)=P'(t)=0\}$ is the common zero set of two linear forms in $u$ (with coefficient vectors $(\prod_{j\ne i}(t-c_j)^2)_i$ and their $t$-derivatives, which are generically independent for $n\ge2$); thus it is a family of $(n-2)$-dimensional affine spaces over $\C\setminus\{c_i\}$, and is irreducible. Hence $D=\overline{\pi(I)}$ is an irreducible hypersurface.
On a generic line $u=u^0+su^1$, the double-root condition reads $a(t)-sb(t)=0=a'(t)-sb'(t)$, i.e.\ the Wronskian $ab'-a'b=0$ (of degree $4n-2$); among its roots, the $n$ roots $t=c_i$ come from the spurious components $u_i=0$. Hence $\deg R=3n-2$.
Factoring the discriminant symbolically for $c=(1,2)$, $(1,3)$, $(1,\frac52,4)$ gave irreducible factors of degrees $4,4,7$, in agreement with $3n-2$.
\end{proof}

\subsection{The minimal model \texorpdfstring{$n=2$}{n=2}: cusps and umbilics}

\begin{figure}[t]
\centering
\includegraphics[width=\textwidth]{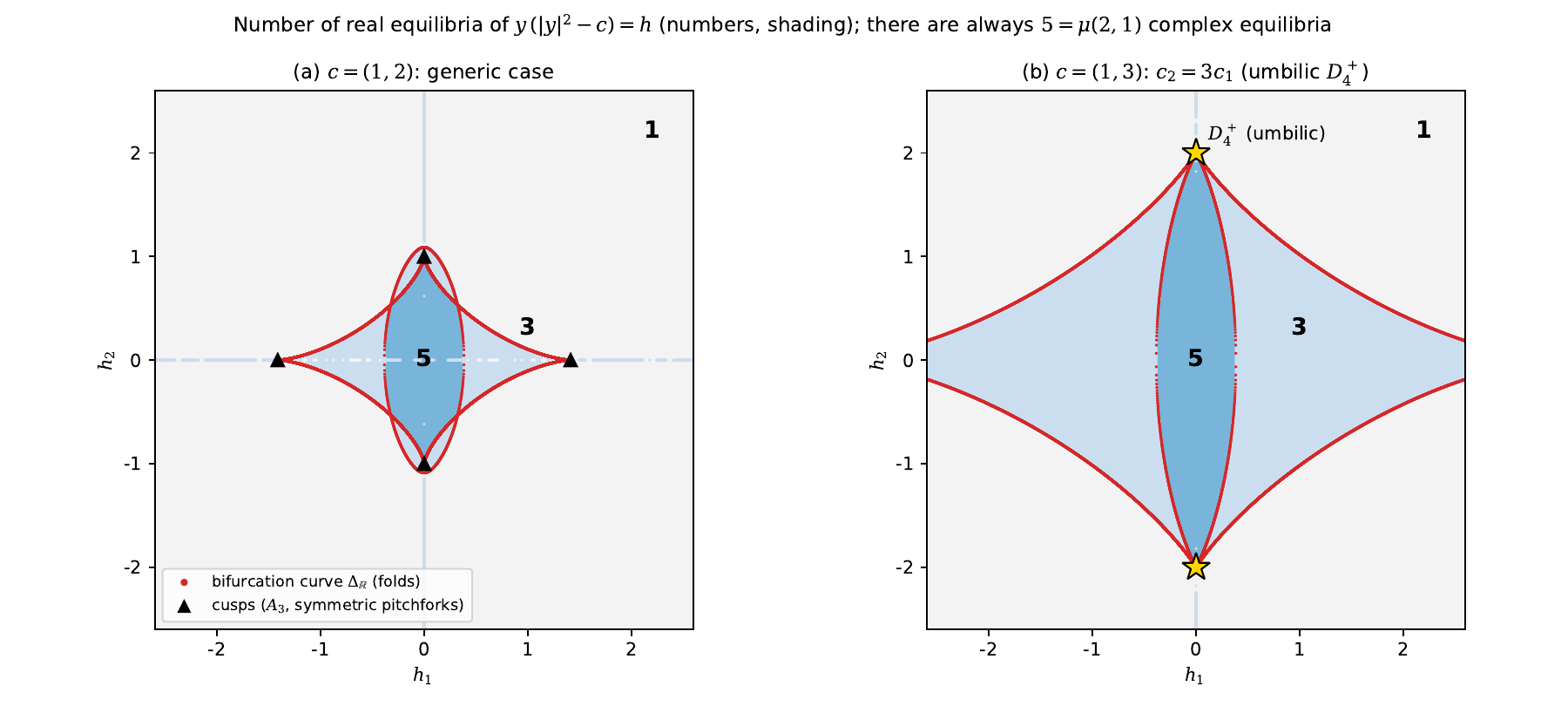}
\caption{The bifurcation curve (red) of the equation with constant term for $k=1$, $n=2$, and the number of real solutions ($1,3,5$). (a) $c=(1,2)$: the only cusps ($\blacktriangle$) are the four points on the coordinate axes; the off-axis cusps are complex. (b) $c=(1,3)$: a pair of off-axis cusps merges with a cusp on the axis to form $D_4^+$ ($\star$).}
\label{fig:tilt}
\end{figure}

\begin{thm}[Singularities of the bifurcation curve for $n=2$]\label{thm:umbilic2}\proved\
Let $k=1$, $n=2$, with $c_1\ne c_2$ nonzero.
\begin{enumerate}
\item The cusps of the bifurcation curve $\Delta$ (points where $P$ has a triple root; Lagrangian singularity $A_3$) are as follows.
      \begin{itemize}
      \item The points on the coordinate axes $(h_1,h_2)=(0,\pm\sqrt{c_1}\,|c_1-c_2|)$ and $(\pm\sqrt{c_2}\,|c_1-c_2|,0)$: pitchfork bifurcations under the symmetry $y_i\mapsto-y_i$ preserved by $h_i=0$.
      \item Four points off the axes: $q=\frac{c_1+c_2}4$ and
            \[
              h_1^2=\frac{(3c_1-c_2)^4}{512(c_1-c_2)},\qquad h_2^2=\frac{(3c_2-c_1)^4}{512(c_2-c_1)} .
            \]
            If $c_1<c_2$ then $h_1^2<0$, so \textbf{these are never real} (except when $c_2=3c_1$).
      \end{itemize}
\item The gradient map $\nabla f$ has a point of Hessian corank $2$ (Lagrangian singularity $D_4$, an umbilic) if and only if $c_2=3c_1$ or $c_1=3c_2$.
      If $c_2=3c_1$, the point is $y=(0,\pm\sqrt{c_1})$, where $\Hess f=0$ and the cubic part is $6\sqrt{c_1}\,v_2(v_1^2+v_2^2)$; its type is $D_4^+$ (hyperbolic umbilic).
      There, the cusp $(0,\pm2c_1^{3/2})$ on the axis and a pair of off-axis cusps merge into one point.
\end{enumerate}
\end{thm}
\begin{proof}
(1) Since $P=P'=P''=0$ is linear in $u$, solving the compatibility condition of three linear equations (a $3\times3$ determinant) for $t$ gives the factor $(t-c_1)^2(t-c_2)^2(4t-c_1-c_2)$. The roots $t=c_i$ give the solutions on the axes, and $t=(c_1+c_2)/4$ gives the values of $u$ above (symbolic computation).
(2) If $\Hess f=\diag(q-c_i)+2yy^{\top}$ has corank $2$, then $\diag(q-c_i)$ is singular, i.e.\ $q=c_l$. If $y_l\ne0$ the matrix determinant lemma makes it nonsingular, so $y_l=0$, and the remaining $1\times1$ block $q-c_m+2y_m^2=3c_l-c_m$ must also vanish. The cubic part follows from $D^3f(v,v,v)=6(y\cdot v)|v|^2$. Since $v_2(v_1^2+v_2^2)$ has exactly one real linear factor, the type is $D_4^+$~\cite{AGZV}.
\end{proof}
\noindent
\textbf{Relation with the minimal model of Hessian--Maslov geometry.}
The minimal model in $X$-coordinates, $f(\xi)=-\frac12\xi^{\top}A^2\xi+\frac14(\xi^{\top}A\xi)^2$, becomes the $f$ above (with $c=\lambda$) under $y=A^{1/2}\xi$.
Hence the condition $\lambda_2=3\lambda_1$ and the location $\xi=(0,\pm1/\sqrt3)$ observed as ``cusps of the caustic curve''~\cite{YoshizawaMaslov} are exactly the $D_4^+$ points ($y=(0,\pm\sqrt{\lambda_1})$) of Theorem~\ref{thm:umbilic2}(2).
That condition is thus explained as the \textbf{condition for the codimension-$3$ singularity $D_4$ of a Lagrangian map to appear in a one-parameter family}. Figure~\ref{fig:tilt} shows the bifurcation curve and the number of real solutions.

\begin{thm}[The ``factor-three rule'' for umbilics, $k=1$, general $n$]\label{thm:threefold}\proved\
For $k=1$, the set of corank-$2$ points of $\nabla f$ is
\[
  \mathcal U=\bigcup_{l=1}^n\Bigl\{y:\ y_l=0,\ \ |y|^2=c_l,\ \ 1+2\sum_{m\ne l}\frac{y_m^2}{c_l-c_m}=0\Bigr\},
\]
of codimension $3$ (nonempty for $n\ge3$). Real points exist if and only if for some $l$ (with $c_l>0$)
\[
  \exists m:\ c_l<c_m\le3c_l\qquad\text{and}\qquad\exists m':\ c_{m'}<c_l\ \text{or}\ c_{m'}\ge3c_l
\]
(when $c_m=3c_l$ one may take $m'=m$).
\end{thm}
\begin{proof}
As in the proof of Theorem~\ref{thm:umbilic2}(2), corank $2$ forces $q=c_l$, $y_l=0$, and the singularity of the remaining block $\diag(c_l-c_m)+2y'y'^{\top}$, i.e.\ $1+2\sum y_m^2/(c_l-c_m)=0$.
Real points: the existence of $w_m=y_m^2/c_l\ge0$ with $\sum w_m=1$ and $\sum w_m/(c_l-c_m)=-1/(2c_l)$ is equivalent to $-1/(2c_l)$ lying in the convex hull of $\{1/(c_l-c_m)\}$; writing this out gives the condition above.
\end{proof}
\noindent
\textbf{Technical remark (comparison with Thom polynomials).}
The closure of the Lagrangian singularity $D_4$ is the degeneracy locus of corank $\ge2$ of a symmetric matrix, and its class is given by the Harris--Tu formula for degeneracy loci of symmetric matrices~\cite{HarrisTu} (the first example of a Lagrangian Thom polynomial, \cite{KazarianSurvey,MikoszPragaczWeber}).
For a general $N\times N$ symmetric matrix with quadratic entries, the corank $\ge2$ locus is predicted to have degree $2^3\binom{N+1}3$ ($32$ for $N=3$).
For Oja--Brockett, however, $\mathcal U$ is, for each $l$, the intersection of two quadric hypersurfaces and one hyperplane (degree $4$), so its total degree is only $4n$ ($12$ for $n=3$).
\textbf{This discrepancy is a quantitative expression of the fact that the potential is not a general quartic but has a strong symmetry through $q=|y|^2$.} The Thom polynomial gives the ``prediction for the generic case'', and the deviation from it serves as a yardstick for the speciality of the structure. The deviation splits into a part due to the isotropic leading term ($32\to20$) and a part due to the absence of cubic terms ($20\to12$) (Section~\ref{sec:thomOB}).

\subsection{The Galois group: the constant term destroys solvability by radicals}

The solutions of the equation without constant term ($H=0$) could be written by iterated square roots only, like $\pm\sqrt{\lambda_a\mu_j}$ and the block solutions of Theorem~\ref{thm:k2class}; that is, the Galois group is solvable (a $2$-group). A constant term changes the situation completely.

\begin{thm}[Galois group of the equation with constant term]\label{thm:galois}\proved\
\begin{enumerate}
\item \textbf{(All $(n,k)$.)} The monodromy group of the fibre $\nabla f^{-1}(H)$ with respect to $H$ (the permutation of solutions as $H$ goes around loops in $\C^{nk}\setminus\Delta$) is transitive.
      In particular, there is no way to distinguish the solutions from one another by rational expressions in the coefficients $(A,D,C)$ (a formula for one solution yields all the others by analytic continuation).
\item \textbf{($k=1$.)} For generic $c$, the Galois group of the equation over $\C(h)$ is the symmetric group $S_{2n+1}=S_{\mu(n,1)}$.
      In particular, for $n\ge2$ the solutions of the equation with constant term \textbf{cannot be expressed by radicals in the coefficients}.
\item \textbf{(Rational examples.)} For $c=(1,2)$, $h=(\frac12,\frac13)$, $P$ is an irreducible quintic over $\Q$ with three real roots, and its Galois group is $S_5$.
      For $c=(1,\frac{23}{10},\frac{31}{10})$, $h=(\frac25,-\frac3{10},\frac14)$ it is an irreducible septic with five real roots, and its Galois group is $S_7$.
\end{enumerate}
\end{thm}
\begin{proof}
(1) The total space of the covering $\{Y:\nabla f(Y)\notin\Delta\}\to\C^{nk}\setminus\Delta$ is $\C^{nk}$ minus a proper algebraic subset, hence connected; the monodromy group of a connected covering is transitive.
(2) By Harris~\cite{Harris79}, the Galois group coincides with the geometric monodromy group. For $k=1$ the equilibria correspond bijectively to the roots of $P$, so it suffices to consider the monodromy of these roots.
The fundamental group of $\C^n\setminus\Delta$ is generated by small loops (meridians) around the irreducible components of $\Delta$ (Zariski's argument by restriction to a generic line).
As in the proof of Proposition~\ref{prop:discdeg}, at a generic point of $D$ the polynomial $P$ has exactly one simple double root (a fold), and $u_i\ne0$. Since $h\mapsto u=h^2$ is finite, a generic point of each irreducible component of $\Delta$ has the same property.
A meridian around a fold acts as the transposition of two roots. The monodromy group is therefore generated by transpositions and is transitive by (1). A transitive permutation group generated by transpositions is the full symmetric group; hence it is $S_{2n+1}$.
(3) If an irreducible polynomial of prime degree $p$ has exactly two non-real roots, its Galois group is transitive (contains a $p$-cycle) and complex conjugation is a transposition, so the group is $S_p$. Irreducibility and the number of real roots were checked by symbolic computation.
\end{proof}
\noindent
\textbf{Evidence for $(2,2)$.} For $\lambda=(3,1)$, $\mu=(2,1)$ and $H$ with entries $(\frac13,\frac27,-\frac15,\frac3{11})$, the eliminant of the lexicographic Gr\"obner basis computed by Singular has degree $25=\mu(2,2)$ and is irreducible over $\Q$.
It follows that the Galois group over $\Q$ acts transitively on the $25$ solutions.

\begin{conj}\label{conj:galois}
For general $(n,k)$, the Galois group of $\nabla f^{-1}(H)$ is the symmetric group $S_{\mu(n,k)}$.
\end{conj}
\noindent
\textbf{Meaning.} For $H=0$, the group of signs $(\Z/2)^{\cdots}$ and the symmetry of the reflection blocks constrain the solutions strongly, and the Galois group is small (solvable).
The constant term breaks these symmetries and raises the Galois group to the largest possible group $S_\mu$.
\textbf{The number of spheres in the bouquet, $\mu(n,k)$, is a topological quantity unchanged by the constant term, and the Galois group acts on these $\mu$ objects as fully as permutations can.}
This provides a concrete and computable starting point for a ``noncommutative Galois theory'' of nonlinear equations with matrix coefficients.

\section{Maslov indices: real walls, complex discriminants, degenerate eigenvalues}\label{sec:maslov}

\subsection{Definition and H\"ormander's formula}

Consider a branch $Y(s)$ of equilibria moving along a parameter $s$. The signed number of times the family of Lagrangian planes $\{(\delta Y,\Hess f(Y(s))\,\delta Y)\}$ meets the ``vertical plane'' (the Maslov cycle) is the \textbf{Maslov index}~\cite{Arnold67,Hormander71}.
If the Hessian is nondegenerate at the endpoints, H\"ormander's formula expresses it as a change of signature; in this work we fix the sign by
\[
  \mathrm{Mas}(Y;s_0\to s_1)=\ind Y(s_1)-\ind Y(s_0)\quad\Bigl(=-\tfrac12\bigl(\operatorname{sgn}\Hess(s_1)-\operatorname{sgn}\Hess(s_0)\bigr)\Bigr),
\]
that is, \textbf{$+1$ each time an eigenvalue of the Hessian crosses zero from positive to negative}.
For the gradient flow, the Maslov index counts ``how many times, and in which direction, stability has been lost''.

\paragraph{Technical remark.} Arnold~\cite{Arnold67} showed that the Maslov class of a Lagrangian submanifold $\Lambda$ is dual to the singular set of the projection (the caustic, the closure of $\Sigma^1$); this is the first example of a Thom polynomial (the Thom polynomial of the Lagrangian singularity $A_2$).
Since $\Lambda_f\cong\R^{nk}$ is contractible, the Maslov index of a closed loop is $0$; what is meaningful is \textbf{the Maslov index of families obtained by varying the parameters (the coefficients $A,D$ and the constant term $H$)}.

\subsection{Main theorem: walls of codimension $2$ and walls of codimension $1$}

We take as parameter space not only diagonal coefficient matrices but \textbf{all positive definite symmetric matrices} $(A,D)\in\mathrm{Sym}^+_n\times\mathrm{Sym}^+_k$.
Since $Y\mapsto UYV$ ($U,V$ orthogonal) transforms $f$ according to $(A,D)\mapsto(UAU^{\top},V^{\top}DV)$, the properties of equilibria depend only on the eigenvalues.

\begin{thm}[Dichotomy of Maslov indices and monodromy]\label{thm:maslovdich}\proved\
Let $W=\{(A,D):A\text{ or }D\text{ has a repeated eigenvalue}\}$.
\begin{enumerate}
\item If $(A,D)\notin W$, all real critical points are nondegenerate. Hence the real critical points form an unramified covering of $\mathrm{Sym}^+_n\times\mathrm{Sym}^+_k\setminus W$ (of degree $N_c(n,k)$).
\item $W$ has codimension $2$ (von Neumann--Wigner~\cite{vNW}). Its complement is therefore connected, and \textbf{along a generic path the Maslov index of every branch is $0$}: the indices (the ranks of the arrangements) do not change.
\item The monodromy along a loop around $W$ only causes sign reversals of eigenvectors ($Y\mapsto$ change of signs column by column); it never exchanges the ranks of arrangements (Section~\ref{sec:monodromy}).
\item Restricted to commuting families (families diagonalized simultaneously), $W$ becomes the codimension-$1$ walls $\{\lambda_a=\lambda_b\}$, $\{\mu_j=\mu_l\}$. On crossing a wall, the Maslov index of the branch $Y_{(J,a)}$ is
      \begin{itemize}
      \item at $\lambda_a=\lambda_b$: $\pm1$ if exactly one of $a,b$ is used or both are used, and $0$ if neither is used;
      \item at $\mu_j=\mu_l$: $\pm1$ if at least one of the columns $j,l$ is used, and $0$ if both are zero columns;
      \end{itemize}
      the sign is determined by the increase or decrease of the index of Proposition~\ref{prop:index} (the change in the number of inversions of the arrangement).
\item When $A$ is indefinite (the minor component flow of Section~\ref{sec:MHM}), a real wall $\{\lambda_a=0\}$ of codimension $1$ appears.
      The branches using the $a$-th row leave for the imaginary world through a pitchfork, and the Maslov index of a branch not using the $a$-th row equals its number $k-r$ of zero columns ($k$ at the origin).
      On the new component $\{\lambda_p\mu_j+\lambda_q\mu_l=0\}$ of the discriminant, by contrast, \textbf{no real branch degenerates} (Maslov index $0$), yet complex critical points merge and the monodromy is nontrivial.
\end{enumerate}
\end{thm}
\begin{proof}
(1) After orthogonal diagonalization, the factors of Theorem~\ref{thm:linearization} are $-\lambda_b\mu_j$, $\lambda_{a(l)}(\mu_l-\mu_j)$, $2\lambda_{a(j)}\mu_j$, $\mu_j(\lambda_{a(j)}-\lambda_b)$ and $(\lambda_p\mu_j+\lambda_q\mu_l)(\lambda_p-\lambda_q)(\mu_j-\mu_l)$.
In the positive definite case the first three and $\lambda_p\mu_j+\lambda_q\mu_l$ never vanish, so degeneration occurs only when eigenvalues coincide.
(2) In the space of symmetric matrices, the set where two eigenvalues coincide has codimension $2$~\cite{vNW}. The complement of a codimension-$2$ set is connected, and along paths in it the Hessian does not degenerate, so the index is constant.
(3) The eigenvalues can be ordered continuously by size, and the eigenvectors can be chosen continuously up to sign; hence the label of a branch (which eigenvalue is used for which column) is preserved, and only signs can change.
(4) Count those factors of Theorem~\ref{thm:linearization} that change sign at the wall.
(5) As $\lambda_a\to0$, only the factors $-\lambda_a\mu_j$ ($j$ a zero column) change sign, and there are $k-r$ of them. For $\lambda_p\mu_j+\lambda_q\mu_l=0$ to occur on a real branch one needs $\lambda_p,\lambda_q>0$, in which case the sum is positive.
\end{proof}
\noindent
\textbf{What we learn.}
(i) ``Crossings'' of eigenvalues and the resulting exchanges of arrangements occur only when the coefficients are restricted to commuting families; generic time evolution produces avoided crossings, whose coupling constants are given explicitly in~\cite{YoshizawaMaslov}.
(ii) The only walls that genuinely produce Maslov indices in codimension $1$ are those where an eigenvalue of $A$ crosses $0$; there, $k$ modes cross zero simultaneously.
(iii) The new component of the discriminant is ``invisible in the real world but a genuine wall in the complex world'', which clarifies the division of labour between the Maslov index (a real invariant) and the monodromy (a complex invariant):
\textbf{real walls are measured by Maslov indices, complex walls by Picard--Lefschetz transformations (reflections in vanishing cycles).}

\subsection{Maslov indices under variation of the constant term}

By Theorem~\ref{thm:secular}, for $k=1$ the Maslov index along a branch can be computed completely.

\begin{cor}\label{cor:maslovtilt}\proved\
Let $k=1$ and let $h(s)$ be a path along which no $h_i$ vanishes. The branch $q(s)$ of equilibria does not cross the poles $c_i$, so
\[
  \mathrm{Mas}=\#\{\text{sign changes of }\varphi'\text{ from positive to negative}\}-\#\{\text{from negative to positive}\}
\]
($\varphi'$ evaluated along the branch; by the index formula of Theorem~\ref{thm:secular}(2)). The sign of $\varphi'$ changes only when $q(s)$ passes through a double root (the bifurcation set $\Delta$), where a pair of indices $(j-1,j)$ is created or annihilated.
\end{cor}
\noindent
The identity $\sum(-1)^{\ind}=1$ of Theorem~\ref{thm:tiltcount}(1) is the global expression of the fact that such creations and annihilations always involve pairs of adjacent indices.

\section{Time-dependent coefficients: what happens to the state when it passes a degeneracy}\label{sec:slow}

\begin{figure}[t]
\centering
\includegraphics[width=\textwidth]{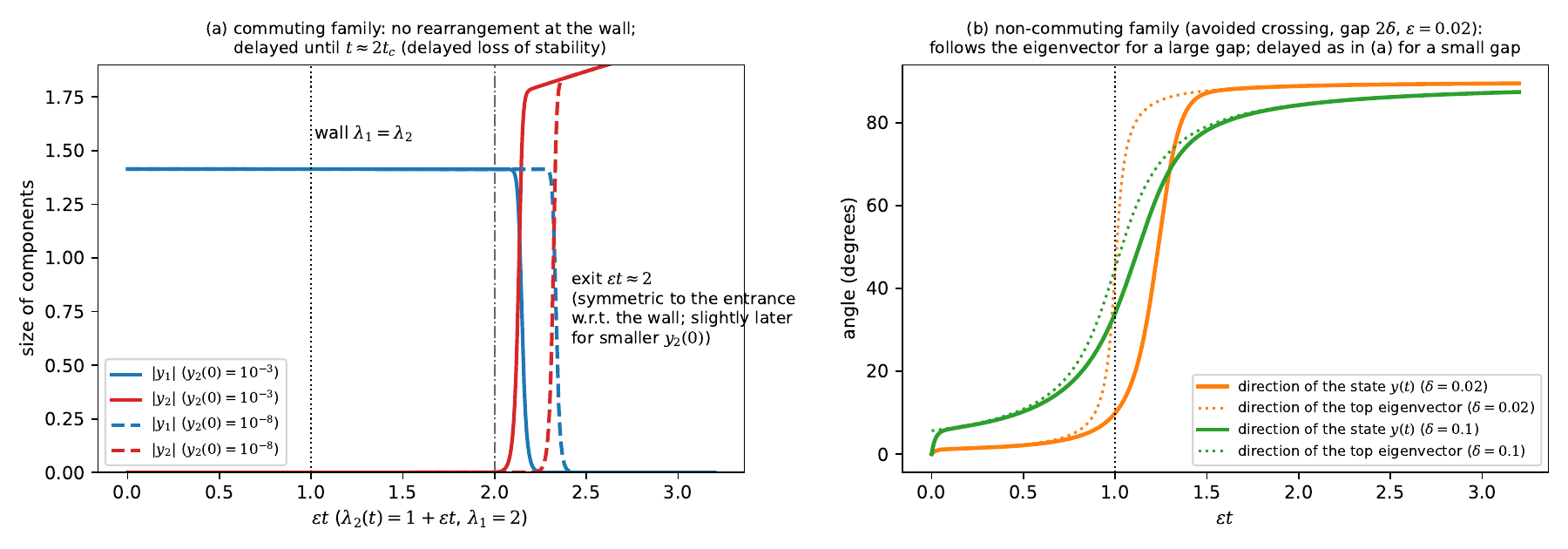}
\caption{The state under time-dependent coefficients ($n=2$, $k=1$, $\varepsilon=0.02$). (a) Commuting family $A=\diag(2,1+\varepsilon t)$: the state remains at the old minimum after passing the wall ($\varepsilon t=1$) and moves to the new minimum at $\varepsilon t\approx2$. (b) Non-commuting family (avoided crossing): direction of the state (solid) and of the top eigenvector (dotted).}
\label{fig:slow}
\end{figure}

When the coefficients $A(t),D(t)$ vary slowly, the solution $Y(t)$ of the flow $\dot Y=A(t)YD(t)-YY^{\top}Y$ follows the branch of minima.
What happens when it passes a degeneracy of the eigenvalues splits into two cases according to the dichotomy of the previous section (Figure~\ref{fig:slow}).

\begin{prop}[Passing a degeneracy]\label{prop:slow}
Let $\varepsilon>0$ be the rate of change.
\begin{enumerate}
\item \textbf{(Tracking.)} If the smallest Hessian eigenvalue along the branch of minima stays $\ge g>0$, then after a sufficiently long time $Y(t)$ stays within $O(\varepsilon/g^2)$ of the branch. \proved\ (A standard singular perturbation argument.)
\item \textbf{(Generic variation: avoided crossings.)} By Theorem~\ref{thm:maslovdich}(2), a generic $A(t)$ avoids crossings of eigenvalues. If the minimal gap is $2\delta$, the eigenvectors rotate over a time of width $\sim\delta/\varepsilon$; for $\varepsilon\ll\delta^2$ the state follows smoothly and the rearrangement takes place continuously, while for $\varepsilon\gtrsim\delta^2$ tracking lags behind. \evidence
\item \textbf{(Commuting variation: delay of loss of stability.)} In a commuting family such as $A(t)=\diag(\lambda_1,\lambda_2(\varepsilon t),\dots)$, when $\lambda_2$ crosses $\lambda_1$ at time $t_c$, the branch of minima becomes a saddle at the wall, but the state does not move away at once.
      The transverse component $z$ obeys $\dot z=\mu_j(\lambda_2-\lambda_1)z$; with initial size $z_0$, the time $t_{\mathrm{exit}}$ at which the state moves to the new minimum is determined by
      \[
        \int_{t_0}^{t_{\mathrm{exit}}}\mu_j\bigl(\lambda_2(\varepsilon s)-\lambda_1\bigr)\,ds\approx\log\frac1{z_0} .
      \]
      For a linear crossing, $\varepsilon t_{\mathrm{exit}}\approx\varepsilon t_c+\sqrt{(\varepsilon t_c)^2+2\varepsilon\log(1/z_0)}$, and in the limit of small $z_0$ the rearrangement is delayed \textbf{up to the time symmetric to the entrance time with respect to the wall} ($\approx2t_c-t_0$). \proved\ (Within linearization; rigorous results for analytic systems are due to Neishtadt~\cite{Neishtadt}.)
\item \textbf{(Walls of the minor component flow.)} For $A=\sigma I-C_{\mathrm{MHM}}$ of Section~\ref{sec:MHM} ($C_{\mathrm{MHM}}$ the covariance matrix, with eigenvalues $\gamma_a$; not to be confused with the constant term $C$ of this section), when $\sigma(t)$ crosses $\gamma_a$ downwards, the column using the $a$-th row shrinks continuously to $0$ (a real pitchfork). When it crosses upwards, a new column grows after the same delay as in (3). (If $\sigma$ depends on time, the correspondence $Y=\sqrt\sigma X$ adds a term $\frac{\dot\sigma}{2\sigma}Y$, which is of first order in $\varepsilon$ and does not change the conclusion.)
\end{enumerate}
\end{prop}
\begin{proof}[Computation for (3)]
In a commuting family the subspace $\{y_2=0\}$ is invariant, and solutions in it stay at the old minimum. The transverse linearization is $\dot z=(\lambda_2(\varepsilon t)-|y|^2)z\approx(\lambda_2-\lambda_1)z$.
For $\lambda_2=1+\varepsilon t$, $\lambda_1=2$, $t_0=0$ one has $\log(z/z_0)=\varepsilon t^2/2-t$, and it suffices to solve for the time at which this equals $\log(1/z_0)$.
\end{proof}
\noindent
\textbf{Numerical check}: for $\varepsilon=0.02$ and $z_0=10^{-3}$, $10^{-8}$, the predictions are $\varepsilon t_{\mathrm{exit}}=2.13$, $2.32$, in agreement with the transition times of the numerical solutions (Figure~\ref{fig:slow}(a)).
In a non-commuting family (gap $2\delta$), the state followed the eigenvector for $\delta=0.1$, while for $\delta=0.02$ a delay close to that of (a) remained (Figure~\ref{fig:slow}(b)).
\textbf{The point}: the influence of a degeneracy of the coefficients on the state differs qualitatively according to whether the degeneracy occurs \textbf{within a commuting family (a discontinuous rearrangement with delay)} or \textbf{within a generic family (a continuous rotation)}, and this distinction is precisely the dichotomy of Maslov indices (Theorem~\ref{thm:maslovdich}).

\section{The Oja--Brockett flow in the light of Thom polynomials: prediction, excess, real types}\label{sec:thomOB}

A Thom polynomial expresses, by a universal polynomial in characteristic classes, the class of the locus where singularities of a prescribed type occur for a ``generic map''.
Ohmoto~\cite{Ohmoto2025} surveys the modern picture (Thom polynomials of Lagrangian and Legendrian type, higher Thom polynomials and Chern--Schwartz--MacPherson classes, real Thom polynomials),
and Ohmoto~\cite{Ohmoto2024} proves the existence of universal polynomials for multi-singularities (the Thom--Kazarian principle) for proper maps over algebraically closed fields of characteristic $0$.
The objects of this work lie within this theory in the following sense.
\begin{itemize}
\item The gradient map $\nabla f$ of the equation with constant term (Section~\ref{sec:tilt}) is a \textbf{Lagrangian map}, whose singularities are classified as $A_2$ (fold), $A_3$ (cusp) and $D_4$ (umbilic).
\item The simplest Thom polynomial of Lagrangian singularities ($A_2$) is the first Maslov class (Vassiliev; \cite[\S5.1]{Ohmoto2025}), and the Maslov indices of Section~\ref{sec:maslov} are its real manifestation.
\item For $k=1$, $\nabla f$ is proper (Theorem~\ref{thm:tiltcount}), so the existence theorem for universal polynomials of multi-singularities~\cite{Ohmoto2024} applies directly.
\end{itemize}
Thom polynomials, however, are predictions for \textbf{generic} maps. The Oja--Brockett potential is not generic, and the actual numbers deviate from the predictions.
The theme of this section is \textbf{to locate the source of this deviation and to compute it}. The conclusion is that ``the deviation is concentrated on the isotropic cone at infinity''.

\subsection{The prediction drops in three tiers}

We compare three kinds of potentials.
\begin{itemize}
\item[(G)] A general quartic polynomial (for which the predictions of Thom polynomials and of B\'ezout's theorem hold).
\item[(I)] Only the leading term agrees with Oja--Brockett ($\frac14q^2$ with $q=y\cdot y$ for $k=1$; $\frac14\tr(G^2)$ in general), the terms of degree $\le3$ being general.
\item[(OB)] Oja--Brockett (no cubic terms; quadratic term $-\frac12\tr(Y^{\top}AYD)$).
\end{itemize}

\begin{prop}[Numbers in three tiers]\label{prop:threetier}\computed\
Gr\"obner basis computations in Singular gave the following numbers (counted with multiplicity; generic coefficients are represented by explicit rational examples).
\begin{center}
\small
\begin{tabular}{@{}lccc@{}}
\toprule
Quantity & (G) & (I) & (OB)\\
\midrule
Critical points, $k=1$, $n=2,3,4$ & $9,27,81$ ($3^n$) & $7,15,31$ ($2^{n+1}-1$) & $5,7,9$ ($2n+1$)\\
Critical points, $(n,k)=(2,2)$ & $81$ & $49$ & $25$\\
Corank-$2$ points (umbilics), $n=3$ & $32$ & $20$ & $12$\\
Degree of the corank-$2$ curve, $n=4$ & $80$ & $40$ & $16$\\
Degree of the bifurcation set, $n=2,3$ & $12,54$ & $10,30$ & $8,14$\\
\bottomrule
\end{tabular}
\end{center}
The column (G) agrees with the predictions (B\'ezout number $3^{nk}$ for critical points, $8\binom{n+1}3$ of Harris--Tu~\cite{HarrisTu} for corank $2$, $2n\cdot3^{n-1}$ for the bifurcation set), and the column (OB) agrees with $\mu(n,k)$, $4n$ (Theorem~\ref{thm:threefold}) and $6n-4$ (Proposition~\ref{prop:discdeg}) of this work.
\end{prop}
\noindent
The drop from (G) to (I) comes from \textbf{the isotropy of the leading term} (the Hessian $qI+2yy^{\top}$ of $\frac14q^2$ drops to rank $1$ on the cone $q=0$),
and the drop from (I) to (OB) from \textbf{the absence of cubic terms} (the symmetry $Y\mapsto-Y$).
For critical points, in the next subsection we prove the numbers for (I) and (OB), and compute the drop from (I) to (OB) rigorously as an excess intersection along the isotropic quadric at infinity.

\subsection{Lifting and B\'ezout: computing the excess of the isotropic cone}

For $k=1$, lift $q=y\cdot y$ to a new variable $s$. The critical-point equations $q\,y+\nabla g(y)=0$ of $f=\frac14q^2+g(y)$ ($\deg g\le3$) are equivalent to
\begin{equation}
  s\,y_i+\partial_ig(y)=0\quad(i=1,\dots,n),\qquad s-y\cdot y=0, \label{eq:lift}
\end{equation}
a system of $n+1$ \textbf{quadratic} equations in $(y,s)\in\C^{n+1}$. Its B\'ezout number $2^{n+1}$ is smaller than the $3^n$ of the original quartic.
(The lifting absorbs the special feature that the leading term is the square of a quadratic form.)

\begin{thm}[Excess of the isotropic cone]\label{thm:liftexcess}\proved\
\begin{enumerate}
\item If $g$ is a general polynomial of degree $\le3$, then $f=\frac14q^2+g$ has exactly $2^{n+1}-1$ critical points.
      Closing \eqref{eq:lift} in projective space $\mathbb P^{n+1}$ (homogeneous coordinates $[y:s:w]$), the only solution at infinity $w=0$ is the point $[0:1:0]$, of multiplicity $1$.
\item For Oja--Brockett ($g=-\frac12\sum c_iy_i^2-h\cdot y$ with $c_i$ distinct and nonzero and $h$ general), the solutions at infinity consist of the point $[0:1:0]$ (multiplicity $1$) and the whole \textbf{isotropic quadric}
      \[
        Z=\{w=s=0,\ y\cdot y=0\}\cong Q^{n-2}\subset\mathbb P^{n-1}.
      \]
      On $Z$ the intersection scheme is reduced and equal to $Z$, and the contribution of $Z$ by Fulton's excess intersection formula~\cite{Fulton} is
      \[
        \int_Z\frac{(1+2h)^{n+1}}{(1+h)^2(1+2h)}=2\bigl[h^{n-2}\bigr]\frac{(1+2h)^n}{(1+h)^2}=2\,(2^n-n-1)
      \]
      ($h$ the hyperplane class, $\deg Z=2$). Consequently
      \[
        \underbrace{2^{n+1}}_{\text{B\'ezout}}=\underbrace{(2n+1)}_{\text{critical points}}+\underbrace{1}_{[0:1:0]}+\underbrace{2(2^n-n-1)}_{\text{isotropic quadric }Z},
      \]
      and the number $2n+1$ of Theorems~\ref{thm:k1} and~\ref{thm:tiltcount} is recovered as an excess intersection computation.
\end{enumerate}
\end{thm}
\begin{proof}
(1) Homogenizing, $F_i=s\,y_i+\partial_ig_3(y)+w\,\partial_ig_2(y)+w^2\partial_ig_1$ and $G=sw-y\cdot y$.
At $w=0$: $s\,y+\nabla g_3(y)=0$ and $y\cdot y=0$. If $y=0$ we get the point $[0:1:0]$. If $y\ne0$, $y$ must be an eigenvector of the cubic form $g_3$ ($\nabla g_3(y)\parallel y$) which is moreover isotropic; but a general $g_3$ has finitely many eigenvectors, none of which lies on the quadric $y\cdot y=0$.
Near $[0:1:0]$, setting $s=1$, the equations read $y_i+O(|y|^2+|w||y|+w^2)=0$, $w-y\cdot y=0$; the Jacobian matrix is the identity, so the multiplicity is $1$.
For general $g$ all finite solutions are simple, so the number of critical points is $2^{n+1}-1$.
(2) $F_i=y_i(s-c_iw)-h_iw^2$ and $G=sw-y\cdot y$. At $w=0$ we get $s\,y_i=0$ and $y\cdot y=0$, so either $y=0$ (the point $[0:1:0]$) or $s=0$ ($Z$).
At points of $Z$ we have $y\ne0$, and $y\cdot y=0$ allows us to choose $y_j\ne0$ and $y_i\ne0$ with $i\ne j$. From $F_j$, locally $s=c_jw+O(w^2)$; substituting into $F_i$ gives $w\bigl(y_i(c_j-c_i)+O(w)\bigr)\in I$, and since the bracket is a unit, $w\in I$, hence $s,\ y\cdot y\in I$.
Thus locally $I=(s,w,y\cdot y)$; the intersection is reduced along $Z$, and $Z$ is a smooth complete intersection in $\mathbb P^{n+1}$ (normal bundle $\mathcal O(1)^2\oplus\mathcal O(2)$).
Since the equations are sections of $\mathcal O(2)^{n+1}$, Fulton's formula~\cite[Chapters 6 and 9]{Fulton} gives the contribution $\int_Zc(\mathcal O(2)^{n+1})c(N_Z)^{-1}$, which is the expression above.
For the coefficient, expanding $(1+2h)^n=\sum_k\binom nk2^k(1+h)^k(-1)^{n-k}$, only the terms $k=n,1,0$ contribute to $h^{n-2}$, giving $2^n-2n+(n-1)=2^n-n-1$.
\end{proof}
\noindent
\textbf{Meaning.} In the presence of cubic terms (which break the symmetry $Y\mapsto-Y$) the isotropic cone at infinity contains no solutions, whereas for Oja--Brockett the whole isotropic quadric $Z$ becomes a solution at infinity and ``absorbs'' exactly $2(2^n-n-1)$ critical points.
This isotropic cone is \textbf{the same object} as the home of the non-real critical points (Proposition~\ref{prop:isotropic}: reflection blocks with $\tr G=0$) and as the place to which critical points escape when eigenvalues collide (Section~\ref{sec:escape}).
Thus ``the place where the predictions of Thom polynomials and B\'ezout fail'' coincides with ``the place where non-real phenomena happen in the complex world''.

\begin{thm}[The first drop: excess intersection in the original coordinates]\label{thm:firstdrop}\proved\
Let $k=1$ and close the critical-point equations $q\,y_i+\partial_ig(y)=0$ ($n$ cubics) in $\mathbb P^n$ (homogeneous coordinates $[y:w]$). The B\'ezout number is $3^n$.
At infinity $w=0$ the equations become $q\,y=0$, so the solutions at infinity are confined to the \textbf{isotropic quadric} $Q=\{w=0,\ y\cdot y=0\}\cong Q^{n-2}$.
\begin{enumerate}
\item (Leading term OB, general cubic terms.) On $Q$ the intersection scheme is reduced and equal to $Q$, and its contribution by Fulton's formula is
      \[
        \int_Q\frac{(1+3h)^n}{(1+h)(1+2h)}=2\bigl[h^{n-2}\bigr]\frac{(1+3h)^n}{(1+h)(1+2h)}=3^n+1-2^{n+1}.
      \]
      Hence there are $3^n-(3^n+1-2^{n+1})=2^{n+1}-1$ critical points, in agreement with Theorem~\ref{thm:liftexcess}(1).
\item (OB, general constant term.) On $Q$ the intersection scheme is the \textbf{double structure} $(w^2,\ y\cdot y)$, a complete intersection (of degree $2\cdot2$). Its contribution is
      \[
        4\bigl[h^{n-2}\bigr]\frac{(1+3h)^n}{(1+2h)^2}=3^n-2n-1,
      \]
      so there are $2n+1$ critical points.
\end{enumerate}
That is, the whole drop from the prediction $3^n$ is \textbf{the contribution of the isotropic quadric $Q$ at infinity}, and the presence or absence of cubic terms corresponds to whether the scheme on $Q$ is reduced (multiplicity $1$) or double (multiplicity $2$). The difference $2^{n+1}-2n-2$ of the two contributions is the second drop, in agreement with the relation between $1+2(2^n-n-1)$ in Theorem~\ref{thm:liftexcess}(2) and $(2^{n+1}-1)-(2n+1)$.
\end{thm}
\begin{proof}
Homogenizing, $F_i=q\,y_i+w\,\partial_ig_3(y)+w^2\partial_ig_2(y)+w^3\partial_ig_1$. At $w=0$ we have $y\ne0$, hence $q=0$.
(1) At points of $Q$, $y_kF_i-y_iF_k=w\bigl(y_k\partial_ig_3-y_i\partial_kg_3\bigr)+O(w^2)$. For general $g_3$, $\nabla g_3(y)$ is not parallel to $y$ at any point of $Q$ (the eigenvectors are finite in number and not isotropic), so one of the brackets is a unit; hence $w\in I$ and then $q\in I$. Thus locally $I=(w,q)$.
$Q$ is a smooth complete intersection with normal bundle $\mathcal O(1)\oplus\mathcal O(2)$ and the equations are sections of $\mathcal O(3)^n$, so the contribution is $\int_Qc(\mathcal O(3))^nc(N_Q)^{-1}$.
The coefficient can be computed via $\frac1{(1+h)(1+2h)}=\frac2{1+2h}-\frac1{1+h}$ and the expansions $1+3h=\frac32(1+2h)-\frac12=3(1+h)-2$, giving $2\cdot\frac{3^n+1-2^{n+1}}{2}$.
(2) $F_i=y_i(q-c_iw^2)-h_iw^3$. Near a point where $y_j$ is a unit, $F_j$ gives $q\equiv c_jw^2\pmod{w^3}$; substituting into $F_i$ gives $w^2\bigl(y_i(c_j-c_i)+O(w)\bigr)\in I$. At points of $Q$ there is $i\ne j$ with $y_i\ne0$, so $w^2\in I$ and hence $I=(w^2,q)$.
This is a complete intersection, the zero scheme of a section of $\mathcal O(2)\oplus\mathcal O(2)$, with fundamental class $2[Q]$. By Fulton's formula~\cite[Proposition 9.1.1]{Fulton} the contribution is $\{c(\mathcal O(3))^nc(\mathcal O(2)^2)^{-1}\cap2[Q]\}_0$, and a similar expansion gives $3^n-2n-1$.
\end{proof}

\begin{rem}[Extension to $k\ge2$ and to umbilics]
For $k\ge2$, lifting $G=Y^{\top}Y$ to a symmetric matrix variable $S$, with $YS-AYD+\cdots=0$ and $S=Y^{\top}Y$, makes the equations quadratic again.
For $(2,2)$, the next task is to compute the differences between the B\'ezout number $2^{4+3}=128$ and the numbers $49$ for (I) and $25$ for (OB) as excess contributions of the isotropic $Y$ at infinity ($Y^{\top}Y=0$) (Problem~\ref{prob:liftk}).
For corank-$2$ points as well, the column (I) of the table equals $2\binom{n+2}3$ for $n=3,4$. Whether this holds in general, and whether the difference from the $8\binom{n+1}3$ of (G) can be written as a contribution of the isotropic cone, remain open.
\end{rem}

\subsection{Real types: umbilics are always hyperbolic}

For real singularities, one complex type splits into several real types. The real types of $D_4$ are the \textbf{hyperbolic $D_4^+$}, for which the cubic form restricted to the degenerate directions has one real linear factor, and the \textbf{elliptic $D_4^-$}, for which it has three.
The theory of real Thom polynomials (\cite[\S8]{Ohmoto2025}, the Borel--Haefliger principle) gives, modulo $2$, the class of the sum of $D_4^+$ and $D_4^-$ from the complex Thom polynomial.

\begin{thm}[Real type of umbilics]\label{thm:hyperbolicumbilic}\proved\
Every real umbilic (real point of corank $2$, Theorem~\ref{thm:threefold}) of the gradient map $\nabla f$ of the problem with constant term for $k=1$ is \textbf{hyperbolic, of type $D_4^+$}. The elliptic type $D_4^-$ never occurs.
\end{thm}
\begin{proof}
Terms of degree $\le2$ do not contribute to third derivatives, so $D^3f(v,v,v)=D^3(\tfrac14q^2)(v,v,v)=6\,(y\cdot v)\,(v\cdot v)$.
At an umbilic the space $K$ of degenerate directions is two-dimensional, $K=\mathrm{span}(e_l,w)$ ($y_l=0$, $w$ orthogonal to $e_l$), and $y\cdot w\ne0$ (otherwise $y\perp K$, contradicting the conditions of Theorem~\ref{thm:threefold}).
Since $v\cdot v$ is positive definite on $K$, the only real linear factor of the binary cubic form $(y\cdot v)(v\cdot v)$ is $y\cdot v$. This is the condition for $D_4^+$~\cite{AGZV}.
\end{proof}
\noindent
\textbf{Numerical check}: constructing $591$ real umbilics for random $c$ with $n=3,4,5$ and counting the real roots of the restricted cubic form, we always found exactly $1$.
\textbf{Meaning.} It is no accident that the cusp at $\lambda_2=3\lambda_1$ observed in Hessian--Maslov geometry (Theorem~\ref{thm:umbilic2}) is of type $D_4^+$:
the positive definite factor $(v\cdot v)$ of the quartic term fixes the real type uniquely.
The mod $2$ count of Borel--Haefliger counts the sum of $D_4^\pm$, but for Oja--Brockett all of them are $D_4^+$.
Adding cubic terms to the potential adds a constant tensor to $D^3f$, and $D_4^-$ may then appear. Here, again, the symmetry $Y\mapsto-Y$ is at work.

\subsection{One-dimensional topology of critical values and the Maxwell set}

Among the objects counted by the theory of multi-singularities~\cite{Ohmoto2024}, the one bearing directly on the Stokes phenomenon is the \textbf{Maxwell set} (the set of constant terms at which two critical points have equal critical values; type $A_1A_1$ of the Legendrian map). For $k=1$ it can be described completely.

\begin{thm}[Reduction to one dimension]\label{thm:onedimV}\proved\
Let $k=1$, $u_i=h_i^2$, and define the \textbf{secular potential}
\[
  V(\sigma)=-\frac{\sigma^2}4-\frac12\sum_{i=1}^n\frac{u_i}{\sigma-c_i}.
\]
\begin{enumerate}
\item $V'(\sigma)=-\frac12\varphi(\sigma)$, where $\varphi$ is the secular function of Theorem~\ref{thm:secular}. Hence the critical points of $V$ are precisely the roots $q_a$ of the secular equation, and the critical values are $f_H(y_a)=V(q_a)$.
\item Fixing $\sigma_0>\max_ic_i$,
\[
  Z(s,H)=\int_{\R^n}e^{-sf_H(y)}dy=\frac{\sqrt s}{2\sqrt\pi}\Bigl(\frac{2\pi}s\Bigr)^{n/2}\int_{-\infty}^{\infty}\prod_{i=1}^n(\sigma-c_i)^{-1/2}\,e^{-sV(\sigma)}\,d\tau
\]
($\sigma=\sigma_0+\sqrt{-1}\,\tau$, principal branch of the argument). The Stokes phenomenon of the $n$-dimensional integral thus reduces to a one-dimensional saddle-point problem on the Riemann surface of $\prod(\sigma-c_i)^{1/2}$.
\end{enumerate}
\end{thm}
\begin{proof}
(1) Using $\sum c_iu_i/(q-c_i)^2=q^2-\sum u_i/(q-c_i)$ when $\varphi(q)=0$, one gets $f_H(y_a)=\frac14q^2-\frac12\sum\frac{c_iu_i}{(q-c_i)^2}-\sum\frac{u_i}{q-c_i}=V(q)$. $V'$ is computed directly.
(2) Write $e^{-sq^2/4}=(\pi s)^{-1/2}\int e^{-\tau'^2/s+\sqrt{-1}\tau'q}d\tau'$ and shift the contour to $\tau'=\sqrt{-1}\,s\sigma/2$ ($\mathrm{Re}\,\sigma=\sigma_0$); the integral over $y$ then becomes a product of Gaussian integrals $\int e^{-\frac s2(\sigma-c_i)y_i^2+sh_iy_i}dy_i=\sqrt{2\pi/(s(\sigma-c_i))}\,e^{su_i/(2(\sigma-c_i))}$ (the same argument as in Theorem~\ref{thm:HS}).
\end{proof}
\noindent
\textbf{Numerical check}: for $c=(1,2)$, $h=(0.5,-0.3)$, $s=1.3$, the ratio of the two-dimensional integral to the one-dimensional representation is $1$ (error $10^{-15}$).

\begin{thm}[Identity for differences of critical values]\label{thm:valuediff}\proved\
Let $k=1$. For two critical points $y_a,y_b$ (possibly complex) with the same constant term $H$, and $q=y\cdot y$,
\[
  f_H(y_a)-f_H(y_b)=\frac14\,(q_b-q_a)\,(y_a-y_b)\cdot(y_a-y_b) .
\]
\end{thm}
\begin{proof}
At a critical point $h=q\,y-Cy$ ($C=\diag(c_i)$), and Euler's identity gives $f_H(y)=-\frac14q^2-\frac12\,h\cdot y$.
Subtracting $y_a\cdot h=q_b(y_a\cdot y_b)-y_a^{\top}Cy_b$ (with $h$ written at $y_b$) from $y_b\cdot h=q_a(y_a\cdot y_b)-y_b^{\top}Cy_a$ (with $h$ written at $y_a$) yields $(y_b-y_a)\cdot h=(q_a-q_b)(y_a\cdot y_b)$.
Hence $f_H(y_a)-f_H(y_b)=\frac14(q_b^2-q_a^2)+\frac12(q_a-q_b)(y_a\cdot y_b)=\frac14(q_b-q_a)(q_a+q_b-2y_a\cdot y_b)$.
\end{proof}
\noindent
\textbf{Numerical check}: for random (including complex) constant terms with $n=2,\dots,5$, at $50$-digit precision, the error was below $10^{-26}$.

\begin{cor}[Maxwell set and real critical values]\label{cor:maxwell}\proved\
Let $k=1$ and let all $h_i$ be nonzero.
\begin{enumerate}
\item \textbf{(Complex Maxwell set.)} Distinct critical points have $q_a\ne q_b$, so two critical values coincide \textbf{only when the difference $y_a-y_b$ is isotropic ($(y_a-y_b)\cdot(y_a-y_b)=0$)}. The Maxwell set, too, is described by the isotropic cone.
\item \textbf{(Order of real critical values.)} If $H$ is real, the critical values of the real critical points are distinct and decrease as $|y|^2$ increases: $|y_a|^2<|y_b|^2\Rightarrow f_H(y_a)>f_H(y_b)$.
\item \textbf{(Non-real critical values are never real.)} If $H$ is real and $y_b$ is non-real, then $\mathrm{Im}\,f_H(y_b)=\mathrm{Im}(q_b)\,|\mathrm{Im}\,y_b|^2\ne0$.
\end{enumerate}
Hence, for real constant terms (off the coordinate hyperplanes), \textbf{there are no Maxwell points involving real critical points}. The order of the dominant saddles in the low-temperature limit $s\to\infty$ is exactly the order of $|y|^2$, and it does not change unless the bifurcation set $\Delta$ is crossed: the $k=1$ model with constant term has no first-order phase transitions.
The directions of Stokes lines are also explicit: $\arg\bigl(f_H(y_a)-f_H(y_b)\bigr)=\arg(q_b-q_a)+\arg\bigl((y_a-y_b)\cdot(y_a-y_b)\bigr)$.
\end{cor}
\begin{proof}
(1) Theorem~\ref{thm:valuediff}; if $q_a=q_b$ then $y_i=h_i/(q-c_i)$ gives $y_a=y_b$. (2) The square of the nonzero real difference $y_a-y_b$ is positive. (3) Applying the identity to $b$ and its conjugate $\bar b$ gives $f_b-\bar f_b=\frac14(\bar q_b-q_b)(2\sqrt{-1}\,\mathrm{Im}\,y_b)\cdot(2\sqrt{-1}\,\mathrm{Im}\,y_b)=2\sqrt{-1}\,\mathrm{Im}(q_b)|\mathrm{Im}\,y_b|^2$. If $q_b$ were real, $y_b=h/(q_b-c)$ would be real too; hence $\mathrm{Im}\,q_b\ne0$.
\end{proof}

\begin{rem}[$k\ge2$]
The same computation shows that for two critical points of general $(n,k)$, with $C=Y_b^{\top}Y_a$,
\[
  f_H(Y_a)-f_H(Y_b)=\tfrac14\bigl[\tr G_b^2-\tr G_a^2+2\tr(CG_a)-2\tr(C^{\top}G_b)\bigr]
\]
(which reduces to Theorem~\ref{thm:valuediff} for $k=1$). Whether the right-hand side factors as for $k=1$, and how the order of real critical values is determined, remain open (Problem~\ref{prob:maxwellk}).
\end{rem}

\subsection{The complete picture for \texorpdfstring{$n=2$}{n=2}: cusps, nodes and the Maxwell conic}

\begin{prop}\label{prop:n2picture}\proved\
Let $k=1$, $n=2$, $0<c_1<c_2$, and $u=(h_1^2,h_2^2)$.
\begin{enumerate}
\item The bifurcation set $\Delta$ is the rational quartic curve in the $u$-plane
      \[
        u_1(t)=\frac{(t-c_1)^3(3t-c_2)}{2(c_2-c_1)},\qquad u_2(t)=\frac{(t-c_2)^3(3t-c_1)}{2(c_1-c_2)}
      \]
      ($t$ the double root); its singularities are \textbf{one cusp} ($t=\frac{c_1+c_2}4$) and \textbf{two nodes} (three in all, $3=\frac{(4-1)(4-2)}2$, in agreement with the genus formula for rational quartics). For $c_2=3c_1$ the cusp and one of the nodes merge into $D_4^+$.
\item The discriminant in $t$ of the critical-value polynomial $R(t;u)=\prod_a(t-f_H(y_a))$ factors as $u_1u_2\cdot M^2\cdot\Delta^3$. The Maxwell set $M$ is the \textbf{conic}
      \[
        (u_1+u_2)^2+\alpha(u_1-u_2)+\frac{\alpha^2}4=0,\qquad\alpha=\frac{(c_1+c_2)^2(c_2-c_1)}4,
      \]
      which touches the real region $u_1,u_2\ge0$ only at the single point $(0,\alpha/2)$ on the axis $u_1=0$.
\end{enumerate}
\end{prop}
\begin{proof}[Proof and verification]
(1) Solving $P(t)=P'(t)=0$ for $u$ gives the formulas. The singular points were found by eliminating from $u(t)=u(t')$ and $u'(t)=0$ (symbolic computation for $c=(1,2),(1,3),(1,5),(2,3)$).
(2) $R$ is the resultant of $P$ and the numerator of $V$, and the factorization of the discriminant is by symbolic computation (the same shape for four values of $c$). With $s=u_1+u_2$, on $M$ one has $u_1=-\frac{(s-\alpha/2)^2}{2\alpha}\le0$, whence the last claim. This is consistent with Corollary~\ref{cor:maxwell}.
\end{proof}
\noindent
Returning to the $h$-plane ($u=h^2$ is $4:1$), $\Delta_h$ is a curve of degree $8$ with $8$ cusps (the $4$ real ones on the axes and $4$ non-real ones; Theorem~\ref{thm:umbilic2}) and $8$ nodes (for $c=(1,2)$: $4$ real ones over $u=(0.1047,0.2822)$ and $4$ purely imaginary ones over $u_1,u_2<0$);
the only real Maxwell points are the $2$ points $(0,\pm\sqrt{\alpha/2})$ on the axis of symmetry.

\subsection{Multi-singularities in three tiers: the case \texorpdfstring{$n=2$}{n=2}}\label{sec:multitier2}

For the same three kinds of potentials as in Proposition~\ref{prop:threetier} ((G) general quartic, (I) only the leading term OB, (OB)), we count the multi-singularities of the gradient map $\nabla f\colon\C^2\to\C^2$.

\begin{prop}[Multi-singularities for $n=2$]\label{prop:multitier2}\computed\
Computations in Singular (with the same rational coefficients as for critical points) gave the following.
\begin{center}
\small
\begin{tabular}{@{}lccc@{}}
\toprule
 & (G) & (I) & (OB)\\
\midrule
Degree of the bifurcation set $\Delta$ & $12$ & $10$ & $8$\\
Geometric genus $g$ of the fold curve & $3$ & $3$ & $1$\\
Number $\kappa$ of cusps ($A_3$) & $16$ & $12$ & $8$\\
Number $\delta$ of nodes of $\Delta$ (pairs of $A_2$) & $36$ & $21$ & $8$\\
Degree of the Maxwell set & $30$ & $16$ & $6=4+2$\\
Pl\"ucker: $\binom{\deg\Delta-1}2=g+\delta+\kappa$ & $55=3{+}36{+}16$ & $36=3{+}21{+}12$ & $21=1{+}8{+}8{+}\mathbf 4$\\
\bottomrule
\end{tabular}
\end{center}
The $6$ of the Maxwell set for (OB) is the sum of the pull-back of the conic of Proposition~\ref{prop:n2picture} (degree $4$) and the two lines $h_1=0$, $h_2=0$ coming from the symmetry.
\end{prop}
\noindent
\textbf{Comparison with the generic case.} Farnik, Jelonek and Ruas~\cite{FarnikJelonekRuas} gave, for a generic polynomial map $\C^2\to\C^2$ of bidegree $(d_1,d_2)$, the number of cusps $d_1^2+d_2^2+3d_1d_2-6d_1-6d_2+7$, the degree $d_1(d_1+d_2-2)$ of $\Delta$, the genus $\frac{(d_1+d_2-3)(d_1+d_2-4)}2$ of the critical curve, and the number of nodes of $\Delta$.
For $d_1=d_2=3$ these are $16$, $12$, $3$, $36$, in complete agreement with the column (G).
In other words, \textbf{as far as these numbers are concerned, the gradient map of a general quartic potential cannot be distinguished from a generic plane map}: the constraint of being a gradient map (a Lagrangian map) does not show up in the numbers at this level.

\textbf{Where the drop occurs.} For (G) and (I) the Pl\"ucker formula closes with affine singularities alone, whereas for (OB) a deficit of $4$ remains.
The leading term of the quartic curve expressing the bifurcation set of (OB) in terms of $u=h^2$ (Proposition~\ref{prop:n2picture}) is $108(u_1+u_2)^4$, so the leading term of $\Delta_h$ in the $h$-plane is a constant multiple of $(h_1^2+h_2^2)^4$.
That is, \textbf{$\Delta_h$ meets the line at infinity only at the two isotropic points $(1:\pm\sqrt{-1}:0)$ (with intersection number $4$ each), and the deficit $4$ in the Pl\"ucker formula is hidden in the singularities at these two points}.
The drop of the genus of the fold curve from $3$ to $1$ likewise occurs because its leading term $\det(qI+2yy^{\top})=3q^2$ is double at the isotropic points and, in the absence of cubic terms for (OB), the curve becomes singular there.
As for critical points (Theorem~\ref{thm:firstdrop}), \textbf{the drops for multi-singularities are all concentrated at the isotropic points at infinity}.

\subsection{Correspondence with the theory of multi-singularities, and remaining problems}

\begin{itemize}
\item What we counted above are multi-singularities of the Lagrangian map $\nabla f$ and of the Legendrian map obtained by adjoining its critical values: cusps $=A_3$, nodes $=$ simultaneous occurrence of two $A_2$, and the Maxwell set $=$ Legendrian $A_1A_1$.
      By Ohmoto~\cite{Ohmoto2024}, for generic proper maps these classes are given by universal polynomials. Since $\nabla f$ is proper for $k=1$, the predictions (for generic maps) and the actual numbers for Oja--Brockett can be compared in the same ``three tiers'' as for critical points and umbilics. The case $n=2$ was done in Proposition~\ref{prop:multitier2}; the case $n\ge3$ and a theoretical computation of the drops form Problem~\ref{prob:multitier}.
\item The factorization $u_1u_2\cdot M^2\cdot\Delta^3$ of the discriminant agrees with the general structure of critical-value maps (maps of Lyashko--Looijenga type): the Maxwell set appears squared and the bifurcation set cubed.
\item Euler characteristics and CSM classes (Yomdin--Nakai, Parusi\'nski--Pragacz, \cite[\S4.2]{Ohmoto2025}) work also in the non-tame case, and provide tools for extending Theorem~\ref{thm:chimult} to $k\ge2$ (Problem~\ref{prob:chimultk}).
\item $f$ is quasi-homogeneous when $Y$ is given weight $1$, $\lambda_a\mu_j$ weight $2$ and the constant term weight $3$, which is the setting of Ohmoto's localization theorem~\cite[Theorem 7.2]{Ohmoto2025}. However, the most degenerate germ $\frac14\tr(G^2)$ is non-isolated along the isotropic cone, so the theorem does not apply directly.
\end{itemize}

\section{Comparison with the adjoint quotient map}\label{sec:adjoint}

At the outset of this study, collisions of eigenvalues were viewed as singularities of the \emph{space of matrices}.
We compare that viewpoint with the one adopted in this work.

\subsection{The adjoint quotient map: essentials}

\begin{figure}[h]
\centering
\includegraphics[width=\textwidth]{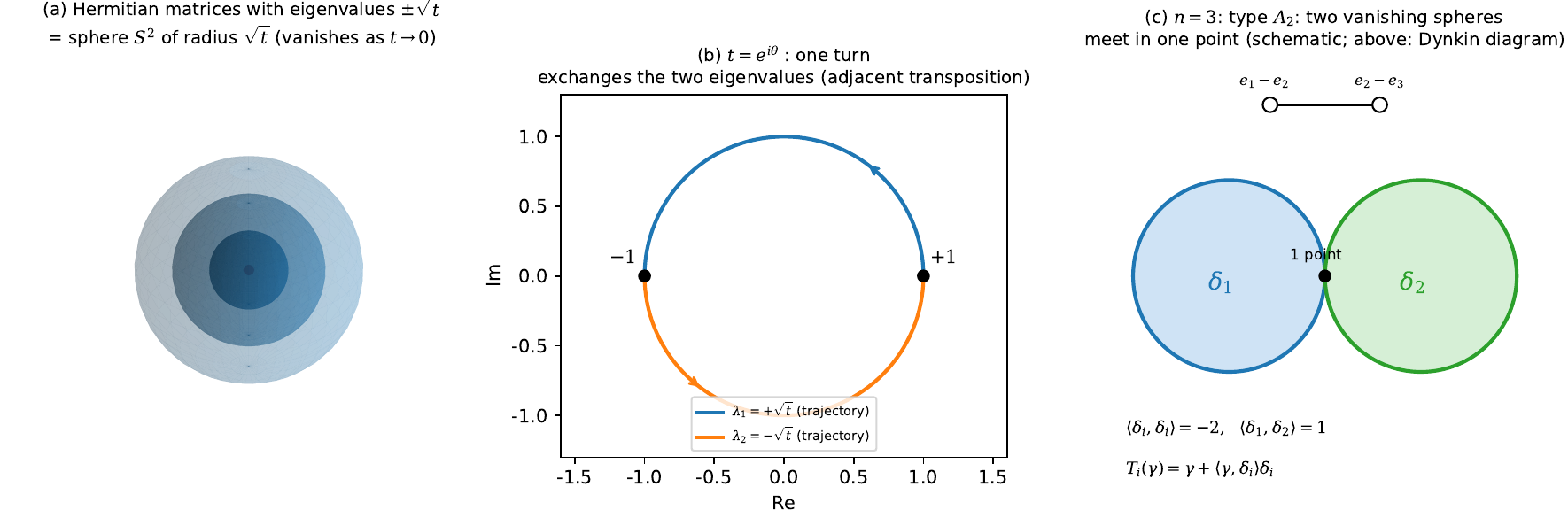}
\caption{Vanishing cycles of the adjoint quotient map. (a) The traceless Hermitian $2\times2$ matrices with eigenvalues $\pm\sqrt t$ form a sphere of radius $\sqrt t$ ($t=1,0.45,0.12$), which collapses to a point as $t\to0$.
(b) As $t=e^{\sqrt{-1}\theta}$ goes once around, the two eigenvalues $\pm\sqrt t$ each turn by half a revolution and are exchanged.
(c) Schematic picture for $n=3$: the two vanishing spheres $\delta_1,\delta_2$ associated with collisions of adjacent eigenvalues meet in one point (above: the Dynkin diagram of type $A_2$).}
\label{fig:springer}
\end{figure}

Consider the map $\chi\colon\g=\mathfrak{gl}_n(\C)\to\C^n$ listing the coefficients of the characteristic polynomial.
Since $\chi(A)$ is the list of elementary symmetric functions of the eigenvalues of $A$, the equality $\chi(A)=\chi(B)$ means that $A$ and $B$ have the same eigenvalues (with multiplicities).
\begin{itemize}
\item The generic fibre (the set of matrices with distinct eigenvalues) is a regular semisimple orbit $G/T$, homotopy equivalent to the flag manifold $U(n)/T$.
      The manifold $U(n)/T$ is the Hermitian isospectral manifold, that is, the very phase space of the Brockett flow.
\item The singular fibre $\chi^{-1}(0)$ is the nilpotent cone $\N$ (contractible).
      Since $\N$ is not an isolated singularity, its Milnor fibre is not a bouquet (its cohomology lives in all even degrees).
      The nearby cycles at the origin form the Springer sheaf, and the monodromy yields an action of $S_n$~\cite{Grinberg,Springer}.
\item Restricting to a Slodowy slice through a subregular nilpotent element, one finds a Kleinian singularity of type $A_{n-1}$ (Brieskorn~\cite{Brieskorn}, Slodowy~\cite{Slodowy}).
      Its Milnor fibre is $\bigvee^{n-1}S^2$. The vanishing cycles correspond to the roots $e_i-e_{i+1}$, and the exchange of adjacent eigenvalues gives the Picard--Lefschetz reflections.
\item On the side of $D$-modules, the invariant holonomic system of Hotta and Kashiwara~\cite{HottaKashiwara,HTT} gives the equations for invariant functions with fixed eigenvalues, and leads to the Springer correspondence.
\end{itemize}
In what follows we explain these points through the examples $n=2$ and $n=3$, so that they can be read without prerequisites (Figure~\ref{fig:springer}).

\subsection{\texorpdfstring{$n=2$}{n=2}: the vanishing sphere is the ``sphere of eigenvectors''}\label{sec:sl2}

Consider traceless $2\times2$ matrices $A=\begin{pmatrix}x&y\\z&-x\end{pmatrix}$ (the trace is the sum of the eigenvalues and only shifts them, so we may take it to be $0$).
The eigenvalues are $\pm\sqrt t$ with $t=-\det A=x^2+yz$. The adjoint quotient map is therefore (essentially) the quadratic form in three variables
\[
  \chi\colon\C^3\to\C,\qquad (x,y,z)\mapsto t=x^2+yz,
\]
which is exactly the complex sphere of Section~\ref{sec:sing} (after the substitution $y=u+\sqrt{-1}v$, $z=u-\sqrt{-1}v$ it reads $x^2+u^2+v^2$).
\begin{itemize}
\item \textbf{Fibres}: for $t\ne0$ the fibre $\chi^{-1}(t)$ is the set of matrices with eigenvalues $\pm\sqrt t$; by Proposition~\ref{prop:cxsphere} it is homotopy equivalent to $S^2$.
\item \textbf{What the vanishing sphere is}: for $t>0$ the \emph{Hermitian} matrices in it, $A=a\sigma_x+b\sigma_y+c\sigma_z$ ($\sigma$ the Pauli matrices), satisfy $a^2+b^2+c^2=t$;
      they form the sphere of radius $\sqrt t$ (Figure~\ref{fig:springer}(a)).
      A Hermitian matrix with these eigenvalues is determined by an eigenvector (a line in $\C^2$), so this sphere is the same as the ``set of eigenvector directions'' $\C P^1$, the flag manifold $U(2)/T$:
      it is the Bloch sphere of quantum mechanics.
\item \textbf{The singular fibre}: at $t=0$ the sphere collapses to a point. $\chi^{-1}(0)=\{x^2+yz=0\}$ is the set $\N$ of nilpotent matrices (those with $A^2=0$), a cone with vertex at the origin.
\end{itemize}
Thus, for $n=2$, \textbf{a ``collision of eigenvalues'' is ``the collapse of the sphere of eigenvectors'', and the collapsing sphere is the vanishing cycle}.

\paragraph{Monodromy $=$ exchange of eigenvalues.}
When $t=\varepsilon e^{\sqrt{-1}\theta}$ ($0\le\theta\le2\pi$) goes once around, the eigenvalue $\sqrt t=\sqrt\varepsilon\,e^{\sqrt{-1}\theta/2}$ turns by only half a revolution, so $+\sqrt\varepsilon$ and $-\sqrt\varepsilon$ are exchanged (Figure~\ref{fig:springer}(b)).
What happens to the vanishing sphere $\delta\in H_2(\chi^{-1}(t))\cong\Z$ is computed by the Picard--Lefschetz formula below.

\subsection{The Picard--Lefschetz formula without prerequisites}\label{sec:PL}

\paragraph{Intersection numbers.}
Two closed $2$-dimensional surfaces $\alpha,\beta$ in a complex surface (of real dimension $4$) meet, in general position, in finitely many points.
Assigning $+1$ or $-1$ to each intersection point according to orientations and summing gives the \textbf{intersection number} $\langle\alpha,\beta\rangle$.
The self-intersection $\langle\delta,\delta\rangle$ is defined as the intersection number of $\delta$ with a slightly displaced copy $\delta'$.
For a vanishing sphere $\delta$ (in the case of three complex variables)
\[
  \langle\delta,\delta\rangle=-2 .
\]
In the example $n=2$, $\chi^{-1}(1)\cong TS^2$ (Proposition~\ref{prop:cxsphere}), so $\delta$ is the zero section $S^2$ and its displacement $\delta'$ is the graph of a vector field on $S^2$.
The intersection points are the zeros of the vector field, so the intersection number is the sum of their indices, $\pm\chi(S^2)=\pm2$ (the sign $-2$ comes from the orientation convention induced by the complex structure).

\paragraph{The Picard--Lefschetz formula.}
Going once around a critical value, an arbitrary cycle $\gamma$ in the fibre changes into
\begin{equation}
  T(\gamma)=\gamma+\langle\gamma,\delta\rangle\,\delta \label{eq:PL}
\end{equation}
(with the sign convention for three complex variables, that is, for fibres of complex dimension $2$).
Intuitively, ``only the cycles meeting the vanishing sphere $\delta$ pick up $\delta$, as many times as they meet it''; cycles disjoint from $\delta$ do not move.
In particular, for $\gamma=\delta$,
\[
  T(\delta)=\delta+(-2)\delta=-\delta .
\]
That is, \textbf{the loop exchanging the eigenvalues reverses the orientation of the vanishing sphere}: $T=-1$ on $H_2\cong\Z$.
If $\langle\cdot,\cdot\rangle$ is regarded as ($-1$ times) an inner product, \eqref{eq:PL} is exactly the formula for the \textbf{reflection} in the hyperplane orthogonal to $\delta$:
regarding $-\langle\delta,\delta\rangle=2$ as the ``squared length'', $T(\gamma)=\gamma-2\frac{(\gamma,\delta)}{(\delta,\delta)}\delta$ with $(\cdot,\cdot)=-\langle\cdot,\cdot\rangle$.

\subsection{\texorpdfstring{$n=3$}{n=3}: exchanges of adjacent eigenvalues act by reflections}\label{sec:A2}

For general $n$, restricting not to the whole space of matrices but to a $2$-dimensional transversal section (a Slodowy slice) through the collision of eigenvalues, one obtains the family of surfaces
\[
  y^2+z^2+(x-\lambda_1)(x-\lambda_2)\cdots(x-\lambda_n)=0\qquad(\lambda_1+\cdots+\lambda_n=0)
\]
(a deformation of the Kleinian singularity $y^2+z^2+x^n=0$ of type $A_{n-1}$), where the $\lambda_i$ are the eigenvalues of the matrix.
When the $\lambda_i$ are real with $\lambda_1<\lambda_2<\cdots<\lambda_n$, the shape of this surface can be visualized as follows.
\begin{itemize}
\item For fixed $x$, $y^2+z^2=-\prod(x-\lambda_i)$ is a (complex) circle.
\item As $x$ runs over the interval $[\lambda_i,\lambda_{i+1}]$ between adjacent eigenvalues, the right-hand side vanishes at the endpoints, where the circle collapses to a point.
      A family of circles collapsing at both ends is a sphere; call it $\delta_i$ ($i=1,\dots,n-1$).
      (On intervals where the right-hand side is negative, taking $y,z$ purely imaginary gives the same picture.)
\item When adjacent eigenvalues collide, $\lambda_i\to\lambda_{i+1}$, the interval shrinks and $\delta_i$ collapses to a point: \textbf{$\delta_i$ is the vanishing sphere of the collision of the adjacent eigenvalues $\lambda_i,\lambda_{i+1}$}.
\item Adjacent spheres $\delta_i$ and $\delta_{i+1}$ share exactly one point, at $x=\lambda_{i+1}$ (where the circle collapses); non-adjacent ones are disjoint (Figure~\ref{fig:springer}(c)).
\end{itemize}
The intersection numbers are therefore
\[
  \langle\delta_i,\delta_i\rangle=-2,\qquad\langle\delta_i,\delta_{i+1}\rangle=1,\qquad\langle\delta_i,\delta_j\rangle=0\ (|i-j|\ge2)
\]
(depending on sign conventions): $-1$ times the \textbf{Cartan matrix} of type $A_{n-1}$.
Identifying $\delta_i$ with the root $\alpha_i=e_i-e_{i+1}$, $(\alpha_i,\alpha_j)=-\langle\delta_i,\delta_j\rangle$ is precisely the inner product of roots.

\paragraph{Explicit computation for $n=3$.}
Let $T_1$ be the monodromy of the loop exchanging $\lambda_1$ and $\lambda_2$ by half-turns. By \eqref{eq:PL} with $\delta=\delta_1$,
\[
  T_1(\delta_1)=\delta_1-2\delta_1=-\delta_1,\qquad T_1(\delta_2)=\delta_2+\langle\delta_2,\delta_1\rangle\delta_1=\delta_1+\delta_2 .
\]
In terms of roots, $s_{\alpha_1}(\alpha_1)=-\alpha_1$ and $s_{\alpha_1}(\alpha_2)=\alpha_1+\alpha_2$, which coincides exactly with the reflection $s_{\alpha_1}$ in the root $\alpha_1$ (the exchange $e_1\leftrightarrow e_2$).
Likewise $T_2=s_{\alpha_2}$ ($e_2\leftrightarrow e_3$). In the basis $(\delta_1,\delta_2)$,
\[
  T_1=\begin{pmatrix}-1&1\\0&1\end{pmatrix},\qquad T_2=\begin{pmatrix}1&0\\1&-1\end{pmatrix},
\]
which satisfy $T_1^2=T_2^2=I$ and $(T_1T_2)^3=I$: the relations of the symmetric group $S_3$ (for the adjacent transpositions $s_1=(1\,2)$, $s_2=(2\,3)$, $s_1^2=s_2^2=1$ and $(s_1s_2)^3=1$).
Thus \textbf{the loops exchanging adjacent eigenvalues act on the space of vanishing spheres $H_2\cong\Z^{n-1}$ by reflections, and they generate the symmetric group $S_n$ (the Weyl group of type $A_{n-1}$)}.
$H_2$ is identified with the root lattice, and the action of $S_n$ is the ``reflection representation'' (the standard representation).

\subsection{Nearby cycles and the Springer sheaf: an elementary account}\label{sec:springer}

\paragraph{Nearby cycles.}
Consider a map $\chi\colon X\to\C$ with singular fibre $X_0=\chi^{-1}(0)$. At each point $p$ of $X_0$ consider the cohomology $H^\bullet(F_p)$ of the Milnor fibre
\[
  F_p=B_\varepsilon(p)\cap\chi^{-1}(t)\qquad(0<|t|\ll\varepsilon\ll1).
\]
It describes ``what the generic fibre looks like in the immediate vicinity of $p$''.
The totality of these as $p$ moves over $X_0$ (a complex of sheaves on $X_0$) is called the \textbf{nearby cycles} $\psi_\chi$.
Since the Milnor fibre returns to itself when $t$ goes once around $0$, a \textbf{monodromy} $T$ acts on the nearby cycles.
\begin{itemize}
\item If $p$ is a smooth point of $X_0$, then $F_p$ is contractible and $H^\bullet(F_p)=H^0=\C$.
\item If $p$ is an isolated singular point, then $F_p\simeq\bigvee^\mu S^{N-1}$ and $H^{N-1}(F_p)=\C^\mu$ is added: this is the bouquet theorem.
\item If $p$ is a non-isolated singular point, $H^\bullet(F_p)$ may be spread over several degrees.
\end{itemize}

\paragraph{The case $n=2$.}
Let $\chi(x,y,z)=x^2+yz$ and $X_0=\N$ (the nilpotent cone).
\begin{itemize}
\item $p=0$ (the zero matrix): $F_0\simeq S^2$, so $H^\bullet(F_0)=H^0\oplus H^2=\C\oplus\C$. The monodromy acts trivially on $H^0$ and by $-1$ on $H^2$ ($T(\delta)=-\delta$ of the previous subsection).
\item $p\ne0$ (a nonzero nilpotent matrix): a smooth point of $\N$, so $H^\bullet(F_p)=\C$ ($H^0$ only).
\end{itemize}

\paragraph{The Springer sheaf.}
The same information can be obtained from the map
\[
  \pi\colon\tilde\N=\{(A,\ell):A\in\N,\ \ell\subset\C^2\ \text{a line},\ A\ell=0\}\longrightarrow\N,\qquad (A,\ell)\mapsto A ,
\]
called the \textbf{Springer resolution}. The \textbf{Springer fibre} $\pi^{-1}(A)$ over each point is
\begin{itemize}
\item for $A=0$: every line $\ell$ satisfies the condition, so $\pi^{-1}(0)=\C P^1\cong S^2$;
\item for $A\ne0$ (nilpotent): only $\ell=\ker A$, so $\pi^{-1}(A)$ is a point.
\end{itemize}
The collection of the cohomologies of the fibres (the direct image $R\pi_*\C$) is called the \textbf{Springer sheaf}.
Comparing with the nearby cycles above, we see that \textbf{they agree at every point} ($H^\bullet(S^2)$ at $0$, $\C$ elsewhere).
For general $n$ as well, the nearby cycles of the adjoint quotient map are isomorphic to the Springer sheaf, and the monodromy action yields an action of the symmetric group $S_n$ (Grinberg~\cite{Grinberg}).

\paragraph{The Springer correspondence ($n=2$).}
Decomposing the Springer sheaf under the action of $S_2=\{1,s\}$ gives
\[
  R\pi_*\C=\underbrace{\C_{\N}}_{s=+1}\ \oplus\ \underbrace{\C_{\{0\}}[-2]}_{s=-1}.
\]
The part with $s=+1$ (trivial representation) is the constant sheaf on the whole nilpotent cone (the closure of the regular nilpotent orbit); the part with $s=-1$ (sign representation) is supported only at the origin (the zero orbit).
Thus the irreducible representations $\{\text{trivial},\ \text{sign}\}$ of $S_2$ correspond bijectively to the nilpotent orbits $\{\text{regular},\ \text{zero}\}$.
This is the simplest case of the \textbf{Springer correspondence}.
For general $n$, the irreducible representations of $S_n$ (Young diagrams) correspond bijectively to the nilpotent orbits (Jordan types, again Young diagrams)~\cite{Springer}.
(There are differing conventions as to which representation goes with which orbit, differing by a twist by the sign representation.)

\subsection{The Hotta--Kashiwara system: equations for invariant functions with fixed eigenvalues}\label{sec:HK}

Finally, we view the same phenomenon from the side of differential equations ($D$-modules).

\paragraph{The equations.}
Consider functions $u(A)$ of a matrix $A\in\g$ satisfying the following two conditions.
\begin{enumerate}
\item \textbf{Invariance}: $u(gAg^{-1})=u(A)$; that is, $u$ is a function of the eigenvalues of $A$ only.
\item \textbf{Fixed eigenvalues}: for the constant-coefficient differential operator $P(\partial)$ built from an invariant polynomial $P$ (for example $\tr(A^2)$), $P(\partial)u=P(B)\,u$, where $B$ is a fixed matrix (its eigenvalues $\beta$ are the ``fixed eigenvalues'').
\end{enumerate}
The $D$-module defined by all these equations is called the \textbf{Hotta--Kashiwara system} (also the Harish-Chandra system)~\cite{HottaKashiwara,HTT}.
A typical solution is the orbital integral
\[
  u_B(A)=\int_{U(n)}e^{\tr(A\,gBg^{-1})}\,dg .
\]
Indeed $P(\partial_A)e^{\tr(AC)}=P(C)e^{\tr(AC)}$, and $P(gBg^{-1})=P(B)$ since $P$ is invariant.
This is precisely the \textbf{HCIZ integral} of Part~VIII, and the integral over $U(n)$ has the closed form $\det[e^{a_i\beta_j}]/(\Delta(a)\Delta(\beta))$.

\paragraph{Solving it for $n=2$.}
Let $A=\begin{pmatrix}x&y\\z&-x\end{pmatrix}$ and fix $B$ with eigenvalues $\pm\beta$.
Since $\tr(AC)=2xa+yc+zb$ for $C=\bigl(\begin{smallmatrix}a&b\\c&-a\end{smallmatrix}\bigr)$, the operator corresponding to the invariant polynomial $q(C)=a^2+bc$ is
\[
  \square=\tfrac14\partial_x^2+\partial_y\partial_z,\qquad \square\,e^{\tr(AC)}=q(C)\,e^{\tr(AC)} .
\]
Invariant functions are functions $u=\varphi(t)$ of $t=x^2+yz$, and the chain rule gives the ordinary differential equation in $t$
\begin{equation}
  \square\varphi(t)=t\,\varphi''(t)+\tfrac32\varphi'(t)=\beta^2\varphi(t) \label{eq:HK2}
\end{equation}
(adding $\frac14\partial_x^2\varphi=\frac12\varphi'+x^2\varphi''$ and $\partial_y\partial_z\varphi=\varphi'+yz\varphi''$).
With $\rho=\sqrt t$ (an eigenvalue of $A$) it becomes $(\rho\varphi)''=4\beta^2(\rho\varphi)$, with solutions
\[
  \varphi_1=\frac{\sinh(2\beta\sqrt t)}{\sqrt t},\qquad \varphi_2=\frac{\cosh(2\beta\sqrt t)}{\sqrt t} .
\]
$\varphi_1$ is an entire function of $t$ and agrees with the orbital integral $u_B$ (the case $n=2$ of HCIZ, $\propto\sinh(2\rho\beta)/(\rho\beta)$).
\begin{itemize}
\item \textbf{$t=0$ (collision of the eigenvalues of $A$) is a regular singular point}. The exponents are $0$ and $-\frac12$; $\varphi_1$ is single-valued, while $\varphi_2\sim t^{-1/2}$ changes sign around $t=0$.
      The monodromy on the solution space is thus $\diag(1,-1)$, the sum of the trivial and sign representations of $S_2$ acting by $\sqrt t\mapsto-\sqrt t$ (exchange of the eigenvalues of $A$);
      it has the same shape as the decomposition $\C_\N\oplus\C_{\{0\}}[-2]$ of the Springer sheaf.
\item \textbf{$t=\infty$ is an irregular singular point} (for $\beta\ne0$): the solutions behave like $e^{\pm2\beta\sqrt t}$.
\item \textbf{For $\beta=0$} (all fixed eigenvalues equal to $0$), \eqref{eq:HK2} becomes $t\varphi''+\frac32\varphi'=0$, with solutions $1$ and $t^{-1/2}$ only, and the irregular singularity disappears.
      The Hotta--Kashiwara system then corresponds (via the Fourier transform) to the $D$-module of the Springer sheaf, whose endomorphism ring is the group ring of $S_n$: this is the Springer correspondence from the side of $D$-modules~\cite{HottaKashiwara}.
\end{itemize}
In short, the content of the $D$-module version of the Springer correspondence is that \textbf{the monodromy at the regular singularity at the collision of eigenvalues ($t=0$) yields representations of the symmetric group, which correspond to nilpotent orbits}.
(Hotta and Kashiwara~\cite{HottaKashiwara} proved that this invariant system is holonomic, and that its variant (the Fourier transform) is regular holonomic and is related, through the Riemann--Hilbert correspondence, to the Springer representations of the Weyl group. A good textbook reference is \cite{HTT}.)

\subsection{Comparison}
We summarize the two viewpoints in a table. The most important difference is that, for the adjoint quotient map, a ``collision of eigenvalues'' is a singularity inside the fibre (the vanishing sphere being the sphere of eigenvectors),
whereas for the Oja--Brockett potential a collision of eigenvalues is the discriminant in parameter space, and there is one vanishing sphere for each equilibrium.
Accordingly, the monodromy appears in different guises: as reflections (the reflection representation of the Weyl group) for the adjoint quotient, and as permutations of vanishing spheres (the transpositions of Section~\ref{sec:monodromy}) for the Oja--Brockett potential.

\begin{center}
\small
\begin{tabular}{@{}p{0.2\textwidth}p{0.36\textwidth}p{0.36\textwidth}@{}}
\toprule
 & Adjoint quotient (Slodowy slice) & Oja--Brockett potential\\
\midrule
Space & Space of matrices $\g$ & Space of candidate eigenvectors $\C^{n\times k}$\\
Bouquet & $\bigvee^{n-1}S^2$ & $\bigvee^{\mu(n,k)}S^{nk-1}$\\
Origin of vanishing spheres & Collisions of adjacent eigenvalues & Each equilibrium (real or non-real)\\
Role of eigenvalue collisions & Singularity in the fibre & Discriminant in parameter space\\
$D$-module & Hotta--Kashiwara system (regular singular at collisions) & Oscillatory integral (irregular singular at $\hbar=0$)\\
\bottomrule
\end{tabular}
\end{center}
Comparing the two within a single framework is one of the problems of Part~IX.

\part{Band matrices, repeated eigenvalues and the S-Oja--Brockett flow}

Up to this point we have mainly treated the case in which the eigenvalues of $A$ and $D$ are distinct, and have regarded coincidences of eigenvalues from the outside, as ``walls in parameter space'' (Sections~\ref{sec:disc}, \ref{sec:escape} and~\ref{sec:maslov}).
In this part we change the viewpoint and confront \textbf{coefficients whose eigenvalues remain coincident}. We further extend the discussion to the \textbf{S-Oja--Brockett equation}~\cite{Yoshizawa23}, in which the coefficient matrix $A$ need not be symmetric, and consider the cases in which $A$ is tridiagonal, pentadiagonal, or in general $(2\ell+1)$-diagonal (with \textbf{band half-width $\ell$}).

\begin{figure}[t]
\centering
\includegraphics[width=\textwidth]{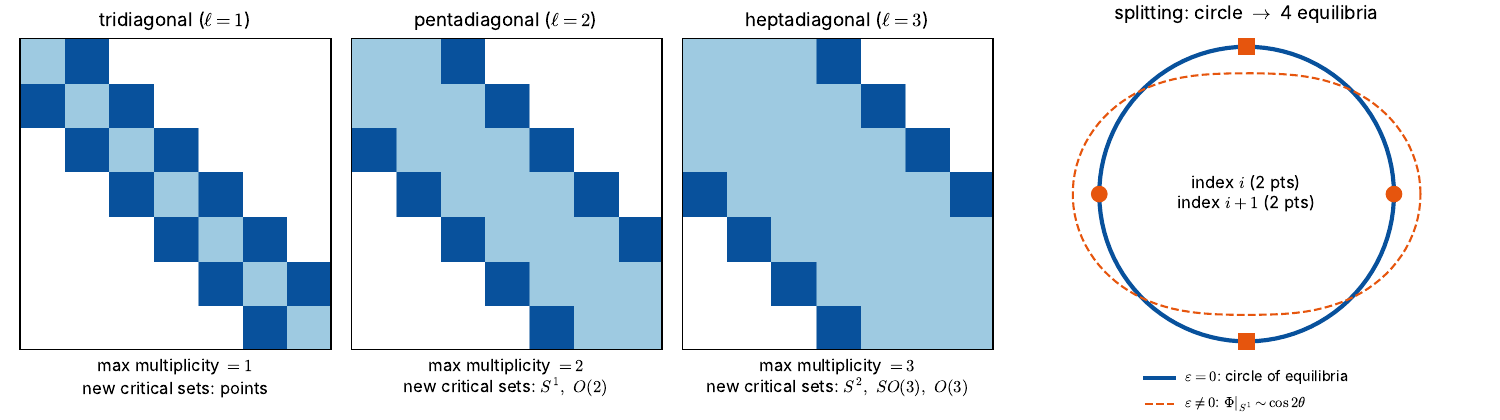}
\caption{The band ladder. Left three panels: nonzero patterns of tri-, penta- and heptadiagonal matrices (dark: the outermost diagonals). If the matrix is irreducible (outermost diagonals nonzero), eigenvalue multiplicities are at most $\ell$, and new topological types are added to the set of equilibria. Right: slightly separating a repeated eigenvalue splits a circle of equilibria into $4$ points ($2$ of index $i$ and $2$ of index $i+1$) (Theorem~\ref{thm:splitting}).}
\label{fig:band}
\end{figure}

A single question runs through this part:
\begin{quote}
\emph{When the band is widened by one step, from width $2\ell+1$ to $2\ell+3$, what new phenomena become possible?}
\end{quote}
The answer can be organized as a ``ladder'' (Figure~\ref{fig:band}).
\begin{itemize}
\item \textbf{Eigenvalues}: for an (irreducible) matrix of band half-width $\ell$, the multiplicity of an eigenvalue is at most $\ell$, and this bound is attained (Theorem~\ref{thm:ladder}). For tridiagonal matrices the eigenvalues are always simple; double eigenvalues first appear for pentadiagonal ones.
\item \textbf{Equilibria}: an eigenvalue of multiplicity $r$ produces continuous families of equilibria of Stiefel type $V_q(\R^r)$ (Theorem~\ref{thm:bstratum}). Each widening of the band adds new topological types to the set of equilibria (points $\to$ circles and $O(2)$ $\to$ $S^2$, $SO(3)$, $O(3)$ $\to\cdots$).
\item \textbf{Global topology}: the topology of the families of equilibria is tied exactly, by a ``splitting formula'', to the generating function of indices in the case of distinct eigenvalues (Theorem~\ref{thm:splitting}). Only the \textbf{parity of the multiplicities} affects the Euler characteristic (Corollary~\ref{cor:parity}).
\item \textbf{The complex world}: in the presence of multiplicities, the Euler characteristic of the generic fibre, the number of solutions of the equation with constant term, and the number of spheres of the bouquet shrink to different quantities (the number of eigenvalues of odd multiplicity, the number of distinct eigenvalues), so that \textbf{the bouquet splits into three different shadows} (Theorems~\ref{thm:chimult} and~\ref{thm:tiltmult}).
\item \textbf{Lagrangian singularities}: the corank of the singularities of the gradient map of the equation with constant term is at most $\ell+1$, and the discrepancy between the codimension predicted for the generic case by Thom polynomials (the Harris--Tu formula) and the actual codimension is determined by the multiplicities (Theorem~\ref{thm:corankladder}).
\end{itemize}

Notation for this part: $k$ is the number of columns and $D$ the weight matrix (positive definite symmetric, not necessarily diagonal). We write $\alpha$ for the distinct eigenvalues of $A$, $r_\alpha$ for their multiplicities and $E_\alpha$ for the eigenspaces; $\beta$ for the distinct eigenvalues of $D$, $k_\beta$ for their multiplicities and $F_\beta$ for the eigenspaces.

\section{The S-Oja--Brockett equation and symmetrization of band matrices}\label{sec:SOB}

\subsection{Reduction by a positive definite symmetrizer}

\begin{thm}[Reduction by a symmetrizer]\label{thm:symmetrizer}\proved\
Suppose that all eigenvalues of $A\in\R^{n\times n}$ are positive and that there is a positive definite symmetric matrix $S$ with $A^{\top}S=SA$ (i.e.\ $A$ is self-adjoint for the inner product defined by $S$).
Let $D$ be positive definite symmetric and consider the S-Oja--Brockett equation~\cite{Yoshizawa23}
\begin{equation}
  \dot X=\eta\bigl(AXD-XDX^{\top}SAX\bigr),\qquad\eta>0 . \label{eq:SOB}
\end{equation}
Then $C=S^{1/2}AS^{-1/2}$ is positive definite symmetric, and with $W=S^{1/2}X$, \eqref{eq:SOB} becomes
\[
  \dot W=\eta\bigl(CWD-WDW^{\top}CW\bigr),
\]
a symmetric Oja--Brockett flow. The equilibria are $X_*=S^{-1/2}W_*$, the linearizations are similar, and their eigenvalues are multiplied by $\eta$.
\end{thm}
\begin{proof}
$C^{\top}=S^{-1/2}A^{\top}S^{1/2}=S^{-1/2}(SAS^{-1})S^{1/2}=C$. Since $C$ is similar to $A$ its eigenvalues are positive, and being symmetric it is positive definite.
Substitute $X^{\top}SAX=W^{\top}S^{-1/2}SAS^{-1/2}W=W^{\top}CW$.
\end{proof}
\noindent
Consequently, \textbf{both the real structure and the complex structure (critical points, bouquet, discriminant, $D$-module) of the S-Oja--Brockett flow are determined by the eigenvalues of the symmetrization $C$ alone},
since the potential is $\Phi_C(S^{1/2}X)$ and the two are related by a linear change of variables.
The complex structure of S-Oja--Brockett stated as a conjecture in Section~\ref{sec:generalization} follows immediately from this reduction.
In the rest of this part we write $A$ again for $C$ and study the symmetric flow
\begin{equation}
  \dot X=F(X):=AXD-XDX^{\top}AX, \label{eq:SOBsym}
\end{equation}
which is the Oja--Brockett flow of this work itself (the only generalization being that $D$ need not be diagonal).

\subsection{Positive diagonal symmetrizers and the graph of the band}

In practice, the important case is when $S$ can be chosen to be a \textbf{positive diagonal matrix} (a diagonal similarity preserves the band shape).

\begin{prop}[Existence of a positive diagonal symmetrizer]\label{prop:diagsym}\proved\
Let $\Gamma$ be the support graph of $A=(a_{ij})$ (with an edge $\{i,j\}$ whenever at least one of $a_{ij},a_{ji}$ is nonzero).
A positive diagonal matrix $S=\diag(s_1,\dots,s_n)$ with $A^{\top}S=SA$ exists if and only if
\begin{enumerate}
\item $a_{ij}a_{ji}>0$ on every edge (no pair with exactly one zero, and no pair of opposite signs), and
\item $\prod_q a_{i_qi_{q+1}}/a_{i_{q+1}i_q}=1$ along every cycle $i_1\to\cdots\to i_p\to i_1$ of $\Gamma$.
\end{enumerate}
It suffices to check the cycle condition on a basis of the cycle space; $S$ can then be constructed by propagating $s_j/s_i=a_{ij}/a_{ji}$ along a spanning tree.
The symmetrization is given by $C_{ij}=\operatorname{sgn}(a_{ij})\sqrt{a_{ij}a_{ji}}$.
\end{prop}
\begin{proof}
The $(i,j)$ entry of $A^{\top}S=SA$ is $a_{ji}s_j=s_ia_{ij}$; a positive solution exists iff (1) holds and $s_j/s_i=a_{ij}/a_{ji}$. Multiplying along a cycle gives (2). Conversely, the values propagated along a spanning tree satisfy the conditions on all edges by the cycle conditions.
The last formula follows from $C_{ij}=s_i^{1/2}a_{ij}s_j^{-1/2}$ and $s_j/s_i=a_{ij}/a_{ji}$.
\end{proof}

The support graph of a matrix of band half-width $\ell$ is the $\ell$-th power $P_n^{\ell}$ of the path $P_n$ (with $i,j$ joined whenever $|i-j|\le\ell$).

\begin{thm}[Number of symmetrization conditions for band matrices]\label{thm:bandcycles}\proved\
Let $n>\ell\ge1$ and suppose all entries inside the band are nonzero ($a_{ij}\ne0$ for $|i-j|\le\ell$).
\begin{enumerate}
\item The conditions for the existence of a positive diagonal symmetrizer consist of the sign conditions $a_{ij}a_{ji}>0$ and the triangle identities
      \[
        a_{i,i+d-1}\,a_{i+d-1,i+d}\,a_{i+d,i}=a_{i+d-1,i}\,a_{i+d,i+d-1}\,a_{i,i+d}\qquad(2\le d\le\ell,\ 1\le i\le n-d).
      \]
      These are independent, and their number equals the dimension of the cycle space,
      \[
        c(n,\ell)=(\ell-1)n-\frac{\ell(\ell+1)}2+1 .
      \]
\item Widening the band from $2\ell+1$ to $2\ell+3$ adds exactly $n-\ell-1$ conditions.
\item The set of diagonally symmetrizable band matrices has dimension exactly $n-1$ larger than the space $J_\ell$ of symmetric band matrices (of dimension $n+\sum_{d=1}^{\ell}(n-d)$).
\end{enumerate}
\end{thm}
\begin{proof}
(1) $P_n^{\ell}$ has $E=\sum_{d=1}^{\ell}(n-d)=\ell n-\ell(\ell+1)/2$ edges and is connected, so its cycle space has dimension $E-n+1=c(n,\ell)$.
For each edge $\{i,i+d\}$ of length $d\ge2$ (an edge not in the spanning tree $P_n$) take the triangle $\{i,i+d-1,i+d\}$.
This triangle contains one edge of length $d$ and one edge each of lengths $d-1$ and $1$; a triangular-matrix argument with respect to edge lengths shows that these cycles are linearly independent, and their number $\sum_{d=2}^{\ell}(n-d)=E-(n-1)$ equals the dimension of the cycle space. Hence they form a basis.
Clearing denominators in the cycle condition for a triangle gives the identity above.
(2) $c(n,\ell+1)-c(n,\ell)=n-\ell-1$.
(3) Subtracting the number of conditions from the dimension $n+2E$ of all band matrices gives $n+2E-(E-n+1)=(n+E)+(n-1)$, which agrees with the dimension of the parametrization $A=S^{-1/2}CS^{1/2}$ ($C\in J_\ell$, $S$ positive diagonal modulo scalars).
\end{proof}
\noindent
Examples: for $\ell=1$ (tridiagonal) the only conditions are the sign conditions $b_ic_i>0$ (classical). For the pentadiagonal case $\ell=2$, $n=5$, with
$a_{i,i+1}=b_i$, $a_{i+1,i}=c_i$, $a_{i,i+2}=d_i$, $a_{i+2,i}=e_i$, they are the three identities $b_1b_2e_1=c_1c_2d_1$, $b_2b_3e_2=c_2c_3d_2$, $b_3b_4e_3=c_3c_4d_3$.
If part of the band vanishes, only the cycles actually contained in the support graph impose conditions.

\begin{rem}[Time-dependent coefficients]
If $A(t)$ depends on time, so does $S(t)$, and the transformation $W=S(t)^{1/2}X$ produces an extra term involving $\frac{d}{dt}S^{1/2}$.
Hence, when transferring the analysis of Section~\ref{sec:slow} to S-Oja--Brockett, one must distinguish the case of constant $S$ (for instance, tridiagonal with constant ratios $a_{i,i+1}/a_{i+1,i}$) from the general case.
\end{rem}

\section{Classification and linearization of equilibria in the presence of multiplicities}\label{sec:multeq}

The results of this section allow repeated eigenvalues for both $A$ and $D$. We state them in the $X$-coordinates (results in the $Y$-coordinates can be transferred by Theorem~\ref{thm:euclid}). Put $G=X^{\top}X$ and $M=X^{\top}AX$.

\begin{thm}[Necessary and sufficient conditions for equilibria]\label{thm:beq}\proved\
$X_*$ is an equilibrium of \eqref{eq:SOBsym} if and only if
\[
  G^2=G,\quad [G,D]=0,\quad [M,D]=0,\quad AX_*=X_*M,\quad GM=M .
\]
In particular $G$ is an orthogonal projection and $\rank G=\rank M=\rank X_*$.
\end{thm}
\begin{proof}
Along the flow one has $\dot G=DM+MD-MDG-GDM$ (computed directly from $F(X)=AXD-XDM(X)$).
At an equilibrium, with $H_0=G-I$, we get $MDH_0+H_0DM=0$. With $\tilde C=D^{1/2}MD^{1/2}\succeq0$ and $\tilde H=D^{1/2}H_0D^{1/2}$ this reads $\tilde C\tilde H+\tilde H\tilde C=0$, i.e.\ $(\gamma_i+\gamma_j)\tilde h_{ij}=0$ in an eigenbasis of $\tilde C$ ($\gamma\ge0$).
Hence $\operatorname{im}\tilde H\subset\ker\tilde C$, i.e.\ $\operatorname{im}H_0\subset D^{-1}\ker M$.
Since $A\succ0$, $\ker M=\ker X_*$, and $H_0v=-v$ for $v\in\ker M$; so $\ker M\subset\operatorname{im}H_0\subset D^{-1}\ker M$. The dimensions being equal, $\operatorname{im}H_0=\ker M=D^{-1}\ker M$.
$H_0$ is symmetric, equal to $-1$ on $\ker M$, with image in $\ker M$; hence $H_0=-P_{\ker M}$, i.e.\ $G=P_{(\ker M)^\perp}$, and since $\ker M$ is $D$-invariant, $[G,D]=0$.
Multiplying the equilibrium equation on the left by $X_*^{\top}$ gives $MD=GDM=DGM=DM$. Hence $[M,D]=0$, and $AX_*D=X_*DM=X_*MD$ yields $AX_*=X_*M$. The converse is checked by substitution.
\end{proof}

\begin{thm}[Geometric description and simultaneous normal form]\label{thm:bnormal}\proved\
For an equilibrium $X_*$ of rank $r$, $V=\operatorname{im}G\subset\R^k$ is $D$-invariant, $U=\operatorname{im}X_*\subset\R^n$ is $A$-invariant, $X_*|_V\colon V\to U$ is an isometry, and $X_*$ vanishes on $V^\perp$ (a \textbf{partial isometry}).
Moreover, choosing orthogonal matrices $Q,R$ and replacing $X_*\mapsto Q^{\top}X_*R$, $A\mapsto Q^{\top}AQ$, $D\mapsto R^{\top}DR$, one can achieve
\[
  X_*=\begin{pmatrix}I_r&0\\0&0\end{pmatrix},\quad A=\diag(\lambda_1,\dots,\lambda_n),\quad D=\diag(d_1,\dots,d_k),\quad M=\diag(\lambda_1,\dots,\lambda_r,0,\dots,0).
\]
The $\lambda_i$ and $d_j$ are not assumed to be distinct.
\end{thm}
\begin{proof}
By Theorem~\ref{thm:beq}, $G,M,D$ are mutually commuting symmetric matrices; take a common orthonormal eigenbasis whose first $r$ vectors span $\operatorname{im}G$.
By $AX_*=X_*M$, the images of these $r$ vectors under $X_*$ are orthonormal eigenvectors of $A$; extend them to an eigenbasis of $A$.
\end{proof}

\begin{thm}[Block decomposition of the linearization]\label{thm:bblocks}\proved\
Writing a perturbation in normal form as $K=(k_{ij})$, the linearization $L=DF(X_*)$ is the direct sum of the following independent blocks.
\begin{enumerate}
\item $i\le r$: $\dot k_{ii}=-2d_i\lambda_ik_{ii}$.
\item $i<j\le r$: the $2\times2$ matrix acting on $(k_{ij},k_{ji})$,
      $T_{ij}=\begin{pmatrix}d_j(\lambda_i-\lambda_j)-d_i\lambda_i&-d_i\lambda_j\\-d_j\lambda_i&d_i(\lambda_j-\lambda_i)-d_j\lambda_j\end{pmatrix}$, with
      \[
        \det T_{ij}=(d_i-d_j)(\lambda_i-\lambda_j)(d_i\lambda_i+d_j\lambda_j).
      \]
\item $r<i\le n$, $j\le r$ (unused row, used column): $\dot k_{ij}=d_j(\lambda_i-\lambda_j)k_{ij}$.
\item $i\le r<j$ (used row, unused column): $\dot k_{ij}=\lambda_i(d_j-d_i)k_{ij}$.
\item $i>r$, $j>r$: $\dot k_{ij}=\lambda_id_jk_{ij}$.
\end{enumerate}
Since the product $d_id_j\lambda_i\lambda_j$ of the off-diagonal entries of $T_{ij}$ is positive, its eigenvalues are distinct and real:
both negative if $(d_i-d_j)(\lambda_i-\lambda_j)>0$, one positive and one negative if $<0$, and one zero and one negative if $=0$.
\end{thm}
\begin{proof}
Substitute the normal form into $DF(X_*)[K]=AKD-KDM-X_*D(K^{\top}AX_*+X_*^{\top}AK)$ and compute entrywise.
The trace of $T_{ij}$ is $-2d_i\lambda_i-2d_j\lambda_j+d_i\lambda_j+d_j\lambda_i$; with $x=d_i/d_j$, $t=\lambda_i/\lambda_j$, $\operatorname{tr}/(d_j\lambda_j)=-2xt+x+t-2$, which is negative both for $x,t>1$ and for $x,t<1$.
When the determinant vanishes the trace is $-d_i(\lambda_i+\lambda_j)$ or $-\lambda_i(d_i+d_j)$, which is negative.
\end{proof}
\noindent
The signs correspond exactly to those of Theorem~\ref{thm:linearization} (the Hessian in $Y$-coordinates): positive eigenvalues of the linearization $=$ negative eigenvalues of the Hessian. The differences are that multiplicities are allowed and that $D$ need not be diagonal.

\begin{thm}[Formula for the numbers of eigenvalues]\label{thm:bcount}\proved\
For occupied indices $i\le r$ put $q_\alpha=\#\{i\le r:\lambda_i=\alpha\}$, $s_\beta=\#\{i\le r:d_i=\beta\}$ and $n_{\alpha\beta}=\#\{i\le r:\lambda_i=\alpha,\ d_i=\beta\}$. The numbers of positive, zero and negative eigenvalues of the linearization are
\begin{align*}
  N_+&=(n-r)(k-r)+\#\{j\le r<i:\lambda_i>\lambda_j\}+\#\{i\le r<j:d_j>d_i\}\\
  &\qquad+\#\{i<j\le r:(d_i-d_j)(\lambda_i-\lambda_j)<0\},\\
  N_0&=\sum_\alpha\Bigl[\tbinom{q_\alpha}2+q_\alpha(r_\alpha-q_\alpha)\Bigr]+\sum_\beta\Bigl[\tbinom{s_\beta}2+s_\beta(k_\beta-s_\beta)\Bigr]-\sum_{\alpha,\beta}\tbinom{n_{\alpha\beta}}2,\\
  N_-&=nk-N_+-N_0 .
\end{align*}
In particular, \textbf{an equilibrium of deficient rank ($r<k$) has at least $(n-r)(k-r)\ge1$ unstable directions}.
\end{thm}
\begin{proof}
Count the signs in each block of Theorem~\ref{thm:bblocks}. $N_0$ counts the pairs for which $T_{ij}$ has a zero eigenvalue ($\lambda_i=\lambda_j$ or $d_i=d_j$, by inclusion--exclusion) and the zeros in (3) and (4) (unused directions in the same eigenspace).
\end{proof}

\subsection{Strata of equilibria as group orbits}

\begin{thm}[Strata of equilibria]\label{thm:bstratum}\proved\
Fix an array of nonnegative integers $\mathbf n=(n_{\alpha\beta})$ with $q_\alpha=\sum_\beta n_{\alpha\beta}\le r_\alpha$ and $s_\beta=\sum_\alpha n_{\alpha\beta}\le k_\beta$ (\textbf{occupation data}).
The set $\mathcal E_{\mathbf n}$ of equilibria with occupation data $\mathbf n$ is \textbf{a single orbit} of the action $X\mapsto QXR^{\top}$ of the group $\mathcal G=\prod_\alpha O(E_\alpha)\times\prod_\beta O(F_\beta)$; hence it is a compact embedded submanifold, of dimension
\[
  d_{\mathbf n}=\sum_\alpha\Bigl(r_\alpha q_\alpha-\tfrac{q_\alpha(q_\alpha+1)}2\Bigr)+\sum_\beta\Bigl(k_\beta s_\beta-\tfrac{s_\beta(s_\beta+1)}2\Bigr)-\sum_{\alpha,\beta}\tbinom{n_{\alpha\beta}}2 .
\]
Moreover:
\begin{enumerate}
\item $N_0=d_{\mathbf n}$ and $\ker DF(X)=T_X\mathcal E_{\mathbf n}$ (the zero eigenvalue is semisimple); that is, \textbf{every family of equilibria is Morse--Bott nondegenerate}.
\item $\mathcal E_{\mathbf n}$ is a normally hyperbolic invariant manifold whose local stable and unstable manifolds have dimensions $d_{\mathbf n}+N_-$ and $d_{\mathbf n}+N_+$, respectively~\cite{HirschPughShub}.
\end{enumerate}
\end{thm}
\begin{proof}
By Theorem~\ref{thm:bnormal}, an equilibrium is obtained by choosing, for each $(\alpha,\beta)$, an isometry between an $n_{\alpha\beta}$-dimensional subspace of $E_\alpha$ and a subspace of $F_\beta$ of the same dimension, with subspaces sharing the same $\alpha$ (or $\beta$) mutually orthogonal.
If two equilibria have the same occupation data, this whole datum can be moved from one to the other by orthogonal transformations of each $E_\alpha$ and each $F_\beta$; so $\mathcal E_{\mathbf n}$ is a single orbit, and as an orbit of a compact group it is a compact embedded submanifold.
The dimension is obtained by counting the families of mutually orthogonal subspaces of $E_\alpha$ (partial flag manifolds), the analogous families in $F_\beta$, and the $O(n_{\alpha\beta})$ of isometries.
(1) Since $F\equiv0$ on $\mathcal E_{\mathbf n}$, $T_X\mathcal E_{\mathbf n}\subset\ker DF(X)$. Using $\binom q2+q(R-q)=Rq-q(q+1)/2$, the $N_0$ of Theorem~\ref{thm:bcount} equals $d_{\mathbf n}$, so equality holds. Zero eigenvalues occur only in diagonalizable blocks and are therefore semisimple.
(2) The nonzero eigenvalues are real and conjugate along the orbit, so there is a uniform spectral gap; the rest follows from the general theory of normally hyperbolic invariant manifolds~\cite{HirschPughShub}.
\end{proof}
\noindent
When the $\lambda$ are distinct and only the weights coincide, this agrees with Theorem~\ref{thm:morsebott}.
If $D$ has simple spectrum ($k_\beta=1$), then $\mathcal E_{\mathbf n}\cong\prod_\alpha V_{q_\alpha}(\R^{r_\alpha})$ (a product of Stiefel manifolds): one simply chooses, in each eigenspace $E_\alpha$, an orthonormal system for the columns occupying it.

\begin{rem}[Real critical sets versus bouquets]\label{rem:wedge}
Since equilibria are partial isometries, $\|X_*\|_F^2=\rank X_*$, and families of different ranks lie on different spheres $\|X\|_F^2=r$. Hence \textbf{distinct families of real equilibria never touch at a point}.
What we call a ``bouquet'' in this work is the shape not of the critical set but of \textbf{the generic fibre of the complexified potential} (Section~\ref{sec:bouquet}).
The topology of the real critical set (this section) and that of the complex fibre (Section~\ref{sec:bouquetmult}) are different objects; the splitting formula and the Euler identity of the next section relate them.
\end{rem}

\section{The band ladder: bounds on multiplicities and degeneracy loci}\label{sec:ladder}

\subsection{Bounds on multiplicities}

A matrix $A$ of band half-width $\ell$ ($a_{ij}=0$ for $|i-j|>\ell$) is called \textbf{irreducible} if all entries on its outermost diagonals are nonzero ($a_{i,i+\ell}a_{i+\ell,i}>0$ in the symmetrizable case).

\begin{thm}[The multiplicity ladder]\label{thm:ladder}\proved\
\begin{enumerate}
\item Every eigenvalue of an irreducible matrix of band half-width $\ell$ (not necessarily symmetric) has geometric multiplicity at most $\ell$. If the matrix is diagonally symmetrizable, the algebraic multiplicity is also at most $\ell$.
\item The bound is attained: for $1\le m\le\ell<n$ and $\lambda>0$ there exists a positive definite irreducible symmetric matrix of band half-width $\ell$ having $\lambda$ as an eigenvalue of multiplicity exactly $m$.
\end{enumerate}
In particular, the eigenvalues of an irreducible tridiagonal matrix ($b_ic_i>0$) are simple, and double eigenvalues first appear for pentadiagonal matrices.
\end{thm}
\begin{proof}
(1) Deleting the first $\ell$ rows and the last $\ell$ columns of $A-\lambda I$ leaves an $(n-\ell)\times(n-\ell)$ lower triangular submatrix with diagonal entries $a_{i,i+\ell}\ne0$. Hence $\rank(A-\lambda I)\ge n-\ell$. If $A$ is symmetrizable it is similar to a symmetric matrix, so algebraic and geometric multiplicities coincide.
(2) Let $L\in\R^{n\times(n-m)}$ be the matrix whose $j$-th column has generic nonzero real entries in rows $j$ through $\min(j+\ell,n)$ and zeros elsewhere, and put $A=\lambda I+LL^{\top}$.
$(LL^{\top})_{ii'}\ne0$ requires a column $j$ with $j\le i,i'\le j+\ell$, so $A$ has band half-width $\ell$.
The outermost entries are $(LL^{\top})_{i,i+\ell}=L_{ii}L_{i+\ell,i}$ (only the term $j=i$ survives); since $i\le n-\ell\le n-m$, the column $i$ exists, and the entry is generically nonzero.
$L$ is lower trapezoidal with nonzero diagonal entries $L_{jj}$, hence of rank $n-m$, so the multiplicity of $\lambda$ is exactly $m$. As $LL^{\top}\succeq0$, $A\succ0$.
\end{proof}

\subsection{Codimension of degeneracy loci and Thom polynomials}

Let $J_\ell^{\circ}$ be the space of irreducible symmetric matrices of band half-width $\ell$, and $\Sigma_m=\{A\in J_\ell^{\circ}:\text{some eigenvalue has multiplicity}\ge m\}$.

\begin{prop}[Codimension of degeneracy loci]\label{prop:ladcodim}\computed\
At the points $A$ constructed in Theorem~\ref{thm:ladder}(2), $\Sigma_m$ is a smooth submanifold of $J_\ell^{\circ}$ of codimension $\frac{m(m+1)}2-1$.
That is, for a basis $U\in\R^{n\times m}$ of the eigenspace, the map $Q\mapsto(\text{traceless part of }U^{\top}QU)$ from $J_\ell$ to $\mathrm{Sym}_0(m)$ is surjective.
\end{prop}
\noindent
For $(n,\ell,m)=(5,2,2),(6,2,2),(7,2,2),(6,3,2),(7,3,2),(6,3,3),(8,4,4)$ we took random constructed points and verified that the rank of this map is $\frac{m(m+1)}2-1$ ($=2,5,9$).
Thus \textbf{even within the band, double eigenvalues have codimension $2$, triple ones $5$ and quadruple ones $9$}: the von Neumann--Wigner codimensions (Section~\ref{sec:disc}) are preserved.

\begin{rem}[The ladder from the viewpoint of Thom polynomials]\label{rem:ladderthom}
For a family of symmetric matrices, the locus ``$A-\lambda I$ has corank $\ge m$ for some $\lambda$'' falls under the Harris--Tu formula for degeneracy loci of symmetric matrices~\cite{HarrisTu} (the simplest case of a Lagrangian Thom polynomial, \cite{KazarianSurvey}), with expected codimension $\frac{m(m+1)}2-1$.
Even for $m=\ell+1$ this number is smaller than $\dim J_\ell$, so \textbf{a computation with characteristic classes alone predicts points of multiplicity $\ell+1$ in $J_\ell$}.
By Theorem~\ref{thm:ladder}, however, all such points are pushed into the set of reducible matrices $\{\prod_ia_{i,i+\ell}=0\}$.
In other words, the band structure ``collects the class represented by the Thom polynomial onto a boundary divisor'', and each rung of the ladder can be understood as a step in which this confinement is released.
\end{rem}

\subsection{The tridiagonal case: a product formula for the discriminant}

For irreducible tridiagonal matrices, the spacings of the eigenvalues are bounded quantitatively in terms of the outer entries.

\begin{thm}[Discriminant of a Jacobi matrix]\label{thm:jacobidisc}\proved\
(The identity itself is a classical consequence of the three-term recurrence; for the general theory of Jacobi matrices see~\cite{Parlett}. We include a proof and use it as a lower bound for spacings.)
Let $A$ be a symmetric tridiagonal matrix with off-diagonal entries $\beta_1,\dots,\beta_{n-1}$, eigenvalues $\lambda_1,\dots,\lambda_n$, and first components $u_{11},\dots,u_{1n}$ of the normalized eigenvectors. Then
\[
  \prod_{i<j}(\lambda_i-\lambda_j)^2\cdot\prod_{i=1}^nu_{1i}^2=\prod_{p=1}^{n-1}\beta_p^{2(n-p)} .
\]
Consequently, for the minimal spacing $g$ and the spread $w=\lambda_{\max}-\lambda_{\min}$ of the eigenvalues,
\[
  g\ \ge\ n^{n/2}\,\frac{\prod_p|\beta_p|^{n-p}}{w^{\,n(n-1)/2-1}} .
\]
For diagonally symmetrizable tridiagonal matrices take $\beta_p=\sqrt{a_{p,p+1}a_{p+1,p}}$.
\end{thm}
\begin{proof}
Let $\chi_p$ be the characteristic polynomial of the principal submatrix on rows $p$ onwards; then the three-term recurrence $\chi_p=(x-a_p)\chi_{p+1}-\beta_p^2\chi_{p+2}$ holds.
At a root $\theta$ of $\chi_{p+1}$ we have $\chi_p(\theta)=-\beta_p^2\chi_{p+2}(\theta)$, so the resultants satisfy $\operatorname{Res}(\chi_p,\chi_{p+1})=\pm\beta_p^{2(n-p)}\operatorname{Res}(\chi_{p+1},\chi_{p+2})$, and inductively $|\operatorname{Res}(\chi_1,\chi_2)|=\prod_p\beta_p^{2(n-p)}$.
On the other hand, the first components of the eigenvectors are given by $u_{1i}^2=\chi_2(\lambda_i)/\chi_1'(\lambda_i)$ (residues of the spectral decomposition $((x-A)^{-1})_{11}=\chi_2/\chi_1$), and $\prod_i\chi_2(\lambda_i)=\pm\operatorname{Res}(\chi_1,\chi_2)$, $\prod_i\chi_1'(\lambda_i)=\pm\prod_{i<j}(\lambda_i-\lambda_j)^2$. Both sides are positive, so equality up to sign suffices.
The inequality follows from $\prod u_{1i}^2\le n^{-n}$ (arithmetic--geometric mean) and by bounding the non-minimal spacings by $w$.
\end{proof}
\noindent
\textbf{Numerical check}: for random Jacobi matrices with $n=3,4,6,8$ the ratio of the two sides was $1$ (error below $10^{-13}$).
\textbf{Consequence}: for the tridiagonal Oja--Brockett flow, collisions of eigenvalues (the discriminant, the failure of tameness, the escape of non-real critical points to infinity; Section~\ref{sec:escape}) can occur only when the outer entries $\beta_p$ approach $0$, and the proximity is measured by $\prod|\beta_p|^{n-p}$.
Combined with the escape rate $|\lambda_1-\lambda_2|^{-1/2}$ observed in Section~\ref{sec:escape}, the size of the non-real critical points is expected to be bounded above by about $\prod_p|\beta_p|^{-(n-p)/2}$.

\begin{rem}[Monodromy within the space of tridiagonal matrices]
Within symmetric tridiagonal matrices, the points with a double eigenvalue are those where some $\beta_p=0$ and the upper and lower blocks share an eigenvalue; they have codimension $2$.
Near such a point, the difference of the two eigenvalues and the ``effective coupling'' $\beta_p\,v_pw_1$ ($v$, $w$ eigenvectors of the upper and lower blocks; $v_pw_1\ne0$ for irreducible blocks) serve as local coordinates, so going once around this locus reverses the signs of the eigenvectors (the Berry phase of Section~\ref{sec:monodromy}).
That is, \textbf{the monodromy around eigenvalue collisions survives the restriction to tridiagonal matrices}, although the collisions themselves lie only on reducible matrices.
\end{rem}

\section{Topology of critical manifolds: the Euler identity and the splitting formula}\label{sec:splitting}

\subsection{The Euler identity and parity}

\begin{prop}[Morse--Bott Euler identity]\label{prop:beuler}\proved\
Let $N_+(\mathbf n)$ be the index of the stratum $\mathcal E_{\mathbf n}$ (the number of positive eigenvalues of the linearization $=$ the number of negative eigenvalues of the Hessian). Then
\[
  \sum_{\mathbf n}(-1)^{N_+(\mathbf n)}\chi(\mathcal E_{\mathbf n})=1 .
\]
\end{prop}
\begin{proof}
The potential is coercive (Theorem~\ref{thm:YHS}), and by Theorem~\ref{thm:bstratum} all critical sets are Morse--Bott nondegenerate.
By Morse--Bott theory, the Euler characteristic $1$ of $\R^{nk}$ is the sum of the contributions $\chi(D\nu^-,S\nu^-)=(-1)^{\operatorname{ind}C}\chi(C)$ of the critical manifolds $C$.
\end{proof}

\begin{lem}\label{lem:stiefelchi}
$\chi(V_q(\R^r))$ equals $1$ for $q=0$, $1+(-1)^{r-1}$ for $q=1$ ($2$ for odd $r$, $0$ for even $r$), and $0$ for $q\ge2$.
\end{lem}
\begin{proof}
$V_1(\R^r)=S^{r-1}$. For $q\ge2$, rotations in the plane spanned by the first two vectors give a free circle action, so $\chi=0$.
\end{proof}

\begin{cor}[The parity principle]\label{cor:parity}\proved\
If $D$ has simple spectrum, the only strata contributing to the Euler identity are those in which each eigenspace $E_\alpha$ is occupied by at most one column and all occupied eigenvalues have odd multiplicity $r_\alpha$.
In particular, for $k=1$, with the distinct eigenvalues of $A$ ordered as $\gamma_1>\cdots>\gamma_s$ (multiplicities $m_1,\dots,m_s$), the identity reads
\[
  (-1)^n+\sum_{\alpha=1}^s(-1)^{m_1+\cdots+m_{\alpha-1}}\bigl(1+(-1)^{m_\alpha-1}\bigr)=1,
\]
and \textbf{eigenvalues of even multiplicity do not contribute to the Euler characteristic}.
\end{cor}
\noindent
The same parity principle appears in the Euler characteristic of the complex generic fibre (Theorem~\ref{thm:chimult}).

\subsection{The splitting formula: what is born when repeated eigenvalues are separated}

\begin{thm}[Splitting formula]\label{thm:splitting}\proved\ $+$\computed\
Let $D$ have simple spectrum. When each eigenvalue $\alpha$ of $A$ (of multiplicity $r_\alpha$) is split slightly into distinct values, each stratum $\mathcal E_{\mathbf n}\cong\prod_\alpha V_{q_\alpha}(\R^{r_\alpha})$ splits into
$\prod_\alpha2^{q_\alpha}r_\alpha!/(r_\alpha-q_\alpha)!$ nondegenerate equilibria, whose index generating function is $t^{N_+(\mathbf n)}\prod_\alpha2^{q_\alpha}\frac{[r_\alpha]_t!}{[r_\alpha-q_\alpha]_t!}$. Consequently
\[
  P_{n,k}(t)=\sum_{\mathbf n}t^{N_+(\mathbf n)}\prod_\alpha2^{q_\alpha}\frac{[r_\alpha]_t!}{[r_\alpha-q_\alpha]_t!}
\]
(the left-hand side being the generating function of Theorem~\ref{thm:P}).
\end{thm}
\begin{proof}[Sketch of proof]
Perturb $A$ within each eigenspace $E_\alpha$ to $A+\varepsilon\Delta$, where $\Delta$ has distinct eigenvalues on $E_\alpha$.
By the general theory of perturbations of Morse--Bott functions, the critical points near $\mathcal E_{\mathbf n}$ correspond to the critical points of the function $h$ obtained by restricting the first-order term in $\varepsilon$ to $\mathcal E_{\mathbf n}$, and their index is $N_+(\mathbf n)+\operatorname{ind}h$.
Computing the first-order term at an equilibrium $X$ (with $j$-th column $u_j\in E_\alpha$), from $YDY^{\top}=\sum_jd_ju_ju_j^{\top}$ and the like one finds
\[
  h=-\tfrac12\,\alpha\sum_{j}d_j^2\,u_j^{\top}\Delta u_j,
\]
a Brockett function on the Stiefel manifold $V_{q_\alpha}(E_\alpha)$ (with distinct weights $d_j^2$).
Its critical points are the $2^{q}r!/(r-q)!$ points at which the $u_j$ are (signed) eigenvectors of $\Delta$, and modulo the group of signs it becomes a $\Z/2$-perfect Morse function on a partial flag manifold (Theorem~\ref{thm:St}). Hence the index generating function is $2^q[r]_t!/[r-q]_t!$, which is palindromic and therefore independent of the sign of $\varepsilon$.
\end{proof}
\noindent
\textbf{Numerical check}: for $(n,k)$ and multiplicities $(3,2;\,2{+}1)$, $(4,2;\,3{+}1)$, $(5,3;\,2{+}2{+}1)$, $(5,3;\,3{+}2)$, counting directly the indices of all equilibria for a perturbed $A$ agreed with the right-hand side.

\subsection{Example: \texorpdfstring{$3\times2$}{3x2} with multiplicities \texorpdfstring{$2+1$}{2+1}}\label{sec:ex32}

Let $A$ have eigenvalues $(a,a,c)$ ($a\ne c$), and $D=\diag(d_1,d_2)$ with $d_1>d_2$.
This can occur if $A$ is pentadiagonal (for $n=3$, a general symmetric matrix) but not if $A$ is irreducible tridiagonal (Theorem~\ref{thm:ladder}).

\begin{prop}\label{prop:ex32}\proved\
The set of equilibria consists of \textbf{$8$ circles and $5$ points}. Their description and indices ($N_+$) are as follows (for $a>c$; values for $a<c$ in parentheses).
\begin{center}
\small
\begin{tabular}{@{}llccc@{}}
\toprule
Rank & Family & Number & Topology & $N_+$\\
\midrule
$0$ & Origin & $1$ & point & $6$ $(6)$\\
$1$ & Column $1$ on the unit circle of $E_a$ & $1$ & $S^1$ & $2$ $(3)$\\
$1$ & Column $2$ on the unit circle of $E_a$ & $1$ & $S^1$ & $3$ $(4)$\\
$1$ & Column $1$ equal to $\pm e_3$ & $2$ & point & $4$ $(2)$\\
$1$ & Column $2$ equal to $\pm e_3$ & $2$ & point & $5$ $(3)$\\
$2$ & Both columns an orthonormal basis of $E_a$ ($O(2)$) & $2$ & $S^1$ & $0$ $(2)$\\
$2$ & Column $1$ in $E_a$, column $2$ equal to $\pm e_3$ & $2$ & $S^1$ & $1$ $(1)$\\
$2$ & Column $2$ in $E_a$, column $1$ equal to $\pm e_3$ & $2$ & $S^1$ & $2$ $(0)$\\
\bottomrule
\end{tabular}
\end{center}
All the circle families are Morse--Bott ($N_0=1$). For $a>c$ the global minimum consists of the two circles of $O(2)$; for $a<c$ it consists of the two circles ``column $2$ in $E_a$, column $1$ equal to $\pm e_3$''.
\end{prop}
\begin{proof}
The families follow from the classification for $D$ with simple spectrum (the remark after Theorem~\ref{thm:bstratum}), and the indices are computed by Theorem~\ref{thm:bcount} (and were also checked numerically).
\end{proof}
\noindent
\textbf{Cross-checks.}
(i) Euler identity: circles have $\chi=0$, so only the points contribute; for $a>c$, $(+1)+2(+1)+2(-1)=1$.
(ii) Splitting formula: each circle splits into $4$ points ($2$ of index $i$ and $2$ of index $i+1$), giving $8\times4+5=37$ points, in agreement with the $37$ points for distinct eigenvalues.
The index generating function, $4+8t+10t^2+8t^3+4t^4+2t^5+t^6=P_{3,2}(t)$, also agrees.

\subsection{The band ladder and the topological types of critical manifolds}

Combining Theorems~\ref{thm:ladder} and~\ref{thm:bstratum}: when $D$ has simple spectrum, the families of equilibria occurring for an irreducible $A$ of band half-width $\ell$ are restricted to the form $\prod_\alpha V_{q_\alpha}(\R^{r_\alpha})$ with $r_\alpha\le\ell$.
\begin{center}
\small
\begin{tabular}{@{}p{0.2\textwidth}p{0.11\textwidth}p{0.3\textwidth}p{0.3\textwidth}@{}}
\toprule
Band & Max.\ multipl. & New families & Points born from one family by splitting\\
\midrule
Tridiagonal ($\ell=1$) & $1$ & (points only; Morse function) & ---\\
Pentadiagonal ($\ell=2$) & $2$ & $S^1=V_1(\R^2)$, $O(2)=V_2(\R^2)$ & $2(1+t)$, $4(1+t)$\\
Heptadiagonal ($\ell=3$) & $3$ & $S^2$, $V_2(\R^3)\cong SO(3)$, $O(3)$ & $2[3]_t$, $4[3]_t[2]_t$, $8[3]_t[2]_t$\\
$(2\ell+1)$-diagonal & $\ell$ & $V_q(\R^{\ell})$, $q\le\ell$ & $2^q[\ell]_t!/[\ell-q]_t!$\\
\bottomrule
\end{tabular}
\end{center}
Widening the band by one step raises the multiplicity bound by $1$ and adds the Stiefel manifolds $V_q(\R^{\ell+1})$. Among them, only the even-dimensional sphere $S^{\ell}$ (for even $\ell$) contributes to the Euler identity.

\section{The complex world: how repeated eigenvalues change the bouquet}\label{sec:bouquetmult}

Let $k=1$, and let $\gamma_1,\dots,\gamma_s$ be the distinct eigenvalues of $A$, with multiplicities $m_1,\dots,m_s$ ($\sum m_\alpha=n$). Complexify the potential $f(y)=\frac14q^2-\frac12\sum_ic_iy_i^2$ ($q=\sum y_i^2$, $c_i=\lambda_i\mu$).
If the eigenvalues are distinct, the generic fibre is $\bigvee^{2n+1}S^{n-1}$ (Theorem~\ref{thm:k1}). In the presence of multiplicities, $f$ becomes $O(m_\alpha,\C)$-invariant on each eigenspace, and the critical points form complex quadrics $\{y_\alpha\cdot y_\alpha=\gamma_\alpha\mu\}$ (non-compact, so $f$ is not tame).

\begin{thm}[Euler characteristic of the generic fibre]\label{thm:chimult}\proved\
Let $o$ be \textbf{the number of eigenvalues of odd multiplicity}. Then the Euler characteristic of the generic fibre $F$ of $f$ is
\[
  \chi(F)=1+(-1)^{n-1}(2o+1).
\]
If the eigenvalues are distinct, $o=n$ and this agrees with the value for the bouquet $\bigvee^{2n+1}S^{n-1}$.
\end{thm}
\begin{proof}
With $s_\alpha=\sum_{i\in\alpha}y_i^2$ we have $f=g(s):=\frac14(\sum_\alpha s_\alpha)^2-\frac12\sum_\alpha\gamma_\alpha s_\alpha$.
The fibres of the map $y\mapsto s$ are products of quadrics $Q_{m_\alpha}=\{y_\alpha\cdot y_\alpha=s_\alpha\}$ ($\simeq S^{m_\alpha-1}$, $\chi=e_\alpha:=1+(-1)^{m_\alpha-1}$) for components with $s_\alpha\ne0$ and cones (contractible, $\chi=1$) for components with $s_\alpha=0$, both locally trivial.
Stratify $\{g=t\}$ according to which $s_\alpha$ vanish: for the set $R$ of remaining indices, $W_R=\{g=t\}\cap\{s_\alpha=0\ (\alpha\notin R)\}$ is $\C^{|R|-1}$ if $|R|\ge2$ ($g$ is linear in one of the remaining variables), two points if $|R|=1$, and empty if $R=\emptyset$.
By additivity and multiplicativity of the Euler characteristic (M\"obius inversion),
\[
  \chi(F)=\sum_R\chi(W_R)\prod_{\alpha\in R}e_\alpha\prod_{\alpha\notin R}(1-e_\alpha)=1-\prod_\alpha(1-e_\alpha)+\sum_\alpha e_\alpha\prod_{\beta\ne\alpha}(1-e_\beta)
\]
(using $e+(1-e)=1$). Substituting $e_\alpha=2$ (odd) or $0$ (even) gives $1-(-1)^o+2o(-1)^{o-1}=1+(-1)^{o-1}(2o+1)$, and since $n\equiv o\pmod2$ the claim follows.
\end{proof}

\begin{ex}[The bouquet comes untied]
If $A=\lambda I$ ($s=1$), then $F=Q_n(\sigma_1)\sqcup Q_n(\sigma_2)\simeq S^{n-1}\sqcup S^{n-1}$, and \textbf{the fibre is not even connected}:
the bouquet of $2n+1$ spheres for distinct eigenvalues comes untied into two separate spheres.
For $n=2$, $\chi$ changes from $-4$ ($\bigvee^5S^1$) to $0$ ($S^1\sqcup S^1$).
\end{ex}

\begin{thm}[Number of solutions of the equation with constant term]\label{thm:tiltmult}\proved\
For generic constant term $h$, the equation $\nabla f(y)=h$ has exactly $2s+1$ complex solutions ($s$ the number of distinct eigenvalues), and its Galois group is $S_{2s+1}$. The number of real solutions is $1+2m'$ ($0\le m'\le s$).
\end{thm}
\begin{proof}
Substituting $y_i=h_i/(q-c_i)$, the secular function becomes $\varphi(q)=q-\sum_\alpha H_\alpha^2/(q-\gamma_\alpha\mu)^2$ ($H_\alpha^2=\sum_{i\in\alpha}h_i^2$), a secular equation with $s$ poles (Theorem~\ref{thm:secular}).
Since the $H_\alpha^2$ take generic values, Theorems~\ref{thm:secular} and~\ref{thm:galois} apply directly.
\end{proof}

\paragraph{Three shadows.}
The bouquet, expressed by the single number $\mu=2n+1$ when the eigenvalues are distinct, splits in the presence of multiplicities into three different quantities.
\begin{center}
\small
\begin{tabular}{@{}lccc@{}}
\toprule
Quantity & Distinct & With multiplicities & What it counts\\
\midrule
Number of spheres of the bouquet (when tame) & $2n+1$ & (not tame) & vanishing cycles\\
Euler-characteristic count $\mu_\chi$ & $2n+1$ & $2o+1$ & parity of multiplicities\\
Solutions with constant term $\mu_{\mathrm{tilt}}$ & $2n+1$ & $2s+1$ & distinct eigenvalues\\
\bottomrule
\end{tabular}
\end{center}
$\mu_\chi$ equals exactly the sum $1+\sum_\alpha e_\alpha$ of the Euler characteristics of the complex critical manifolds (the origin and the quadrics): \textbf{although $f$ is not tame, the Euler characteristic agrees with the Morse--Bott count}.
The generalization by a constant term (fibres of the gradient map), on the other hand, counts each family as a single point.
In terms of the band ladder: for tridiagonal matrices all three shadows equal $2n+1$, while for pentadiagonal matrices with $d$ double eigenvalues one has $\mu_\chi=2n+1-4d$ and $\mu_{\mathrm{tilt}}=2n+1-2d$, so that they separate for the first time.

\begin{rem}[The case $k\ge2$]
For $k\ge2$, when eigenvalues coincide, non-real critical points escape to infinity (Section~\ref{sec:escape}); for $(2,2)$, $8$ of them escape.
For tridiagonal matrices, by Theorem~\ref{thm:jacobidisc}, this escape is confined to outer entries approaching $0$.
A formula expressing the Euler characteristic of the generic fibre for $k\ge2$ in terms of multiplicities is open (Problem~\ref{prob:chimultk}).
\end{rem}

\section{The corank ladder of Lagrangian singularities}\label{sec:corankladder}

For the equation with constant term of Section~\ref{sec:tilt} ($k=1$), we study the singularities of the gradient map $\nabla f$ (degeneracy of the Hessian $\Hess f=\diag(q-c_i)+2yy^{\top}$) in the presence of repeated eigenvalues. Let $E_\alpha$ be the set of coordinates with eigenvalue $\gamma_\alpha$ (value of $c$), and $y_\alpha$ the corresponding components.

\begin{thm}[The corank ladder]\label{thm:corankladder}\proved\
\begin{enumerate}
\item If $q$ differs from every value of $c$, the corank of $\Hess f$ is at most $1$.
\item If $q=\gamma_\alpha$, the corank is
      \[
        \operatorname{corank}\Hess f=\begin{cases}m_\alpha-1,& y_\alpha\ne0,\\ m_\alpha,& y_\alpha=0,\ 1+2\sum_{j\notin E_\alpha}\frac{y_j^2}{\gamma_\alpha-c_j}\ne0,\\ m_\alpha+1,& y_\alpha=0,\ 1+2\sum_{j\notin E_\alpha}\frac{y_j^2}{\gamma_\alpha-c_j}=0.\end{cases}
      \]
\item Hence the maximal corank is $\max_\alpha m_\alpha+1$ ($\max m_\alpha$ if there are no other distinct eigenvalues), and for an irreducible $A$ of band half-width $\ell$ it is \textbf{at most $\ell+1$}.
\item Real points of corank $m_\alpha+1$ exist if and only if the factor-three rule of Theorem~\ref{thm:threefold} holds (with $c_l$ replaced by $\gamma_\alpha$).
\end{enumerate}
\end{thm}
\begin{proof}
Solve $Dv=-2(y\cdot v)y$ ($D=\diag(q-c_i)$).
(1) If $D$ is nonsingular, the solution space is at most one-dimensional.
(2) If $y_\alpha\ne0$, the $E_\alpha$ components give $y\cdot v=0$, hence $Dv=0$ and $\ker=E_\alpha\cap y^\perp$ (of dimension $m_\alpha-1$).
If $y_\alpha=0$, then $E_\alpha\subset\ker$, and in addition a solution $v=-2(y\cdot v)D^{-1}y$ (on $E_\alpha^\perp$) with $y\cdot v\ne0$ exists iff $1=-2y^{\top}D^{-1}y$, which is the condition in the table.
(3) Theorem~\ref{thm:ladder}. (4) The same convex-hull argument as in the proof of Theorem~\ref{thm:threefold}.
\end{proof}

\begin{rem}[Comparison with Thom polynomials: excess codimension due to symmetry]\label{rem:corankthom}
For the gradient map of a general quartic potential, the set of points of corank $r$ has codimension $\frac{r(r+1)}2$ (degeneracy loci of symmetric matrices, Harris--Tu~\cite{HarrisTu}; the leading part of the Thom polynomials of Lagrangian singularities, \cite{KazarianSurvey,MikoszPragaczWeber}).
For Oja--Brockett, the set of points of corank $r=m+1$ is $\{y_\alpha=0,\ q=\gamma_\alpha,\ 1+2\sum y_j^2/(\gamma_\alpha-c_j)=0\}$, of codimension only $m+2$.
The excess is $\frac{(m+1)(m+2)}2-(m+2)=\frac{(m+2)(m-1)}2$: $0$ for $m=1$ (no multiplicity; the $D_4$ umbilic), $2$ for $m=2$ and $5$ for $m=3$.
\textbf{The $O(m)$ symmetry of an eigenvalue of multiplicity $m$ breaks the Thom-polynomial prediction by exactly this amount} (the origin of the discrepancy in the case without multiplicities is discussed in Section~\ref{sec:thomOB}).
Moreover, for $m\ge2$ the whole hypersurface $\{q=\gamma_\alpha\}$ has corank $m-1\ge1$, and its image collapses to the set $\{h_\alpha=0\}$ of codimension $m$ in the space of real constant terms.
That the real bifurcation set has components not of codimension $1$ is a phenomenon peculiar to repeated eigenvalues, which never occurs for generic maps.
\end{rem}

\section{Summary: what the band width determines}\label{sec:bandsummary}

\begin{center}
\small
\begin{tabular}{@{}p{0.3\textwidth}p{0.2\textwidth}p{0.2\textwidth}p{0.22\textwidth}@{}}
\toprule
 & Tridiagonal & Pentadiagonal & $(2\ell+1)$-diagonal\\
\midrule
Conditions for diagonal symmetrization (besides signs) & $0$ & $n-2$ & $(\ell-1)n-\frac{\ell(\ell+1)}2+1$\\
Maximal eigenvalue multiplicity & $1$ & $2$ & $\ell$\\
Families of equilibria & isolated points (Morse) & $S^1$, $O(2)$ & $V_q(\R^{r})$, $r\le\ell$\\
Eigenvalue collisions & only as $\beta_p\to0$ (quantitative bound) & codimension $2$ & codimension $\frac{m(m+1)}2-1$\\
Complex: $\mu_\chi$, $\mu_{\mathrm{tilt}}$ ($k=1$) & $2n+1$, $2n+1$ & $2n+1-4d$, $2n+1-2d$ & $2o+1$, $2s+1$\\
Corank of Lagrangian singularities ($k=1$) & $\le2$ (up to $D_4$) & $\le3$ & $\le\ell+1$\\
\bottomrule
\end{tabular}
\end{center}
Widening the band by one step (i) adds $n-\ell-1$ symmetrization conditions, (ii) raises the multiplicity bound by one, (iii) adds new Stiefel manifolds to the families of equilibria, (iv) separates the shadows of the bouquet one by one, and (v) raises the bound on the corank of singularities of the gradient map by one.
All five arise from the ladder of a single quantity: the dimension of the eigenspaces.

\part{\texorpdfstring{$D$}{D}-modules: oscillatory integrals and the Stokes phenomenon}

The original claim of this work was the following.
\begin{quote}
When one considers the oscillatory integral $\int e^{-f/\hbar}$, the critical values $-\frac14\sum\lambda^2\mu^2$ appear as exponential factors of the irregular singularity at $\hbar=0$. In other words, the eigenvalues are encoded on the side of $D$-modules through the Stokes phenomenon.
\end{quote}
In this part we examine this claim by dividing it into three parts:
\begin{itemize}
\item (a) the oscillatory integral satisfies a $D$-module, and $\hbar=0$ is an irregular singular point;
\item (b) its exponential factors are the critical values;
\item (c) the role of the Stokes phenomenon.
\end{itemize}
To state the conclusion first: the claim is slightly imprecise, and is refined as follows (end of Section~\ref{sec:stokes}).
\textbf{The eigenvalues themselves} (critical values) are encoded in the \textbf{irregular type} of the $D$-module (the exponential factors $e^{-f(p)/\hbar}$),
while \textbf{their ordering and the intersection pattern of the vanishing cycles} are encoded in the \textbf{Stokes matrices}.
It is not that ``the eigenvalues are encoded through the Stokes phenomenon''; rather, the eigenvalues are visible directly as exponential factors, and the Stokes phenomenon records the relations among them.
Before that, we explain with the simplest example what it means for ``critical values to appear as exponential factors'' and what one learns from it.

\subsection*{Preliminary 1: how critical values appear (Laplace's method)}

\begin{figure}[h]
\centering
\includegraphics[width=\textwidth]{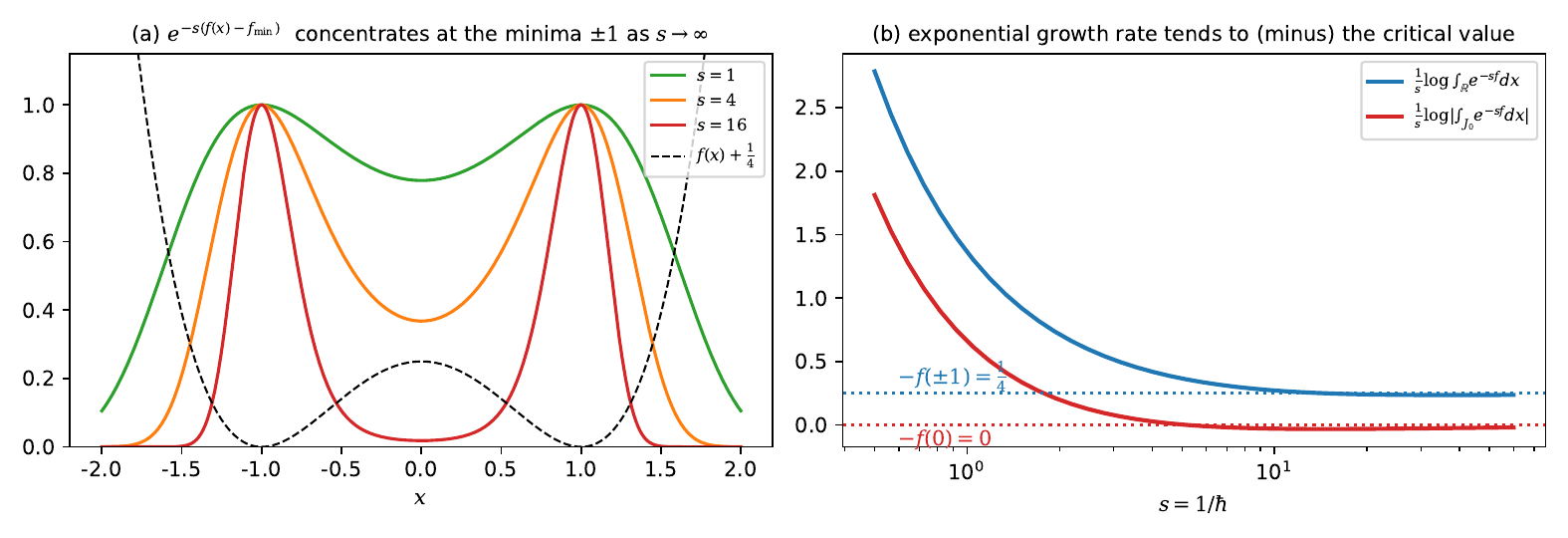}
\caption{Laplace's method ($f=\frac14x^4-\frac12x^2$). (a) $e^{-s(f-f_{\min})}$ concentrates at the minima $\pm1$ as $s$ grows.
(b) As $s\to\infty$, $\frac1s\log(\text{integral})$ tends to $-f(\pm1)=\frac14$ for the integral over the real axis and to $-f(0)=0$ for the integral over the thimble $J_0$.}
\label{fig:laplace}
\end{figure}

Let $N=1$, $f=\frac14x^4-\frac12x^2$, and let $s=1/\hbar$ grow.
\begin{enumerate}
\item \textbf{Concentration of the integrand.} $e^{-sf(x)}$ is large where $f$ is small, and the contrast becomes more extreme as $s$ increases.
      As $s\to\infty$, $e^{-sf}$ concentrates in the immediate vicinity of the minima $x=\pm1$ of $f$ (critical value $f(\pm1)=-\frac14$) (Figure~\ref{fig:laplace}(a)).
\item \textbf{Quadratic approximation.} Near a minimum $p$, $f(x)\approx f(p)+\frac12f''(p)(x-p)^2$, so
      \[
        \int e^{-sf(x)}dx\approx e^{-sf(p)}\int e^{-\frac s2f''(p)(x-p)^2}dx=e^{-sf(p)}\sqrt{\frac{2\pi}{s\,f''(p)}} .
      \]
      Adding the two contributions $p=\pm1$ gives $\int_\R e^{-sf}dx\approx2\sqrt{\pi/s}\,e^{s/4}$.
\item \textbf{The exponential growth rate is the critical value.} Taking logarithms and dividing by $s$,
      \[
        \frac1s\log\int_\R e^{-sf}dx\ \longrightarrow\ -f(p)=\frac14\qquad(s\to\infty)
      \]
      (blue curve in Figure~\ref{fig:laplace}(b)). \textbf{The ``rate'' at which the integral grows exponentially in $s$ is exactly the critical value (with its sign changed).}
\item \textbf{Other critical points.} The integral over the real axis sees only the minima. Integrating instead over the thimble $J_0$ (the imaginary axis) through the critical point $0$, the growth rate is $-f(0)=0$ (red curve).
      Considering the integrals over all $\mu$ thimbles, all $\mu$ critical values appear as growth rates; the same holds for non-real critical points.
\end{enumerate}

\subsection*{Preliminary 2: what ``encoded'' means}

The essential point is that \textbf{the critical values can be read off from the coefficients of the differential equation satisfied by the integral, without computing the integral itself}.
As shown in the next section, one obtains a linear differential equation of the form $\frac{d}{ds}J=M(s)J$ with $M(s)\to M_0$ as $s\to\infty$.
The solutions then behave like $e^{s\cdot(\text{eigenvalue of }M_0)}$ (the matrix version of Example~\ref{ex:regirreg}(2)).
Hence
\[
  \text{eigenvalues of }M_0\ =\ -(\text{critical values}).
\]
$M_0$ is a \emph{coefficient} of the differential equation, an algebraic datum obtainable from integration by parts alone, without solving the eigenvalue problem directly.
This is the sense in which ``the eigenvalues are encoded in the $D$-module''. For the Oja--Brockett potential the critical values are $-\frac14\lambda_i^2\mu_j^2$ and so on, so $\lambda_i^2\mu_j^2$ can be read off from the roots of the characteristic polynomial of $M_0$.

\subsection*{Preliminary 3: what one learns from it}

\begin{enumerate}
\item \textbf{Which equilibrium dominates.} At low temperature ($\hbar\to0$), the contribution $e^{-f_{\min}/\hbar}$ of the equilibrium with the smallest critical value (the minimum) overwhelms the rest.
      The stationary distribution of the noisy Oja--Brockett flow (Section~\ref{sec:why-oscint}, reason 2) concentrates in the direction of the principal components.
\item \textbf{Contributions of the second and later equilibria.} The integral is expressed as a sum of exponentials (a transseries) $\sum_pC_p\,e^{-f(p)/\hbar}(\cdots)$.
      The differences $f(q)-f(p)$ of the exponents determine the accuracy of approximations and the rate of divergence of the asymptotic series (Section~\ref{sec:stokes}).
\item \textbf{Detection of invisible equilibria.} For $k\ge2$, the critical values of non-real critical points (for example $+\frac12\lambda_1\lambda_2\mu_1\mu_2$) appear among the eigenvalues of $M_0$.
      Equilibria that never appear in the real flow appear clearly in the coefficients of the differential equation (Section~\ref{sec:irregtype}).
\item \textbf{Detection of eigenvalue collisions.} As the parameters vary, the locus where eigenvalues of $M_0$ (exponential factors) merge contains the discriminant (bifurcations of equilibria) (Theorem~\ref{thm:confluence}).
\end{enumerate}

\section{The Gauss--Manin system made explicit}\label{sec:GM}

\subsection{Review and background: why the Gauss--Manin system}

Let us review the story so far.
\begin{itemize}
\item Section~\ref{sec:sing}: the generic fibre of $f$ is a bouquet of $\mu$ spheres, each corresponding to a critical point.
\item Section~\ref{sec:dmod-prelim}: a thimble $J_p$ emanates from each critical point, giving $\mu$ oscillatory integrals $\int_{J_p}e^{-f/\hbar}dx$.
\item Preliminary 1: the integral over each thimble behaves like $e^{-f(p)/\hbar}$.
\end{itemize}
Analysing the $\mu$ integrals asymptotically one by one is laborious. We therefore construct \textbf{one linear differential equation having all $\mu$ of them as solutions}:
the Gauss--Manin system. The name comes from the following.
\begin{itemize}
\item The classical Gauss--Manin connection is the differential equation satisfied by integrals over the fibres $f^{-1}(c)$ (period integrals) $\int_{\gamma(c)}\omega$ as functions of the value $c$.
      Its origin lies in Gauss's study of the hypergeometric equation for elliptic integrals (periods of cubic curves); Manin extended it to general families.
\item Oscillatory integrals are Laplace transforms of period integrals: $\int_{J_p}e^{-sf}dx=\int e^{-sc}\bigl(\int_{\delta_p(c)}\frac{dx}{df}\bigr)dc$ (the complex version of \eqref{eq:laplaceV}).
      The equation in $s$ satisfied by oscillatory integrals is therefore the Laplace transform of the Gauss--Manin connection in $c$ of period integrals, and is also called the Gauss--Manin system (theory of Brieskorn lattices~\cite{DouaiSabbah}).
\item The equation in $c$ has regular singularities at the critical values $c=f(p)$; after Laplace transform these turn into exponential factors $e^{-sf(p)}$ at $s=\infty$.
\end{itemize}
In this work we construct the equation in $s$ directly from integration by parts, as described next.

We first summarize to what each part of the $D$-module (Gauss--Manin system) obtained in this section corresponds for the Oja--Brockett flow.
\begin{center}
\small
\begin{tabular}{@{}p{0.3\textwidth}p{0.62\textwidth}@{}}
\toprule
On the $D$-module side & Meaning and use\\
\midrule
Rank $=\mu$ & Dimension of the solution space $=$ number of vanishing cycles $=$ number of (complex) equilibria\\
Irregular type (exponential factors) & Critical values $=$ energies of the equilibria (Boltzmann weights); the eigenvalue information\\
Coefficients of leading terms & Hessian determinants $=$ products of the local convergence rates of the Oja--Brockett flow at the equilibria (Section~\ref{sec:linearization})\\
All coefficients of asymptotic expansions & Computable exactly from the $D$-module by recurrences\\
Stokes matrices & Intersection numbers of vanishing cycles; the ordering of eigenvalues and the connections between equilibria\\
Singularities in the parameters & The discriminant $=$ bifurcations of equilibria (pitchforks, etc.) and escape to infinity\\
Regular singularity at $\hbar=\infty$ & Monodromy at infinity (spectrum); universal quantities independent of the eigenvalues (Section~\ref{sec:spectrum})\\
The differential equation itself & High-dimensional integrals $Z(\hbar)$ and moments can be computed accurately by solving ordinary differential equations numerically\\
\bottomrule
\end{tabular}
\end{center}

In summary, the $D$-module \textbf{packs all the information about the equilibria of the eigenvalue problem (energies, stability, connections, bifurcations) into a single system of linear differential equations},
and it is also a means of extracting that information in computable form.

\subsection{Method of derivation}

Let $s=1/\hbar$ and consider $J_\alpha(s)=\int x^\alpha e^{-sf}dx$. There are two kinds of relations.
\begin{itemize}
\item \textbf{Integration by parts}: $\int\partial_v(x^\alpha e^{-sf})dx=0$ gives $\alpha_vJ_{\alpha-e_v}=s\int x^\alpha(\partial_vf)e^{-sf}$.
\item \textbf{Differentiation}: $\frac{d}{ds}J_\alpha=-\int x^\alpha f\,e^{-sf}$.
\end{itemize}
Reducing higher $J_\alpha$ to a finite basis by integration by parts and expressing the derivative formula in that basis, one obtains a first-order system $\frac{dJ}{ds}=M(s)J$.
(The contour may be a thimble or the whole real space; the relations are the same for every contour.)

\subsection{The Poincar\'e rank: definition and meaning}\label{sec:poincare}

\begin{defn}
Consider a first-order system $\frac{d}{d\hbar}J=B(\hbar)J$ in the variable $\hbar$, where $B$ has a pole of order $r+1$ at $\hbar=0$:
\[
  \hbar^{r+1}\frac{d}{d\hbar}J=\bigl(B_0+\hbar B_1+\hbar^2B_2+\cdots\bigr)J,\qquad B_0\ne0 .
\]
If the order of the pole cannot be lowered further by a change of unknowns $J=P(\hbar)\tilde J$ ($P$ an invertible matrix with entries rational in $\hbar$), $r$ is called the \textbf{Poincar\'e rank} at $\hbar=0$.
\end{defn}
\begin{itemize}
\item \textbf{$r=0$}: a simple pole, i.e.\ a regular singular point (Example~\ref{ex:regirreg}(1)). Solutions grow at most like $\hbar^{\alpha}(\log\hbar)^m$.
\item \textbf{$r=1$}: a pole of order $2$. If the eigenvalues of $B_0$ are distinct, the formal solutions have the form
      \[
        J\sim\sum_p C_p\,e^{-c_p/\hbar}\,\hbar^{\rho_p}\,\bigl(v_p+\hbar v_p^{(1)}+\hbar^2v_p^{(2)}+\cdots\bigr)
      \]
      ($-c_p$ the eigenvalues of $B_0$); the exponents are \textbf{linear} in $1/\hbar$.
\item \textbf{General $r$}: the exponents are polynomials of degree $r$ in $1/\hbar$ ($e^{c/\hbar^r}$, etc.). The Poincar\'e rank expresses ``the degree in $1/\hbar$ of the exponents''.
\end{itemize}
\paragraph{Meaning.}
\begin{enumerate}
\item \textbf{The number of Stokes lines.} The directions in which the relative size of two exponential terms $e^{-c_p/\hbar^r}$ and $e^{-c_q/\hbar^r}$ switches are the \textbf{Stokes lines}:
      the directions in which $(c_q-c_p)/\hbar^r$ is real, of which there are $2r$ in the $\hbar$-plane.
      For $r=1$ there is, for each pair of exponential factors $c_p,c_q$, just one line (through the origin), $\arg\hbar\equiv\arg(c_q-c_p)\pmod\pi$.
\item \textbf{$r=1$ for oscillatory integrals.} The exponents of the oscillatory integral $\int e^{-f/\hbar}$ are $-f(p)/\hbar$, linear in $1/\hbar$; so the Gauss--Manin system has Poincar\'e rank $1$ at $\hbar=0$.
      This holds however complicated the polynomial $f$ may be; the complexity shows up in the size ($=\mu$) and the eigenvalues (critical values) of $B_0$.
\item \textbf{The eigenvalues of $B_0$ are the irregular type.} In the rank-one case, the eigenvalues of $B_0$ (with sign changed) are the exponential factors $c_p$, i.e.\ the critical values.
\end{enumerate}

\subsection{\texorpdfstring{$n=k=1$}{n=k=1}}

For $f=c_0(\frac14x^4-\frac12x^2)$ ($c_0=\lambda^2\mu^2$) and the basis $(J_0,J_1,J_2)$ we obtained
\begin{equation}
  \frac{d}{ds}\begin{pmatrix}J_0\\J_1\\J_2\end{pmatrix}=
  \begin{pmatrix}-\frac1{4s}&0&\frac{c_0}4\\[2pt]0&\frac{c_0s-2}{4s}&0\\[2pt]\frac1{4s}&0&\frac{c_0s-3}{4s}\end{pmatrix}
  \begin{pmatrix}J_0\\J_1\\J_2\end{pmatrix}. \label{eq:GM11}
\end{equation}
\begin{itemize}
\item It has the form $M(s)=M_0+M_1/s$. In terms of $\hbar$, $\hbar^2\frac{dJ}{d\hbar}=-(M_0+\hbar M_1)J$, so
      $\hbar=0$ is an \textbf{irregular singular point of Poincar\'e rank $1$} and $\hbar=\infty$ ($s=0$) is a \textbf{regular singular point}.
\item The eigenvalues of $M_0$ are $\{0,\ c_0/4,\ c_0/4\}$, the negatives of the critical values $\{0,-\lambda^2\mu^2/4,-\lambda^2\mu^2/4\}$ (corresponding to solutions behaving like $e^{-sf(p)}$).
\item The odd part $J_1$ satisfies $J_1'=(\frac{c_0}4-\frac1{2s})J_1$ on its own, so $J_1=s^{-1/2}e^{c_0s/4}$ (corresponding to $J_{+1}-J_{-1}$).
      The even part $(J_0,J_2)$ is of second order and has as a solution $\int_{\R}e^{-sf}dx=\frac\pi2e^{c_0s/8}\bigl(I_{-1/4}(\frac{c_0s}8)+I_{1/4}(\frac{c_0s}8)\bigr)$ (modified Bessel functions).
\end{itemize}

\subsection{\texorpdfstring{$n=2,\ k=1$}{n=2, k=1}}

For $A=\diag(a,b)$, on the part invariant under the sign changes $x\mapsto-x$, $y\mapsto-y$ (basis $J_{00},J_{20},J_{02}$), we derived by symbolic computation a $3\times3$ system $\frac{dJ}{ds}=(M_0+M_1/s)J$ in the same way.
\begin{itemize}
\item The eigenvalues of $M_0$ are $\{0,\ a^2/4,\ b^2/4\}$, matching the critical values $\{0,-a^2/4,-b^2/4\}$ (the orbits of the origin, $\pm v_1$ and $\pm v_2$).
\item We computed the actual integrals $\int_{\R^2}x^my^ne^{-sf}$ numerically and confirmed that they satisfy this equation for $a=2,b=1$ and $s=0.7,1.5,3.0$ (relative errors $10^{-6}$ to $10^{-8}$).
\end{itemize}
The rank $3$ of the invariant part equals the number of orbits of critical points modulo the group of signs ($\{0\},\{\pm v_1\},\{\pm v_2\}$).
The remaining $2$ of the total rank $5=\mu$ are carried by the parts antisymmetric under signs (differences such as those of $J_{\pm v_1}$).

\section{Irregular type $=$ critical values}\label{sec:irregtype}

For tame polynomials, the leading part at $\hbar=0$ of the Brieskorn lattice is given by ``multiplication by $f$ on the Jacobian algebra $\C[x]/(\partial f)$''~\cite{DouaiSabbah},
and its eigenvalues (with multiplicities) determine the irregular type. We computed the characteristic polynomial of this map with Singular.
\begin{center}
\begin{tabular}{@{}p{0.3\textwidth}p{0.42\textwidth}p{0.2\textwidth}@{}}
\toprule
$(n,k)$, parameters & Eigenvalues ($=$ critical values) and multiplicities & Kind\\
\midrule
$(2,1)$, $\lambda=(2,1)$ & $0^{(1)},\ -1^{(2)},\ -\frac14^{(2)}$ & all real\\
$(3,1)$, $\lambda=(3,2,1)$ & $0^{(1)},\ -\frac94^{(2)},\ -1^{(2)},\ -\frac14^{(2)}$ & all real\\
$(2,2)$, $\lambda=(3,1)$, $\mu=(2,1)$ & $0^{(1)}$; $-9,-\frac94,-1,-\frac14$ (each $^{(2)}$) & real, $r\le1$\\
 & $-\frac{37}4,\ -\frac{13}4$ (each $^{(4)}$) & real, $r=2$\\
 & $+3^{(8)}$ & \textbf{non-real} ($=\tfrac12\lambda_1\lambda_2\mu_1\mu_2$)\\
\bottomrule
\end{tabular}
\end{center}
In conclusion, (a) and (b) are verified, with critical values of the following form.
\begin{itemize}
\item For $k=1$, the exponential factors are only $-\frac14\lambda_i^2\mu^2$ and $0$; the original claim holds as stated.
\item For $k\ge2$, roots of products of eigenvalues and weights, $-\frac m4(-\prod\lambda\prod\mu)^{2/m}$, are added (Theorem~\ref{thm:count}).
\end{itemize}

\section{The Stokes phenomenon}\label{sec:stokes}

\subsection{Numerical confirmation for \texorpdfstring{$n=k=1$}{n=k=1}}

\begin{figure}[h]
\centering
\includegraphics[width=0.95\textwidth]{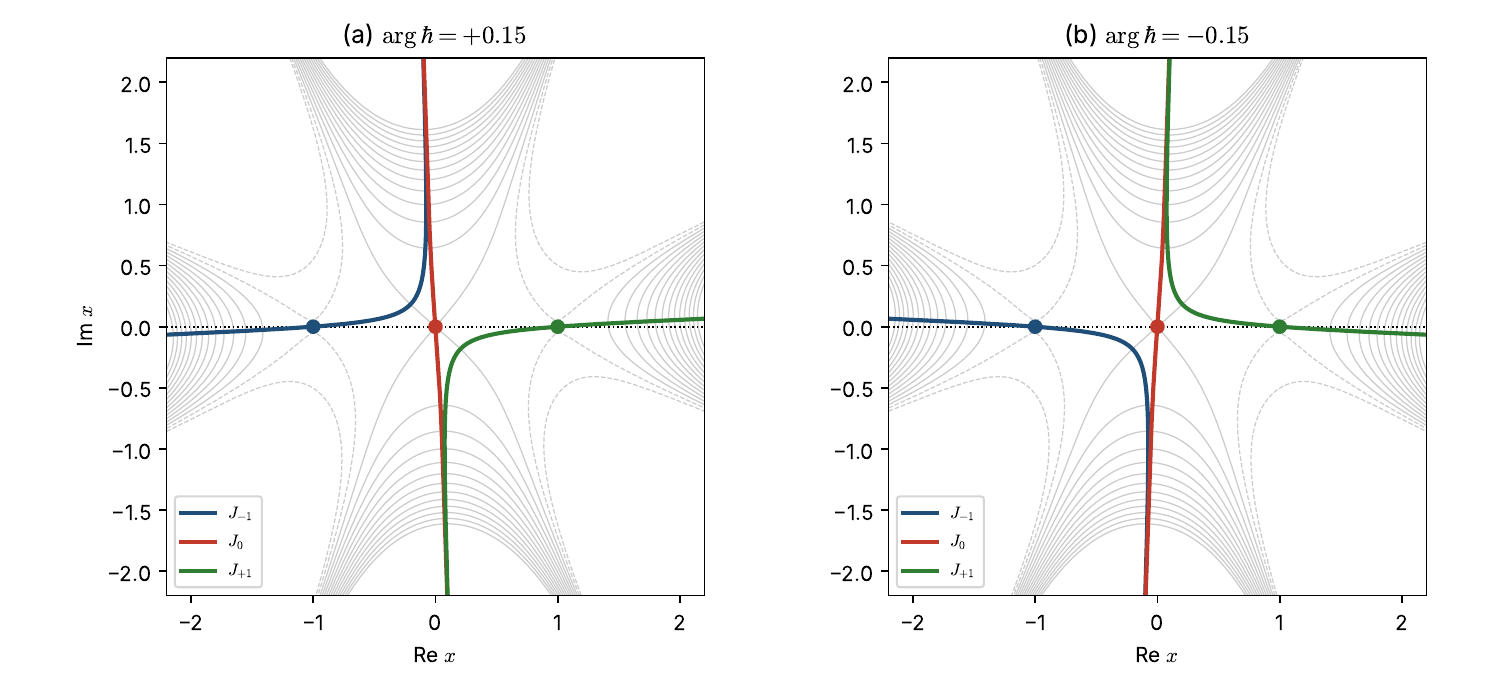}
\caption{Lefschetz thimbles for $n=k=1$, $|\hbar|=0.5$ (grey: level curves of $\mathrm{Re}(f/\hbar)$). The sign of $\arg\hbar$ decides whether $J_{\pm1}$ bends upward or downward near the origin.}
\label{fig:thimble}
\end{figure}

Since all critical values of $f=\frac14x^4-\frac12x^2$ are real, at $\arg\hbar=0$ the quantity $\mathrm{Im}(f/\hbar)$ is the same at all critical points, and \textbf{the real axis is a Stokes line}.
We constructed numerically the steepest-descent paths (thimbles) from each critical point along which $\mathrm{Re}(f/\hbar)$ increases, and computed the integrals over them (Figure~\ref{fig:thimble}).
\begin{itemize}
\item For both $\arg\hbar=\pm0.15$, we found the decomposition $\R=J_{-1}+J_0+J_{+1}$ (residual $2\times10^{-5}$).
\item Comparing the difference of the thimble integrals on the two sides $\arg\hbar=\pm\delta$ (same $|\hbar|$) with $J_0$, the ratio was $-0.989$ for $\delta=0.02$ and $-0.997$ for $\delta=0.005$:
      \[
        J_{\pm1}^{(+)}-J_{\pm1}^{(-)}=-J_0 .
      \]
      This is the Stokes jump, and the coefficient $\mp1$ corresponds to the intersection number of vanishing cycles.
\item The real integral itself does not jump (it is analytic for $\hbar>0$). What jumps is its decomposition into thimbles, which shows up as the coefficient of the subdominant exponential factor $e^{0/\hbar}$.
\end{itemize}

\subsection{Intersections of vanishing cycles and Stokes jumps}

We explain this for $n=k=1$ (Figure~\ref{fig:cells}).
\begin{itemize}
\item \textbf{Vanishing cycles}: as the value $c$ approaches a critical value, the pair of points (an $S^0$) of the fibre (four points) that collide and disappear.
      There are three critical points, hence three vanishing cycles.
\item \textbf{Intersections}: two vanishing cycles ``intersect'' if they share a point.
      In the tree of Figure~\ref{fig:cells}(b), the thimble of the origin (red) and those of $\pm1$ (blue) each share one point, so their intersection numbers are $\pm1$;
      the two thimbles of $\pm1$ share no point, so their intersection number is $0$.
\end{itemize}
For general $N$ the intersection numbers (counted with orientation) of the vanishing spheres $S^{N-1}$ are likewise defined.

The shape of the thimble $J_p$ depends on $\arg\hbar$ (Figure~\ref{fig:thimble}). When $\arg\hbar$ varies across a direction (Stokes line) in which
$\mathrm{Im}(f(p)/\hbar)=\mathrm{Im}(f(q)/\hbar)$ for two critical points $p,q$, the steepest-descent path of $J_p$ comes to pass through $q$, and
\[
  J_p\ \longmapsto\ J_p\pm\langle\delta_p,\delta_q\rangle\,J_q
\]
($\delta_p,\delta_q$ the vanishing cycles). \textbf{The coefficients of the jumps (Stokes coefficients) are the intersection numbers of vanishing cycles}; this is what ``the intersections determine the Stokes phenomenon'' means.
The matrix of all jump coefficients (an upper triangular matrix) is called the \textbf{Stokes matrix} $S$.

\subsection{What one learns from the Stokes matrix}\label{sec:stokesmeaning}

Although the Stokes matrix is merely an integer matrix, the following properties and phenomena can be read from it.
\begin{enumerate}
\item \textbf{Switching of asymptotic expansions (which approximation is valid in which direction).}
      If $S_{pq}\ne0$, then as $\arg\hbar$ crosses the Stokes line, the exponential term $S_{pq}e^{-f(q)/\hbar}$ of the equilibrium $q$ suddenly appears in (or disappears from) the asymptotic expansion of the contribution of the equilibrium $p$.
      If $S_{pq}=0$, then $p$ and $q$ are ``invisible to each other''.
      For real parameters, the physical $\hbar>0$ lies exactly on a Stokes line, so which exponential terms the asymptotic expansion of the real integral contains is decided by half of the Stokes matrix (the ``median sum'').
\item \textbf{Rate of divergence of asymptotic series (large-order behaviour).}
      The coefficients of the asymptotic series $\sum a_m\hbar^m$ around an equilibrium $p$ behave for large $m$ like
      \[
        a_m\ \approx\ \frac{S_{pq}}{2\pi\sqrt{-1}}\,\frac{\Gamma(m+\rho)}{(f(q)-f(p))^{m+\rho}}\,a^{(q)}_0\qquad(m\to\infty)
      \]
      (Dingle~\cite{Dingle}, Berry--Howls~\cite{BerryHowls}; $\rho$ the difference of powers).
      Thus \textbf{measuring the growth of the coefficients reveals numerically the Stokes coefficients and the differences of critical values}. For $n=k=1$ we confirmed that the coefficient ratio is $4(m-1)$, i.e.\ agrees with $f(0)-f(\pm1)=\frac14$.
\item \textbf{Relation with monodromy.}
      The total change as $\hbar$ goes once around $0$ (the formal monodromy times the two Stokes matrices) coincides with the monodromy at the regular singular point $\hbar=\infty$.
      Hence the information $e^{2\pi\sqrt{-1}\alpha}$ of the spectrum at infinity (Section~\ref{sec:spectrum}) can be read off from the Stokes matrix $S$ as eigenvalues of $S^{-\top}S$ or the like (Cecotti--Vafa~\cite{CecottiVafa}, Dubrovin~\cite{Dubrovin}; signs and the direction of transposition depend on conventions).
      For $(2,2)$ the monodromy has $13$ eigenvalues $+1$ and $12$ eigenvalues $-1$ (Theorem~\ref{thm:spec22}), which provides a check on the Stokes matrix.
\item \textbf{Invariance under variation of parameters.}
      Since Stokes coefficients are integers, they do not change under continuous variation of the parameters (as long as the order of the arguments of the critical values is not exchanged).
      When the order is exchanged, they change according to a definite rule given by the action of the braid group (Hurwitz moves). Hence ``Stokes matrices modulo the braid group action'' are invariants of the parameters as long as the discriminant is not crossed.
      They record ``combinatorial information about the ordering of the eigenvalues''.
\item \textbf{Connections between equilibria.}
      Which pairs of equilibria have $S_{pq}\ne0$ is the same as whether, for the complexified flow (Section~\ref{sec:cflow}), the unstable manifold of $p$ meets the stable manifold of $q$ (intersection of thimbles).
      The relation with connecting orbits of the real flow is stated as Conjecture~\ref{conj:connect}.
\end{enumerate}

\subsection{What is troublesome about the Stokes phenomenon}

\begin{enumerate}
\item \textbf{Asymptotic expansions are valid only sector by sector.}
      An approximation of the form $e^{-f(p)/\hbar}\times(\text{power series in }\hbar)$ gains or loses exponential terms across Stokes lines;
      no single formula represents all directions.
\item \textbf{Power series diverge.}
      The coefficients of the asymptotic expansion $\sum a_k\hbar^k$ around an equilibrium $p$ grow like $a_k\sim(k-1)!/\Delta^k$, where $\Delta=f(q)-f(p)$ is the difference from the critical value of an intersecting critical point $q$ (Dingle~\cite{Dingle}, Berry--Howls~\cite{BerryHowls}).
      For $n=k=1$ we confirmed that the coefficient ratio of the asymptotic expansion of the Bessel function is $4(k-1)$, i.e.\ agrees with $\Delta=\frac14=f(0)-f(\pm1)$.
\item \textbf{Close critical values spoil approximations.}
      For $(2,2)$, $\lambda=(3,1)$, $\mu=(2,1)$, a saddle with critical value $-9$ lies right next to the minimum value $-9.25$ ($\Delta=\frac14$).
      Indeed, the leading-order approximation is off by $15\%$ up to about $s=1/\hbar=10$, and reaches $0.7\%$ only at $s=128$ (Section~\ref{sec:normalization}).
      \textbf{When products $\lambda_i\mu_j$ are close to one another, the accuracy of the low-temperature approximation deteriorates.}
\item \textbf{Ambiguity on the real axis.}
      For real parameters all critical values are real, so the physically natural $\hbar>0$ lies exactly on a Stokes line.
      The decomposition into thimbles then depends on ``whether one approaches from above or from below'', and Borel sums of the asymptotic series acquire an ambiguous imaginary part,
      which cancels against the contributions of other critical points (resurgence).
\end{enumerate}

\subsection{What understanding deepens}

\begin{itemize}
\item \textbf{Global topology appears in local approximations.} Integer Stokes coefficients (intersection numbers of vanishing cycles) govern the switching of approximations.
\item \textbf{Eigenvalue spacings determine the quality of approximations.} The poor convergence of asymptotic expansions is governed by differences of critical values, that is, by differences of the squares of the $\lambda_i\mu_j$.
\item \textbf{The network of equilibria becomes visible.} Which equilibria intersect (have nonzero Stokes coefficients) is conjectured to be related to which equilibria are connected in the real flow (connecting orbits) (Conjecture~\ref{conj:connect}).
\end{itemize}

\subsection{What the Stokes matrix carries (the claim restated)}

The entries of the Stokes matrix are intersection numbers of vanishing cycles (integers), and they do not change under variation of the parameters as long as the discriminant is not crossed.
Hence \textbf{the values of the eigenvalues themselves are carried by the irregular type (exponential factors), while the Stokes matrix carries the ordering of the eigenvalues and the intersection pattern of the vanishing cycles (combinatorial information)}.
The original claim is correctly restated as follows.
\begin{quote}
The eigenvalues (and weights) are encoded in the \textbf{irregular type} (the exponential factors $e^{-f(p)/\hbar}$) of the $D$-module of the oscillatory integral, and their ordering and the intersections of vanishing cycles are encoded in the \textbf{Stokes matrix}. For $k\ge2$, roots of products of eigenvalues and weights are also added to the exponential factors.
\end{quote}

\subsection{Unification: the discriminant is the confluence of exponential factors}\label{sec:confluence}

As the parameters $\theta$ (eigenvalues $\lambda$ and weights $\mu$) vary, the eigenvalues of $M_0(\theta)$, i.e.\ the exponential factors $\{-f_\theta(p)\}$, move.
We state the relation between the discriminant (the parameters at which critical points degenerate) and the confluence of exponential factors as a theorem.

\begin{thm}[Confluence of exponential factors]\label{thm:confluence}\proved\
Consider a family of polynomials $f_\theta$ ($\theta$ a parameter), uniformly tame near $\theta_0$ (i.e.\ $\|\nabla f_\theta(x)\|\ge\delta>0$ for $\theta$ near $\theta_0$ and $\|x\|\ge R$).
\begin{enumerate}
\item If a critical point $p_0$ is degenerate at $\theta_0$, then for generic $\theta$ near $\theta_0$ there are at least $2$ critical points near $p_0$, whose critical values converge to the same value $f_{\theta_0}(p_0)$ as $\theta\to\theta_0$.
      That is, at least two of the exponential factors of the Gauss--Manin system (eigenvalues of $M_0(\theta)$) merge at $\theta_0$.
\item The number of merging exponential factors (with multiplicity) equals the Milnor number $\mu(p_0)\ge2$ of $p_0$.
\item The converse fails: exponential factors may merge without any critical point being degenerate.
\end{enumerate}
\end{thm}
\begin{proof}
(1)(2) Critical points are the solutions of $\nabla f_\theta(x)=0$. Take a small ball $B$ around $p_0$ with no critical points on its boundary.
The number (with multiplicity) of preimages of $0$ under $\nabla f_\theta\colon B\to\C^N$ is constant under continuous variation of $\theta$ as long as no solution crosses the boundary (invariance of the local degree of holomorphic maps; the multivariable Rouch\'e theorem).
At $\theta=\theta_0$ this number is the multiplicity of $p_0$, i.e.\ its Milnor number $\mu(p_0)=\dim\mathcal O_{p_0}/(\partial f_{\theta_0})$,
and $p_0$ is degenerate iff $\mu(p_0)\ge2$ (nondegenerate $\iff$ Hessian determinant $\ne0$ $\iff$ $\mu=1$).
For generic $\theta$ all critical points are nondegenerate (off the discriminant), so $B$ contains exactly $\mu(p_0)$ distinct critical points $p_1(\theta),\dots,p_{\mu(p_0)}(\theta)$.
Since $B$ can be taken arbitrarily small, $p_i(\theta)\to p_0$, and by continuity of $f$, $f_\theta(p_i(\theta))\to f_{\theta_0}(p_0)$.
By uniform tameness, no critical points appear from or disappear to infinity as $\theta\to\theta_0$, so the total number $\mu$ is preserved and the eigenvalues of $M_0(\theta)$ coincide with these $\mu$ critical values (Section~\ref{sec:irregtype}).
(3) Counterexample: for $(2,2)$ with $\lambda_1\mu_1=\lambda_2\mu_2$, the values $-\frac14\lambda_1^2\mu_1^2$ and $-\frac14\lambda_2^2\mu_2^2$ of two real critical points coincide, but the critical points lie at different places and are nondegenerate (the discriminant of Theorem~\ref{thm:disc} has no such factor).
Also, critical points related by the group of signs always have equal values.
\end{proof}

\noindent
Part (1) of the theorem states ``discriminant $\subset$ confluence locus of exponential factors''. For $(2,2)$, the merging exponential factors on each component of the discriminant can be written explicitly.
\begin{center}
\small
\begin{tabular}{@{}p{0.2\textwidth}p{0.42\textwidth}p{0.3\textwidth}@{}}
\toprule
Component of the discriminant & Merging exponential factors (critical values) & What happens\\
\midrule
$\lambda_1=\lambda_2$ & $-\frac14\lambda_1^2\mu_j^2=-\frac14\lambda_2^2\mu_j^2$, etc. & real critical points merge into Morse--Bott families; non-real ones go to infinity\\
$\mu_1=\mu_2$ & $-\frac14\lambda_i^2\mu_1^2=-\frac14\lambda_i^2\mu_2^2$, etc. & likewise\\
$\lambda_1\mu_1+\lambda_2\mu_2=0$ & $-\frac14(\lambda_1^2\mu_1^2+\lambda_2^2\mu_2^2)=\frac12\lambda_1\lambda_2\mu_1\mu_2$ & pitchfork (one real-type point and two reflection-type points)\\
$\lambda_1\mu_2+\lambda_2\mu_1=0$ & $-\frac14(\lambda_1^2\mu_2^2+\lambda_2^2\mu_1^2)=\frac12\lambda_1\lambda_2\mu_1\mu_2$ & likewise\\
\bottomrule
\end{tabular}
\end{center}
At the collisions $\lambda_1=\lambda_2$ and $\mu_1=\mu_2$ the assumption of uniform tameness fails (non-real critical points escape to infinity, Section~\ref{sec:escape}).
There, instead of (1), ``the exponential factors of the critical points remaining at finite distance merge, while those of the critical points escaping to infinity disappear from the $D$-module (the rank drops)''.
\begin{quote}
\textbf{The discriminant in parameter space is contained in the locus where the irregular type of the $D$-module of the oscillatory integral degenerates (confluence of exponential factors, or disappearance of exponential factors).
Conversely, where exponential factors merge without any critical point degenerating (e.g.\ $\lambda_1\mu_1=\lambda_2\mu_2$), only the configuration of Stokes lines changes.}
\end{quote}

\part{The general theory of the Gauss--Manin system and the Oja--Brockett flow}

In this part we study, for general $(n,k)$, the oscillatory integral
\[
  Z(s)=\int_{\R^{n\times k}}e^{-s f(Y)}\,dY,\qquad s=1/\hbar,
\]
and the Gauss--Manin system it satisfies, and we clarify to which properties of the Oja--Brockett flow its properties correspond.
Throughout, $A=\diag(\lambda)$, $D=\diag(\mu)$, and we use the coordinates $Y=A^{1/2}XD^{1/2}$ ($dX$ and $dY$ differ only by a constant factor).

\section{\texorpdfstring{$Y$}{Y}-coordinates: the metric becomes Euclidean}\label{sec:euclid}

\begin{thm}\label{thm:euclid}
With $Y=A^{1/2}XD^{1/2}$, the YHS metric \eqref{eq:metric} becomes the Euclidean metric $\|dY\|^2$, and the Oja--Brockett flow becomes
\begin{equation}
  \boxed{\ \dot Y=AYD-Y\,Y^{\top}Y=-\nabla_Yf\ } \label{eq:OBY}
\end{equation}
(the Euclidean gradient flow of $f=\frac14\tr((Y^{\top}Y)^2)-\frac12\tr(Y^{\top}AYD)$).
Hence the linearization at an equilibrium is $-\Hess_Yf$, and the negatives of its eigenvalues are the local convergence rates.
\end{thm}
\begin{proof}
$\tr(A\Omega D\Omega^{\top})=\|A^{1/2}\Omega D^{1/2}\|_F^2$.
Moreover $\dot Y=A^{1/2}\dot XD^{1/2}=A^{1/2}(AXD-XDX^{\top}AX)D^{1/2}=AYD-Y(D^{1/2}X^{\top}A^{1/2})(A^{1/2}XD^{1/2})=AYD-YY^{\top}Y$.
\end{proof}
By this reduction, the Oja--Brockett flow becomes ``the sum of a linear term $AYD$ with constant coefficients, carrying both eigenvalues and weights, and a universal cubic term $YY^{\top}Y$''.
The cubic term is independent of the parameters and equivariant under $Y\mapsto gYh^{\top}$ ($g\in O(n)$, $h\in O(k)$).

\section{The Gauss--Manin system for general \texorpdfstring{$(n,k)$}{(n,k)}}\label{sec:GMgeneral}

\subsection{Definition}

For a multi-index $\alpha\in\Z_{\ge0}^{n\times k}$ put $J_\alpha(s)=\int Y^\alpha e^{-sf}dY$ (the contour may be the real space or a thimble).
There are two kinds of relations:
\begin{align}
  &\text{(integration by parts)}\quad \alpha_{ij}J_{\alpha-e_{ij}}=s\int Y^\alpha\,\partial_{ij}f\,e^{-sf}dY,\qquad \partial_{ij}f=(YG)_{ij}-\lambda_i\mu_jY_{ij}, \label{eq:ibp}\\
  &\text{(differentiation)}\quad \frac{d}{ds}J_\alpha=-\int Y^\alpha f\,e^{-sf}dY . \label{eq:dds}
\end{align}
If $f$ is tame, the $J_\alpha$ span a space of dimension $\mu(n,k)$ over $\C(s)$ (corresponding to a basis of the Jacobian algebra), and one obtains a first-order system $\frac{d}{ds}J=M(s)J$ of size $\mu$:
the (Fourier--Laplace transform of the) Gauss--Manin system.

\subsection{The Euler identity and scaling}

\begin{thm}[Euler identity]\label{thm:euler}
For all $(n,k)$ and every multi-index $\alpha$,
\begin{equation}
  s\frac{d}{ds}J_\alpha=-\frac{nk+|\alpha|}{4}\,J_\alpha+\frac s4\sum_{i,j}\lambda_i\mu_j\,J_{\alpha+2e_{ij}} . \label{eq:euler}
\end{equation}
\end{thm}
\begin{proof}
Write $f=f_4+f_2$ with $f_4=\frac14\tr(G^2)$ of degree $4$ and $f_2=-\frac12\sum\lambda_i\mu_jY_{ij}^2$ of degree $2$; for the Euler operator $E=\sum Y_{ij}\partial_{ij}$ we have $Ef=4f_4+2f_2$.
From $\sum_{ij}\int\partial_{ij}(Y_{ij}Y^\alpha e^{-sf})=0$ we get $(nk+|\alpha|)J_\alpha=s\int Y^\alpha(4f_4+2f_2)e^{-sf}=s\int Y^\alpha(4f-2f_2)e^{-sf}$.
Combining this with \eqref{eq:dds} gives \eqref{eq:euler}.
\end{proof}

\begin{cor}[Scaling]\label{cor:scaling}
Regarding $Z$ as a function of $c_{ij}=\lambda_i\mu_j$, we have $\partial Z/\partial c_{ij}=\frac s2J_{2e_{ij}}$ and
\begin{equation}
  \Bigl(s\frac{\partial}{\partial s}-\frac12\sum_{i,j}c_{ij}\frac{\partial}{\partial c_{ij}}+\frac{nk}4\Bigr)Z=0 . \label{eq:scaling}
\end{equation}
That is, $Z(s;c)=s^{-nk/4}\,\Phi(s^{1/2}c)$.
\end{cor}
\paragraph{Meaning.}
\begin{itemize}
\item \textbf{The low-temperature limit $\hbar\to0$ is the same as the limit in which all eigenvalues and weights become large simultaneously} ($c\mapsto s^{1/2}c$).
      The structure of the irregular singularity $\hbar=0$ is therefore the structure in the limit of ``well-separated eigenvalues''.
\item On the side of the Oja--Brockett flow, $A\mapsto tA$ gives $f\mapsto t^2f$, and the flow is sped up by a factor $t$ in time.
      Varying $\hbar$ corresponds to changing the time scale of the flow.
\end{itemize}

\subsection{Interpretation as Stein identities}\label{sec:steinstat}

Dividing \eqref{eq:ibp} by $Z$ gives the Stein identities \eqref{eq:stein} for the moments of the Gibbs distribution $e^{-sf}dY/Z$.
In particular, from $\alpha=e_{ij}$ and \eqref{eq:ibp}, for all $(i,j)$,
\[
  \bigl\langle Y_{ij}(YG)_{ij}\bigr\rangle=\lambda_i\mu_j\bigl\langle Y_{ij}^2\bigr\rangle+\hbar ,
\]
and summing gives $\langle\tr(G^2)\rangle=\langle\tr(Y^{\top}AYD)\rangle+nk\hbar$ (a ``virial theorem'' for the Gibbs distribution).
At low temperature $\hbar\to0$ this reduces to the equilibrium relation $\tr(G^2)=\tr(Y^{\top}AYD)$ (which gave $f=-\frac14\tr G^2$).

\paragraph{The role of Stein identities in statistics.}
Stein's original lemma is the one-line formula $\mathbb E[(X-\mu)g(X)]=\sigma^2\,\mathbb E[g'(X)]$ for $X\sim N(\mu,\sigma^2)$ (integration by parts).
For a general density $p$ and a vector field $g$ it reads
\[
  \mathbb E_p\bigl[\nabla\cdot g+g\cdot\nabla\log p\bigr]=0,
\]
which is the general form of \eqref{eq:stein}. In statistics it has been used as follows.
\begin{enumerate}
\item \textbf{Unbiased risk estimation (SURE)}: the expected squared error of an estimator $\hat\mu(X)$ can be estimated unbiasedly from $X$ alone, without the unknown $\mu$ (Stein~\cite{Stein}).
      The simplest proof that the James--Stein shrinkage estimator~\cite{JamesStein} beats the usual estimator (in dimension $\ge3$) also rests on this.
\item \textbf{Characterization and approximation of distributions (Stein's method)}: since ``the identity holds for all $g$'' characterizes the distribution, the size of its violation measures the distance between distributions.
      This is used, for example, for error bounds in the central limit theorem~\cite{Stein72}.
\item \textbf{Estimation without normalizing constants}: only $\nabla\log p$ enters the identity, so \textbf{the normalizing constant $Z$ drops out}.
      This allows parameters to be estimated without computing $Z$ (score matching~\cite{Hyvarinen}).
\end{enumerate}
For the density $p\propto e^{-sf}$ of this work, $\nabla\log p=-s(YG-AYD)$ is \textbf{an explicit polynomial}, so item 3 applies directly.
For instance, the identity for $\alpha=e_{ij}$ can be read as $\lambda_i\mu_j=\bigl(\langle Y_{ij}(YG)_{ij}\rangle-\hbar\bigr)/\langle Y_{ij}^2\rangle$, so that
$\lambda_i\mu_j$ can be estimated from long-time samples of the noisy Oja--Brockett flow using only second- and fourth-order sample moments (without knowing $Z$).
In this work, on the other hand, the same identities are collected as ``exact relations among moments'' and used to construct the Gauss--Manin system (Section~\ref{sec:GMgeneral}) and the loop equations (Section~\ref{sec:loop}).
Whether used for estimation or for constructing differential equations, their role is the same: \textbf{to relate moments without passing through $Z$}.

\section{Integral representations by polar decomposition: Rayleigh quotients and the Brockett partition function}\label{sec:polar}

\subsection{\texorpdfstring{$k=1$}{k=1}: the Rayleigh quotient}

\begin{thm}\label{thm:rayleigh}
For $k=1$ ($D=\mu$),
\begin{equation}
  Z(s)=\frac12\int_{S^{n-1}}K_n\bigl(s,\ \mu\,x^{\top}Ax\bigr)\,d\sigma(x),\qquad
  K_n(s,t)=\int_0^\infty u^{\frac n2-1}e^{-s(\frac{u^2}4-\frac{tu}2)}du . \label{eq:rayleigh}
\end{equation}
That is, the oscillatory integral is the transform, by a universal kernel $K_n$ (a parabolic cylinder function), of the distribution of the \textbf{Rayleigh quotient $x^{\top}Ax$} on the sphere.
\end{thm}
\begin{proof}
In polar coordinates $y=rx$ ($x\in S^{n-1}$), $f=\frac14r^4-\frac12\mu r^2x^{\top}Ax$ and $dy=r^{n-1}dr\,d\sigma$; put $u=r^2$.
\end{proof}
\noindent(Numerical check: for two parameter sets with $n=2$ and for $n=3$, direct integration and \eqref{eq:rayleigh} agree to $10$ digits.)

\begin{thm}[Decomposition of the flow, $k=1$]\label{thm:flowk1}
Writing $y=rx$ ($r>0$, $|x|=1$), the Oja--Brockett flow $\dot y=\mu Ay-|y|^2y$ for $k=1$ decomposes as
\begin{equation}
  \dot x=\mu\bigl(Ax-(x^{\top}Ax)\,x\bigr),\qquad \dot r=r\bigl(\mu\,x^{\top}Ax-r^2\bigr). \label{eq:flowk1}
\end{equation}
The angular part is independent of $r$ and is \textbf{exactly Oja's one-unit flow (the gradient flow of the Rayleigh quotient)}.
The radial part is a logistic-type equation driven by the Rayleigh quotient $x^{\top}Ax$.
\end{thm}
\begin{proof}
Compute $\dot r=x^{\top}\dot y$ and $\dot x=(\dot y-\dot rx)/r$.
\end{proof}

\paragraph{Parallelism between integral and flow.}
\eqref{eq:rayleigh} and \eqref{eq:flowk1} share the same structure.
\begin{itemize}
\item \textbf{Angular part}: the Rayleigh quotient, whose critical points are the eigenvectors and whose critical values are the eigenvalues $\lambda_i$.
\item \textbf{Radial part}: once $\lambda_i$ is fixed, $u=r^2$ comes to rest at $\mu\lambda_i$ (flow), or the saddle $u=t$ of $K_n$ produces $e^{st^2/4}$ (integral).
      In this way the exponential factors $e^{s\mu^2\lambda_i^2/4}=e^{-sf(\pm v_i)}$ appear.
\item The origin (exponential factor $e^0$) is the contribution of the endpoint $u=0$ of $K_n$.
\end{itemize}
Moreover, if $\phi(t)$ is the density of the distribution of the Rayleigh quotient $x^{\top}Ax$ ($x$ uniform on the sphere), then $Z(s)=\frac12\int\phi(t)K_n(s,\mu t)\,dt$.
$\phi$ is a function on the interval $[\lambda_n,\lambda_1]$ that is \textbf{singular only at the eigenvalues $\lambda_i$} (the critical values of the Rayleigh quotient).
\begin{quote}
\textbf{The eigenvalues first appear as singularities of the distribution of the Rayleigh quotient (information of regular-singular type), and the transform by the kernel $K_n$ turns them into exponential factors of an irregular singularity.}
\end{quote}

\subsection{General \texorpdfstring{$k$}{k}: the Brockett partition function and Wishart-type averages}

\begin{thm}\label{thm:brockettwishart}
For $n\ge k$,
\begin{equation}
  Z(s)=2^{-k}\int_{G>0}\det(G)^{\frac{n-k-1}2}\,e^{-\frac s4\tr(G^2)}\ \mathcal B_s\bigl(G^{1/2}DG^{1/2}\bigr)\,dG, \label{eq:bw}
\end{equation}
\begin{equation}
  \mathcal B_s(N)=\int_{\St(n,k)}\exp\Bigl(\frac s2\tr\bigl(\Theta^{\top}A\Theta\,N\bigr)\Bigr)\,d\Theta . \label{eq:brockettZ}
\end{equation}
Here $G$ ranges over the $k\times k$ positive definite symmetric matrices and $d\Theta$ is the standard measure on the Stiefel manifold.
$\mathcal B_s(N)$ is \textbf{the partition function of Brockett's function $\tr(\Theta^{\top}A\Theta N)$}, expressed by the hypergeometric function ${}_0F_0$ of two matrix arguments~\cite{Muirhead}.
\end{thm}
\begin{proof}
Decomposing $Y=\Theta G^{1/2}$ ($\Theta\in\St(n,k)$) gives $dY=2^{-k}\det(G)^{(n-k-1)/2}dG\,d\Theta$ (Muirhead~\cite{Muirhead}, Theorem 2.1.14).
Substitute $\tr(Y^{\top}AYD)=\tr(\Theta^{\top}A\Theta\,G^{1/2}DG^{1/2})$.
\end{proof}
\noindent(Numerical check: for $(n,k)=(2,2)$, $\St(2,2)=O(2)$ and $\mathcal B_s(N)=4\pi e^{\frac s2\frac{\lambda_1+\lambda_2}2\tr N}I_0\bigl(\frac s2\frac{\lambda_1-\lambda_2}2\rho\bigr)$, where $\rho$ is the difference of the eigenvalues of $N$ and $I_0$ the modified Bessel function.
The direct four-dimensional integral and \eqref{eq:bw} agreed to a relative error of $4\times10^{-6}$.)

\paragraph{Meaning: the Brockett flow lives inside the $D$-module.}
\begin{itemize}
\item The angular part $\mathcal B_s$ is the partition function of Brockett's function; the critical points of its Laplace asymptotics are the equilibria of the Brockett flow (arrangements of eigenvectors on the Stiefel manifold).
\item The radial part (the integral over the Gram matrix $G$) selects $G=\diag(\lambda_{a(j)}\mu_j)$, which maximizes $-\frac14\tr G^2+\frac12\sum_j\lambda_{a(j)}(GD)_{jj}$;
      this yields the critical values $-\frac14\sum\lambda_{a(j)}^2\mu_j^2$.
\item Critical points of deficient rank ($r<k$) come from the boundary ($\det G=0$) of the cone of $G$.
\item Non-real critical points (with $Y^{\top}Y$ a non-diagonal complex matrix) appear as \emph{complex} saddles of the $G$-integral; since they do not lie on the real contour, they are visible only through the Stokes phenomenon.
\end{itemize}
On the side of the flow, too, the Gram matrix obeys an almost closed equation $\dot G=DH+HD-2G^2$ ($H=Y^{\top}AY$), and the angular part becomes a Brockett-type flow.
\textbf{The parallelism between the decomposition of the integral and that of the flow} is the backbone of the relation between the $D$-module and the Oja--Brockett flow.

\section{The linearization spectrum and the Hessian determinant}\label{sec:linearization}

\subsection{Explicit formulas at real equilibria}

\begin{thm}\label{thm:linearization}
At a real equilibrium $(J,a)$ ($Y_{a(j),j}=\pm\sqrt{\lambda_{a(j)}\mu_j}$ for $j\in J$, all other entries $0$), the eigenvalues of $\Hess_Yf$ (the negatives of the eigenvalues of the linearization) are exhausted by the following.
\begin{enumerate}
\item Zero column $j\notin J$, unused row $b\notin a(J)$: $-\lambda_b\mu_j$.
\item Zero column $j\notin J$, used row $a(l)$ ($l\in J$): $\lambda_{a(l)}(\mu_l-\mu_j)$.
\item Nonzero column $j\in J$, its own direction: $2\lambda_{a(j)}\mu_j$.
\item Nonzero column $j\in J$, unused row $b$: $\mu_j(\lambda_{a(j)}-\lambda_b)$.
\item Pair of nonzero columns $\{j,l\}\subset J$ ($p=a(j)$, $q=a(l)$): the two eigenvalues of the $2\times2$ matrix
      $\begin{pmatrix}\lambda_p\mu_j+\lambda_q\mu_l-\lambda_q\mu_j&\sqrt{\lambda_p\mu_j\lambda_q\mu_l}\\ \sqrt{\lambda_p\mu_j\lambda_q\mu_l}&\lambda_p\mu_j+\lambda_q\mu_l-\lambda_p\mu_l\end{pmatrix}$,
      whose product is
      \begin{equation}
        (\lambda_p\mu_j+\lambda_q\mu_l)(\lambda_p-\lambda_q)(\mu_j-\mu_l) .
      \end{equation}
\end{enumerate}
Consequently
\begin{equation}
\begin{aligned}
  \det\Hess_Yf={}&\prod_{j\notin J}\Bigl[\prod_{b\notin a(J)}(-\lambda_b\mu_j)\prod_{l\in J}\lambda_{a(l)}(\mu_l-\mu_j)\Bigr]
  \cdot\prod_{j\in J}\Bigl[2\lambda_{a(j)}\mu_j\prod_{b\notin a(J)}\mu_j(\lambda_{a(j)}-\lambda_b)\Bigr]\\
  &\cdot\prod_{\{j,l\}\subset J}(\lambda_{a(j)}\mu_j+\lambda_{a(l)}\mu_l)(\lambda_{a(j)}-\lambda_{a(l)})(\mu_j-\mu_l) .
\end{aligned}\label{eq:detH}
\end{equation}
\end{thm}
\begin{proof}
Differentiating $\nabla f=YG-AYD$ ($G=Y^{\top}Y$) in the direction $H$, the Hessian is the linear map
\[
  \Hess f(Y)[H]=HG+Y\bigl(H^{\top}Y+Y^{\top}H\bigr)-AHD .
\]
At an equilibrium $Y_*=\sum_{j\in J}y_jE_{a(j),j}$ ($y_j^2=c_j:=\lambda_{a(j)}\mu_j$), $G=\sum_{j\in J}c_jE_{jj}$ is diagonal.
Apply it to a matrix unit $H=E_{bl}$ (with a single $1$ in row $b$, column $l$) and compute the three terms in turn.
\begin{itemize}
\item First term: $E_{bl}G=G_{ll}E_{bl}$, with $G_{ll}=c_l$ ($l\in J$) or $0$ ($l\notin J$).
\item Second term: $H^{\top}Y=E_{lb}Y_*$ is the matrix ``with the $b$-th row of $Y_*$ placed in row $l$''. It is $0$ if $b$ is an unused row and $y_mE_{lm}$ if $b=a(m)$ ($m\in J$).
      Hence for $b=a(m)$, $Y_*(H^{\top}Y_*+Y_*^{\top}H)=y_m\bigl(Y_*E_{lm}+Y_*E_{ml}\bigr)=y_m\bigl([l\in J]\,y_lE_{a(l),m}+y_mE_{a(m),l}\bigr)$,
      using $Y_*e_l=y_le_{a(l)}$ ($l\in J$) and $=0$ ($l\notin J$).
\item Third term: $AE_{bl}D=\lambda_b\mu_lE_{bl}$.
\end{itemize}
Distinguishing cases yields the following five types.
\begin{enumerate}
\item $l\notin J$, $b$ unused: $\Hess[E_{bl}]=(0+0-\lambda_b\mu_l)E_{bl}$; eigenvalue $-\lambda_b\mu_l$.
\item $l\notin J$, $b=a(m)$: $\Hess[E_{bl}]=(c_m-\lambda_b\mu_l)E_{bl}=\lambda_{a(m)}(\mu_m-\mu_l)E_{bl}$.
\item $l\in J$, $b=a(l)$ (own direction): $\Hess[E_{bl}]=(c_l+c_l+c_l-c_l)E_{bl}=2c_lE_{bl}$.
\item $l\in J$, $b$ unused: $\Hess[E_{bl}]=(c_l-\lambda_b\mu_l)E_{bl}=\mu_l(\lambda_{a(l)}-\lambda_b)E_{bl}$.
\item $l\in J$, $b=a(m)$, $m\in J$, $m\ne l$: $\Hess[E_{a(m),l}]=(c_l+c_m-\lambda_{a(m)}\mu_l)E_{a(m),l}+\sqrt{c_lc_m}\,E_{a(l),m}$.
      For each pair $\{j,l\}\subset J$, with $p=a(j)$, $q=a(l)$, the two-dimensional space spanned by $E_{p,l}$ and $E_{q,j}$ is invariant, and
      $\Hess[E_{q,j}]=(c_j+c_l-\lambda_q\mu_j)E_{q,j}+\sqrt{c_jc_l}\,E_{p,l}$, $\Hess[E_{p,l}]=\sqrt{c_jc_l}\,E_{q,j}+(c_j+c_l-\lambda_p\mu_l)E_{p,l}$:
      this is the $2\times2$ matrix of the statement.
\end{enumerate}
These cases classify the matrix units without overlap, so the Hessian decomposes as a direct sum of these one- and two-dimensional invariant subspaces.
Finally we compute the determinant of the $2\times2$ blocks. With $S=c_j+c_l=\lambda_p\mu_j+\lambda_q\mu_l$,
\[
  (S-\lambda_q\mu_j)(S-\lambda_p\mu_l)-c_jc_l=S^2-S(\lambda_q\mu_j+\lambda_p\mu_l)+\lambda_p\lambda_q\mu_j\mu_l-\lambda_p\lambda_q\mu_j\mu_l
  =S\,(\lambda_p-\lambda_q)(\mu_j-\mu_l)
\]
(since $S-\lambda_q\mu_j-\lambda_p\mu_l=(\lambda_p-\lambda_q)(\mu_j-\mu_l)$). Taking the product of the eigenvalues of all blocks gives \eqref{eq:detH}.
\end{proof}
\noindent(Numerical check: agreement at all real equilibria for $(2,2),(3,2),(3,3),(4,2)$.)

Note that the factors are far simpler than in the formula in $X$-coordinates (Proposition~\ref{prop:index}).
The index (number of negative eigenvalues) is obtained as follows: (1) is always negative, (2) is negative iff $\mu_l<\mu_j$, (4) iff $\lambda_b>\lambda_{a(j)}$, and (5) iff $(\lambda_p-\lambda_q)(\mu_j-\mu_l)<0$; this reproduces Proposition~\ref{prop:index}.

\subsection{Non-real equilibria}

\begin{prop}[By computation]\label{prop:detnonreal}
At the $8$ non-real equilibria for $(n,k)=(2,2)$, the Hessian determinants are all equal:
\begin{equation}
  \det\Hess_Yf=8\,\lambda_1\lambda_2\mu_1\mu_2\,(\lambda_1\mu_1+\lambda_2\mu_2)(\lambda_1\mu_2+\lambda_2\mu_1) \label{eq:detHnonreal}
\end{equation}
(exact agreement for $5$ sets of integer parameters).
\end{prop}
Note that it does not contain the collision factor $(\lambda_1-\lambda_2)(\mu_1-\mu_2)$:
at a collision the non-real equilibria do not degenerate but escape to infinity (Section~\ref{sec:escape}).

\subsection{Consequences: discriminant, normalization, transition rates}

\begin{cor}[Discriminant]
For $(2,2)$, the union of the zero sets of the Hessian determinants \eqref{eq:detH}, \eqref{eq:detHnonreal} of all equilibria consists of the collision factors and the new component $(\lambda_1\mu_1+\lambda_2\mu_2)(\lambda_1\mu_2+\lambda_2\mu_1)$.
This agrees with the non-collision part of the discriminant (Theorem~\ref{thm:disc}).
\textbf{The discriminant is the set of parameters at which ``the linearization degenerates at some equilibrium''}, and the Oja--Brockett flow bifurcates there.
\end{cor}

\begin{cor}[Normalization $=$ local convergence rates]\label{sec:normalization}
The integral over the thimble of an equilibrium $p$ behaves like
\[
  \int_{J_p}e^{-sf}dY\ \sim\ \Bigl(\frac{2\pi}s\Bigr)^{nk/2}\prod_{\kappa}\kappa^{-1/2}\ e^{-sf(p)}\qquad(s\to\infty),
\]
where $\kappa$ runs over the eigenvalues of $\Hess_Yf$ at $p$, i.e.\ \textbf{the local convergence rates of the Oja--Brockett flow}.
\end{cor}
\noindent(Numerical check: for $(2,2)$, $\lambda=(3,1)$, $\mu=(2,1)$, the ratio of the real integral to the leading term (from the $4$ minima) at $s=1,4,16,64,128$ was $0.942,1.151,1.082,1.015,1.007$;
$(\text{ratio}-1)s\to0.94$, so it converges to $1$ with a $1/s$ correction.)

\begin{ex}[Leading term for $(3,2)$]\label{ex:laplace32}
The global minima are the $4$ points of Proposition~\ref{prop:globalmin}, at which the Hessian determinant is
\[
  D_*=4\lambda_1\lambda_2(\mu_1\mu_2)^2(\lambda_1-\lambda_2)(\mu_1-\mu_2)(\lambda_1\mu_1+\lambda_2\mu_2)(\lambda_1-\lambda_3)(\lambda_2-\lambda_3)
\]
(checked directly with sympy). Hence
\[
  Z(s)=4\Bigl(\frac{2\pi}s\Bigr)^{3}D_*^{-1/2}\exp\Bigl(\frac s4(c_{11}^2+c_{22}^2)\Bigr)\bigl(1+O(s^{-1})\bigr).
\]
The factor $(\lambda_1\mu_1+\lambda_2\mu_2)$ is the same as the ``new component'' of the discriminant (Theorem~\ref{thm:disc}).
The leading term is thus obtained elementarily, but the full series of $1/s$ corrections and the exponentially small terms due to the Stokes phenomenon are determined by the Gauss--Manin system.
\end{ex}

\paragraph{A measure concentrated on zeros: an integral that sees all equilibria.}
Laplace's method for $e^{-sf}$ sees only the \emph{minima}. To see all real equilibria on an equal footing, one may use the size of the gradient, $|\nabla f|^2$, as the weight instead of the potential.

\begin{prop}[Gibbs measure of the gradient]\label{prop:kacrice}
Let $N=nk$ and suppose all real critical points are nondegenerate. As $\varepsilon\to0$,
\begin{equation}
  \int_{\R^{N}}e^{-|\nabla f(Y)|^2/\varepsilon}\,dY=(\pi\varepsilon)^{N/2}\sum_{p\in\mathrm{Crit}_{\R}(f)}\frac{1}{|\det\Hess f(p)|}\,\bigl(1+o(1)\bigr). \label{eq:kacrice}
\end{equation}
Moreover, the signed integral weighted by the Hessian determinant is, for every $\varepsilon>0$, \textbf{exactly}
\begin{equation}
  \int_{\R^{N}}\det\Hess f(Y)\,e^{-|\nabla f(Y)|^2/\varepsilon}\,dY=(\pi\varepsilon)^{N/2}\sum_{p}(-1)^{\ind p}=(\pi\varepsilon)^{N/2} . \label{eq:mq}
\end{equation}
\end{prop}
\begin{proof}
(1) Near a critical point $p$, $\nabla f(p+h)=Hh+O(|h|^2)$ ($H=\Hess f(p)$), and $\int e^{-|Hh|^2/\varepsilon}dh=(\pi\varepsilon)^{N/2}/|\det H|$.
Away from critical points $|\nabla f|$ is bounded below by a positive constant (and $|\nabla f|\ge c|Y|^3$ at infinity), so the contribution there is exponentially small.
(2) Consider the change of variables by $F=\nabla f\colon\R^N\to\R^N$: $\int\det DF\cdot g(F(Y))\,dY=\deg F\cdot\int g$ for every integrable $g$.
Apply this to $g(z)=e^{-|z|^2/\varepsilon}$. The degree $\deg F$ is the sum of $\operatorname{sign}\det H=(-1)^{\ind}$ over the critical points.
On a large sphere $F$ is homotopic to the outward vector field $Y\mapsto YG$, so by the Poincar\'e--Hopf theorem $\deg F=\chi(\text{ball})=1$.
\end{proof}
\noindent
\eqref{eq:kacrice} is a ``Gibbs measure of zeros'', in which each equilibrium is weighted by the reciprocal $1/|\det\Hess f(p)|$ of the product of its convergence rates;
it is the matrix version of the one-variable formula $\int e^{-F(x)^2/\varepsilon}dx\approx\sqrt{\pi\varepsilon}\sum_i1/|F'(r_i)|$.
\eqref{eq:mq} is the simplest case of the Mathai--Quillen form~\cite{MathaiQuillen} (a signed version of the Kac--Rice formula), and provides the check $P_{n,k}(-1)=1$ for the index generating function $P_{n,k}(t)$ (Theorem~\ref{thm:P}).
We checked this numerically for $(n,k)=(2,1)$, $c=(6,2)$:
the left-hand side of \eqref{eq:mq} divided by $(\pi\varepsilon)$ was $1.000000$ for each of $\varepsilon=1,0.3,0.05$,
while the left-hand side of \eqref{eq:kacrice} divided by $(\pi\varepsilon)$ was $0.2815,\ 0.2672,\ 0.2520$, approaching the sum $\frac14$ on the right-hand side.

\paragraph{Information geometry: $Z$ is the normalizing constant of an exponential family.}
Writing $c_{ij}=\lambda_i\mu_j$,
\[
  f=\tfrac14\tr G^2-\tfrac12\sum_{i,j}c_{ij}\,y_{ij}^2
\]
is \textbf{linear} in $c$. Taking $c=(c_{ij})$ to be a general $n\times k$ matrix, consider the family of probability distributions
\[
  P_c(dY)=\frac{1}{Z(c)}e^{-sf_c(Y)}dY,\qquad Z(c)=\int e^{-sf_c}dY .
\]
This is an \textbf{exponential family} with sufficient statistics $T_{ij}(Y)=y_{ij}^2$, natural parameters $\theta_{ij}=\frac s2c_{ij}$ and base measure $e^{-\frac s4\tr G^2}dY$~\cite{Amari}.
Hence the following standard facts apply directly.
\begin{enumerate}
\item $\log Z$ is a strictly convex function of $\theta$, with $\partial_{\theta_{ij}}\log Z=\langle y_{ij}^2\rangle$ (the first moments of the loop equations).
\item The Fisher metric is the Hessian of $\log Z$, $g_{(ij),(kl)}=\operatorname{Cov}(y_{ij}^2,y_{kl}^2)$.
\item The KL divergence between two distributions is the Bregman divergence of $\log Z$:
\[
  \mathrm{KL}(P_c\,\|\,P_{c'})=\frac s2\sum_{i,j}(c_{ij}-c'_{ij})\langle y_{ij}^2\rangle_c+\log Z(c')-\log Z(c) .
\]
\end{enumerate}
For Oja--Brockett the parameters are restricted to rank-one matrices $c=\lambda\mu^{\top}$, so $\{P_{\lambda\mu^{\top}}\}$ is an $(n+k-1)$-dimensional \textbf{curved exponential family},
and its Fisher metric is the restriction to this submanifold.

\begin{thm}[Asymptotic expansion of the KL divergence]\label{thm:KL}\proved\
Suppose $c,c'$ lie in the same chamber (with the same ordering $c_{11}>c_{21}>\cdots$, etc.) and that the global minima are the $2^k$ points $Y_*=\sum_{r\le k}\pm\sqrt{c_{rr}}E_{rr}$.
As $s\to\infty$,
\begin{equation}
  \mathrm{KL}(P_c\,\|\,P_{c'})=\frac s4\sum_{r=1}^k(c_{rr}-c'_{rr})^2+\mathcal B_\psi(c',c)+O(s^{-1}), \label{eq:KLasym}
\end{equation}
where $\psi(c)=-\frac12\log D_*(c)$, $D_*(c)=\det\Hess f_c(Y_*)$ is the Hessian determinant at the minima,
and $\mathcal B_\psi(c',c)=\psi(c')-\psi(c)-\nabla\psi(c)\cdot(c'-c)$ is the Bregman divergence of $\psi$.
\end{thm}
\begin{proof}
By Corollary~\ref{sec:normalization}, $\log Z(c)=s\Phi(c)+\log\bigl(2^k(2\pi/s)^{N/2}\bigr)+\psi(c)+O(s^{-1})$, where $\Phi(c)=\frac14\sum_{r\le k}c_{rr}^2=-f_c(Y_*)$.
This expansion may be differentiated termwise in $c$ (uniformly in the interior of the chamber).
KL equals the Bregman divergence $L(c')-L(c)-\nabla_cL(c)\cdot(c'-c)$ of $L(c)=\log Z(c)$, and Bregman divergences are linear in the function.
Since $\Phi$ is quadratic, its Bregman divergence is $\frac14\sum_r(c'_{rr}-c_{rr})^2$; constant terms do not contribute; the remainder is $\mathcal B_\psi$.
\end{proof}

\noindent
$D_*(c)$ can be made explicit for general $c$. For $k=1$, $D_*=2c_{11}\prod_{b\ge2}(c_{11}-c_{b1})$; for $k=2$,
\[
  D_*(c)=4c_{11}c_{22}\prod_{b\ge3}(c_{11}-c_{b1})(c_{22}-c_{b2})\cdot\bigl[(c_{11}+c_{22}-c_{12})(c_{11}+c_{22}-c_{21})-c_{11}c_{22}\bigr]
\]
(checked with sympy). For $c=\lambda\mu^{\top}$ the last bracket becomes $(\lambda_1-\lambda_2)(\mu_1-\mu_2)(\lambda_1\mu_1+\lambda_2\mu_2)$, in agreement with the $D_*$ of Example~\ref{ex:laplace32}.

\begin{ex}[Numerical check, $(n,k)=(2,1)$]
We computed $Z$ by the Bessel representation \eqref{eq:bessel} below, obtained $\langle y_{ij}^2\rangle=\frac2s\partial_{c_{ij}}\log Z$ by numerical differentiation, and evaluated KL exactly.
\begin{itemize}
\item From $c=(6,2)$ to $c'=(6,3)$ (top entry unchanged): $\mathrm{KL}=0.019021,\ 0.018885,\ 0.018852,\ 0.018844$ for $s=10,40,160,640$,
      converging with rate $1/s$ to the prediction $\mathcal B_\psi=\frac12\bigl[\log\frac{48}{36}-\frac14\bigr]=0.018841$.
      This is the same value as the KL divergence $\frac12[\tr(H'H^{-1})-N+\log\frac{\det H}{\det H'}]$ between two normal distributions centred at the same point.
\item From $c=(6,2)$ to $c'=(5,2)$ (top entry changed): $\mathrm{KL}-\frac s4(6-5)^2=0.027307,\ 0.026822,\ 0.026707,\ 0.026678$,
      converging to the prediction $\mathcal B_\psi=\frac12\bigl[\log\frac{48}{30}-\frac5{12}\bigr]=0.026667$.
\end{itemize}

\end{ex}

\noindent
The meaning of \eqref{eq:KLasym} is as follows.
\begin{itemize}
\item \textbf{The divergent part} $\frac s4\sum_r(c_{rr}-c'_{rr})^2$ is determined solely by the difference of the minimum values of the two models.
\item \textbf{The finite part} $\mathcal B_\psi$ is the Bregman divergence of the logarithm of the Hessian determinant at the minimum, i.e.\ of \textbf{the product of the local convergence rates}.
      Since $D_*$ is a product of discriminant factors (eigenvalue differences and $\lambda_1\mu_1+\lambda_2\mu_2$), $\psi(c')=-\frac12\log D_*(c')\to+\infty$ as $c'$ approaches the discriminant, and the finite part diverges logarithmically.
      That is, \textbf{the discriminant appears as the singularity of the finite part of the KL divergence (the renormalized KL)}.
\end{itemize}
For fixed $s$, however, KL is finite. The divergence reflects the fact that the limits $s\to\infty$ and ``approach to the discriminant'' do not commute; the following remark describes how they fail to commute.

\begin{rem}[Eigenvalue collisions and the real log canonical threshold (RLCT)]\label{rem:rlct}
Consider the power of $s$ in the normalized integral $Z(s)e^{sf_{\min}}=\int e^{-s(f-f_{\min})}dY$ as $s\to\infty$.
In algebraic statistics this corresponds to the quantity called the \textbf{real log canonical threshold} (Watanabe's $\lambda$~\cite{Watanabe}).
\begin{itemize}
\item \textbf{Off the discriminant}: the minima are isolated and nondegenerate, so $Z(s)e^{sf_{\min}}\sim C\,s^{-N/2}$ (RLCT $=N/2$).
\item \textbf{When eigenvalues collide}: the set of minima becomes a manifold of dimension $d$ (the Stiefel orbits of Section~\ref{sec:disc}).
      In the Morse--Bott case only the transverse directions give Gaussian integrals, and $Z(s)e^{sf_{\min}}\sim C'\,s^{-(N-d)/2}$: the RLCT drops to $(N-d)/2$.
      For example, for $k=1$ and $\lambda_1=\lambda_2$ the minima form a circle ($d=1$), and the power increases by $s^{1/2}$.
\item \textbf{A uniform representation connecting the two}: for $k=1$, $n=2$, carrying out the angular integral in the Rayleigh representation (Theorem~\ref{thm:rayleigh}) gives the exact one-dimensional representation
\begin{equation}
  Z(s)=\pi\int_0^\infty e^{-s\left(\frac{w^2}4-\frac{\bar c\,w}2\right)}\,I_0\!\Bigl(\frac{s\,\delta\,w}2\Bigr)dw,\qquad
  \bar c=\frac{c_1+c_2}2,\quad\delta=\frac{c_1-c_2}2, \label{eq:bessel}
\end{equation}
      with $I_0$ the modified Bessel function. For $s\delta\to\infty$, $I_0(x)\sim e^x/\sqrt{2\pi x}$ produces the $s^{-1}$ of an isolated minimum and the prefactor $(c_1-c_2)^{-1/2}$;
      for $\delta=0$, $I_0=1$ and $Z=2\pi^{3/2}s^{-1/2}e^{sc^2/4}(1+o(1))$.
      The argument $s\delta w/2$ of the Bessel function is the \textbf{transition variable} connecting the two asymptotic regimes.
\end{itemize}
Numerical check: for $c=(6,2)$, $s=1.3$, \eqref{eq:bessel} and the direct two-dimensional integral agree to $13$ digits;
for $\delta=0$ ($c=4$), $Z\,e^{-sc^2/4}s^{1/2}/(2\pi^{3/2})=1.000000$ ($s=20,80,320$).

Thus, on the discriminant, the RLCT jumps because ``isolated minima merge into an orbit'', and the coefficient of $\log s$ changes by $d/2$;
approaching from outside the discriminant, the prefactor $(c_1-c_2)^{-1/2}$, i.e.\ the finite part $\psi=-\frac12\log D_*$, diverges.
These are the same phenomenon seen with the limit $s\to\infty$ taken first and with the collision taken first, respectively;
the structure is the same as the divergence of $1/|F'(r_i)|$ when roots of a one-variable function merge.
\end{rem}

\subsection{Dual coordinates, the Pythagorean theorem, and the information geometry of eigenvalue collisions}\label{sec:infogeom}

Here we regard the stationary distribution of the noisy Oja--Brockett flow,
$p(Y)=Z(A,D;1)^{-1}\exp\bigl[\frac12\tr(AYDY^{\top})-\frac14\tr((YY^{\top})^2)\bigr]$
(and its tempered version $e^{-sf}/Z$), as a statistical manifold with the parameters $(A,D)$ as coordinates, and summarize what the basic tools of dual differential geometry (information geometry~\cite{Amari}) say.
As above, we take the exponential family $\{P_c\}$, in which the products $c_{ij}=\lambda_i\mu_j$ vary independently, as the ``large manifold'', and regard the actual model $c=\lambda\mu^{\top}$ as a curved submanifold of it.

\paragraph{Two coordinate systems and two potentials.}
\begin{center}
\small
\begin{tabular}{@{}p{0.17\textwidth}p{0.36\textwidth}p{0.38\textwidth}@{}}
\toprule
 & e-coordinates (natural parameters) & m-coordinates (expectation parameters)\\
\midrule
Definition & $\theta_{ij}=\frac s2c_{ij}$ & $\eta_{ij}=\langle|y_{ij}|^2\rangle$\\
Potential & $\psi(\theta)=\log Z$ & $\varphi(\eta)=\theta\cdot\eta-\psi(\theta)$ (negative entropy)\\
Mutual relation & $\eta=\nabla_\theta\psi$ & $\theta=\nabla_\eta\varphi$\\
``Straight lines'' & e-geodesics: linear in $\theta$ (geometric means of distributions) & m-geodesics: linear in $\eta$ (mixtures of distributions)\\
\bottomrule
\end{tabular}
\end{center}
The Fisher metric is $g=\nabla^2_\theta\psi=\mathrm{Cov}(|y_{ij}|^2,|y_{kl}|^2)$ (Section~\ref{sec:feynman}(i)), and the KL divergence can be written as
$\mathrm{KL}(P\|Q)=\psi(\theta_Q)+\varphi(\eta_P)-\theta_Q\cdot\eta_P$ (the ``canonical divergence'' of the dual potentials);
the Bregman representation of the previous subsection is a rewriting of this.
\textbf{The key point is that $\eta$ is given by derivatives of $\log Z$}; hence, given the explicit representations of Section~\ref{sec:explicit}, one can pass between $\theta$ and $\eta$ numerically exactly.

\paragraph{The Pythagorean theorem and the projection theorem.}
A submanifold $M$ of the large manifold defined by constraints linear in $\theta$ is called \textbf{e-flat}.
\textbf{The sets of eigenvalue collisions are e-flat}: for example $\{c_1=c_2\}$ for $k=1$, and in general $\{c_{1j}=c_{2j}\ (\forall j)\}$, corresponding to $\{\lambda_1=\lambda_2\}$, or $\{c_{i1}=c_{i2}\ (\forall i)\}$, corresponding to $\{\mu_1=\mu_2\}$.
The general theory of dually flat manifolds gives the following~\cite{Amari}.
\begin{enumerate}
\item \textbf{Projection theorem}: the KL-minimizing point $Q^*=\arg\min_{Q\in M}\mathrm{KL}(P\|Q)$ from $P$ to $M$ is unique, and is the point where the m-geodesic from $P$ to $M$ meets $M$ orthogonally (with respect to the Fisher metric).
      For e-flat $M=\{\theta\in\theta_0+L\}$ this is equivalent to \textbf{moment matching}: $\eta(Q^*)-\eta(P)\perp L$.
      For the collision $\{c_1=c_2\}$, $L$ is the $(1,1)$ direction, so the condition is $\langle|y_1|^2+|y_2|^2\rangle_{Q^*}=\langle|y_1|^2+|y_2|^2\rangle_P$: \textbf{the nearest collision model is ``the model with equalized eigenvalues preserving the total variance''}.
\item \textbf{Pythagorean theorem}: for all $R\in M$,
      \[
        \mathrm{KL}(P\|R)=\mathrm{KL}(P\|Q^*)+\mathrm{KL}(Q^*\|R) .
      \]
\end{enumerate}
\textbf{Numerical example} ($(n,k)=(2,1)$, $s=1$, $P$: $c=(6,2)$). Computing $Z$ by the Bessel representation \eqref{eq:bessel} and determining $Q^*$ by moment matching gives $c_1=c_2=5.80049$.
For $R$: $c_1=c_2=2,3,5,7$, the left-hand sides $\mathrm{KL}(P\|R)=4.75275,\ 3.16727,\ 1.38355,\ 1.58314$ agree with the right-hand sides to $30$ digits.

\paragraph{Statistical meaning.}
$\mathrm{KL}(P\|Q^*)$ is ``the information lost when $P$ is explained by a model with degenerate eigenvalues''; estimated from data, it corresponds to the expectation of the test statistic of the \textbf{likelihood-ratio test for equality of eigenvalues} (the sphericity test in principal component analysis, ``are the lower eigenvalues equal?'').
The Pythagorean theorem guarantees that the likelihood ratio of nested models decomposes orthogonally into ``the approximation error'' and ``the error within the degenerate model''.

\begin{figure}[t]
\centering
\includegraphics[width=\textwidth]{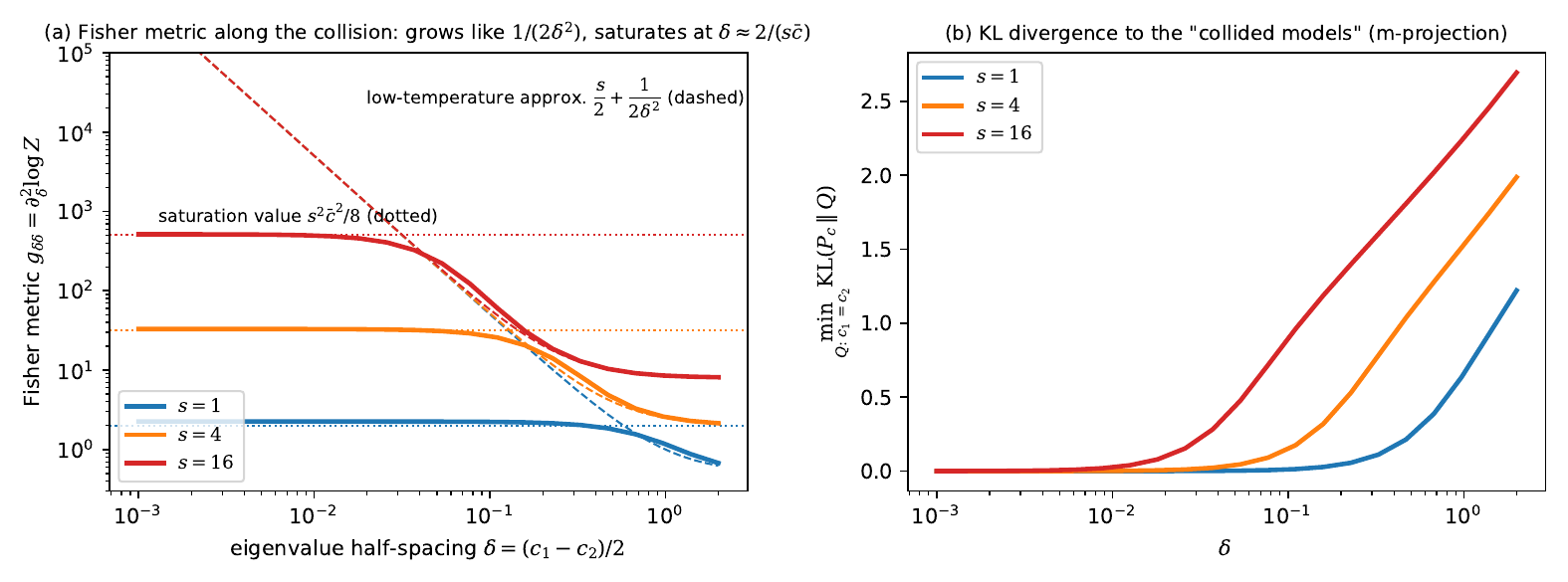}
\caption{Information geometry of a collision for $(n,k)=(2,1)$, $\bar c=4$. (a) The Fisher metric in the direction of the collision. Dashed: the low-temperature approximation $\frac s2+\frac1{2\delta^2}$; dotted: the value $s^2\bar c^2/8$ at $\delta=0$.
(b) KL divergence of the m-projection onto the set of collided models $\{c_1=c_2\}$. All values are exact numerics from the Bessel representation \eqref{eq:bessel}.}
\label{fig:infogeom}
\end{figure}

\paragraph{The Fisher metric near a collision.}
For $k=1$, $n=2$, fix $\bar c=\frac{c_1+c_2}2$ and consider the Fisher metric $g_{\delta\delta}=\partial_\delta^2\log Z$ in the direction of the half-spacing $\delta=\frac{c_1-c_2}2$ (Figure~\ref{fig:infogeom}(a)).
\begin{itemize}
\item \textbf{Low temperature ($s\bar c\delta\gg1$)}: $g_{\delta\delta}\approx\frac s2+\frac1{2\delta^2}$. The first term comes from radial fluctuations, the second from the soft mode of ``rotation of the principal axis''.
      The curvature of the soft mode $z$ is proportional to $s\cdot2\delta$, so $z\sim N(0,\frac1{2s\delta})$, and the variance of $\partial_\delta\log p\ni s z^2$ is $\frac1{2\delta^2}$.
      \textbf{This value is universal, independent of both $s$ and $\bar c$}; it is the same as the Fisher information of the variance parameter of a normal distribution.
      For general $(n,k)$, the same computation gives $\frac m{2\delta^2}$ if there are $m$ soft modes with curvature proportional to $\delta$.
\item \textbf{Very close to the collision ($\delta\lesssim2/(s\bar c)$)}: $g_{\delta\delta}$ saturates at a finite value $\approx s^2\bar c^2/8$. At $\delta=0$ the orientation of the principal axis is uniformly distributed, and the value is $(s/2)^2$ times the variance $\bar c^2/2$ of $|y_1|^2-|y_2|^2=W\cos2\phi$.
\end{itemize}
\textbf{What we learn.} $g_{\delta\delta}\approx\frac1{2\delta^2}$ means that the spacing $\delta$ is measured on a \textbf{logarithmic scale}: the Fisher--Rao distance is $\int\frac{d\delta}{\sqrt2\,\delta}=\frac1{\sqrt2}\log\frac{\delta_1}{\delta_2}$.
In the low-temperature limit, therefore, a collision is infinitely far away (a logarithmic divergence), whereas at finite temperature the distance is cut off at $\delta\approx2/(s\bar c)$ and remains finite.
This restates, in the language of the metric, the ``order of the two limits'' of Remark~\ref{rem:rlct}.
The same can be seen in $\mathrm{KL}(P\|Q^*)$ in Figure~\ref{fig:infogeom}(b): for $s\bar c\delta\lesssim1$ it is quadratically small, like $\frac12g\,\delta^2$, and beyond that, at low temperature, it grows roughly at the rate $\frac12\log(s\bar c\delta)$.
\textbf{Statistical paraphrase}: the eigenvalue ratio $\lambda_1/\lambda_2$ is a more natural parameter (with uniform estimation accuracy) than the difference $\lambda_1-\lambda_2$;
and while the variance of the estimate of the principal axis (eigenvector) diverges like $\propto1/(s\delta)$, the relative accuracy of the spacing $\delta$ itself is preserved.

\paragraph{Collisions of $\lambda$ versus collisions of $\mu$.}
At the level of second-order information near the global minimum (the low-temperature form of the Fisher metric, the jump $\frac12$ of the RLCT), $\lambda_1=\lambda_2$ and $\mu_1=\mu_2$ are indistinguishable: both add one soft rotational mode.
Their difference lies, as seen in Section~\ref{sec:escape}, in \textbf{how the non-real critical points escape} ($G$ bounded or diverging like $\delta^{-1}$), which shows up in the exponentially small terms (contributions of other critical values) of the low-temperature expansion of $\log Z$.
The leading terms of real information geometry do not see this, but our expectation is that it appears in higher-order corrections through the Stokes phenomenon.

\begin{cor}[Eyring--Kramers transition rate]\label{sec:kramers}
For the noisy Oja flow \eqref{eq:langevin} with $k=1$, the sign reversal from the top eigenvector $v_1$ to $-v_1$ takes place through the two saddles $\pm v_2$ (of index $1$).
Substituting the eigenvalues of Theorem~\ref{thm:linearization} into the Eyring--Kramers formula~\cite{BEGK}, the mean transition rate is
\begin{equation}
  \kappa_{v_1\to-v_1}\approx\frac{\mu(\lambda_1-\lambda_2)}{\pi}\sqrt{\frac{\lambda_1}{\lambda_2}\prod_{b\ge3}\frac{\lambda_1-\lambda_b}{\lambda_2-\lambda_b}}\
  \exp\Bigl(-\frac{\mu^2(\lambda_1^2-\lambda_2^2)}{4\hbar}\Bigr)\qquad(\hbar\to0).
\end{equation}
The barrier height is the difference of critical values $f(v_2)-f(v_1)$, and the prefactor is determined by the Hessian eigenvalues at the two equilibria.
\end{cor}
\begin{proof}
For the noisy gradient system $dY=-\nabla f\,dt+\sqrt{2\hbar}\,dW$, the theorem of Bovier, Eckhoff, Gayrard and Klein~\cite{BEGK} (the Eyring--Kramers formula) states:
if the transition from a minimum $m$ to another minimum passes through a saddle $z$ of index $1$, the rate per saddle is
\[
  \frac{|\kappa_-(z)|}{2\pi}\sqrt{\frac{\det\Hess f(m)}{|\det\Hess f(z)|}}\;e^{-(f(z)-f(m))/\hbar}\,\bigl(1+o(1)\bigr),
\]
where $\kappa_-(z)$ is the unique negative eigenvalue of the Hessian at the saddle. The hypotheses (potential in general position, nondegenerate saddles) are satisfied when the $\lambda$ are distinct.
Let $k=1$, $c_i=\lambda_i\mu$. By Theorem~\ref{thm:linearization}:
\begin{itemize}
\item at the minimum $m=\sqrt{c_1}\,e_1$ the eigenvalues are $2c_1$ and $\mu(\lambda_1-\lambda_b)$ ($b\ge2$), so $\det\Hess f(m)=2c_1\prod_{b\ge2}\mu(\lambda_1-\lambda_b)$;
\item at the saddle $z=\pm\sqrt{c_2}\,e_2$ the eigenvalues are $2c_2$, $\mu(\lambda_2-\lambda_1)<0$ and $\mu(\lambda_2-\lambda_b)$ ($b\ge3$), and $\kappa_-=-\mu(\lambda_1-\lambda_2)$.
\end{itemize}
Hence
\[
  \frac{\det\Hess f(m)}{|\det\Hess f(z)|}=\frac{2c_1\,\mu(\lambda_1-\lambda_2)\prod_{b\ge3}\mu(\lambda_1-\lambda_b)}{2c_2\,\mu(\lambda_1-\lambda_2)\prod_{b\ge3}\mu(\lambda_2-\lambda_b)}
  =\frac{\lambda_1}{\lambda_2}\prod_{b\ge3}\frac{\lambda_1-\lambda_b}{\lambda_2-\lambda_b} .
\]
The barrier height is $f(z)-f(m)=-\frac{c_2^2}4+\frac{c_1^2}4=\frac{\mu^2(\lambda_1^2-\lambda_2^2)}4$.
The two saddles $\pm v_2$ contribute equally to the transition $v_1\to-v_1$, so the rate is twice the above expression, which gives the claim.
(Paths through $\pm v_3,\dots$ have higher barriers and are exponentially suppressed.)
\end{proof}
\textbf{The irregular type (critical values) and the Hessian determinants of the $D$-module directly determine the transition rates of the stochastic learning rule.}

\section{The Birkhoff normal form and the spectrum at infinity}\label{sec:spectrum}

\subsection{Good bases}

The Brieskorn lattice of a tame polynomial (more generally, of a cohomologically tame polynomial) admits a \textbf{good basis}, in which the Gauss--Manin system takes the Birkhoff normal form
\begin{equation}
  t\cdot[b]=[b]\bigl(A_0+\theta A_1+\theta^2\partial_\theta\bigr),\qquad A_1=\diag(\alpha_1,\dots,\alpha_\mu) \label{eq:birkhoff}
\end{equation}
(Sabbah~\cite{Sabbah98}; Schulze's algorithm~\cite{Schulze05}), where $\theta$ plays the role of $\hbar$.
\begin{itemize}
\item The eigenvalues of $A_0$ are the \textbf{critical values} (with multiplicities); they give the irregular type at $\hbar=0$.
\item The diagonal entries $\alpha_i$ of $A_1$ form the \textbf{spectrum at infinity}; they give the exponents of the regular singularity at $\hbar=\infty$.
      The numbers $e^{2\pi\sqrt{-1}\alpha_i}$ are the eigenvalues of the \textbf{monodromy at infinity} (the change of the fibre as the value goes once around a large circle in the value plane).
      The spectrum lies in $[0,N]$ and is symmetric about $N/2$~\cite{Sabbah98}.
\end{itemize}

\subsection{Computational results for \texorpdfstring{$k=1$}{k=1}}

Using the Singular library \texttt{gmspoly.lib} (Schulze), we computed a good basis and $A_0$, $A_1$ for $f$ in $Y$-coordinates.
\begin{center}
\begin{tabular}{@{}cll@{}}
\toprule
$n$ & Eigenvalues of $A_0$ (critical values) & Spectrum at infinity ($A_1$)\\
\midrule
$1$ & $0,\ -\frac14^{(2)}$ & $\frac14,\ \frac12,\ \frac34$\\
$2$ & $0,\ -1^{(2)},\ -\frac14^{(2)}$ & $\frac12,\ 1^{(3)},\ \frac32$\\
$3$ & $0,\ -\frac94^{(2)},\ -1^{(2)},\ -\frac14^{(2)}$ & $1,\ \frac54,\ \frac32^{(3)},\ \frac74,\ 2$\\
$4$ & (omitted) & $\frac32^{(2)},\ 2^{(5)},\ \frac52^{(2)}$\\
$5$ & (omitted) & $2^{(2)},\ \frac94,\ \frac52^{(5)},\ \frac{11}4,\ 3^{(2)}$\\
\bottomrule
\end{tabular}
\end{center}
($\lambda=(1),(2,1),(3,2,1),\dots$, $\mu=1$. The eigenvalues of $A_0$ agreed with the critical values $-\frac14\lambda_i^2\mu^2$ and $0$.)

\begin{prop}[By computation, $n\le5$]\label{prop:spectrum}
For $k=1$, with $m=\lfloor n/2\rfloor$, the spectrum at infinity is
\[
  \frac n2\ (\text{multiplicity }2m+1),\qquad \frac n2\pm\frac12\ (\text{$m$ each}),\qquad \frac n2\pm\frac14\ (\text{once each, only for odd }n).
\]
The spectrum is independent of the eigenvalues $\lambda_i$ and symmetric about $n/2$.
\end{prop}
\paragraph{Meaning.}
\begin{itemize}
\item \textbf{Universality}: the spectrum (and hence the monodromy at infinity) does not depend on the values of the eigenvalues.
      It is determined solely by the leading part $\frac14\tr(G^2)$ of $f$, i.e.\ by the universal cubic term $YY^{\top}Y$ of the flow.
\item The eigenvalues of the monodromy at infinity are $+1$ ($n+1$ times) and $-1$ ($n$ times) for even $n$, and $+1$ ($n-1$ times), $-1$ ($n$ times) and $\pm\sqrt{-1}$ for odd $n$.
\item In the decomposition under the sign group $(\Z/2)^n$, the odd parts ($n$ one-dimensional pieces) all sit at the centre $n/2$, and the even part (of rank $n+1$) carries the rest.
\end{itemize}
For $(2,2)$, \texttt{goodBasis} stopped with an internal error of the library, and the spectrum has not been computed (a task for the future).
The routine \texttt{isTame} of the same library implements Broughton's criterion (\cite{Broughton}, Proposition 3.1; the same as Lemma~\ref{lem:criterion}),
and declared $(1,1),(2,1),(3,1),(2,2)$ tame.

\section{Dictionary between the Gauss--Manin system and the Oja--Brockett flow}\label{sec:dictionaryGM}

\begin{center}
\small
\begin{longtable}{@{}p{0.34\textwidth}p{0.34\textwidth}p{0.24\textwidth}@{}}
\toprule
Gauss--Manin system ($D$-module) & Oja--Brockett flow & Reference\\
\midrule
\endhead
Rank $\mu(n,k)$ & Number of complex equilibria (real $N_c$ plus non-real) & Theorem~\ref{thm:count}\\
Eigenvalues of $A_0$ (multiplication by $f$) & Values of the Lyapunov function at the equilibria & Section~\ref{sec:irregtype}\\
Eigenvectors of $A_0$ (canonical basis) & The equilibria (idempotents of the Jacobian algebra) & General theory\\
Leading coefficients $\prod\kappa^{-1/2}$ & Local convergence rates $\kappa$ at the equilibria & Corollary~\ref{sec:normalization}\\
Stokes coefficients & Connections between equilibria (conjecturally: connecting orbits) & Conjecture~\ref{conj:connect}\\
$\hbar\to0$ & Scaling up of eigenvalues, acceleration of time & Corollary~\ref{cor:scaling}\\
Spectrum at $\hbar=\infty$ & The universal cubic term $YY^{\top}Y$ at infinity & Proposition~\ref{prop:spectrum}\\
Discriminant in parameters & Bifurcations (pitchforks), escape to infinity & Theorem~\ref{thm:disc}\\
Polar decomposition of the integral (Rayleigh/Brockett) & Polar decomposition of the flow (Oja flow/Brockett flow) & Theorems~\ref{thm:rayleigh}--\ref{thm:brockettwishart}\\
Moment relations of the Gibbs distribution & Stationary state of the noisy flow & Section~\ref{sec:why-oscint}\\
\bottomrule
\end{longtable}
\end{center}

\section{List of main theorems and open problems}\label{sec:theorems}

We list the results of this study that we consider worth stating as independent theorems, together with the location of their proofs.
Those whose proofs are not complete are stated explicitly as open problems at the end.

\subsection{Theorems with proofs}
\begin{center}
\small
\begin{longtable}{@{}p{0.42\textwidth}p{0.2\textwidth}p{0.3\textwidth}@{}}
\toprule
Content & Location & Proof\\
\midrule
\endhead
Reduction to $Y$-coordinates: the YHS metric is Euclidean and the flow is $\dot Y=AYD-YY^{\top}Y$ & Theorem~\ref{thm:euclid} & Complete (direct computation)\\
Reduction of complex critical points, solutions in reflection blocks, the number $\mu(n,k)$ and the critical values & Theorems~\ref{thm:classification}, \ref{thm:count}, Proposition~\ref{prop:block} & Complete for reflection-type solutions; completeness is Problem~\ref{prob:open-class}\\
$k=2$: non-real critical point $\iff$ $G_{12}\ne0$, in which case $\tr G=0$ & Proposition~\ref{prop:isotropic} & Complete\\
Explicit formulas for the linearization spectrum and the Hessian determinant & Theorem~\ref{thm:linearization} & Complete (entrywise computation)\\
Morse--Bott property at weight collisions & Theorem~\ref{thm:morsebott} & Complete\\
Integral representations by polar decomposition (Rayleigh, Brockett--Wishart) & Theorems~\ref{thm:rayleigh}, \ref{thm:brockettwishart} & Complete (Jacobian from the literature)\\
Tameness for $k=1$ and the bouquet $\bigvee^{2n+1}S^{n-1}$ & Theorem~\ref{thm:k1} & Complete (uses Broughton's theorem)\\
No isotropic escape & Proposition~\ref{prop:iso} & Complete\\
Global minimum value and minimizers & Proposition~\ref{prop:globalmin} & Complete\\
Confluence of exponential factors (discriminant $\subset$ confluence locus) & Theorem~\ref{thm:confluence} & Complete (under uniform tameness)\\
Gibbs measure of the gradient; exact Mathai--Quillen-type formula & Proposition~\ref{prop:kacrice} & Complete\\
Asymptotic expansion of the KL divergence & Theorem~\ref{thm:KL} & Assumes termwise differentiability of the Laplace expansion\\
Eyring--Kramers transition rate ($k=1$) & Corollary~\ref{sec:kramers} & Substitution into a known theorem\\
Dual representation of the partition function (an integral of dimension independent of $n$) & Theorem~\ref{thm:HS} & Complete\\
Explicit series for the partition function ($\beta=1$: zonal polynomials; $\beta=2$: Schur functions and determinants) & Theorems~\ref{thm:zonal}, \ref{thm:schur} & Complete\\
Single series for $k=1$ and closed form via erfc for $\beta=2$ & Corollaries~\ref{cor:k1series}, \ref{cor:erfc} & Complete\\
Scaling law and the explicit form of $Z(A,D;1)$ & Propositions~\ref{prop:scaling}, \ref{prop:Z1} & Complete\\
Feynman-parameter representation, Stein's PDE for $k=1$, divided-difference representation for $\beta=2$ & Section~\ref{sec:feynman} & Complete\\
Complete classification for $k=2$ and $\mu(n,2)=8n^2-4n+1$ & Theorem~\ref{thm:k2class} & Complete (the $4\times4$ determinant \eqref{eq:detHnonreal} by symbolic computation)\\
Separation of the Hessian determinant outside the support & Lemma~\ref{lem:outside} & Complete\\
Product of the Hessian determinants over all critical points for $k=1,2$ & Theorem~\ref{thm:poissonprod-general} & Complete (counting factors; agrees with symbolic computation for $n\le4$)\\
Dual coordinates, the projection and Pythagorean theorems, and the Fisher metric of collisions & Section~\ref{sec:infogeom} & General theory applied, plus numerics\\
Identification with the minor component flow (MHM), $f_{A}(\sqrt{-1}Y)=f_{-A}(Y)$, $Z_A(e^{2\pi\sqrt{-1}}s)=e^{-\pi\sqrt{-1}nk/2}Z_{-A}(s)$ & Section~\ref{sec:MHM} & Complete (origin of spurious critical points numerical)\\
Equation with constant term: solutions $=$ fibres of the gradient map, signed count of real solutions $=1$, $\mu$ complex solutions when tame & Proposition~\ref{prop:tilt}, Theorem~\ref{thm:tiltcount} & Complete (degree theory and Jelonek's theorem)\\
Secular equation for $k=1$, index formula, number $1+2m$ of real solutions, uniqueness of the global minimum & Theorem~\ref{thm:secular} & Complete\\
Degree $3n-2$ of the bifurcation set for $k=1$ ($6n-4$ in $h$) & Proposition~\ref{prop:discdeg} & Complete (agrees with symbolic computation for $n\le3$)\\
Cusps and the $D_4^+$ umbilic ($c_2=3c_1$) for $n=2$; the factor-three rule for general $n$ & Theorems~\ref{thm:umbilic2}, \ref{thm:threefold} & Complete\\
Galois group of the equation with constant term: transitivity (all $(n,k)$), $S_{2n+1}$ for $k=1$ & Theorem~\ref{thm:galois} & Complete (uses Harris's theorem)\\
Dichotomy of Maslov indices and monodromy & Theorem~\ref{thm:maslovdich} & Complete\\
Delay of loss of stability under time-dependent coefficients (commuting families) & Proposition~\ref{prop:slow} & Complete within linearization; avoided crossings numerical\\
Comparison with Thom-polynomial predictions (three tiers); excess of the isotropic cone via lifting & Proposition~\ref{prop:threetier}, Theorem~\ref{thm:liftexcess} & Numbers by computation; complete for critical points with $k=1$\\
Real umbilics are only of hyperbolic type $D_4^+$ & Theorem~\ref{thm:hyperbolicumbilic} & Complete\\
The first drop (excess intersection on the isotropic quadric in the original coordinates) & Theorem~\ref{thm:firstdrop} & Complete ($k=1$)\\
Reduction to one dimension, identity for differences of critical values, Maxwell set, order of real critical values & Theorems~\ref{thm:onedimV}, \ref{thm:valuediff}, Corollary~\ref{cor:maxwell} & Complete ($k=1$)\\
Cusps, nodes and the Maxwell conic for $n=2$ & Proposition~\ref{prop:n2picture} & Symbolic computation\\
Three tiers of multi-singularities for $n=2$, agreement with Farnik--Jelonek--Ruas, isotropic points at infinity & Proposition~\ref{prop:multitier2} & Computation\\
Symmetrization of S-Oja--Brockett, conditions for diagonal symmetrization of band matrices & Theorems~\ref{thm:symmetrizer}, \ref{thm:bandcycles} & Complete\\
Classification of equilibria with multiplicities, strata, Morse--Bott property, normal hyperbolicity & Theorems~\ref{thm:beq}--\ref{thm:bstratum} & Complete\\
The multiplicity ladder and the discriminant of Jacobi matrices & Theorems~\ref{thm:ladder}, \ref{thm:jacobidisc} & Complete\\
Euler identity, parity principle, splitting formula & Proposition~\ref{prop:beuler}, Corollary~\ref{cor:parity}, Theorem~\ref{thm:splitting} & Complete (splitting formula: sketch plus numerics)\\
$\chi$ of the generic fibre with repeated eigenvalues, number of solutions with constant term, the corank ladder & Theorems~\ref{thm:chimult}, \ref{thm:tiltmult}, \ref{thm:corankladder} & Complete ($k=1$)\\
\bottomrule
\end{longtable}
\end{center}

\subsection{Computer-assisted results (stated as theorems, proved by computation)}
\begin{itemize}
\item The discriminant for $(2,2)$ (Theorem~\ref{thm:disc}) and the product of the Hessian determinants over all critical points (Theorem~\ref{thm:poissonprod}).
\item Tameness of $(2,2)$ (Broughton's criterion, Section~\ref{sec:tame}).
\item The spectrum at infinity for $k=1$, $n\le5$ (Proposition~\ref{prop:spectrum}) and the spectrum for $(2,2)$ (Theorem~\ref{thm:spec22}).
\item The sectorwise Gauss--Manin system for $(2,2)$ (Theorem~\ref{thm:gm22}) and the rank of the invariant loop equations (Theorem~\ref{thm:loop}).
\end{itemize}
Some of these rest on exact algebraic computation (Gr\"obner bases), others on numerical computation; which is the case is stated in each place.

\subsection{Open problems}
\begin{prob}[Completeness of the classification]\label{prob:open-class}
Prove that, for generic parameters, there are no solutions of types other than reflection blocks ($p\notin\{1,m-1\}$) (Conjecture~\ref{conj:classification}).
The present argument is a dimension count; a proof that ``the conditions are independent'' is missing.
\end{prob}
\begin{prob}[Tameness for general $(n,k)$]
Prove that $f$ is tame for $k\ge2$ (Conjecture~\ref{conj:tame}).
By Proposition~\ref{prop:iso}, what remains is to exclude sequences of critical points with $G\to\infty$ and $Y\to\infty$ simultaneously.
Broughton's criterion for $(3,2)$ did not finish.
\end{prob}
\begin{prob}[General formula for the spectrum at infinity]
Prove Proposition~\ref{prop:spectrum} for all $n$ and extend it to $k\ge2$ (Conjecture~\ref{conj:spectrum}).
Explain why $(2,2)$ coincides with the Thom--Sebastiani square of $(2,1)$ (invariance of the spectrum along the coupling family $f_t$).
\end{prob}
\begin{prob}[Discriminant and product formula]
Determine the discriminant for general $(n,k)$ (Conjecture~\ref{conj:disc}) and prove the product formula for the Hessian determinants over all critical points (Conjecture~\ref{conj:poissonprod}).
For $k\le2$ this is settled by Theorem~\ref{thm:poissonprod-general}; what remains are the determinants on the supports of reflection blocks of size $\ge3$.
\end{prob}
\begin{prob}[Stokes matrices]
Determine the Stokes matrices (intersection numbers of vanishing cycles) of the Oja--Brockett potential for $(2,1)$ and $(2,2)$, and test the relation with real connecting orbits (Conjecture~\ref{conj:connect}).
\end{prob}
\begin{prob}[Galois group]
Prove that the Galois group of the equation with constant term is $S_{\mu(n,k)}$ for general $(n,k)$ (Conjecture~\ref{conj:galois}).
Transitivity was shown in Theorem~\ref{thm:galois}(1); what remains is to prove that at a generic point of the bifurcation set exactly two solutions merge (only folds occur).
\end{prob}
\begin{prob}[Counting umbilics]
For $k\ge2$, find the degree of the corank-$2$ locus (Lagrangian singularity $D_4$) of the gradient map $\nabla f$, and explain its difference from the generic prediction of the Harris--Tu formula by the symmetry of $f$ ($4n$ for $k=1$, Theorem~\ref{thm:threefold}).
\end{prob}
\begin{prob}[Excess computation by lifting, $k\ge2$]\label{prob:liftk}
For $k\ge2$, compute the difference between the B\'ezout number of the quadratic system obtained by lifting $S=Y^{\top}Y$ as a variable and $\mu(n,k)$, as an excess intersection along the isotropic $Y$ at infinity ($Y^{\top}Y=0$). For $(2,2)$ the goal is to reproduce the $49$ (leading term OB only) and $25$ (OB) of the table (Theorem~\ref{thm:liftexcess} treats $k=1$).
Likewise, explain the number $2\binom{n+2}3$ of corank-$2$ points (leading term OB only, computed for $n=3,4$) and $4n$ (OB).
\end{prob}
\begin{prob}[Maxwell set, $k\ge2$]\label{prob:maxwellk}
For $k\ge2$, factor the formula for the difference of the critical values of two critical points (the remark in Section~\ref{sec:thomOB}), and determine the order of the real critical values and the Maxwell set. For $k=1$ the difference is $\frac14(q_b-q_a)(y_a-y_b)^{\cdot2}$ (Theorem~\ref{thm:valuediff}).
\end{prob}
\begin{prob}[Three tiers of multi-singularities]\label{prob:multitier}
For $k=1$, $n=2$ we obtained cusps $16\to12\to8$, nodes $36\to21\to8$ and Maxwell-set degrees $30\to16\to6$ (Proposition~\ref{prop:multitier2}).
(1) Compute these drops theoretically as local intersection numbers and Milnor numbers at the isotropic points at infinity.
(2) For $n\ge3$, compare in three tiers the curve of cusps, the curve of nodes, and the numbers of $A_4$, $A_2A_3$, triple points and $D_4$ points (in the generic case predicted by the universal polynomials of Ohmoto~\cite{Ohmoto2024}).
\end{prob}
\begin{prob}[Transversality within the band]
Prove that, in the space of irreducible symmetric matrices of band half-width $\ell$, the set of points having an eigenvalue of multiplicity $m\le\ell$ is a smooth submanifold of codimension $\frac{m(m+1)}2-1$ \emph{at every point} (Proposition~\ref{prop:ladcodim} is a computation at the constructed points).
\end{prob}
\begin{prob}[Generic fibre with repeated eigenvalues, $k\ge2$]\label{prob:chimultk}
For $k\ge2$ with repeated eigenvalues of $A$ or $D$, express the Euler characteristic (homology) of the generic fibre in terms of the multiplicities. For $k=1$ this is Theorem~\ref{thm:chimult}.
For $(2,2)$ with $\lambda_1=\lambda_2$, determine how the escape of the $8$ non-real points (Section~\ref{sec:escape}) shows up in the Euler characteristic.
\end{prob}
\begin{prob}[Formula for the Milnor number]
Explain $\mu(n,2)=(2n+1)^2+8\binom n2-4n$ (proved by direct classification in Theorem~\ref{thm:k2class}) as a count of critical points entering and leaving along the coupling family $f_t$.
\end{prob}

\part{The random-matrix viewpoint: the partition function as a quartic matrix integral}

In this part we reread the partition function as a quartic matrix integral and study the following three topics.
\begin{enumerate}
\item We make the Gauss--Manin system for $(n,k)=(2,2)$ completely explicit, sector by sector under the sign group, and determine the spectrum at infinity (\S\ref{sec:gm22}).
\item We solve exactly, by the HCIZ integral, the complex version ($\beta=2$) with an external field on one side only (\S\ref{sec:beta2}).
\item We organize the loop equations (Stein identities) by restricting them to invariants, and show that they close for a one-sided external field but not for a two-sided one (\S\ref{sec:loop}).
\end{enumerate}
Notation follows the $Y$-coordinates of Section~\ref{sec:euclid}: $Y\in\R^{n\times k}$, $G=Y^{\top}Y$, $A=\diag(\lambda_1,\dots,\lambda_n)$, $D=\diag(\mu_1,\dots,\mu_k)$, $c_{ij}=\lambda_i\mu_j$, and
\[
  f(Y)=\tfrac14\tr(G^2)-\tfrac12\tr(Y^{\top}AYD),\qquad \dot Y=AYD-YG=-\nabla f .
\]

\section{The partition function as a quartic matrix integral}\label{sec:quartic}

\subsection{Why study the partition function}

Let us first make the purpose of this part clear.
The aim is not \emph{to obtain the partition function $Z(s)=\int e^{-sf(Y)}dY$ in closed form} for its own sake;
indeed, for the original Oja--Brockett case with general external fields on both sides ($\beta=1$), no closed form is to be expected (\S\ref{sec:loop}).
We study the partition function as a ``generating function'' from which the following information can be extracted.
\begin{enumerate}
\item \textbf{Information on equilibria}: from the asymptotic expansion as $s\to\infty$ one reads off the critical values (exponents), the Hessian determinants (prefactors), and all further correction terms.
      The Gauss--Manin system (\S\ref{sec:gm22}) provides this for all $\mu$ equilibria at once.
\item \textbf{Statistics of noisy learning rules}: $Z^{-1}e^{-sf}$ is the stationary distribution of the noisy Oja--Brockett flow (Section~\ref{sec:why-oscint}).
      Its means and variances $\langle y_{ij}^2\rangle=\frac2s\partial_{c_{ij}}\log Z$ express how accurately principal components are estimated under noise;
      Fisher information and KL divergences (Theorem~\ref{thm:KL}) are also derivatives of $\log Z$.
\item \textbf{Exactly solvable cases as benchmarks}: the complex case ($\beta=2$) with a one-sided external field is exactly solvable by the HCIZ integral (\S\ref{sec:beta2}).
      Its answer serves as a benchmark for approximations and numerical computations in the general case, and gives clues to the structure, namely ``which exponential factors appear''.
\item \textbf{Closing the hierarchy of moments}: the loop equations (Stein identities) are exact relations among moments; on which family of observables they close is determined by the symmetry and by the rank of the Gauss--Manin system (\S\ref{sec:loop}).
\item \textbf{Behaviour for large matrices}: as $n,k\to\infty$, methods of random matrix theory (planar limits of loop equations, BBP-type phase transitions) allow one to discuss the distribution of eigenvalues and the emergence of outlier eigenvalues;
      this corresponds to the question ``when can noisy PCA detect the principal components?''.
\end{enumerate}
Below we first reread the partition function in the language of random matrices (\S\ref{sec:quartic-rm}), and then proceed to the completely explicit Gauss--Manin system for $(2,2)$, the exact solution for $\beta=2$, and the loop equations.

\subsection{Rereading in the language of random matrices}\label{sec:quartic-rm}

Returning to the original variable $X$, $Y=A^{1/2}XD^{1/2}$ and $dY=(\det A)^{k/2}(\det D)^{n/2}dX$. Hence
\begin{equation}
  Z(A,D;s)=\int_{\R^{n\times k}}e^{-sf(Y)}\,dY
  =\int\exp\Bigl[\frac s2\tr(AYDY^{\top})-\frac s4\tr\bigl((YY^{\top})^2\bigr)\Bigr]dY \label{eq:quarticZ}
\end{equation}
is \textbf{a quartic model of rectangular matrices with two external fields $A$ and $D$}. In the language of random matrices, the situation is as follows.
\begin{itemize}
\item Without external fields ($A=D=0$), the distribution of $Y$ is $O(n)\times O(k)$-invariant and reduces to an integral over the eigenvalues of $G$ (a Wishart-type quartic model).
\item If one external field is scalar (e.g.\ $A=\lambda I_n$), $O(n)$-invariance remains, and the integral becomes an integral over the $k\times k$ matrix $G$ (a special case of Theorem~\ref{thm:brockettwishart}).
\item If both are general, the continuous symmetry disappears and only the finite group $(\Z/2)^{n+k}$ (sign changes of rows and columns) remains.
\end{itemize}
As will be seen below, this difference in symmetry directly determines the structure of the Gauss--Manin system and the way the loop equations close.

\begin{rem}[The sign group and sectors]
For $\varepsilon\in\{\pm1\}^n$ and $\delta\in\{\pm1\}^k$, $Y\mapsto\diag(\varepsilon)Y\diag(\delta)$ preserves $f$.
A monomial $Y^\alpha$ transforms by a character $\chi_\alpha$ of this group (the parities of its degrees in each row and each column).
Since the integration-by-parts relations preserve characters, the Gauss--Manin system splits as a direct sum of \textbf{sectors} indexed by characters.
In a sector with nontrivial character, the real integral $\int_{\R^{nk}}Y^\alpha e^{-sf}dY$ vanishes by symmetry,
so the solutions there come solely from integrals over complex Lefschetz thimbles.
\end{rem}

\section{The completely explicit Gauss--Manin system for \texorpdfstring{$(2,2)$}{(2,2)}}\label{sec:gm22}

\subsection{Sector decomposition}
Let $\lambda=(3,1)$, $\mu=(2,1)$ ($c_{11}=6,\ c_{12}=3,\ c_{21}=2,\ c_{22}=1$).
Splitting the monomial basis of the Jacobian algebra (Singular's \texttt{kbase}, $25$ elements) according to characters gives Table~\ref{tab:sectors}.
A character is written as the parities of the degrees in (row 1, row 2, column 1, column 2), and the monomial $y_{11}^{a}y_{12}^{b}y_{21}^{c}y_{22}^{d}$ as $(a,b,c,d)$.

\begin{table}[h]
\centering
\small
\begin{tabular}{cclc}
\toprule
Character & Rank & Basis & Eigenvalues of $M_0$ $=-f_c$ \\
\midrule
$0000$ & 8 & $1,\ y_{22}^2,\ y_{21}^2,\ y_{12}^2,\ y_{11}^2,\ y_{22}^4,\ y_{12}^2y_{21}^2,\ y_{11}^2y_{22}^2$ & $0,\ \tfrac14,\ 1,\ \tfrac94,\ 9,\ \tfrac{13}4,\ \tfrac{37}4,\ -3$\\
$0011$ & 1 & $y_{21}y_{22}$ & $-3$\\
$1100$ & 1 & $y_{12}y_{22}$ & $-3$\\
$0101$ & 3 & $y_{22},\ y_{22}^3,\ y_{11}^2y_{22}$ & $\tfrac14,\ \tfrac{37}4,\ -3$\\
$0110$ & 3 & $y_{21},\ y_{21}y_{22}^2,\ y_{12}^2y_{21}$ & $1,\ \tfrac{13}4,\ -3$\\
$1001$ & 3 & $y_{12},\ y_{12}y_{22}^2,\ y_{12}y_{21}^2$ & $\tfrac94,\ \tfrac{13}4,\ -3$\\
$1010$ & 3 & $y_{11},\ y_{12}y_{21}y_{22},\ y_{11}y_{22}^2$ & $9,\ \tfrac{37}4,\ -3$\\
$1111$ & 3 & $y_{12}y_{21},\ y_{11}y_{22},\ y_{11}y_{22}^3$ & $\tfrac{13}4,\ \tfrac{37}4,\ -3$\\
\midrule
Total & 25 & & \\
\bottomrule
\end{tabular}
\caption{Sector decomposition of the Gauss--Manin system for $(2,2)$. $\frac{d}{ds}J=M(s)J$, $M(s)=M_0+O(1/s)$.}
\label{tab:sectors}
\end{table}

\begin{thm}[Sectorwise Gauss--Manin system for $(2,2)$]\label{thm:gm22}\computed\
In each sector, the basis $J_b(s)=\int Y^b e^{-sf}dY$ satisfies a closed first-order system $\frac{d}{ds}J=M(s)J$, whose entries are polynomials in $s$ and $1/s$, with poles of order at most $2$.
\begin{enumerate}
\item The eigenvalues of $M_0=\lim_{s\to\infty}M(s)$ are the negatives of the critical values occurring in that sector (Table~\ref{tab:sectors}).
      Taken over all sectors, they reproduce exactly the multiset of $25$ critical values ($17$ real, $8$ non-real).
\item The non-real critical value $f_c=3$ (the complex Householder block of size $2$, with $s^2=-\lambda_1\lambda_2\mu_1\mu_2=-6$, giving $f_c=-\frac24\cdot(-6)=3$) appears exactly once in each of the $8$ sectors.
      This reflects the fact that the $8$ non-real critical points form a single orbit of the sign group (with stabilizer of order $2$).
\item The rank-one sectors $0011$ and $1100$ satisfy $\frac{dJ}{ds}=-\bigl(3+\frac2s\bigr)J$, with solution $J=C\,s^{-2}e^{-3s}$.
      Since the real integral vanishes, this solution is realized solely by integrals over thimbles through non-real critical points.
\item For example, in the sector $0101$ (basis $y_{22},y_{22}^3,y_{11}^2y_{22}$),
\[
M(s)=\begin{pmatrix}
\frac{3s-4}{4s} & -\frac12 & \frac32\\[2pt]
\frac{60s^2+96s-7}{16s^2} & -\frac{28s+17}{8s} & \frac{6s-5}{4s}\\[2pt]
\frac{140s^2+296s-7}{64s^2} & \frac{5-70s}{32s} & \frac{74s-23}{8s}
\end{pmatrix}.
\]
The matrices of the other sectors have a similar form (all are stored in the computation files).
\end{enumerate}
\end{thm}

\paragraph{Derivation and verification.}
We generated the integration-by-parts relations $\partial_vY^{b'}-s\,Y^{b'}\partial_vf\equiv0$ up to degree $10$ (and up to $12$ as a check),
reduced them in Singular by a Gr\"obner basis over $\Q(s)$, and expressed the normal form of $-fY^b$ in the basis; a zero remainder confirmed that the system closes.
The matrices for degrees $10$ and $12$ agreed exactly.
Further, for the trivial sector ($8\times8$) we computed $J_b(1)$ and $\frac{d}{ds}J_b(1)=-\int Y^bf e^{-sf}dY$ directly by the four-dimensional trapezoidal rule (on $[-5.5,5.5]^4$, $121$ points per axis);
$\frac{dJ}{ds}=M(1)J$ held in all $8$ rows with relative errors around $10^{-14}$ (the limit of double precision).
The resulting $Z(1)=J_{\mathbf 0}(1)=84465.5239\ldots$ agrees with the value from the Brockett--Wishart representation (Theorem~\ref{thm:brockettwishart}).

\subsection{The spectrum at infinity}
We determined the eigenvalues of $A_1$ in the Birkhoff normal form $t\cdot[b]=[b](A_0+\theta A_1+\theta^2\partial_\theta)$ (the spectrum at infinity) with Singular's \texttt{gmspoly.lib} (Schulze).

\begin{thm}[Spectrum for $(2,2)$]\label{thm:spec22}\computed\
For generic $\lambda,\mu$ (agreement for $(\lambda,\mu)=((3,1),(2,1))$ and $((5,2),(3,1))$),
\[
  \spec_\infty(f)=\bigl\{\,1,\ \tfrac32^{(6)},\ 2^{(11)},\ \tfrac52^{(6)},\ 3\,\bigr\}
\]
(superscripts are multiplicities). It is symmetric about $nk/2=2$, and the monodromy at infinity has $13$ eigenvalues $+1$ and $12$ eigenvalues $-1$.
\end{thm}

\begin{rem}[Thom--Sebastiani square]
In terms of generating functions in half-integer steps,
\[
  t^{2}\bigl(1+6t+11t^2+6t^3+t^4\bigr)=\bigl(t\,(1+3t+t^2)\bigr)^2,
\]
which is the square, in the sense of Thom--Sebastiani sums (sums of spectra), of the spectrum $\{\frac12,1^{(3)},\frac32\}$ of $(2,1)$:
the spectrum of the decoupled $f_0=f(\text{column }1)+f(\text{column }2)$ (\S\ref{sec:coupling}).
For $(2,2)$, therefore, neither $\mu$ nor the spectrum at infinity changes as the coupling $t$ moves from $0$ to $1$.
This is not a general phenomenon, however: for $(3,2)$, $\mu(f_0)=49\ne61=\mu(f_1)$.
\end{rem}

\begin{rem}[Why \texttt{goodBasis} does not work out of the box]
The library routine \texttt{goodBasis} stops for $(2,2)$ for two successive reasons.
\begin{enumerate}
\item The degree truncation used in building the Brieskorn lattice is too small, and \texttt{lift} fails with the error ``second module not contained in the first''. Giving the loop condition some margin ($+4$) resolves this.
\item Next, in the transformation to Birkhoff normal form (\texttt{glift}), a denominator $1-k-\alpha_i+\alpha_j$ vanishes.
      This is a \textbf{resonance}, where differences of spectral numbers are integers, and means that the transformation to normal form is not unique; the spectrum itself is well defined.
\end{enumerate}
We therefore made the routine output the spectrum just before \texttt{glift}. This modified version reproduces the known result for $(3,1)$ (Proposition~\ref{prop:spectrum}).
We also confirmed that the exponents of the regular singularity at $s=0$ (via a cyclic vector and the Frobenius method) determine the spectrum only modulo $1$;
the exponents of each sector are consistent with the ranks in Table~\ref{tab:sectors}.
\end{rem}

\subsection{The coupling family and the origin of non-real critical points}\label{sec:coupling}
Consider the family with coupling strength $t$ between the two columns,
\[
  f_t=\tfrac14\bigl(G_{11}^2+G_{22}^2\bigr)+\tfrac t2G_{12}^2-\tfrac12\sum_{i,j}c_{ij}y_{ij}^2 .
\]
$t=1$ is the Oja--Brockett potential and $t=0$ the sum over separate columns.

\begin{prop}\computed\ \label{prop:coupling}
The Milnor numbers (dimensions of the Jacobian algebras) are as follows.
\begin{center}
\begin{tabular}{cccc}
\toprule
$(n,2)$ & $t=0$ & generic $t$ & $t=1$\\
\midrule
$(2,2)$ & 25 & 33 & 25\\
$(3,2)$ & 49 & 73 & 61\\
\bottomrule
\end{tabular}
\end{center}
As $t\to1$ from generic $t$, the $4n$ critical points of ``same-eigenvector type'', with both columns pointing in the direction of the same eigenvector $e_i$, escape to infinity;
for instance, in the family with both columns along $e_1$, $x^2=(c_{11}-tc_{12})/(1-t^2)$, which diverges as $t\to1$.
As $t\to0$, on the other hand, the non-real block-type critical points escape to infinity.
\end{prop}

Moving $t$ by homotopy continuation (an RK4 predictor with a Newton corrector), the paths that failed to converge were exactly those starting from same-eigenvector-type points,
in agreement with the analytic explanation above.

\begin{conj}\label{conj:mun2}
$\mu(n,2)=(2n+1)^2+8\binom n2-4n$.
\end{conj}
\noindent For $n=2,3,4$ this gives $25,61,113$, in agreement with the values of Theorem~\ref{thm:count}.
The formula itself has been proved (by direct classification) in Theorem~\ref{thm:k2class}; what remains is to justify the interpretation below as a count of critical points entering and leaving along the coupling family $f_t$.
The interpretation is: $(2n+1)^2$ is the contribution of the decoupled sum $f_0$ (Thom--Sebastiani), $8\binom n2$ counts the non-real blocks newly born from the coupling, and $-4n$ counts the same-eigenvector-type points escaping to infinity at $t=1$.

\section{\texorpdfstring{$\beta=2$}{beta=2}: exact solution with a one-sided external field}\label{sec:beta2}

Let $Y\in\C^{m\times n}$ ($n\ge m$) and let the external field act on one side only (a scalar $b$ on the $n$-side):
\[
  f(Y)=\tfrac14\tr\bigl((YY^\dagger)^2\bigr)-\tfrac b2\tr\bigl(AYY^\dagger\bigr),\qquad A=\diag(a_1,\dots,a_m),\quad
  Z_2(s)=\int_{\C^{m\times n}}e^{-sf(Y)}\,dY .
\]

\begin{thm}[Determinant formula]\label{thm:beta2}\computed\
If the $a_i$ are distinct,
\begin{equation}
  \begin{gathered}
  Z_2(s)=C_{m,n}\,\Bigl(\frac{sb}2\Bigr)^{-\frac{m(m-1)}2}\frac{1}{\Delta(a)}\,
  \det\Bigl[K_{n-m+j}(s,\,b\,a_i)\Bigr]_{i,j=1}^m,\\
  K_p(s,u)=\int_0^\infty w^{p-1}e^{-s(\frac{w^2}4-\frac{uw}2)}dw ,
  \end{gathered}\label{eq:beta2}
\end{equation}
where $\Delta(a)=\prod_{i<j}(a_j-a_i)$ and $C_{m,n}$ is a constant independent of $s,a,b$.
\end{thm}

\begin{proof}[Derivation]
It consists of three steps.
\begin{enumerate}
\item Put $W=YY^\dagger$. The complex Wishart change of variables gives $dY\propto\det W^{\,n-m}dW$.
\item Diagonalizing $W=U\diag(w)U^\dagger$ gives $dW\propto\Delta(w)^2\,dw\,dU$.
      The integral over $U(m)$ is computed by the HCIZ formula $\int_{U(m)}e^{\tau\tr(AUwU^\dagger)}dU=c_m\,\det[e^{\tau a_iw_j}]/\bigl(\tau^{m(m-1)/2}\Delta(a)\Delta(w)\bigr)$ ($\tau=sb/2$).
\item The remaining integral of $\Delta(w)\det[e^{\tau a_iw_j}]\prod_jw_j^{n-m}e^{-sw_j^2/4}$ becomes, by Andr\'eief's identity, $m!\det[\int w^{n-m+j-1}e^{\tau a_iw-sw^2/4}dw]$.
\end{enumerate}
\end{proof}

For $m=n=2$ we carried out the integral over the $z$-disc analytically, obtaining $(2\pi/s)(1-e^{-sw_1w_2/2})$, and compared with direct integration:
for $5$ parameter sets the ratio agreed with the constant $-\pi$ to $10$ digits (the sign depends on the orientation convention for $\Delta$).

\paragraph{What can be read off.}
\begin{itemize}
\item \textbf{The kernel is the same as for $k=1$.} $K_p$ is exactly the parabolic-cylinder-type kernel of the Rayleigh representation for $k=1$ (Theorem~\ref{thm:rayleigh}).
      Thus the one-sided model with $\beta=2$ decomposes completely into ``an $m\times m$ determinant of $k=1$ kernels''.
\item \textbf{The exponents are determined by subsets.} As $s\to\infty$, $K_p(s,u)$ is the sum of $e^{su^2/4}$ from the saddle $w=u$ and power terms from the endpoint $w=0$.
      Hence the expansion of the determinant contains only the exponents, one for each subset $S\subset\{1,\dots,m\}$,
      \[ \exp\Bigl(\frac{sb^2}4\sum_{i\in S}a_i^2\Bigr), \]
      $2^m$ of them, corresponding to the values $-\frac{b^2}4\sum_{i\in S}a_i^2$ of the critical orbits $W=\diag(b\,a_i\,\mathbf 1_{i\in S})$.
\item \textbf{There are no block-type exponents.} The critical values of complex Householder blocks do not appear. This is consistent with the escape of non-real critical points to infinity when all the $\mu$ of the external field coincide (the same mechanism as in \S\ref{sec:coupling}).
\item \textbf{Factorization of Stokes coefficients.} $Z_2$ has the structure of a tensor (exterior) product of the columns $\{1,e^{sb^2a_i^2/4}\}$,
      so the Stokes coefficients are also expected to factor into products of the $2\times2$ data for $k=1$ \conjectured.
\end{itemize}

\begin{rem}[Comparison with $\beta=1$]
For $\beta=1$ (real $Y$) with a one-sided external field, there is no HCIZ-type closed formula for orbital integrals over $O(m)$.
Nevertheless, as shown in the next section, the invariant Gauss--Manin system has the same rank $2^m$, with exponents of the same subset type.
For $\beta=1$ with two-sided external fields (the original Oja--Brockett case), the exponents of non-real blocks are added and the rank exceeds $2^m$ ($8$ in the trivial sector for $(2,2)$).
\end{rem}

\section{Explicit representations of the partition function: the method of Itzykson and Zuber}\label{sec:explicit}

In this section we express the partition function \emph{exactly}, keeping the parameters $(A,D)$.

\paragraph{Where $\beta$ enters.}
$\beta\in\{1,2\}$ is an index specifying \textbf{the real dimension of the number system of the matrix entries} ($1$ for real, $2$ for complex numbers), following the convention of the Dyson index in random matrix theory.
With $\mathbb F_1=\R$, $\mathbb F_2=\C$, and $Y\in\mathbb F_\beta^{\,n\times k}$, set
\[
  Y^*=\begin{cases}Y^{\top}&(\beta=1)\\ Y^\dagger=\bar Y^{\top}&(\beta=2)\end{cases},\qquad
  G=Y^*Y,\qquad
  f_\beta(Y)=\tfrac14\tr(G^2)-\tfrac12\tr(Y^*AYD),
\]
and
\begin{equation}
  Z_\beta(s;A,D)=\int_{\mathbb F_\beta^{\,n\times k}}e^{-sf_\beta(Y)}\,dY, \label{eq:Zbeta}
\end{equation}
where $dY$ is Lebesgue measure on $\mathbb F_\beta^{\,n\times k}\cong\R^{\beta nk}$ ($dy=da\,db$ for a complex entry $y=a+\sqrt{-1}b$).
That is, \textbf{$\beta$ enters the right-hand side through the domain of integration $\mathbb F_\beta^{\,n\times k}$ and the meaning of $Y^*$}.
The formula has the same shape for both $\beta$ because, in components,
\[
  f_\beta(Y)=\tfrac14\sum_{j,l}\Bigl|\sum_iy_{ij}^*y_{il}\Bigr|^2-\tfrac12\sum_{i,j}\lambda_i\mu_j|y_{ij}|^2
\]
($y^*$ is $y$ for $\beta=1$ and $\bar y$ for $\beta=2$).
$\beta=1$ is the original Oja--Brockett case, and the $Z(A,D;s)$ of Section~\ref{sec:quartic} is $Z_1(s;A,D)$.
In particular, the stationary distribution of the noisy Oja--Brockett flow (the Gibbs distribution of Section~\ref{sec:why-oscint} with $\hbar=1$),
\[
  p(Y)=\frac1{Z(A,D;1)}\exp\Bigl[\tfrac12\tr(AYDY^{\top})-\tfrac14\tr\bigl((YY^{\top})^2\bigr)\Bigr],
\]
has normalizing constant $Z(A,D;1)=Z_1(1;A,D)$ (note $\tr((YY^{\top})^2)=\tr(G^2)$).
Below, $A=\diag(\lambda_1,\dots,\lambda_n)$, $D=\diag(\mu_1,\dots,\mu_k)$, $n\ge k$, and $c_{ij}=\lambda_i\mu_j$.

\subsection{The three tools of Itzykson and Zuber}
The paper of Itzykson and Zuber~\cite{ItzyksonZuber} treats integrals with quadratic plus quartic matrix potentials by means of three tools.
\begin{enumerate}
\item \textbf{Reduction to invariants} (their (1.4)): for vector models, integrating out the $O(N)$ degrees of freedom reduces the integral to one over the matrix of inner products $(S_i\cdot S_j)$, with the factor $|\det|^{(N-p-1)/2}$ in the measure.
      The Brockett--Wishart representation of this work (Theorem~\ref{thm:brockettwishart}) is the same thing.
\item \textbf{Character expansion of angular integrals} (their (3.17)--(3.20)): $\int_{U(N)}e^{\beta\tr(M_1UM_2U^\dagger)}dU=\sum_{\kappa}\beta^{|\kappa|}\frac{\sigma_\kappa}{|\kappa|!\,d_\kappa}\chi_\kappa(M_1)\chi_\kappa(M_2)$.
      The key is the orthogonality relation $\int\chi_\kappa(M_1UM_2U^\dagger)dU=\chi_\kappa(M_1)\chi_\kappa(M_2)/\chi_\kappa(1)$.
\item \textbf{Closed forms via determinants} (the HCIZ formula (3.4) and the orthogonal polynomial argument): combining Vandermonde determinants and products of characters into a determinant of one-variable integrals.
\end{enumerate}
In our model the external fields are on \emph{both} sides ($A$ and $D$), so there are two angular integrals, over $O(n)$ (or $U(n)$) and $O(k)$ (or $U(k)$).
The closed HCIZ formula (3.4) concerns a single group and cannot be used directly.
However, \textbf{the character expansion of tool 2 can be applied to the two groups in succession}; this is the key to what follows.
We also give a ``dual'' representation by the Hubbard--Stratonovich (HS) transformation.

\subsection{Dual representation: an integral of dimension independent of \texorpdfstring{$n$}{n}}

\begin{thm}[Hubbard--Stratonovich dual representation]\label{thm:HS}\proved\
Fix $\tau>\frac s2\max_i\lambda_i\max_j\mu_j$. Let $\Lambda$ range over $k\times k$ real symmetric matrices for $\beta=1$ and Hermitian matrices for $\beta=2$, with Lebesgue measure $d\Lambda$. Then
\begin{equation}
  Z_\beta(s;A,D)=\mathcal N_\beta\int d\Lambda\ e^{-\tr(\Lambda+\sqrt{-1}\tau)^2/s}\ \prod_{i=1}^n\pi^{\beta k/2}\det\Bigl(\tau-\tfrac s2\lambda_iD-\sqrt{-1}\Lambda\Bigr)^{-\beta/2}, \label{eq:HS}
\end{equation}
where $\mathcal N_\beta^{-1}=\int e^{-\tr\Lambda^2/s}d\Lambda$, i.e.\
$\mathcal N_1^{-1}=(\pi s)^{k/2}(\pi s/2)^{k(k-1)/4}$ and $\mathcal N_2^{-1}=(\pi s)^{k/2}(\pi s/2)^{k(k-1)/2}$;
the branch of $\det^{-1/2}$ is the one that is positive as $\tau\to\infty$.
\end{thm}
\begin{proof}
Completing the square, $-\frac1s\tr\Lambda^2+\sqrt{-1}\tr(\Lambda G)=-\frac1s\tr\bigl(\Lambda-\frac{\sqrt{-1}s}2G\bigr)^2-\frac s4\tr G^2$, so
$e^{-\frac s4\tr G^2}=\mathcal N_\beta\int e^{-\tr\Lambda^2/s+\sqrt{-1}\tr(\Lambda G)}d\Lambda$.
The integrand is an entire function of $\Lambda$ with Gaussian decay in real directions, so shifting the contour $\Lambda\mapsto\Lambda+\sqrt{-1}\tau I$ does not change the value.
After the shift, for each row $r_i$ ($1\times k$) of $Y$ the exponent is $-r_iM_ir_i^*$ with $M_i=\tau-\frac s2\lambda_iD-\sqrt{-1}\Lambda$.
The Hermitian part $\tau-\frac s2\lambda_iD$ of $M_i$ is positive definite, so the double integral over $(Y,\Lambda)$ converges absolutely and Fubini's theorem allows the order of integration to be exchanged.
Since $\tr G=\sum_ir_i^*r_i$, the rows separate; multiplying the Gaussian integrals $\int e^{-rMr^*}dr=\pi^{\beta k/2}\det M^{-\beta/2}$ over the rows gives \eqref{eq:HS}.
\end{proof}
\noindent
\eqref{eq:HS} is an integral of \textbf{dimension independent of $n$} ($k(k+1)/2$ for $\beta=1$, $k^2$ for $\beta=2$): one-dimensional for $k=1$ and three-dimensional for $k=2$, $\beta=1$.
Compared with the original $nk$-dimensional integral, it is the more advantageous the larger $n$ is. Moreover, the $\lambda_i$ enter in the simple form ``each row contributes one determinant factor''.

\subsection{The real case (\texorpdfstring{$\beta=1$}{beta=1}): expansion in zonal polynomials}

\paragraph{Zonal polynomials.}
For each partition $\kappa=(\kappa_1\ge\kappa_2\ge\cdots)$ there is a symmetric polynomial $C_\kappa$ (James's zonal polynomial, the Jack polynomial with $\alpha=2$)~\cite{Muirhead}.
Two properties are fundamental:
\begin{itemize}
\item $(\tr X)^p=\sum_{|\kappa|=p}C_\kappa(X)$ (normalization);
\item $\displaystyle\int_{O(m)}C_\kappa(XHWH^{\top})\,dH=\frac{C_\kappa(X)\,C_\kappa(W)}{C_\kappa(I_m)}$ ($dH$ the normalized Haar measure).
\end{itemize}
The latter is the $O(m)$ version of the orthogonality relation of Itzykson--Zuber. In two variables, $C_{(p,q)}(x,y)\propto(xy)^q\sum_{r=0}^{p-q}\frac{(\frac12)_r(\frac12)_{p-q-r}}{r!\,(p-q-r)!}x^ry^{p-q-r}$.

\begin{thm}[Expansion in zonal polynomials]\label{thm:zonal}\proved\
For $\beta=1$,
\begin{equation}
  Z_1(s;A,D)=c_{n,k}\sum_{\kappa:\ \ell(\kappa)\le k}\frac{(s/2)^{|\kappa|}}{|\kappa|!}\,
  \frac{C_\kappa(\lambda)\,C_\kappa(\mu)}{C_\kappa(1^n)\,C_\kappa(1^k)}\,\mathcal M_\kappa(s), \label{eq:zonal}
\end{equation}
where $c_{n,k}=\dfrac{\pi^{nk/2}}{\Gamma_k(n/2)}\cdot\dfrac{\pi^{k^2/2}}{\Gamma_k(k/2)}$ and $\Gamma_k(a)=\pi^{k(k-1)/4}\prod_{j=0}^{k-1}\Gamma\bigl(a-\frac j2\bigr)$.
$\mathcal M_\kappa$ is the $k$-dimensional integral over the eigenvalues $g_1>\cdots>g_k>0$ of $G$,
\[
  \mathcal M_\kappa(s)=\int_{g_1>\cdots>g_k>0}C_\kappa(g)\prod_rg_r^{\frac{n-k-1}2}\prod_{i<j}(g_i-g_j)\,e^{-\frac s4\sum_rg_r^2}\,dg,
\]
whose radial part is expressible by the Gamma function: with $h=|\kappa|+\frac{k(n-k-1)}2+\frac{k(k-1)}2$,
\[
  \mathcal M_\kappa(s)=\frac12\Bigl(\frac4s\Bigr)^{\frac{h+k}2}\Gamma\Bigl(\frac{h+k}2\Bigr)\cdot\int_{\{\omega\in S^{k-1}:\ \omega_1>\cdots>\omega_k>0\}}C_\kappa(\omega)\prod_r\omega_r^{\frac{n-k-1}2}\prod_{i<j}(\omega_i-\omega_j)\,d\omega .
\]
For $k=2$ the angular part is a one-dimensional integral over $\varphi\in(0,\frac\pi4)$. The series \eqref{eq:zonal} converges absolutely for all $(\lambda,\mu)\in\C^{n+k}$, and $Z_1$ is an entire function of $(\lambda,\mu)$.
\end{thm}
\begin{proof}
By the singular value decomposition $Y=U\Sigma V^{\top}$ ($U\in O(n)$, $V\in O(k)$) and the Wishart change of variables,
$dY=c_{n,k}\prod_rg_r^{\frac{n-k-1}2}\prod_{i<j}(g_i-g_j)\,dg\,dU\,dV$ ($g_r=\sigma_r^2$; $dU,dV$ normalized Haar measures)~\cite{Muirhead}.
$\tr G^2=\sum g_r^2$ does not depend on $U,V$. Average $e^{\frac s2\tr(AYDY^{\top})}=\sum_p\frac1{p!}\sum_{|\kappa|=p}C_\kappa\bigl(\frac s2AYDY^{\top}\bigr)$ over $U$ and $V$.
First, $\int_{O(n)}C_\kappa(AUSU^{\top})dU=C_\kappa(A)C_\kappa(S)/C_\kappa(I_n)$ with $S=\Sigma V^{\top}DV\Sigma^{\top}$.
The nonzero eigenvalues of $S$ are those of $g^{1/2}V^{\top}DVg^{1/2}$, so $C_\kappa(S)=C_\kappa(g\,V^{\top}DV)$.
Next, $\int_{O(k)}C_\kappa(gV^{\top}DV)dV=C_\kappa(g)C_\kappa(D)/C_\kappa(I_k)$.
If $\ell(\kappa)>k$ then $C_\kappa(g)=0$.
Justification of termwise integration: for $\lambda,\mu>0$ all terms are nonnegative, so the monotone convergence theorem allows sum and integral to be exchanged (the sum equals the finite $Z_1$).
For general complex $(\lambda,\mu)$, the nonnegativity of the coefficients of zonal polynomials in the monomial basis gives $|C_\kappa(\lambda)|\le C_\kappa(|\lambda|)$, so each term is bounded in absolute value by the corresponding term at $(|\lambda|,|\mu|)$.
Hence the series converges absolutely, and locally uniformly, so that $Z_1$ is entire.
For the radial part, put $g=r\omega$ and count the degree of the integrand in $r$ to obtain the Gamma function.
\end{proof}

\begin{cor}[$k=1$: a single series]\label{cor:k1series}
For $k=1$, with $e_p=[t^p]\prod_{i=1}^n(1-c_it)^{-\beta/2}$ ($c_i=\lambda_i\mu$), for $\beta=1,2$,
\begin{equation}
  Z_\beta(s)=\frac{\pi^{\beta n/2}}2\sum_{p=0}^\infty e_p\Bigl(\frac s2\Bigr)^p\Bigl(\frac4s\Bigr)^{\frac{\beta n}4+\frac p2}\frac{\Gamma\bigl(\frac{\beta n}4+\frac p2\bigr)}{\Gamma\bigl(\frac{\beta n}2+p\bigr)} . \label{eq:k1series}
\end{equation}
The $e_p$ are easily computed by recursion ($e_p=\sum_{r}e^{(n-1)}_{p-r}\frac{(\beta/2)_r}{r!}c_n^r$).
\end{cor}
\begin{proof}
Expand $e^{\frac s2\sum c_iy_i^2}$ and use the spherical monomial integrals $\int_{S^{n-1}}\prod u_i^{2m_i}d\sigma=2\prod\Gamma(m_i+\frac12)/\Gamma(|m|+\frac n2)$
and the radial integral $\int_0^\infty r^{a-1}e^{-sr^4/4}dr=\frac14(4/s)^{a/4}\Gamma(a/4)$. Since $\Gamma(m+\frac12)=\sqrt\pi(\frac12)_m$, the sum over $|m|=p$ collects into $e_p$. The case $\beta=2$ is similar.
\end{proof}

\begin{cor}[$k=1$, $\beta=2$: closed form]\label{cor:erfc}
If the $c_i$ are distinct,
\[
  Z_2(s)=\frac{\pi^{n+\frac12}}{\sqrt s}\sum_{i=1}^n\frac{e^{sc_i^2/4}\,\operatorname{erfc}\!\bigl(-\frac{c_i\sqrt s}2\bigr)}{\prod_{j\ne i}\frac s2(c_i-c_j)} .
\]
\end{cor}
\begin{proof}
Put $w_i=|y_i|^2$, so that $d^2y_i=\pi\,dw_i$. For fixed $W=\sum w_i$, the integral $\int e^{\frac s2\sum c_iw_i}$ over the simplex is the divided difference (Hermite--Genocchi formula)
$\sum_ie^{\frac s2c_iW}/\prod_{j\ne i}\frac s2(c_i-c_j)$. Substitute the remaining $\int_0^\infty e^{-\frac s4W^2+\frac s2c_iW}dW=\sqrt{\pi/s}\,e^{sc_i^2/4}\operatorname{erfc}(-c_i\sqrt s/2)$.
\end{proof}
\noindent
The exponent $e^{sc_i^2/4}$ corresponds exactly to the critical value $-\frac14c_i^2$ ($Y=\sqrt{c_i}e_i$), and the asymptotic expansion of $\operatorname{erfc}$ gives the contribution (power terms) of the critical point $Y=0$.
The exponential factors of the Gauss--Manin system (Section~\ref{sec:irregtype}) are directly visible in the closed formula.

\subsection{The complex case (\texorpdfstring{$\beta=2$}{beta=2}): a completely explicit series via Schur functions and determinants}

For $\beta=2$, Schur functions $s_\kappa$ replace zonal polynomials. As in (3.20) of Itzykson--Zuber,
$\int_{U(m)}s_\kappa(XHWH^\dagger)dH=s_\kappa(X)s_\kappa(W)/s_\kappa(1^m)$ and $(\tr X)^p=\sum_{|\kappa|=p}f^\kappa s_\kappa(X)$
($f^\kappa$ the dimension of the irreducible representation of the symmetric group, i.e.\ the number of standard Young tableaux). Moreover, one factor of $\Delta(g)^2$ and $s_\kappa(g)$ combine into a single determinant $\det[g_i^{\kappa_{k+1-j}+j-1}]$,
so that, by Andr\'eief's identity, the eigenvalue integral becomes \textbf{a determinant of one-variable integrals (Gamma functions)}.

\begin{thm}[A completely explicit series for $\beta=2$]\label{thm:schur}\proved\
For $\beta=2$,
\begin{equation}
  Z_2(s;A,D)=\frac{\pi^{nk}}{\prod_{j=1}^k\Gamma(n-j+1)\Gamma(j)}\sum_{\kappa:\ \ell(\kappa)\le k}\Bigl(\frac s2\Bigr)^{|\kappa|}\frac{f^\kappa}{|\kappa|!}\,
  \frac{s_\kappa(\lambda)\,s_\kappa(\mu)}{s_\kappa(1^n)\,s_\kappa(1^k)}\ \det\Bigl[m_{\kappa_{k+1-j}+j+l-2}\Bigr]_{j,l=1}^k, \label{eq:schur}
\end{equation}
where
\[
  m_q=\int_0^\infty g^{q+n-k}e^{-sg^2/4}dg=\frac12\Bigl(\frac4s\Bigr)^{\frac{q+n-k+1}2}\Gamma\Bigl(\frac{q+n-k+1}2\Bigr),\]
\[
  s_\kappa(1^m)=\prod_{i<j\le m}\frac{\kappa_i-\kappa_j+j-i}{j-i} .
\]
All coefficients are written in terms of Gamma functions and rational numbers; \textbf{no integral remains}.
\end{thm}
\begin{proof}
Use the complex Wishart change of variables $\int F(Y^\dagger Y)dY=\frac{\pi^{nk}}{\tilde\Gamma_k(n)}\int_{G>0}F(G)\det G^{n-k}dG$
and the eigenvalue decomposition of Hermitian matrices $dG=\frac{\pi^{k(k-1)/2}}{k!\prod_j\Gamma(j)}\Delta(g)^2dg\,dU$ ($g\in\R_+^k$ unordered).
Averaging successively over $U(n)$ and $U(k)$ as in the proof of Theorem~\ref{thm:zonal} produces $s_\kappa(\lambda)s_\kappa(\mu)s_\kappa(g)/(s_\kappa(1^n)s_\kappa(1^k))$.
Finally use $\Delta(g)s_\kappa(g)=\det[g_i^{\kappa_{k+1-j}+j-1}]$, $\Delta(g)=\det[g_i^{l-1}]$ and Andr\'eief's identity
$\int\det[\phi_j(g_i)]\det[\psi_l(g_i)]\prod w(g_i)dg=k!\det[\int\phi_j\psi_lw]$; the factors $k!$ cancel.
\end{proof}
\noindent
For a one-sided field ($D=bI_k$), $s_\kappa(\mu)/s_\kappa(1^k)=b^{|\kappa|}$, and \eqref{eq:schur} becomes the Taylor expansion of the determinant formula obtained from HCIZ (Theorem~\ref{thm:beta2}).
\eqref{eq:schur} is its \textbf{extension to two-sided fields}: the HCIZ formula gives no closed form there, but the combination of character expansion and Andr\'eief's identity still works.

\subsection{Numerical verification}
The following values show that representations obtained by mutually independent derivations all agree (\eqref{eq:zonal}, \eqref{eq:schur}, \eqref{eq:k1series} truncated at degree $P$; \eqref{eq:HS} by Gauss--Legendre quadrature).
\begin{center}
\footnotesize
\begin{tabular}{@{}lllll@{}}
\toprule
 & Case & Parameters $(s;\lambda;\mu)$ & Series & Independent representation\\
\midrule
(i) & $\beta=1$, $(2,2)$ & $0.6;\ (1.6,0.7);\ (1.3,0.5)$ & $109.420207755474$ & $109.420207755474$\\
(ii) & $\beta=1$, $(2,2)$ & $1;\ (3,1);\ (2,1)$ & --- & $84465.5239$\\
(iii) & $\beta=2$, $(2,2)$ & $0.6;\ (1.6,0.7);\ (1.3,0.5)$ & $2606.37020662978$ & $2606.37020662970$\\
(iv) & $\beta=1$, $(3,1)$ & $1;\ (3,2,1);\ 2$ & $29256.8729198564$ & $29256.8729198738$\\
(v) & $\beta=2$, $(3,1)$ & $1;\ (3,2,1);\ 2$ & $439468.394065650$ & $439468.394065821$\\
(vi) & $\beta=2$, $(3,1)$ & $1;\ (1.5,0.7,0.3);\ 1.2$ & $213.107494022486$ & $213.107494022486$\\
\bottomrule
\end{tabular}
\end{center}
\noindent
The series are \eqref{eq:zonal} ($P=30$) for (i), \eqref{eq:schur} ($P=60$) for (iii) and (vi), and \eqref{eq:k1series} for (iv) and (v).
The independent representations are the dual representation \eqref{eq:HS} for (i), (iii), (iv), (v) (Gauss--Legendre quadrature with $128^3$ or $128^4$ points for $k=2$),
and \eqref{eq:HS} with $192^3$ points for (ii), which agrees with the value $84465.5239$ obtained earlier by direct four-dimensional integration; (vi) uses the closed formula of Corollary~\ref{cor:erfc}.

\subsection{\texorpdfstring{$s$}{s} is not an independent parameter: the scaling law}

\begin{prop}[Scaling law]\label{prop:scaling}\proved\
$Z_\beta(s;A,D)=s^{-\beta nk/4}\,Z_\beta(1;\sqrt s\,A,\,D)$.
\end{prop}
\begin{proof}
(This is the integrated form of the differential equation of Corollary~\ref{cor:scaling} in Section~\ref{sec:GMgeneral}; it can also be shown directly.)
With $Y=s^{-1/4}Y'$, $sf_\beta(Y)=\frac14\tr(G'^2)-\frac{\sqrt s}2\tr(Y'^*AY'D)$ and $dY=s^{-\beta nk/4}dY'$.
\end{proof}
\noindent
That is, changing the ``temperature'' $1/s$ is the same as multiplying the eigenvalues $\lambda_i$ by $\sqrt s$.
Hence \textbf{knowing $Z(A,D;1)$ as a function of $(\lambda,\mu)$ determines its values for all $s$}:
low temperature $s\to\infty$ can be read as the limit of ``large eigenvalues'', and high temperature $s\to0$ as that of ``small eigenvalues''.
(One may equally multiply $D$ by $\sqrt s$, or both $\lambda_i$ and $\mu_j$ by $s^{1/4}$, since $Z$ depends only on the products $c_{ij}=\lambda_i\mu_j$.)

\subsection{The explicit form of \texorpdfstring{$Z(A,D;1)$}{Z(A,D;1)}}

Setting $s=1$, the powers of $2$ in the formulas above cancel neatly.

\begin{prop}[Explicit form at $s=1$]\label{prop:Z1}\proved\
\begin{enumerate}
\item \textbf{$n=k=1$, $\beta=1$ ($c=\lambda\mu>0$):}
      \[
        Z(c;1)=\int_{\R}e^{-\frac14y^4+\frac c2y^2}dy=\frac\pi2\sqrt c\;e^{c^2/8}\Bigl[I_{-1/4}\bigl(\tfrac{c^2}8\bigr)+I_{1/4}\bigl(\tfrac{c^2}8\bigr)\Bigr]
      \]
      ($I_\nu$ the modified Bessel function).
\item \textbf{$k=1$, $\beta=1,2$:} with $e_p=[t^p]\prod_i(1-c_it)^{-\beta/2}$,
      \begin{equation}
        Z_\beta(1;A,D)=\pi^{\frac{\beta n+1}2}\sum_{p=0}^\infty\frac{e_p}{2^p\,\Gamma\bigl(\frac p2+\frac{\beta n}4+\frac12\bigr)} . \label{eq:Z1k1}
      \end{equation}
\item \textbf{$k=1$, $\beta=2$, distinct $c_i$:} with $\varphi(c)=e^{c^2/4}\operatorname{erfc}(-c/2)$,
      \[
        Z_2(1;A,D)=2^{n-1}\pi^{n+\frac12}\sum_{i=1}^n\frac{\varphi(c_i)}{\prod_{j\ne i}(c_i-c_j)} .
      \]
\item \textbf{General $k$, $\beta=2$:}
      \begin{equation}
        \begin{aligned}
        Z_2(1;A,D)={}&\frac{2^{k(n-1)}\pi^{nk}}{\prod_{j=1}^k\Gamma(n-j+1)\Gamma(j)}\sum_{\ell(\kappa)\le k}\frac{f^\kappa}{|\kappa|!}\,
        \frac{s_\kappa(\lambda)\,s_\kappa(\mu)}{s_\kappa(1^n)\,s_\kappa(1^k)}\\
        &\times\det\Bigl[\Gamma\Bigl(\tfrac{\kappa_{k+1-j}+j+l+n-k-1}2\Bigr)\Bigr]_{j,l=1}^k .
        \end{aligned}\label{eq:Z1beta2}
      \end{equation}
\end{enumerate}
\end{prop}
\begin{proof}
(1) is the standard Bessel representation of the integral $\int_0^\infty x^{-1/2}e^{-x^2/4+cx/2}dx$ obtained by putting $x=y^2$.
(2) follows by setting $s=1$ in \eqref{eq:k1series} and using the duplication formula $\Gamma(2z)=2^{2z-1}\Gamma(z)\Gamma(z+\frac12)/\sqrt\pi$ ($z=\frac{\beta n}4+\frac p2$).
(3) is Corollary~\ref{cor:erfc} with $s=1$.
(4) Set $s=1$ in \eqref{eq:schur}. In each term of the expansion of the determinant, the exponents of $2$ in the $m_q$ add up to $|\kappa|+k(n-1)$ independently of the permutation, so $2^{|\kappa|+k(n-1)}$ factors out and cancels against $(1/2)^{|\kappa|}$.
\end{proof}
\noindent
We confirmed that (1) agrees with numerical integration to more than $15$ digits, and (4) with \eqref{eq:schur} to more than $25$ digits.
\textbf{Closed finite formulas (elementary functions or finitely many special functions) have been obtained only for $k=1$ and for $\beta=2$.}
For $\beta=1$, $k\ge2$ the powers of $2$ cancel in the same way, and $Z_1(1;A,D)$ is a series in $C_\kappa(\lambda)C_\kappa(\mu)$ with coefficients involving $\Gamma\bigl(\frac{|\kappa|}2+\frac{nk}4\bigr)$ and the angular part of $\mathcal M_\kappa$.
The reason why it does not simplify further may be understood as follows. $Z$ is a solution of a Gauss--Manin system of rank $\mu(n,k)$ (Section~\ref{sec:gm22})
with one exponential factor $e^{-sf(p)}$ per critical point ($\mu(n,k)$ in all, including those of non-real critical points in addition to $e^{sc_{ij}^2/4}$ and the like from real ones).
For $\beta=2$ these are combined into a single determinant by Andr\'eief's identity, but for $\beta=1$ there is no such determinantal structure.

\subsection{Feynman's trick: what differentiation with respect to parameters reveals}\label{sec:feynman}

We use ``differentiation under the integral sign with respect to parameters'' (Feynman's trick) systematically.
To this end we \textbf{temporarily regard the coefficients $c_{ij}=\lambda_i\mu_j$ as independent variables}:
\[
  Z_\beta(s;C)=\int\exp\Bigl[-\tfrac s4\tr(G^2)+\tfrac s2\sum_{i,j}c_{ij}|y_{ij}|^2\Bigr]dY,\qquad C=(c_{ij}) .
\]
The original $Z_\beta(s;A,D)$ is its restriction to $c_{ij}=\lambda_i\mu_j$ (a rank-one matrix).
(If the coefficients are not of rank one, the structure of the critical points changes and real critical points unrelated to eigenvectors may appear; see Section~\ref{sec:MHMspurious}.) Below, $\langle\cdot\rangle$ denotes the average with respect to the density $e^{-sf}/Z$.

\paragraph{(i) First derivatives are second moments.}
\[
  \frac{\partial\log Z}{\partial c_{ij}}=\frac s2\bigl\langle|y_{ij}|^2\bigr\rangle,\qquad
  \frac{\partial\log Z}{\partial\lambda_i}=\frac s2\sum_j\mu_j\bigl\langle|y_{ij}|^2\bigr\rangle=\frac s2\bigl\langle(YDY^*)_{ii}\bigr\rangle .
\]
Second derivatives are covariances, $\frac{\partial^2\log Z}{\partial c_{ij}\partial c_{kl}}=\frac{s^2}4\mathrm{Cov}\bigl(|y_{ij}|^2,|y_{kl}|^2\bigr)$, and since covariance matrices are positive semidefinite,
\textbf{$\log Z$ is a convex function of $C$}; in particular $\langle|y_{ij}|^2\rangle$ increases monotonically in $c_{ij}$.
This is the starting point of the information geometry of Section~\ref{sec:infogeom} ($\frac s2c_{ij}$ the natural parameters, $\langle|y_{ij}|^2\rangle$ the expectation parameters, $\log Z$ the potential).

\paragraph{(ii) Differentiation in $s$ and scaling (the virial theorem).}
$\partial_s\log Z=-\langle f\rangle$, and differentiating Proposition~\ref{prop:scaling} in $s$ gives, for all $(n,k)$ and $\beta$,
\[
  s\,\partial_sZ=-\frac{\beta nk}4Z+\frac12\sum_{i,j}c_{ij}\,\partial_{c_{ij}}Z .
\]
This is equivalent to the virial theorem of Section~\ref{sec:steinstat} ($\beta=1$, $\hbar=1/s$), $\langle\tr(G^2)\rangle=\langle\tr(Y^*AYD)\rangle+\beta nk/s$,
and \textbf{the fourth moment can be written through the $s$-derivative of $Z$ alone}: $\bigl\langle\tr(G^2)\bigr\rangle=4\bigl(\frac{\beta nk}{2s}+\partial_s\log Z\bigr)$.

\paragraph{(iii) For $k=1$ the differential equations close.}
For $k=1$, $\tr(G^2)=(\sum_m|y_m|^2)^2$, so fourth moments are also second derivatives in $c$: $\langle|y_i|^2|y_m|^2\rangle=\frac4{s^2}\frac{\partial_i\partial_mZ}Z$ ($\partial_i=\partial/\partial c_i$).
The Stein identity (integration by parts $\int\sum_x\partial_x\bigl(x\,e^{-sf}\bigr)dY=0$, the sum running over the real components $x$ of $y_i$: $y_i$ itself for $\beta=1$, its real and imaginary parts for $\beta=2$)
gives $\beta=s\langle|y_i|^2(|y|^2-c_i)\rangle$, hence
\begin{equation}
  \beta\,Z=\frac4s\,\partial_i\Bigl(\sum_{m=1}^n\partial_m\Bigr)Z-2c_i\,\partial_iZ\qquad(i=1,\dots,n), \label{eq:steinpde}
\end{equation}
a system of \textbf{$n$ second-order partial differential equations}. Summing over $i$ and combining with $\partial_sZ=-\frac1{s^2}(\sum\partial_m)^2Z+\frac1s\sum c_m\partial_mZ$ gives back (ii).
\eqref{eq:steinpde} is a differential equation for $Z$ ``in parameter space'', a multivariable counterpart of the Gauss--Manin system (an equation in $s$).

\paragraph{(iv) Feynman-parameter representation.}
For $k=1$, put $w_i=|y_i|^2$, $W=\sum w_i$ and $t_i=w_i/W$. Then $t=(t_1,\dots,t_n)$ is distributed on the simplex according to the Dirichlet distribution $\mathrm{Dir}(\frac\beta2,\dots,\frac\beta2)$, and
\begin{equation}
  Z_\beta(s;c)=\frac{\pi^{\beta n/2}}{\Gamma(\beta n/2)}\int_0^\infty W^{\frac{\beta n}2-1}e^{-\frac s4W^2}\,
  \mathbb E_{t\sim\mathrm{Dir}(\beta/2)}\Bigl[e^{\frac s2W\,(t_1c_1+\cdots+t_nc_n)}\Bigr]\,dW \label{eq:feynmanpar}
\end{equation}
(from $\int_{\mathbb F_\beta}g(|y|^2)dy=\frac{\pi^{\beta/2}}{\Gamma(\beta/2)}\int_0^\infty g(w)w^{\frac\beta2-1}dw$).
This is a representation by ``Feynman parameters'', like $\frac1{ab}=\int_0^1\frac{dt}{(ta+(1-t)b)^2}$, and shows that \textbf{the $n$ coefficients $c_i$ enter only through the single combination $t\cdot c$}.
The inner expectation is a confluent Lauricella function $\Phi_2^{(n)}(\frac\beta2,\dots,\frac\beta2;\frac{\beta n}2;\frac s2Wc)$.

\paragraph{(v) $\beta=2$: divided differences and smoothness at collisions.}
For $\beta=2$, $\mathrm{Dir}(1,\dots,1)$ is the uniform distribution on the simplex, and by the Hermite--Genocchi formula \eqref{eq:feynmanpar} becomes a \textbf{divided difference}:
\[
  \begin{gathered}
  Z_2(s;c)=\pi^n\Bigl(\frac2s\Bigr)^{n-1}\varphi_s[c_1,\dots,c_n]=\pi^n\Bigl(\frac2s\Bigr)^{n-1}\int_{\Delta_{n-1}}\varphi_s^{(n-1)}(t\cdot c)\,dt,\\
  \varphi_s(c)=\sqrt{\frac\pi s}\,e^{sc^2/4}\operatorname{erfc}\Bigl(-\frac{c\sqrt s}2\Bigr),
  \end{gathered}
\]
where $\varphi_s[c_1,\dots,c_n]=\sum_i\varphi_s(c_i)/\prod_{j\ne i}(c_i-c_j)$ is the divided difference at $n$ points.
Since $\varphi_s$ satisfies the first-order equation $\varphi_s'=\frac s2c\,\varphi_s+1$, every $\varphi_s^{(m)}$ has the form ``polynomial $\times\,\varphi_s$ $+$ polynomial''.
This representation shows the following.
\begin{itemize}
\item The denominators $c_i-c_j$ of Corollary~\ref{cor:erfc} are only apparent: \textbf{$Z$ is smooth even when eigenvalues collide}; its value at the collision $c_1=c_2$ is given by the confluent divided difference (a derivative) $\varphi_s'$.
\item Each term $\varphi_s(c_i)/\prod_{j\ne i}(c_i-c_j)$, on the other hand, diverges at a collision. Since each term corresponds to the contribution of the critical point $|y_i|^2=c_i$,
      this shows that \textbf{the contributions of individual critical points diverge at a collision, while their sum is smooth}:
      the integral-side view of the merging of isolated critical points into a critical manifold at a collision (the Morse--Bott property of Section~\ref{sec:disc}).
\end{itemize}

\paragraph{(vi) For $k\ge2$ they do not close.}
For $k\ge2$ the Stein identity still gives $\beta=s\bigl\langle\mathrm{Re}\bigl(\bar y_{ij}(YG)_{ij}\bigr)\bigr\rangle-sc_{ij}\bigl\langle|y_{ij}|^2\bigr\rangle$, but $\bar y_{ij}(YG)_{ij}$ contains quartic terms \textbf{carrying phases}, such as $\bar y_{ij}y_{il}\bar y_{ml}y_{mj}$ ($l\ne j$), which cannot be written as polynomials in the $|y|^2$ (derivatives in $c$).
The differential equations in $c$ therefore do not close, and new moments must be introduced one after another, as in the loop equations (Section~\ref{sec:loop}).
This difference between $k=1$ and $k\ge2$ parallels the difference between whether the critical points are exhausted by real ones ($k=1$) or not ($k\ge2$) (making this relation precise is a task for the future).

\paragraph{Numerical confirmation.}
For $(2,1)$, $c=(1.3,0.6)$, \eqref{eq:Z1k1}, \eqref{eq:feynmanpar} and \eqref{eq:k1series} agree to more than $20$ digits for both $\beta=1,2$,
and the scaling law ($s=2.7$), \eqref{eq:steinpde}, the formula in (ii) and the divided-difference representation ($n=3$) all hold to more than $15$ digits.
\eqref{eq:Z1beta2} agrees with \eqref{eq:schur} for $(2,2)$, $\lambda=(1.6,0.7)$, $\mu=(1.3,0.5)$ ($1564.7406277857$).

\subsection{What has been obtained and what remains}
\begin{itemize}
\item \textbf{Obtained}: $Z$ is an entire function of $(\lambda,\mu)$, and the coefficients of its Taylor expansion have been determined explicitly.
      For $\beta=2$ the coefficients are all determinants of Gamma functions, completely in closed form.
      For $\beta=1$ the coefficients involve the $k$-dimensional ($k-1$-dimensional apart from the radial part) integrals $\mathcal M_\kappa$; for $k=1$ they are completely closed, and for $k=2$ one one-dimensional angular integral remains.
      Moreover, the dual representation \eqref{eq:HS} gives an exact low-dimensional integral representation independent of $n$.
\item \textbf{Remaining}: the series converge for all $s$, but as $s\to\infty$ (low temperature) the number of terms needed grows like $s\max c_{ij}^2$, and efficiency drops, although there is no cancellation.
      For low-temperature asymptotics the Gauss--Manin system (Section~\ref{sec:gm22}) and the stationary-phase method are better suited; the two approaches are complementary.
      Writing $\mathcal M_\kappa$ as a finite sum of Gamma functions for $\beta=1$, $k\ge2$ (which seems possible, since zonal polynomials in two variables can be written via Legendre polynomials) is left for future work.
\item \textbf{Relation with Itzykson--Zuber}: in the two-matrix model $\int dM_1dM_2e^{-V(M_1)-V(M_2)+\beta\tr M_1M_2}$ they treated, the angular integral involves a single group (HCIZ), and the remaining eigenvalue integral was the hard part.
      In our model, conversely, the eigenvalue side is simple, $e^{-\frac s4\sum g^2}$, expressible by Gamma functions, while the angular integral spans two groups ($O(n)$ and $O(k)$).
      We overcame this difficulty by applying the character expansion (their (3.20)) twice.
\end{itemize}

\section{Loop equations: restriction to invariants and closure}\label{sec:loop}

\subsection{Loop equations as Stein identities}
For any polynomial vector field $V$, integration by parts gives
\begin{equation}
  \langle\operatorname{div}V\rangle=s\,\langle V\cdot\nabla f\rangle,\qquad \langle g\rangle=\int g\,e^{-sf}dY . \label{eq:steinloop}
\end{equation}
These are the loop equations (Schwinger--Dyson equations) of random matrix theory, and the Stein identities of statistics.
The integration-by-parts relations \eqref{eq:ibp} used to construct the Gauss--Manin system are merely the case $V=Y^\alpha\partial_{ij}$.

Take $V=YG^p$. Since $\nabla f=YG-AYD$, a direct computation gives
\begin{equation}
  (n+p)\langle\tr G^p\rangle+\sum_{r=0}^{p-1}\langle\tr G^r\,\tr G^{p-r}\rangle
  =s\langle\tr G^{p+2}\rangle-s\langle\tr(G^pY^{\top}AYD)\rangle,\qquad \tr G^0=k. \label{eq:loopp}
\end{equation}
For $p=0$ this is the virial theorem $nk=s\langle\tr G^2\rangle-s\langle\tr(Y^{\top}AYD)\rangle$.

\paragraph{The key point.} The last term on the right, $\tr(G^pY^{\top}AYD)$, is a constant multiple of $\tr G^{p+1}$ only when both $A$ and $D$ are scalars.
If only one is scalar it is a polynomial in the entries of $G$; if both are general it is neither.
The behaviour of this term determines ``on which family of observables'' the loop equations close.

\subsection{A criterion for closure}
If $f$ is invariant under a compact group $H$, averaging over $H$ (the Reynolds operator) shows that all relations among invariant observables are obtained from $H$-equivariant vector fields.
We therefore proceed as follows.
\begin{itemize}
\item Observables: $H$-invariant polynomials.
\item Relations: \eqref{eq:steinloop} for $H$-equivariant $V$.
\item The dimension of the quotient (invariant observables modulo relations) is the rank of the invariant Gauss--Manin system.
\end{itemize}
We computed this by finite-dimensional linear algebra truncated at degree $\le N$ (rank computations modulo the prime $p=2^{31}-1$, and exact computations over $\Q$).

\begin{thm}[Rank of invariant loop equations]\label{thm:loop}\computed\
Let $s$ be generic.
\begin{enumerate}
\item \textbf{Scalar fields on both sides} ($A=\lambda I_n$, $D=\mu I_k$, $H=O(n)\times O(k)$).
      The observables are polynomials in $\tr G,\dots,\tr G^k$, and the equivariant vector fields are $q(\tr G,\dots)\,YG^e$ ($0\le e<k$).
      The loop equations close on this family, with rank $k+1$ (checked for $k=1,2$ and $n=2,3$).
      The exponents are the values $-r(\lambda\mu)^2/4$ ($r=0,\dots,k$) of the critical orbits on which $G$ is $\lambda\mu$ times a projection of rank $r$.
\item \textbf{One-sided field} ($A=\lambda I_n$, $D$ general, $n\ge k$, $H=O(n)$).
      The observables are polynomials in the entries of $G$ (algebraically independent since $n\ge k$), and the equivariant vector fields are $Y\,P(G)$ ($P$ a $k\times k$ polynomial matrix).
      The loop equations close on this family, with rank $2^k$ (checked for $k=1,2$ and $n=2,3$).
      The eigenvalues as $s\to\infty$ ($k=2$, $\lambda=1$, $\mu=(3,1)$) are $0,\frac14,\frac94,\frac{10}4$, the negatives of the values $-\frac{\lambda^2}4\sum_{j\in S}\mu_j^2$ of the critical orbits $G=\diag(\lambda\mu_j\mathbf 1_{j\in S})$.
\item \textbf{Two-sided fields} (distinct $\lambda_i$ and distinct $\mu_j$, $H=(\Z/2)^{n+k}$).
      The equations close on no ``family of traces'', whether $O(n)$-invariant, $O(k)$-invariant or otherwise. The smallest closed family is the whole invariant ring of the sign group, of rank $8$ for $(2,2)$ (the trivial sector of Table~\ref{tab:sectors}).
\end{enumerate}
\end{thm}

\begin{rem}[When the scalar is on the smaller side]
When the scalar field is on the $k$-side ($D=\mu I_k$, $A$ general), the roles in (2) are reversed.
The invariants are the entries of $W=YY^{\top}$ ($n\times n$, of rank $\le k$), and for $n>k$ there are relations among them (vanishing of minors).
The critical orbits are Stiefel manifolds, one for each set $P$ of rows ($|P|\le k$) (Section~\ref{sec:disc}).
The rank of the invariant Gauss--Manin system is therefore conjectured to be $\sum_{r\le k}\binom nr$ ($7$ for $(3,2)$) \conjectured; this has not been verified.
\end{rem}

The meaning of ``does not close'' in (3) is made precise by the following proposition.

\begin{prop}\proved\label{prop:noclose}
Suppose the $\lambda_i$ are distinct and the $\mu_j$ are distinct. The ring spanned by traces of words alternating between $Y,Y^{\top}$ and polynomials in $A,D$,
\[\tr\bigl(Y^{\top}p_1(A)Yq_1(D)Y^{\top}p_2(A)Y\cdots\bigr),\]
coincides with the invariant ring $\R[Y]^{(\Z/2)^{n+k}}$ of the sign group $(\Z/2)^{n+k}$.
\end{prop}
\begin{proof}
By Lagrange interpolation, the diagonal matrix units are polynomials in $A$: $E_i=\prod_{l\ne i}(A-\lambda_l)/(\lambda_i-\lambda_l)$; likewise for $D$.
Hence all cycle monomials
\[\tr(E_{i_1}YF_{j_1}Y^{\top}E_{i_2}YF_{j_2}Y^{\top}\cdots)=y_{i_1j_1}y_{i_2j_1}y_{i_2j_2}\cdots\]
arise as traces of words.
On the other hand, invariant monomials of the sign group (even degree in each row and each column) correspond to multisets of edges of the bipartite graph with all degrees even;
these decompose into cycles, and so are products of cycle monomials. The reverse inclusion is obvious.
\end{proof}

\noindent
Consequently, with two-sided fields, even starting from trace-type observables, insertions of $A$ and $D$ keep appearing from the last term of \eqref{eq:loopp},
and the system does not close until one descends to \textbf{non-trace} observables such as the individual $y_{ij}^2$.
Indeed, the basis of the trivial sector in Table~\ref{tab:sectors} contains $y_{11}^2,\dots,y_{22}^2$.
The smallest closed system is precisely the Gauss--Manin system of the trivial sector of the sign group (rank $8$ for $(2,2)$).

\begin{rem}[A pitfall of truncation]
For the one-sided field with $k=2$, the dimension of the quotient at truncation degree $N$ was consistently $6$ for $N=4,\dots,10$.
On inspection, however, the two extra classes always had representatives only in the top degree;
building the system from the classes with low-degree representatives alone gives a $4\times4$ closed system, whose eigenvalues are the four critical values above.
The cause is that the zero set of the ideal generated by the leading part $\tr(P^{\top}G^2)$ (the entries of $G^2$) is not just the origin over $\C$ (e.g.\ $G=\bigl(\begin{smallmatrix}1&i\\ i&-1\end{smallmatrix}\bigr)$ satisfies $G^2=0$),
the same phenomenon as the isotropic directions in $Y$-coordinates (Proposition~\ref{prop:iso}). Naive truncation by degree yields only an upper bound for the rank.
\end{rem}

\subsection{Summary: symmetry, rank and closure}
\begin{center}
\small
\begin{tabular}{@{}p{0.17\textwidth}p{0.14\textwidth}p{0.22\textwidth}p{0.11\textwidth}p{0.22\textwidth}@{}}
\toprule
External field & Remaining symmetry & Closed family of observables & Rank ($k=2$) & $\beta=2$ counterpart\\
\midrule
Scalar on both sides & $O(n)\times O(k)$ & polynomials in $\tr G^j$ & $3=k+1$ & eigenvalue integral (Selberg type)\\
One-sided & $O(n)$ & polynomials in entries of $G$ & $4=2^k$ & determinant formula via HCIZ\\
General on both sides & $(\Z/2)^{n+k}$ & whole sign-invariant ring & $8$ ($(2,2)$) & no closed formula known\\
\bottomrule
\end{tabular}
\end{center}

The more continuous the symmetry, the fewer observables the loop equations need to close, and the smaller the rank of the Gauss--Manin system.
With continuous symmetry the critical points form (non-isolated) orbits, so $\mu$ on the whole $Y$-space is infinite;
the invariant part, however, has finite rank, and its exponents are given by the values of the critical \emph{orbits}.
With two-sided fields (the original Oja--Brockett case) the continuous symmetry is completely broken, and non-real critical points and non-trace observables appear simultaneously.

\subsection{Conjectures and problems}
\begin{conj}[$\beta$-independence of the rank for one-sided fields]\label{conj:onesided}
The rank of the invariant Gauss--Manin system with a one-sided field is $2^k$ for both $\beta=1,2$, with exponents $\exp(\frac{s\lambda^2}4\sum_{j\in S}\mu_j^2)$, one for each subset $S\subset\{1,\dots,k\}$.
The difference between $\beta=1$ and $\beta=2$ appears only in the powers $s^{\rho_S}$ attached to each exponent and in the Stokes coefficients.
\end{conj}
\noindent Evidence: checked for $k=1,2$ (for $\beta=2$ it follows for all $k$ from Theorem~\ref{thm:beta2}).

\begin{conj}[Trivial sector with two-sided fields]
For general $(n,k)$, the rank of the trivial sector equals the number of orbits of critical points under the sign group.
For $(2,2)$ there are $7$ orbits of real critical points (the $7$ real values in Table~\ref{tab:sectors}) and $1$ non-real orbit, $8$ in all.
\end{conj}

\begin{prob}[Large $N$]
Consider the limit $n,k\to\infty$ with $k/n$ fixed. For a one-sided field the loop equations close, so the planar limit of $\tr G^p$ is expected to be determined by an algebraic resolvent (a Pastur-type equation for Wishart matrices with external field),
and a BBP-type phase transition, in which outlier eigenvalues emerge when eigenvalues of the external field exceed a critical value, should occur.
For two-sided fields, a $\beta=1$ version of HCIZ or Guionnet--Ma\"{\i}da-type asymptotics of spherical integrals will presumably be needed.
\end{prob}

\part{Conjectures and problems towards generalization}

\section{A systematic guide to the literature relevant to Part~III onwards}\label{sec:survey}

For the tools used from Part~III onwards we summarize, field by field, the basic literature, its relation to this work, and what this work adds.
Bibliographic details (volume, issue, pages, series) were checked against the bibliographic pages of publishers, Numdam, EuDML, arXiv and the like.

\paragraph{(1) Global topology of polynomials and tameness.}
That the generic fibre of a polynomial $f\colon\C^N\to\C$ is a bouquet of spheres, with tameness (a lower bound on the gradient at infinity) as the condition, is due to Broughton~\cite{Broughton}.
Bifurcation values at infinity were studied by H\`a and L\^e~\cite{HaLe} for $N=2$, and for general $N$ with isolated singularities at infinity by Siersma--Tib\u{a}r~\cite{SiersmaTibar} and Parusi\'nski~\cite{Parusinski95}.
The structure of the set of points at which a polynomial map fails to be proper was determined by Jelonek~\cite{Jelonek}. Foundations of local topology are Milnor~\cite{Milnor} and Hamm~\cite{Hamm}.
\textbf{Relation to this work}: the Oja--Brockett potential is tame for $k=1$ and $(2,2)$ (Section~\ref{sec:tame}), with proofs using the eigenvalue structure.
The failure of tameness at eigenvalue collisions, with non-real critical points escaping to infinity like $|\lambda_1-\lambda_2|^{-1/2}$ (Section~\ref{sec:escape}), is a concrete example of ``bifurcation values at infinity'' in the sense of H\`a--L\^e and Parusi\'nski arising within a parameter space.
The Jelonek set of the gradient map was used in counting solutions of the equation with constant term (Section~\ref{sec:tilt}).

\paragraph{(2) Vanishing cycles, intersection forms, Picard--Lefschetz theory.}
The standard textbook on vanishing cycles, intersection forms and monodromy of isolated singularities is Arnold--Gusein-Zade--Varchenko~\cite{AGZV}.
Methods for computing intersection diagrams of plane curves are due to A'Campo~\cite{ACampo} and Gusein-Zade~\cite{GZ}; the construction of global Lefschetz thimbles and the route to Gauss--Manin systems are due to Pham~\cite{Pham}.
A reformulation of thimble decompositions in physics is given by Witten~\cite{Witten}.
\textbf{Relation to this work}: that the real parts of vanishing spheres are determined by indices (Section~\ref{sec:dictionary}) is an application of local theory, whereas the facts that the vanishing spheres of non-real critical points have no real part and that they appear combinatorially as reflection blocks indexed by pairs of rows (Theorem~\ref{thm:k2class}) are specific to our object.

\paragraph{(3) Discriminants, simultaneous singularities, Springer theory.}
The relation between simple singularities and nilpotent varieties of simple Lie algebras is due to Brieskorn~\cite{Brieskorn} and Slodowy~\cite{Slodowy};
the Springer correspondence~\cite{Springer} and its generalization via nearby cycles to Grinberg~\cite{Grinberg}; the invariant holonomic system of the adjoint quotient to Hotta--Kashiwara~\cite{HottaKashiwara}; a textbook on $D$-modules is Hotta--Takeuchi--Tanisaki~\cite{HTT}.
\textbf{Relation to this work}: the components of eigenvalue collisions agree with the discriminant of the adjoint quotient (reflection hyperplanes of the Weyl group), but for Oja--Brockett \textbf{another component}, $\lambda_p\mu_j+\lambda_q\mu_l=0$, appears (Section~\ref{sec:newcomp}). It comes from the ``product'' structure of two diagonal matrices and does not occur in the theory of the adjoint quotient.
Section~\ref{sec:maslov} shows that this component is invisible to Maslov indices and visible only to monodromy.

\paragraph{(4) Gauss--Manin systems, Brieskorn lattices, $D$-modules of tame polynomials.}
The general theory of Gauss--Manin systems and Brieskorn lattices of tame polynomials is due to Sabbah~\cite{Sabbah98} and Douai--Sabbah~\cite{DouaiSabbah}, and the computation of good bases to Schulze~\cite{Schulze05}.
\textbf{Relation to this work}: these general theories start from the assumption of tameness. For the Oja--Brockett potential, this work makes the Gauss--Manin system explicit sector by sector (Theorem~\ref{thm:gm22}), determines the spectrum at infinity (Proposition~\ref{prop:spectrum}, Theorem~\ref{thm:spec22}), and shows that its coefficients are expressed by the local convergence rates of the flow (eigenvalues of the linearization) (Section~\ref{sec:dictionaryGM}).

\paragraph{(5) The Stokes phenomenon and hyperasymptotics.}
The classic on divergent series and Stokes lines is Dingle~\cite{Dingle}; hyperasymptotic expansions of integrals with saddles are due to Berry--Howls~\cite{BerryHowls}.
The relation of Stokes matrices to soliton counting and $tt^*$ geometry is due to Cecotti--Vafa~\cite{CecottiVafa}, and Frobenius manifolds and Stokes matrices to Dubrovin~\cite{Dubrovin}.
\textbf{Relation to this work}: the entries of Stokes matrices are intersection numbers of vanishing cycles, which in the interpretation of Cecotti--Vafa count connecting orbits of the real gradient flow.
For Oja--Brockett the connecting orbits are classically known as the cell structure of the Brockett flow, so Stokes matrices can be compared with the attaching of cells (Conjecture~\ref{conj:connect}).

\paragraph{(6) Random matrices and matrix integrals.}
The integral formulas of Harish-Chandra~\cite{HarishChandra} and Itzykson--Zuber~\cite{ItzyksonZuber}, Andr\'eief's identity~\cite{Andreief}, asymptotics of spherical integrals by Guionnet--Ma\"{\i}da~\cite{GuionnetMaida}, and the phase transition of spiked models by Baik--Ben Arous--P\'ech\'e~\cite{BBP}.
Textbooks include Muirhead~\cite{Muirhead}, Mehta~\cite{Mehta} and Forrester~\cite{Forrester}; for loop equations and topological recursion, Eynard~\cite{Eynard}.
\textbf{Relation to this work}: the partition function of Oja--Brockett is a quartic matrix integral with external fields. With a one-sided field it is exactly solvable by HCIZ and the loop equations close; with two-sided fields they do not (Theorem~\ref{thm:loop}, Proposition~\ref{prop:noclose}).

\paragraph{(7) Lagrangian singularities, Maslov indices, Thom polynomials.}
The relation between the Maslov class and caustics is due to Arnold~\cite{Arnold67}, the Maslov index in the framework of Fourier integral operators to H\"ormander~\cite{Hormander71}, and oscillatory integrals and Lagrangian singularities to Duistermaat~\cite{Duistermaat74}.
Thom polynomials originate with Thom~\cite{Thom}, Boardman~\cite{Boardman} and Porteous~\cite{Porteous}; a textbook on intersection theory is Fulton~\cite{Fulton}.
For surveys see Kazarian~\cite{KazarianSurvey}; positivity of Thom polynomials of Lagrangian singularities is due to Mikosz--Pragacz--Weber~\cite{MikoszPragaczWeber}, and degrees of degeneracy loci of symmetric matrices to Harris--Tu~\cite{HarrisTu}.
The signature of Hessians of quadratic forms and Maslov indices in the context of information geometry are discussed in~\cite{YoshizawaMaslov}.
The modern picture of Thom polynomials (Lagrangian type, higher Thom polynomials and CSM classes, real Thom polynomials) is surveyed by Ohmoto~\cite{Ohmoto2025}, and the existence of universal polynomials for multi-singularities (the Thom--Kazarian principle) is proved by Ohmoto~\cite{Ohmoto2024}.
\textbf{Relation to this work}: the solutions of the equation with constant term are fibres of a gradient map (a Lagrangian map), whose singularities are classified as Lagrangian singularities $A_k$, $D_4$ (Section~\ref{sec:tilt}).
The computation of the discrepancy between the general prediction (Harris--Tu) and the actual numbers as an excess intersection on the isotropic cone (Section~\ref{sec:thomOB}), the fact that real umbilics are restricted to the hyperbolic type $D_4^+$, and the appearance of $D_4^+$ at eigenvalue ratio $3$ have, as far as we could find, no precedent in the literature.

\paragraph{(8) Galois groups and monodromy.}
That the Galois group of an enumerative problem equals its geometric monodromy group is due to Harris~\cite{Harris79}; subsequent developments are surveyed by Sottile--Yahl~\cite{SottileYahl}.
\textbf{Relation to this work}: we determined the Galois group of the cubic matrix equation $C+AXD-XDX^{\top}AX=0$ to be $S_{2n+1}$ for $k=1$, and proved transitivity in general (Theorem~\ref{thm:galois}). The contrast with the case without constant term (solvable) is an algebraic expression of ``the constant term breaks the symmetry''.

\paragraph{(9) Secular equations and delay.}
Stationary values of quadratic functions on spheres and secular equations: Forsythe--Golub~\cite{ForsytheGolub}.
Delay of loss of stability in dynamic bifurcations: Neishtadt~\cite{Neishtadt}.
\textbf{Relation to this work}: the former underlies Theorem~\ref{thm:secular}, the latter the delay of rearrangements under time-dependent coefficients (Proposition~\ref{prop:slow}).

\paragraph{(10) Band matrices, Jacobi matrices, invariant manifolds.}
Basic properties of eigenvalues and eigenvectors of symmetric tridiagonal (Jacobi) matrices: Parlett~\cite{Parlett}. The stable manifold theorem for normally hyperbolic invariant manifolds: Hirsch--Pugh--Shub~\cite{HirschPughShub}.
\textbf{Relation to this work}: used for the multiplicity ladder (Theorem~\ref{thm:ladder}), the product formula for the discriminant of Jacobi matrices (Theorem~\ref{thm:jacobidisc}) and the normal hyperbolicity of strata of equilibria (Theorem~\ref{thm:bstratum}). We found no previous work relating the band width to the topology of equilibria, bouquets and Lagrangian singularities of the Oja--Brockett flow.

\paragraph{(11) Eigenvalue dynamical systems.}
The double bracket flow: Brockett~\cite{Brockett88,Brockett}; Oja's learning rule~\cite{Oja82,Oja89,OjaKarhunen}; Xu~\cite{Xu}; the Toda flow and the QR method: Symes~\cite{Symes}, Deift--Nanda--Tomei~\cite{DNT}, Kostant~\cite{Kostant79}; integrable gradient flows: Bloch--Brockett--Ratiu~\cite{BBR}; the textbook Helmke--Moore~\cite{HelmkeMoore}.
The global gradient structure of the Oja--Brockett flow is due to Yoshizawa--Helmke--Starkov~\cite{YHS}, a unified treatment of principal and minor components to Manton--Helmke--Mareels~\cite{MHM}, and the extension to general square matrices to Tsuzuki--Ohki~\cite{TsuzukiOhki}.
\textbf{Relation to this work}: all of these are results about the real world. This work repositions that real structure as a ``real slice'' of the structure of the complex world (bouquets, discriminants, $D$-modules, Galois groups).

\section{Conjectures on the Oja--Brockett potential}\label{sec:conj}

Each conjecture is accompanied by its statement, evidence, degree of confidence and possible approaches.

\begin{conj}[Completeness of the classification]\label{conj:classification}
For generic $\lambda,\mu$, the solutions of the core problem \eqref{eq:core} consist of reflection-type blocks \eqref{eq:householder} only.
Hence Theorems~\ref{thm:classification} and~\ref{thm:count} hold for all $(n,k)$.
\begin{itemize}
\item \textbf{Evidence}: the formula for $\mu(n,k)$ agreed with the dimension of the Jacobian algebra computed by Singular for $(2,2),(3,2),(2,3),(4,2),(3,3),(4,3)$; for $(2,2),(3,2),(3,3)$ the sets of critical values also agreed.
\item \textbf{Confidence}: high. What is missing is only a proof, for generic parameters, that ``no solutions exist for symmetric involutions $R$ with $p\notin\{1,m-1\}$''.
\item \textbf{Approach}: for each type of $R$, write the condition $\spec(\Lambda_P^{-1}sR)=\{\mu\}$ as a system of equations on the Grassmannian of eigenspaces of $R$,
      and show, from the fact that there are fewer unknowns than equations, that the set of parameters admitting solutions is a proper algebraic subset (a dimension estimate for the image of a projection).
\end{itemize}
\end{conj}

\begin{conj}[Tameness]\label{conj:tame}
For generic $A,D$, the Oja--Brockett potential $f\colon\C^{nk}\to\C$ is tame.
\begin{itemize}
\item \textbf{Evidence}: proved for $k=1$ (all $n$) and $(2,2)$; strong evidence for $(3,2)$; isotropic escape is excluded for every $k$ (Proposition~\ref{prop:iso}).
      Numerically, too, the minimum of $\|\nabla f\|$ increases with the radius.
\item \textbf{Confidence}: high.
\item \textbf{Approach}: split the case $G=Y^{\top}Y\to\infty$ according to the scales of the spectrum of $G$, and repeat the argument of Proposition~\ref{prop:iso} (linear independence of eigenvectors of matrix pencils) at each scale.
      It is natural to take $Y(s)$ as a Puiseux series by the curve selection lemma and to compare leading terms.
\end{itemize}
\end{conj}

\begin{conj}[Bouquet]\label{conj:bouquet}
For generic $A,D$, the generic fibre is $f^{-1}(c)\simeq\bigvee^{\mu(n,k)}S^{nk-1}$,
of which $N_c(n,k)$ spheres come from real critical points and $\mu(n,k)-N_c(n,k)$ from non-real ones.
\begin{itemize}
\item \textbf{Evidence}: follows from Conjectures~\ref{conj:classification} and~\ref{conj:tame} and Broughton's theorem.
\item \textbf{Confidence}: becomes a theorem once Conjecture~\ref{conj:tame} is proved.
\end{itemize}
\end{conj}

\begin{conj}[Discriminant]\label{conj:disc}
The discriminant for general $(n,k)$ is given (up to multiplicities) by the product of the following factors.
\begin{itemize}
\item Vanishing and collisions of eigenvalues and weights: $\prod\lambda_i\prod\mu_j\prod_{i<i'}(\lambda_i-\lambda_{i'})\prod_{j<j'}(\mu_j-\mu_{j'})$.
\item Degeneration conditions of reflection blocks: $(\lambda_i\mu_j)^m=-\prod_{i'\in P}\lambda_{i'}\prod_{j'\in T_P}\mu_{j'}$ ($m\ge2$, $i\in P$, $j\in T_P$);
      for $m=2$ this reads $\lambda_i\mu_j+\lambda_{i'}\mu_{j'}=0$.
\end{itemize}
Moreover, all the new components appear as ``confluences of exponential factors (critical values)''.
\begin{itemize}
\item \textbf{Evidence}: exact agreement for $(2,2)$ (Theorem~\ref{thm:disc}). The degeneration conditions are derived from $w_i=0$ in Proposition~\ref{prop:block}.
\item \textbf{Confidence}: medium. Blocks with $m\ge3$, and confluences between critical values of different blocks, have not been checked.
\end{itemize}
\end{conj}

\begin{conj}[$D$-module]\label{conj:dmod}
For generic $A,D$, the $D$-module of the oscillatory integral $\int e^{-f/\hbar}$ has the following properties.
\begin{enumerate}
\item Its rank is $\mu(n,k)$; $\hbar=0$ is an irregular singular point of Poincar\'e rank $1$ and $\hbar=\infty$ is a regular singular point.
\item The irregular type (exponential factors) is given by $\{-\frac14\sum_Pm_Ps_P^2\}$ (Theorem~\ref{thm:count}).
\item The Stokes matrices are given by the intersection matrix of a distinguished basis of vanishing cycles.
      Within the range of positive real parameters, the Stokes matrices are constant as long as the discriminant is not crossed.
\end{enumerate}
\begin{itemize}
\item \textbf{Evidence}: (1) and (2) follow from tameness and the general theory of Brieskorn lattices, and were checked for $(1,1),(2,1),(3,1),(2,2)$.
      (3) is an expectation from Picard--Lefschetz theory; the coefficient $-1$ was checked for $(1,1)$.
\item \textbf{Confidence}: high for (1) and (2) under Conjecture~\ref{conj:tame}; medium for (3).
\end{itemize}
\end{conj}

\begin{conj}[Real connecting orbits and intersections of vanishing cycles]\label{conj:connect}
For real critical points $p,q$ whose indices differ by $1$, the intersection number of their vanishing cycles equals the (oriented) number of connecting orbits of the real Oja--Brockett flow joining $p$ and $q$.
In particular, the remainder $Q_{n,k}$ in the strong Morse inequalities (Section~\ref{sec:shell}) can be computed from these intersection numbers.
\begin{itemize}
\item \textbf{Evidence}: for $(1,1)$, the intersection numbers $\pm1$ of the vanishing cycles of the origin and of $\pm1$ agree with the fact that there is exactly one real connecting orbit $0\to\pm1$ each.
      The claim is of the same type as the method of A'Campo and Gusein-Zade~\cite{ACampo,GZ} for real morsifications in two variables.
\item \textbf{Confidence}: low to medium. For $k\ge2$ the vanishing cycles of non-real critical points also take part in the intersections, so a modification may be needed.
\end{itemize}
\end{conj}

\begin{rem}[Generating function of the counts]
Since $b_r$ is a sum over set partitions, it has an exponential generating function:
\[
  b_r=(r!)^2\,[x^r]\exp\Bigl(\sum_{m\ge1}\frac{h_m}{(m!)^2}x^m\Bigr),\qquad h_1=1,\ h_2=2,\ h_m=m2^{m-1}\ (m\ge3).
\]
Indeed it reproduces $b_2=4$, $b_3=36$, $b_4=464$.
The ratios $b_r/r!$ grow as $1,1,2,6,19.3,73.3$; for large $k$ most critical points are non-real.
\end{rem}

\section{Conjectures on the Gauss--Manin system}\label{sec:conjGM}

\begin{conj}[Spectrum at infinity]\label{conj:spectrum}
\begin{enumerate}
\item For $k=1$, the spectrum at infinity is given for all $n$ by the formula of Proposition~\ref{prop:spectrum}.
\item For general $(n,k)$ as well, the spectrum at infinity is independent of $\lambda,\mu$ (off the discriminant) and symmetric about $nk/2$.
\end{enumerate}
\begin{itemize}
\item \textbf{Evidence}: (1) was computed for $n\le5$. The symmetry in (2) follows from Sabbah's general theory under tameness (Conjecture~\ref{conj:tame});
      independence of the parameters follows from the local constancy of the spectrum off the discriminant.
\item \textbf{Task}: for $(2,2)$, \texttt{goodBasis} stops. A promising approach is to decompose the Gauss--Manin system under the sign group $(\Z/2)^{n+k}$ and compute piece by piece.
\end{itemize}
\end{conj}

\begin{conj}[Factorization of Hessian determinants]\label{conj:detH}
At every (real or non-real) equilibrium, the Hessian determinant $\det\Hess_Yf$ is, up to a constant factor, a product of
$\lambda_i$, $\mu_j$, collision factors $\lambda_i-\lambda_{i'}$, $\mu_j-\mu_{j'}$, and degeneration factors of reflection blocks ($\lambda_i\mu_j+\lambda_{i'}\mu_{j'}$ for $m=2$).
Moreover, the product over all equilibria gives the discriminant (in a form with multiplicities).
\begin{itemize}
\item \textbf{Evidence}: proved for real equilibria in Theorem~\ref{thm:linearization}; for the non-real equilibria of $(2,2)$, Proposition~\ref{prop:detnonreal}.
\end{itemize}
\end{conj}

\begin{conj}[Brockett--Wishart representation and holonomy]\label{conj:bw}
In the representation \eqref{eq:bw}, the Gauss--Manin system of $Z(s)$ can be constructed, from the holonomic system satisfied by the Brockett partition function $\mathcal B_s$ (the system of PDEs for ${}_0F_0$ of two matrix arguments~\cite{Muirhead}) and the integral over $G$, as a ``Wishart-type direct image of the $D$-module of the Brockett flow''.
In particular, the rank $\mu(n,k)$ of the Gauss--Manin system can be explained as a combination of the rank on the Brockett side and the contribution of $G$.
\end{conj}

\begin{prob}[Transition rates for general $k$]
Determine all saddles of index $1$ governing transitions between minima of the noisy Oja--Brockett flow \eqref{eq:langevin}, and write the Eyring--Kramers transition rates in closed form using Theorem~\ref{thm:linearization}.
\end{prob}

\begin{prob}[All orders of the asymptotic expansion]
Derive from the Gauss--Manin system a recurrence for the coefficients $a_k$ of the asymptotic expansion around a minimum, and confirm that the $\Delta$ in their growth $(k-1)!/\Delta^k$ is ``the difference from the nearest intersecting critical value''.
Explain quantitatively, for the example $(2,2)$ ($\Delta=\frac14$), why the leading-order approximation converged slowly.
\end{prob}

\section{Directions of generalization}\label{sec:generalization}

\subsection{Non-symmetric matrices: the S-Oja--Brockett equation}

For non-symmetric $A$, Yoshizawa~\cite{Yoshizawa23} considered the $S$-weighted flow
$\dot X=AXB-XBX^{\top}SAX$ ($S$ a positive definite solution of $A^{\top}S=SA$) and showed that it is the gradient flow of the potential
$g(X)=\frac14\tr((SAXBX^{\top})^2)-\frac12\tr(SA^2XB^2X^{\top})$.
The transformation to $\tilde A=\sqrt S A\sqrt S^{-1}$ (symmetric) reduces it to the YHS case.
Since this reduction is a linear change of variables, \textbf{the structure of the complex critical points of the S-Oja--Brockett potential (real/non-real classification, the number $\mu(n,k)$, critical values, bouquet) is determined by the eigenvalues of the symmetrization and given by the same formulas as in the YHS case} (Theorem~\ref{thm:symmetrizer}).
A detailed analysis of band matrices was carried out in Sections~\ref{sec:SOB}--\ref{sec:bandsummary}. When $A$ has complex eigenvalues (the extension to general square matrices by Tsuzuki and Ohki~\cite{TsuzukiOhki}), however, the structure of the real world itself changes, and a separate study is needed.

\subsection{Repeated weights or eigenvalues}

If the $\mu_j$ or $\lambda_i$ are repeated, $f$ becomes a Morse--Bott function, and its critical points appear as $O(m)$-orbits (real) or quadrics (complex).
The complete classification of the real critical sets and the Morse--Bott property were obtained in Theorem~\ref{thm:bstratum}, and the Euler characteristic of the generic fibre for $k=1$ in Theorem~\ref{thm:chimult}. What remains is the following.
\begin{prob}
For $k\ge2$ with multiplicities, classify the complex critical sets and find an analogue of the bouquet in which vanishing cycles are replaced by ``vanishing manifolds'' (a Morse--Bott version).
In connection with the escape of non-real critical points to infinity (Section~\ref{sec:escape}), determine the number $\lambda$ of vanishing cycles at infinity.
For $(2,2)$ with $\lambda_1=\lambda_2$, the $8$ non-real points escape, so $\lambda\ge8$ is expected.
\end{prob}

\subsection{Other eigenvalue dynamical systems}

\begin{prob}[Toda flow and QR flow]
The QR algorithm is the time-one map of the Toda flow~\cite{Symes,DNT}, and the Toda lattice gives the quantum cohomology of flag manifolds~\cite{Kostant79,GiventalKim}.
The mirror (Landau--Ginzburg potential) of the flag manifold has $n!$ critical points,
the same as the number of real critical points of the Oja--Brockett potential with $k=n$ and all columns nonzero ($n!$ up to signs).
Compare their vanishing cycles and Stokes structures.
\end{prob}

\subsection{Lie-theoretic generalizations}

The Oja--Brockett potential is equivariant under the action $X\mapsto gXh^{\top}$ of $O(n)\times O(k)$ ($A\mapsto gAg^{\top}$, $D\mapsto hDh^{\top}$),
and $XDX^{\top}$ is a quantity resembling a moment map.
\begin{prob}
Construct analogous potentials with $(O(n),O(k))$ replaced by other pairs of compact Lie groups (e.g.\ real forms of $U(n)\times U(k)$, symplectic groups).
Examine whether the complex Householder reflections appearing in the block structure of critical points are replaced by reflections of the corresponding Weyl groups.
\end{prob}
\begin{prob}[Monodromy group]
Determine the monodromy group induced on $H_{nk-1}(f^{-1}(c);\Z)\cong\Z^{\mu}$ by the fundamental group of the complement of the discriminant.
Examine whether it is generated by the $S_n\times S_k$ coming from permutations of $\lambda$ and $\mu$ and by Picard--Lefschetz reflections.
\end{prob}

\subsection{Unification with the adjoint quotient and the Hotta--Kashiwara system}

\begin{prob}
Regarding the oscillatory integral $\int e^{-f/\hbar}dX$ as a function of $A$ (or $\lambda$), study it as a holonomic $D$-module on $\mathrm{Sym}_n$.
Examine whether its characteristic variety and singular locus coincide with the discriminant of Conjecture~\ref{conj:disc}, and whether it can be related to the Hotta--Kashiwara system (Section~\ref{sec:adjoint}) by Fourier transform or otherwise.
\end{prob}

\begin{prob}[Thom--Boardman theory and the projection of the incidence variety]\label{prob:thom}
Consider the projection $\pi$ from the incidence set $\mathcal I=\{(A,D,Y):AYD=YG\}$ to parameter space.
The kernel of $d\pi$ equals $\ker\Hess_Yf$, and the discriminant is the set of singular values of $\pi$.
Apply the Thom polynomials $\mathrm{Tp}(\Sigma^1)=c_1(\nu)$, $\mathrm{Tp}(A_2)=c_1(\nu)^2+c_2(\nu)$ ($\nu=\pi^*T\mathcal P-T\mathcal I$)~\cite{Thom,Boardman,Porteous} to this map.
Three points require care.
\begin{enumerate}
\item The space of positive definite matrices is contractible, so ordinary cohomology yields nothing; one must work with $O(n)\times O(k)$-equivariant cohomology (or universal bundles over flag manifolds)~\cite{Fulton}.
\item After complexification $\pi$ is not proper: at collisions non-real critical points escape to infinity (Section~\ref{sec:escape}), so contributions in a compactification including infinity must be counted.
\item Besides collision factors, the discriminant has components such as $\lambda_i\mu_j+\lambda_{i'}\mu_{j'}=0$ (Conjecture~\ref{conj:disc}), where the degeneration is a pitchfork (multiplicity $2$).
\end{enumerate}
\end{prob}

\subsection{Applications to numerical analysis}

\begin{prob}
In the discrete-time Oja rule and in the QR method, convergence slows down when the initial value is close to the stable manifold of an unstable equilibrium.
Quantify this delay in terms of the index formula (Proposition~\ref{prop:index}) and vanishing cycles.
Also examine whether non-real critical points influence the behaviour of real iterations (for example, when the parameters are close to the new component of the discriminant).
\end{prob}

\appendix
\part{Appendix}

\section{Record of computations}\label{app:computations}

\begin{center}
\small
\begin{longtable}{@{}p{0.28\textwidth}p{0.36\textwidth}p{0.28\textwidth}@{}}
\toprule
Content & Method & Result\\
\midrule
\endhead
Check of the YHS gradient & Comparison with $A^{-1}(\nabla f)D^{-1}$ for random $X$ & Agreement\\
Real critical points, index formula & Numerical Hessians at all critical points & Agreement for $6$ choices of $(n,k)$\\
Completeness of real critical points, $(3,2)$ & $3000$ runs of a nonlinear solver & $37$ points\\
Index generating function \eqref{eq:P} & Full enumeration and symbolic computation & Agreement in $10$ cases\\
Indices on the Stiefel manifold & Hessians restricted to tangent spaces & Agreement for $(3,2),(4,2),(4,3)$\\
Strong Morse inequalities for shells & Polynomial division & $Q\ge0$ ($10$ cases)\\
Complexified flow & Numerical integration of ODEs & $\mathrm{Im}f$ conserved ($10^{-8}$)\\
Tameness for $k=1$ & Minimization of $\|\nabla f\|$ on complex spheres & Increases with the radius\\
Euler characteristic for $k=1$ & Stratification, squaring map, Riemann--Hurwitz & $1+(-1)^{n-1}(2n+1)$\\
Curve configuration for $n=3$ & Intersections and tangencies with sympy & Tangency values $=-a_k^2/4$\\
Dimension $\mu(n,k)$ of the Jacobian algebra & Singular \texttt{vdim(std(jacob(f)))} & Table~\ref{tab:mu}\\
Sets of critical values & Elimination in Singular $\to$ roots of minimal polynomials & Agreement for $(2,2),(3,2),(3,3)$\\
Non-real critical points of $(2,2)$ & Exact solution with sympy & $8$ points, critical value $\frac12\lambda_1\lambda_2\mu_1\mu_2$\\
Reconstruction of $3\times3$ blocks & Construction of $X$ from Proposition~\ref{prop:block} & $\|\nabla f\|<10^{-8}$, nondegenerate\\
Tameness test & Singular with $W$ as a parameter & $\mu=d$ for $(2,1),(3,1),(2,2)$\\
 & Random rational $W$ & $61=61$ for $(3,2)$\\
Discriminant of $(2,2)$ & Elimination and factorization in Singular & Theorem~\ref{thm:disc}\\
Approach to collisions & Newton continuation & $|X|\sim\text{gap}^{-1/2}$\\
Monodromy & Continuation along complex loops & $4$ transpositions (per loop)\\
Real parts of vanishing circles & Newton projection & $S^1,S^0,\emptyset$\\
Gauss--Manin system & Linear algebra of integration-by-parts relations (sympy) & \eqref{eq:GM11} etc.\\
Numerical check of the GM system, $(2,1)$ & Numerical differentiation of double integrals & Relative error $10^{-6}$ to $10^{-8}$\\
Irregular type & Characteristic polynomial of multiplication by $f$ on the Jacobian algebra & Table in Section~\ref{sec:irregtype}\\
Stokes jump & Numerical construction of thimbles and integration & Ratio $\to-1$\\
Tameness test (recheck) & \texttt{isTame} of Singular's \texttt{gmspoly.lib} & Tame for $(1,1),(2,1),(3,1),(2,2)$\\
Good basis, spectrum & \texttt{goodBasis} ($k=1$, $n\le5$) & Proposition~\ref{prop:spectrum}\\
Rayleigh representation, $k=1$ & Direct integration vs.\ \eqref{eq:rayleigh} & Agreement to $10$ digits\\
Brockett--Wishart representation, $(2,2)$ & Four-dimensional lattice integral vs.\ three-dimensional integral & Relative error $4\times10^{-6}$\\
Linearization spectrum & Numerical Hessians in $Y$-coordinates & Agreement for $4$ choices of $(n,k)$\\
Hessian determinants at non-real points & Exact solution with sympy & Formula \eqref{eq:detHnonreal}\\
Leading coefficients & Brockett--Wishart representation for $s\le128$ & Ratio $\to1$\\
Growth of asymptotic coefficients & Coefficients of Bessel functions & Ratio $\approx4(k-1)$\\
Figure of $V(c)$ & Sums of roots; numerical differentiation of areas on a grid & Figure~\ref{fig:volume}\\
\bottomrule
\end{longtable}
\end{center}
The parameters used in the computations are stated in the main text.
The code is written in Python (numpy, scipy, sympy, matplotlib) and Singular~\cite{Singular}, and is included with the source files.

\section*{Acknowledgements}
\addcontentsline{toc}{section}{Acknowledgements}
The motivation for deepening the study of the Oja--Brockett flow came in particular from the exchanges at the Japan--Australia Singularity Theory workshops held at Saitama University in 2024 and at the University of Sydney in 2026. The author is deeply grateful to all those involved.

\end{document}